\documentclass[11pt,a4paper,reqno]{amsart}
\usepackage[text={156mm,234mm},centering]{geometry}
\usepackage{amsmath,amssymb,mathtools}
\usepackage{microtype}
\numberwithin{equation}{section}
\usepackage[foot]{amsaddr}
\usepackage{mathrsfs}
\usepackage{needspace}
\usepackage[hidelinks]{hyperref}
\usepackage{xcolor}
\allowdisplaybreaks

\newtheorem{corollary}{Corollary}[section]
\newtheorem{lemma}[corollary]{Lemma}
\newtheorem*{ack}{Acknowledgements}
\newtheorem*{ai}{Declaration of AI Use}
\newtheorem{theorem}[corollary]{Theorem}
\newtheorem{proposition}[corollary]{Proposition}
\newtheorem*{proposition*}{Proposition}
\newtheorem*{theoremAintro}{Theorem~\ref{thm:A}}
\newtheorem*{theoremBintro}{Theorem~\ref{thm:B}}
\theoremstyle{definition}
\newtheorem{convention}[corollary]{Convention}
\newtheorem{definition}[corollary]{Definition}
\newtheorem{example}[corollary]{Example}
\newtheorem{remark}[corollary]{Remark}
\newtheorem*{remark*}{Remark}

\title[Koszul duality with commutation factors]
{Koszul Duality with Commutation Factors in Deformation Quantization}

\author[R. Chen]{Ruobing Chen\textsuperscript{1}}
\author[Z. Li]{Zhuyang Li\textsuperscript{1}}
\author[G. Sharygin]{Georgy Sharygin\textsuperscript{2,3,4}}

\address{\textsuperscript{1}\,School of Mathematics,
  Sichuan University, Chengdu 610064, P.R. China}

\address{\textsuperscript{2}\,NRC ``Kurchatov institute'',
  Kurchatov square, 1, 123182, Moscow, Russia}

\address{\textsuperscript{3}\,MIPT, Institutskii per.~9,
  141700, Dolgoprudny, Russia}

\address{\textsuperscript{4}\,Lomonosov MSU,
  Leninskie Gory dom~1, 119991, Moscow, Russia}

\email{astrocola@163.com \textnormal{(Chen)}}
\email{lzyscdx2020@163.com \textnormal{(Li)}}
\email{sharygin@itep.ru \textnormal{(Sharygin)}}
\date{}

\hypersetup{bookmarksdepth=3}

\begin{document}
\setcounter{secnumdepth}{3}
\setcounter{secnumdepth}{3}

\begin{abstract}
Shoikhet showed that, for a quadratic Poisson structure on a
finite-dimensional vector space, the polynomial algebra and its Koszul dual
exterior algebra admit deformation quantizations that remain Koszul dual.
Calaque, Felder, Ferrario, and Rossi proved the result for Kontsevich's
quantization by establishing two-brane formality.

The current paper generalizes their results to bigraded spaces. More precisely, let $X$ be a finite-dimensional complex vector space with a cohomological grading and an internal grading by an abelian group equipped with a commutation factor.
Given a formal quadratic Poisson bivector on $X$, we use the two-brane construction to deform the braided symmetric algebras on $X^\vee$ and $X[-1]$ to quadratic Koszul algebras over $\mathbb C[[\hbar]]$.
We show that these algebras remain Koszul dual.
\end{abstract}

\maketitle

\setcounter{tocdepth}{1}
\tableofcontents

\section{Introduction}
\label{sec:introduction}

For a finite-dimensional complex vector space $X$, the polynomial algebra
$\mathrm{Sym}(X^\vee)$ and the exterior algebra $\bigwedge X$ are Koszul dual. A quadratic Poisson bracket on $\mathrm{Sym}(X^\vee)$ induces
a quadratic graded Poisson bracket on $\bigwedge X$. The problem is to quantize these brackets
by a formality morphism so that the deformed algebras remain Koszul dual.
Shoikhet \cite[\S0.3]{ShoikhetKoszul} proved that Koszul duality is preserved by universal quantizations
obtained from Tamarkin's formality theorem \cite{Tamarkin1998}.
Calaque, Felder, Ferrario, and Rossi \cite[Theorem~8.6]{CFFR}
established the corresponding result for Kontsevich's quantization
\cite{Kontsevich}.

Given two linear subspaces $U,V\subseteq X$, the two-brane construction in \cite[\S6.2]{CFFR} gives algebras $A,B$
and an $A_\infty$ $A$--$B$ bimodule $K$.
The triple $(A,B,K)$ determines an $A_\infty$ category with two objects.
The formality morphism takes values in the Hochschild cochains of this category and allows us to deform $A$, $B$, and $K$ simultaneously.
For the polynomial and exterior
algebras, the derived actions on the deformation of $K$ induce the Ext
algebra isomorphisms in the quadratic case.

We adapt the two-brane construction to finite-dimensional complex vector spaces
with an internal grading by an abelian group $G$, a commutation factor
$\varepsilon:G\times G\to\mathbb C^\times$, and an independent cohomological
grading. For $U=X$ and $V=0$, a formal quadratic Poisson bivector deforms $A$ and $B$ to $A_\hbar$ and $B_\hbar$, respectively. For each of these algebras, the direct sum of its tensor-length components is a quadratic Koszul algebra.
Theorem~\ref{thm:B} shows that the first unsuspended Taylor components of the derived actions on the deformed bimodule induce the Ext algebra isomorphisms both before and after completion in each fixed bidegree.
In the completed case,
we compute Ext using continuous Hom.

\subsection{Internal and cohomological gradings}
\label{sec:intro-grading}

Fix an abelian group $G$.
A commutation factor on $G$ is a bicharacter $\varepsilon:G\times G\to \mathbb C^\times $ satisfying $\varepsilon(\alpha,\beta)\varepsilon(\beta,\alpha)=1$ for all $\alpha,\beta\in G$ \cite{ScheunertConference}.
The grading group $\widehat G$ and its commutation factor are 
$$
\widehat G\mathrel{:=} G\oplus \mathbb Z_{\mathrm{coh}},\quad \widehat \varepsilon((\alpha,p),(\beta,q)) \mathrel{:=}\varepsilon(\alpha,\beta)(-1)^{pq}.
$$
The braiding sends $v\otimes w$ to $\varepsilon(\alpha,\beta)(-1)^{pq}w\otimes v$ for homogeneous elements $v,w$ of degrees $(\alpha,p)$ and $(\beta,q)$, respectively.
For $G=\mathbb Z$ and $\varepsilon(i,j)=(-1)^{ij}$, the resulting braiding agrees with the bigraded sign convention in \cite[Appendix to \S1, p.~64]{deligne1999notes}.

The diagonal values $\varepsilon(\alpha,\alpha)$ do not determine $\varepsilon$. For example, take
$$
G=\mathbb Z/2\times \mathbb Z/2,\quad \varepsilon((a,b),(c,d))=(-1)^{ad+bc}.
$$
Here $\varepsilon(\alpha,\alpha)=1$ for every $\alpha\in G$, whereas $\varepsilon((1,0),(0,1))=-1$.

For any commutation factor $\varepsilon$ on an abelian group $G$, there exists a normalized group $2$-cocycle $\sigma:G\times G\to\mathbb C^\times$ such that the twisted commutation factor on $G$ is the super commutation factor
$$
\varepsilon^\sigma(\alpha,\beta)=\varepsilon(\alpha,\beta)\frac{\sigma(\alpha,\beta)}{\sigma(\beta,\alpha)}=(-1)^{p_\varepsilon(\alpha)p_\varepsilon(\beta)},
$$
where $p_\varepsilon:G\to\mathbb Z/2\mathbb Z$ is determined by $\varepsilon(\alpha,\alpha)=(-1)^{p_\varepsilon(\alpha)}$ \cite[Theorem~2.3]{BahturinMontgomery} (see also \cite{Pop}). For finitely generated $G$, the categorical formulation is given in \cite[Remark~2.6]{CovoloMichel}.

Throughout, let $X$ be a finite-dimensional $\widehat G$-graded vector space over $\mathbb C$. For a $\widehat G$-graded vector space $M$, the shift is $M[r]^{(\alpha,p)}=M^{(\alpha,p+r)}$, and the suspension $s:M\to M[1]$ has degree $(0,-1)$.
The tensor and shift conventions for the bar, Koszul and Hochschild complexes are fixed in \S\ref{subsec:grading-conventions}.

\subsection{Deformation quantization and two-brane formality}
\label{sec:intro-quantization}
The two-brane construction of \cite{CFFR} arises from the Poisson sigma model with coisotropic boundary conditions \cite{cattaneo2004}.
For graded subspaces $U,V\subseteq X$, set
$$
\begin{gathered}
 A\mathrel{:=}\widehat S_{\widehat\varepsilon}(U^\vee\oplus(X/U)[-1]),\qquad B\mathrel{:=}\widehat S_{\widehat\varepsilon}(V^\vee\oplus(X/V)[-1]),\\
 K\mathrel{:=}\widehat S_{\widehat\varepsilon}\bigl((U\cap V)^\vee\oplus(X/(U+V))[-1]\bigr).
\end{gathered}
$$
Here $\widehat S_{\widehat\varepsilon}$ denotes the symmetric algebra completed in tensor length in each $\widehat G$-degree, as in \eqref{eq:degreewise-symmetric-completion}.
The homogeneous components of $A$, $B$ and $K$ are linearly compact.
As in \S\ref{subsec:two-brane-data}, fix a homogeneous decomposition of $X$ adapted to $U,V$ and an
ordered homogeneous basis compatible with this decomposition.
The products on $A$ and $B$ and the unsuspended Taylor
components of the $A_\infty$ bimodule structure on $K$ are sums over graphs without Type~I vertices \cite[Proposition~6.5]{CFFR}.

The algebras $A$ and $B$ and the bimodule $K$ define an $A_\infty$ category $\mathrm{Cat}_\infty(A,B,K)$ with
objects $\mathbf c$ and $\mathbf d$.
Its morphism spaces are
$\mathrm{Hom}(\mathbf c,\mathbf c)=A$,
$\mathrm{Hom}(\mathbf d,\mathbf d)=B$,
$\mathrm{Hom}(\mathbf d,\mathbf c)=K$ and
$\mathrm{Hom}(\mathbf c,\mathbf d)=0$.
Write ${{\mathcal{C}}^\bullet(\mathrm{Cat}_\infty(A,B,K))}$ for its continuous Hochschild cochain complex and set
${\widehat{\mathcal T}_{\mathrm{poly},\varepsilon}}(X)
={\widehat S_{\widehat\varepsilon}}(X^\vee\oplus X[-1])$.
The Schouten bracket gives ${\widehat{\mathcal T}_{\mathrm{poly},\varepsilon}}(X)$ a
$\Lambda\mathrm{Lie}_\infty$ structure, that is, a shifted $L_\infty$ structure.
On ${{\mathcal{C}}^\bullet(\mathrm{Cat}_\infty(A,B,K))}$, the Hochschild differential and the
Gerstenhaber bracket determine the $\Lambda\mathrm{Lie}_\infty$ structure.
For $n\ge1$, the sum over graphs with $n$ Type~I vertices in \eqref{eq:unsuspended-taylor-components} defines $\mathcal U_n^\varepsilon$.

\begin{theoremAintro}[{Variant of \cite[Theorem~7.2]{CFFR} and \cite[Theorem~3.5]{CattaneoRossiTorossian}}]
For the chosen adapted decomposition and basis, the maps
$\mathcal U_n^\varepsilon$, $n\ge1$, are the unsuspended Taylor components of a
$\Lambda\mathrm{Lie}_\infty$ quasi-isomorphism
$$
 \mathcal U^\varepsilon:
 {\widehat{\mathcal T}_{\mathrm{poly},\varepsilon}}(X)
 \rightsquigarrow{{\mathcal{C}}^\bullet(\mathrm{Cat}_\infty(A,B,K))}.
$$
Each $\mathcal U_n^\varepsilon$ is jointly continuous on products of homogeneous components.
\end{theoremAintro}

The derived left and right actions
$L_A:A\rightsquigarrow\mathrm{End}^\infty_{-B}(K)$ and
$R_B:B\rightsquigarrow
\mathrm{End}^\infty_{A-}(K)^{\mathrm{op}_{\widehat\varepsilon}}$
are $A_\infty$ quasi-isomorphisms by
Corollary~\ref{cor:keller-condition}.
Here $\mathrm{End}_{-B}^{\infty}(K)$ and
$\mathrm{End}_{A-}^{\infty}(K)$ are the endomorphism dg algebras
of $K$ as a right $A_\infty$ $B$-module and a left $A_\infty$
$A$-module, respectively.
Ferrario also treats the derived actions and their deformations in
\cite[Chs.~6 and~8]{FerrarioThesis}.

{\emergencystretch=2em
Proposition~\ref{prop:taylor-morphism} shows that $\mathcal U^\varepsilon$
is a continuous $\Lambda\mathrm{Lie}_\infty$ morphism.
As a consequence of Keller's condition, the projections $p_A$ and $p_B$ from ${\mathcal{C}}^\bullet(\mathrm{Cat}_\infty(A,B,K))$ to the Hochschild cochains of $A$ and $B$, respectively, are quasi-isomorphisms (Corollary~\ref{cor:hochschild-component-projections}).
Put $W=U^\vee\oplus(X/U)[-1]$ and let $\Psi_J$ be the Fourier isomorphism chosen for $A$ in \S\ref{subsec:fourier-transform}. For $F\in A\widehat\otimes S_{\widehat\varepsilon}^r(W^\vee[-1])$, equation~\eqref{eq:projected-hkr} gives $p_A\mathcal U_1^\varepsilon\Psi_J^{-1}(F)=(-1)^r\mathrm{HKR}_A^\varepsilon(F)$, where $\mathrm{HKR}_A^\varepsilon$ is the continuous HKR map for $A$. Proposition~\ref{prop:hkr} therefore shows that
$p_A\mathcal U_1^\varepsilon$ is a quasi-isomorphism. Since $p_A$
is a quasi-isomorphism, so is $\mathcal U_1^\varepsilon$.\par}

Let $\hbar$ have degree $(0,0)$. A formal graded quadratic Poisson structure on $X$ is a series
$$
 \pi_\hbar\in\hbar\Bigl(\widehat{\mathcal T}_{\mathrm{poly},\varepsilon}(X)^{(0,2)}\Bigr)^{\mathrm{wt}=0}[[\hbar]]
 \qquad\text{with}\qquad
 \{\pi_\hbar,\pi_\hbar\}_{\mathrm{Sch},\varepsilon}=0,
$$
where the weight is $1$ on $X^\vee$ and $-1$ on $X[-1]$.
Maurer--Cartan twisting deforms the structure $\mu_\varepsilon$ of $\mathrm{Cat}_\infty(A,B,K)$ to
$$
 \mu_{\varepsilon,\hbar}=\mu_\varepsilon+
 \sum_{n\ge1}\frac{1}{n!}\mathcal U_n^\varepsilon(\pi_\hbar^{\otimes n}).
$$
The series defining $\mu_{\varepsilon,\hbar}$ converges
$\hbar$-adically in each $\widehat G$-degree. The components of $\mu_{\varepsilon,\hbar}$ with values in $A[[\hbar]]$ and $B[[\hbar]]$ define the
deformed $A_\infty$-algebra structures. Those with values in $K[[\hbar]]$ define the deformed
$A_\infty$-bimodule.

\subsection{Koszul duality under deformation quantization}
\label{sec:intro-koszul}

In the special case $U=X$ and $V=0$, we have
$$
A={\widehat S_{\widehat\varepsilon}}(X^\vee),\qquad
B={\widehat S_{\widehat\varepsilon}}(X[-1]),\qquad
K=\mathbb C.
$$
The subalgebras $S_{\widehat\varepsilon}(X^\vee)\subseteq A$ and
$S_{\widehat\varepsilon}(X[-1])\subseteq B$ are the graded analogues
of the polynomial and exterior algebras, respectively, and are shifted
quadratic duals (\S\ref{subsec:shifted-quadratic-duals}).
We refer to \cite{Priddy,Beilinson1996,PolishchukPositselski2005} for quadratic duality and Koszulity, to \cite{Chenyu} for mixed polynomial and exterior algebras, and to \cite{Braverman1996} for PBW deformations.

We now deform this pair using a formal quadratic Poisson \textit{bivector} in the sense of
Definition~\ref{def:graded-quadratic-poisson}. Thus we take
$$
\pi_\hbar=\sum_{j\ge1}\hbar^j\pi_j,\qquad
\{\pi_\hbar,\pi_\hbar\}=0,\qquad
\pi_j\in
({S_{\widehat\varepsilon}^{2}}(X^\vee)
\cdot{S_{\widehat\varepsilon}^{2}}(X[-1]))^{(0,2)}
\quad(j\ge1).
$$
We assign weights $1$ and $-1$ to $X^\vee$ and $X[-1]$, respectively. Each coefficient $\pi_j$ then has
weight zero, and we give $\hbar$ weight zero as well.
Khoroshkin and Merkulov \cite[\S\S1.2 and~4.2]{KhoroshkinMerkulov} study formality maps on the weight-zero subspaces and
apply them to $\mathbb Z$-graded quadratic Poisson structures.
By Lemma~\ref{lem:binary-support}, the Maurer--Cartan twist by $\pi_\hbar$ produces associative binary products $d_2^{A,\hbar}$ and $d_2^{B,\hbar}$ on $A_\hbar=A[[\hbar]]$ and $B_\hbar=B[[\hbar]]$, respectively.
Both products preserve tensor length.

For $E=A$ or $B$, let $E_{(w)}$ be the component of Adams weight $w$ (tensor length $w$), and put $E_{\hbar,(w)}=E_{(w)}[[\hbar]]$.
Set
$$
 A_\hbar^\circ=\bigoplus_{w\ge0} A_{\hbar,(w)},\qquad
 B_\hbar^\circ=\bigoplus_{w\ge0} B_{\hbar,(w)},\qquad
 K_\hbar^\circ=\mathbb C[[\hbar]].
$$
For each element of $E_\hbar^\circ$, the coefficients of all powers of $\hbar$ are supported in a common finite set of Adams weights. The star products make $A_\hbar^\circ$ and $B_\hbar^\circ$ flat, associative, unital, augmented $K_\hbar^\circ$-algebras, with
$$
 E_\hbar^\circ/\hbar E_\hbar^\circ\cong\bigoplus_{w\ge0}E_{(w)}\subset E.
$$

The unsuspended Taylor components of $\mu_{\varepsilon,\hbar}$
with values in $K[[\hbar]]$ give the $A_\infty$
$A_\hbar$--$B_\hbar$ bimodule $K_\hbar$ on $\mathbb C[[\hbar]]$.
Its restriction to $A_\hbar^\circ$ and $B_\hbar^\circ$
gives the $A_\infty$ $A_\hbar^\circ$--$B_\hbar^\circ$ bimodule
$K_\hbar^\circ$.
The left $A_\hbar$-module and right $B_\hbar$-module structures on
$K_\hbar$ are induced by the augmentation maps
(Lemma~\ref{lem:formal-augmentation}).

For $A_\hbar^\circ$ and $B_\hbar^\circ$ we compute Ext in the module categories of
\S\ref{subsec:ext-categories}, with gradings by $\widehat G$ and by Adams weight.
For $A_\hbar$ and $B_\hbar$, Ext is computed by continuous Hom
from the Koszul resolutions of Proposition~\ref{prop:deformed-koszul-resolutions}. 

\begin{theoremBintro}[{Variant of \cite[Theorem~8.6]{CFFR}}]
For the formal quadratic Poisson bivector $\pi_\hbar$ fixed above,
$A_\hbar^\circ$ and $B_\hbar^\circ$ are Koszul with respect to Adams weight. 
\par\smallskip\noindent\textup{(i)} The derived actions
$$
L_{A,\hbar}:A_\hbar\rightsquigarrow \mathrm{End}^\infty_{-B_\hbar}(K_\hbar),\qquad R_{B,\hbar}:B_\hbar\rightsquigarrow \mathrm{End}^\infty_{A_\hbar-}(K_\hbar) ^{\mathrm{op}_{\widehat\varepsilon}}
$$
are $A_\infty$ morphisms over $\mathbb C[[\hbar]]$. Their first unsuspended Taylor components $L_{A,\hbar,1}$ and $R_{B,\hbar,1}$ restrict to $A_\hbar^\circ$ and $B_\hbar^\circ$, respectively, and induce
isomorphisms of $\widehat G$-graded $\mathbb C[[\hbar]]$-algebras that,
for each $w\ge0$, identify $A_{\hbar,(w)}$ and $B_{\hbar,(w)}$ with the
respective Ext summands in resolution degree $w$:
$$
A_\hbar^\circ\cong \mathrm{Ext}^{\bullet}_{-B_\hbar^\circ} (K_\hbar^\circ,K_\hbar^\circ),\qquad B_\hbar^\circ\cong \mathrm{Ext}^{\bullet}_{A_\hbar^\circ-} (K_\hbar^\circ,K_\hbar^\circ) ^{\mathrm{op}_{\widehat\varepsilon}}.
$$
\par\smallskip\noindent\textup{(ii)} After completion in each fixed $\widehat G$-degree, $L_{A,\hbar,1}$ and $R_{B,\hbar,1}$
induce isomorphisms of $\widehat G$-graded $\mathbb C[[\hbar]]$-algebras
$$
A_\hbar\cong \mathrm{Ext}^{\bullet}_{-B_\hbar}(K_\hbar,K_\hbar),\qquad B_\hbar\cong \mathrm{Ext}^{\bullet}_{A_\hbar-}(K_\hbar,K_\hbar) ^{\mathrm{op}_{\widehat\varepsilon}}.
$$
The multiplications on Ext are defined by~\eqref{eq:totalized-yoneda} and
\eqref{eq:completed-yoneda-product}.
The opposite products use the commutation factor $\widehat\varepsilon$ on $\widehat G$.
\end{theoremBintro}

Shoikhet \cite[\S2.6]{ShoikhetPBW2007} conjectured that symmetrization induces an algebra isomorphism from the Kontsevich star algebra to the PBW algebra obtained from the deformed cobar relations. 
 Calaque, Felder, and Rossi \cite[Theorem~1.1]{CFR} obtain such an isomorphism by correcting the symmetrization map.
The correction is in general nontrivial.
They recover the relations from the cobar differential
associated with the deformed $A_\infty$ structure on the Koszul dual exterior algebra~\cite[Theorem~2.7]{CFR}.
 Theorem~\ref{thm:relations} gives the following quadratic presentation
for each $E\in\{A,B\}$:
$$
{T_{\mathbb C[[\hbar]]}}(E_{\hbar,(1)})
/\langle {R_{E,\hbar}^{(2)}}\rangle\cong E_\hbar^\circ,\qquad
{R_{E,\hbar}^{(2)}}=\ker\bigl(
d_2^{E,\hbar}:E_{\hbar,(1)}^{\otimes_{\mathbb C[[\hbar]]}2}
\to E_{\hbar,(2)}\bigr).
$$
For $E=A,B$, the corresponding presentation of $E_\hbar$ is
obtained by completing the tensor algebra and taking the closure
of $\langle R_{E,\hbar}^{(2)}\rangle$ in each $\widehat G$-degree; see
Corollary~\ref{cor:complete-quadratic-presentations}.

For example, the quantum plane with $q\in\mathbb C^\times\setminus\{1,-1\}$ has generators $x,y$ and relation
$xy=qyx$.
With the commutation factor and degrees specified in Example~\ref{ex:quantum-plane}, take $X^\vee=\mathbb Cx\oplus\mathbb Cy$.
Choose $\theta_x,\theta_y\in X[-1]$ so that
$s\theta_x,s\theta_y$ are dual to $x,y$, respectively.
For $\lambda\in\mathbb C$, the formal bivector $\pi_\hbar=-\hbar q^{-1}\lambda xy\theta_x\theta_y$ deforms $xy=qyx$ to
$$
xy=q_\hbar yx,\qquad
q_\hbar=q(1-\lambda\hbar)+O(\hbar^2).
$$
For the presentations of both deformed algebras, see Example~\ref{ex:quantum-plane}.

\subsection{Relation to previous work}
\label{sec:intro-positioning-examples}

Keller \cite[\S\S8.2 and~10.2]{KellerDerivingDG} treats
equivalences between derived categories of dg modules and
Koszul duality through dg bimodules.
For the two-object $A_\infty$ category, we verify Keller's condition in the sense of \cite[\S1.5]{CFFR}.

Ferrario, Rossi, and Willwacher
\cite[Theorem~1.1]{FRW}
establish an $A_\infty$-bimodule quasi-isomorphism between
the classical two-brane $A_\infty$-bimodule $K$ and the
Koszul complex in the polynomial--exterior case.
In Appendix~\ref{app:relative-comparisons}, we construct
continuous $A_\infty$ $A$--$B$ bimodule quasi-isomorphisms
$\mathcal K_K(A;K)\to\mathcal B_K(A;K)
\overset{\mu}{\rightsquigarrow}K$.
For a finite-dimensional complex Lie algebra $\mathfrak g$,
Rossi \cite[Proposition~6.1]{rossi2013}
identifies $\mathrm U(\mathfrak g)$ with the Kontsevich deformation of
$\mathrm{Sym}(\mathfrak g)$. He then compares the Chevalley--Eilenberg resolution $\mathrm
U(\mathfrak g)\otimes\bigwedge\mathfrak g$ with the two-brane bimodule for the linear Poisson structure on
$\mathfrak g^\vee$ by $A_\infty$ bimodule quasi-isomorphisms~\cite[Theorem~7.1]{rossi2013}.
Chevalley--Eilenberg complexes and Koszul resolutions in
the color setting are developed in
\cite[\S4]{oystaeyen2006}.

Ferrario \cite[Theorem~1]{ferrario2012} proves that deformation
quantization of quadratic Poisson structures preserves
$A_\infty$-Morita equivalence for a pair of Koszul-dual
$A_\infty$-algebras. Lu, Palmieri, Wu, and Zhang
\cite[\S5.2]{lu2008koszul} establish equivalences between certain triangulated subcategories of the derived categories
of an Adams-connected $A_\infty$-algebra and its Koszul dual.

For Keller admissible triples, Liao and Seol
\cite[Theorem~4.10]{LiaoSeol2023} use direct sum totalization to compute
Hochschild cohomology and prove that the Hochschild cohomologies
of the two dg algebras are isomorphic as Gerstenhaber algebras.
Guan, Holstein, Lazarev, and Rasmussen
\cite[Theorem~4.7 and Corollary~4.12]{GuanHolsteinLazarevRasmussen2026}
study Morita invariance and Koszul duality for Hochschild
cohomology of the second kind, defined using twisted
derived categories.
In Section~\ref{sec:keller-hochschild} we form the Hochschild cochain complexes by taking the product over all arities, using continuous maps on completed tensor products of $A$, $B$, and $K$.

Willwacher \cite[Theorem~7]{WillwacherModules} constructs
a Poisson structure on $\mathbb R^n$ that vanishes at
the origin. For this Poisson structure, one cannot deform evaluation at the origin into a character of the Kontsevich
star algebra using differential operators at the origin.

Kajiura and Stasheff \cite{Stasheff2006} use open-closed homotopy algebras to describe deformations of
$A_\infty$ algebras by $L_\infty$ algebras.
For stable formality morphisms of CFFR type, Willwacher
\cite[\S5, Proposition~2]{Willwacher2015}
identifies the brane and curvature characteristic
functions.
Merkulov and Willwacher \cite{MerkulovWillwacherTwoStep}
construct explicit quantizations of Poisson structures
and Lie bialgebras in two steps.

\subsection{Organization of the paper}
\label{sec:intro-roadmap}

The reader may skip Section~\ref{sec:notation-conventions} on a first reading and refer back to it as needed.

Section~\ref{sec:notation-conventions} reviews graded vector spaces with
linearly compact homogeneous components and fixes conventions for
$A_\infty$ and $\Lambda\mathrm{Lie}_\infty$ algebras and for bar and
Koszul complexes.
In Section~\ref{sec:schouten}, we introduce directed graphs to describe the Schouten bracket and the insertion of graph operations. Section~\ref{sec:two-brane} constructs the two-brane bimodule, and
Sections~\ref{sec:keller-hochschild} and~\ref{sec:formality} use the derived actions and Hochschild projections
to prove Theorem~\ref{thm:A}.
In Section~\ref{sec:formal-koszul} we deform $A$, $B$, and $K$ simultaneously by Maurer--Cartan twisting.
When $U=X$, $V=0$, and $\pi_\hbar$ is a formal quadratic Poisson bivector, we prove Koszul duality both
before and after completion (Theorem~\ref{thm:B}).
Section~\ref{sec:quadratic-presentations} derives the quadratic presentations and applies them to two quantum planes in \S\ref{subsec:quantum-planes}.

Appendix~\ref{app:sign-calculations} contains the suspension and sign
calculations, including the sign of the star graph used in \S\ref{subsec:first-component}.
Appendix~\ref{app:configuration-bimodule} contains the configuration-space calculations.
In Appendix~\ref{app:continuous-module-comparisons}, we give the calculations used for Keller's condition and the derived right action.
Appendix~\ref{app:relative-comparisons} compares the relative bar and Koszul complexes as $A_\infty$ $A$--$B$ bimodules.

\section{Preliminaries and conventions}\label{sec:notation-conventions}
In this section, we fix our conventions for gradings, signs, completed tensor products, and continuous Hom.
For bar and Koszul complexes formed with completed tensor products, the direct sum over resolution degrees carries the coproduct topology.

\subsection{Degrees, shifts and signs}\label{subsec:grading-conventions}

\subsubsection{Graded spaces, shifts and tensor products}\label{subsec:degrees-and-shifts}
Let $W,V$ be vector spaces graded by $\widehat G=G\oplus\mathbb Z_{\mathrm{coh}}$.
For $w\in W^{(\alpha,p)}$, write $\deg w=(\alpha,p)$ for its degree, $\deg_G w=\alpha$ for its \textit{internal degree}, and $|w|=p$ for its \textit{cohomological degree.}
The commutation factor $\varepsilon$ on $G$ extends to $\widehat G$ by
$$
\widehat\varepsilon\bigl((\alpha,p),(\beta,q)\bigr)=\varepsilon(\alpha,\beta)(-1)^{pq}.
$$
A linear map $f:W\to V$ has degree $c=(\alpha,p)\in\widehat G$ if $f(W^a)\subseteq V^{a+c}$ for every $a\in\widehat G$. For such a map, write $\deg f=c$, $\deg_G f=\alpha$ and $|f|=p$. Denote the space of these maps by $\mathrm{Hom}_{\mathbb C}(W,V)^c$.

For $c\in\widehat G$, the shift $W[c]$ is given by $W[c]^d=W^{d+c}$. For $c=(0,r)$, it is also denoted by $W[r]$.
The \emph{suspension} $s:W\to W[1]$ and the \emph{desuspension} $s^{-1}:W\to W[-1]$ have degrees $(0,-1)$ and $(0,1)$, respectively. For $w\in W$, write $\bar w=sw$ and $\underline w=s^{-1}w$.

The tensor product $W\otimes V$ over $\mathbb C$ has homogeneous components
$$
(W\otimes V)^d=\bigoplus_{a+b=d}W^a\otimes V^b.
$$
The tensor unit is $\mathbb C$, concentrated in degree $(0,0)$.
For $w\in W^a$ and $v\in V^b$, the \emph{braiding} $\beta_{W,V}:W\otimes V\to V\otimes W$ is given by
\begin{equation}\label{eq:graded-braiding}
\beta_{W,V}(w\otimes v)=\widehat\varepsilon(a,b)\,v\otimes w.
\end{equation}
An additional $\mathbb Z^r$-grading, $r\ge1$, is included in the internal grading by taking $G\oplus\mathbb Z^r$ with the commutation factor
$$
 ((\alpha,\mathbf u),(\beta,\mathbf v))\longmapsto\varepsilon(\alpha,\beta).
$$
We continue to use $\deg_G$ and $\deg$ for the degrees in $G$ and $\widehat G$, respectively.

For homogeneous linear maps $f:W\to W'$ and $g:V\to V'$ of $\widehat G$-graded spaces, the \emph{tensor product of maps} $f\otimes g:W\otimes V\to W'\otimes V'$ has degree $\deg f+\deg g$. On homogeneous $w\in W$ and $v\in V$, it is given by the Koszul rule
\begin{equation}\label{eq:tensor-product-of-maps}
(f\otimes g)(w\otimes v)=\widehat\varepsilon(\deg g,\deg w)\,f(w)\otimes g(v).
\end{equation}

For integers $i,j$, write $[i,j]=\{k\in\mathbb Z:i\le k\le j\}$ and abbreviate $[1,n]$ to $[n]$, so that $[0]=\varnothing$.
Let $V_1,\ldots,V_n$ be $\widehat G$-graded spaces and let $v_j\in V_j$ be homogeneous. In an indexed tensor product, the factors are taken from left to right in increasing order of the index. For $I\subseteq[n]$, write $v_I=\bigotimes_{i\in I}v_i$, with $v_\varnothing=1\in\mathbb C$.

For $\sigma\in\mathfrak S_n$, the braiding induces the isomorphism of degree $(0,0)$
$$
\beta_\sigma:\bigotimes_{j=1}^n V_j\longrightarrow\bigotimes_{j=1}^n V_{\sigma(j)},
\qquad v_{[n]}\longmapsto
\epsilon_\beta(\sigma;v_{[n]})\,\bigotimes_{j=1}^n v_{\sigma(j)}.
$$
We call $\epsilon_\beta(\sigma;v_{[n]})$ the \emph{Koszul scalar}. It is the product of $\widehat\varepsilon(\deg v_i,\deg v_j)$ over all $i<j$ with $\sigma^{-1}(i)>\sigma^{-1}(j)$. When $\varepsilon\equiv1$, each factor is $(-1)^{|v_i||v_j|}$ and the product is the classical Koszul sign. For $I=\{i_1<\cdots<i_p\}$ and $J=\{j_1<\cdots<j_q\}$ with $I\sqcup J=[n]$, write $\epsilon_\beta(I,J;v)=\epsilon_\beta(\sigma;v_{[n]})$, where $\sigma(r)=i_r$ for $r\in[p]$ and $\sigma(p+s)=j_s$ for $s\in[q]$.

For $\lambda_1,\ldots,\lambda_n\in\mathbb Z$, the tensor product of inverse shifts $\bigotimes_{j=1}^n s^{-\lambda_j}:\bigotimes_{j=1}^n V_j[\lambda_j]\to\bigotimes_{j=1}^n V_j$ satisfies the following identity by the Koszul rule \eqref{eq:tensor-product-of-maps} and $|s^{\lambda_i}v_i|=|v_i|-\lambda_i$:
\begin{equation}\label{eq:ordered-inverse-shifts}
\left(\bigotimes_{j=1}^n s^{-\lambda_j}\right)
\left(\bigotimes_{j=1}^n s^{\lambda_j}v_j\right)
=(-1)^{\sum_{i<j}\lambda_j(|v_i|-\lambda_i)}\,v_{[n]}.
\end{equation}
In particular,
$$
\begin{gathered}
(s^{-1})^{\otimes n}\circ s^{\otimes n}
 =(-1)^{\binom n2}\mathrm{id}_{\bigotimes_{j=1}^n V_j},\quad
s^{\otimes n}\circ(s^{-1})^{\otimes n}
 =(-1)^{\binom n2}\mathrm{id}_{\bigotimes_{j=1}^n V_j[1]}.
\end{gathered}
$$
For $n=0$, the empty tensor product of maps is $\mathrm{id}_{\mathbb C}$.

\subsubsection{Opposite algebras and graded modules}\label{subsec:opposite-algebras-and-graded-modules}

A \emph{$\widehat G$-graded algebra} is an associative $\mathbb C$-algebra $E=\bigoplus_{a\in\widehat G}E^a$ such that $E^aE^b\subseteq E^{a+b}$ for all $a,b\in\widehat G$. It is \emph{unital} if there is an element $1_E\in E^{(0,0)}$ such that $1_Ee=e=e1_E$ for every $e\in E$.
For $e\in E^a$ and $e'\in E^b$, multiplication in the \textit{opposite algebra} $E^{\mathrm{op}_{\widehat\varepsilon}}$ is given by $e\cdot_{\mathrm{op}_{\widehat\varepsilon}}e'=\widehat\varepsilon(a,b)\,e'e$.

The \emph{enveloping algebra} of $E$ is $E^e=E\otimes E^{\mathrm{op}_{\widehat\varepsilon}}$. For $e_i\in E^{a_i}$, its multiplication is given by $(e_1\otimes e_2^{\mathrm{op}})(e_3\otimes e_4^{\mathrm{op}})=\widehat\varepsilon(a_2,a_3+a_4)\,e_1e_3\otimes(e_4e_2)^{\mathrm{op}}$.

Let $E$ be a unital $\widehat G$-graded algebra. A \emph{graded left $E$-module} is a $\widehat G$-graded space $M$ with an associative action $E\otimes M\to M$ of degree $(0,0)$ satisfying $1_E m=m$ for every $m\in M$. A \emph{graded right $E$-module} is defined similarly, with action $M\otimes E\to M$ and $m1_E=m$.

Let $D$ be a unital $\widehat G$-graded algebra. A \emph{graded $E$--$D$ bimodule} is a graded space $M$ with a graded left $E$-module structure and a graded right $D$-module structure such that $(em)d=e(md)$ for all $e\in E$, $m\in M$ and $d\in D$.

When $D=E$, $M$ is a \emph{graded $E$-bimodule}. The left action of $E^e$ on $M$ is given by $(e\otimes e'^{\mathrm{op}})m=\widehat\varepsilon(\deg e',\deg m)\,(em)e'$ for homogeneous $e,e'\in E$ and $m\in M$.

Let $M,N$ be graded left $E$-modules. A map $f:M\to N$ of degree $c$ is \emph{graded $E$-linear} if $f(em)=\widehat\varepsilon(c,\deg e)\,e f(m)$ for homogeneous $e\in E$ and $m\in M$. For graded right $E$-modules the condition is $f(me)=f(m)e$.

For a graded $E$-module $M$, the shifted space $M[c]$, $c\in\widehat G$, is again a graded $E$-module, called the \emph{shifted module}. The left and right actions on $M[c]$ are given by
\begin{equation}\label{eq:shifted-module-actions}
 e\cdot_{[c]}m=\widehat\varepsilon(c,\deg e)\,em,
 \qquad m\cdot_{[c]}e=me,
\end{equation}
respectively, where the products on the right are taken in $M$. In particular, the suspension $s:M\to M[1]$ is graded $E$-linear.

\Needspace{10\baselineskip}
\subsection{Symmetric algebras and quadratic duals}\label{subsec:symmetric-algebras}

\subsubsection{Symmetric algebras and PBW bases}\label{subsec:symmetric-algebras-pbw-bases}

Let $W$ be a finite-dimensional $\widehat G$-graded vector space.
Its symmetric algebra is given by
$$
S_{\widehat\varepsilon}(W):=T(W)\big/\bigl(vw-\widehat\varepsilon(a,b)\,wv\mid v\in W^a,\ w\in W^b\bigr).
$$
Thus the space of quadratic relations of $S_{\widehat\varepsilon}(W)$ is $R_W=\mathrm{im}(1-\beta_{W,W})\subset W^{\otimes2}$. We write $S_{\widehat\varepsilon}^n(W)$ for the subspace of tensor length $n$.
For homogeneous $w_1,\ldots,w_n$ in any $\widehat G$-graded space $W$ and $I=\{i_1<\cdots<i_k\}\subseteq[n]$, write $w_I^\odot=w_{i_1}\cdots w_{i_k}$ for the image of $w_I$ in $S_{\widehat\varepsilon}^k(W)$, with $w_\varnothing^\odot=1$.

Let $w_1,\ldots,w_N$ be an ordered homogeneous basis of $W$. By the color PBW theorem with zero bracket and zero cocycle~\cite[Theorem~3.1]{PetitVanOystaeyen}, the following monomials form the \emph{PBW basis} of $S_{\widehat\varepsilon}(W)$.
\begin{equation}\label{eq:ordered-pbw-basis}
\mathfrak B=
\left\{w_1^{a_1}\cdots w_N^{a_N}\ \middle|\
a_i\in\mathbb Z_{\geq0},\  a_i\leq1
\text{ whenever }\widehat\varepsilon(\deg w_i,\deg w_i)=-1\right\}.
\end{equation}
Monomials in $S_{\widehat\varepsilon}(W)$ and its completion are taken with respect to an ordered homogeneous basis of $W$.

\subsubsection{Shifted quadratic duals}\label{subsec:shifted-quadratic-duals}

The \emph{graded dual} $W^\vee$ has components $(W^\vee)^d=\mathrm{Hom}_{\mathbb C}(W,\mathbb C)^d\cong\mathrm{Hom}_{\mathbb C}(W^{-d},\mathbb C)$ for $d\in\widehat G$, where the isomorphism is restriction to $W^{-d}$.

For homogeneous $\phi,\psi\in W^\vee$ and $u,v\in W$, the \emph{pairing} $\langle-,-\rangle:(W^\vee)^{\otimes2}\otimes W^{\otimes2}\to\mathbb C$ on tensor squares is given by
\begin{equation*}
\langle\phi\otimes\psi,u\otimes v\rangle
=\widehat\varepsilon(\deg\psi,\deg u)\,\phi(u)\psi(v).
\end{equation*}

Since $R_W=\mathrm{im}(1-\beta_{W,W})$, its \emph{annihilator} with respect to this pairing is
$$
R_W^\perp
=\{\xi\in(W^\vee)^{\otimes2}\mid \langle\xi,r\rangle=0\text{ for all }r\in R_W\}
=\ker(1-\beta_{W^\vee,W^\vee}).
$$

The Koszul rule for $s^{-1}:W^\vee\to W^\vee[-1]$ reads
\begin{equation*}
\beta_{W^\vee[-1],W^\vee[-1]}(s^{-1})^{\otimes2}
=-(s^{-1})^{\otimes2}\beta_{W^\vee,W^\vee}.
\end{equation*}
Thus $(s^{-1})^{\otimes2}R_W^\perp=\mathrm{im}(1-\beta_{W^\vee[-1],W^\vee[-1]})$, and the \emph{shifted quadratic dual} of $S_{\widehat\varepsilon}(W)$ is
$$
T(W^\vee[-1])\big/\big\langle(s^{-1})^{\otimes2}R_W^\perp\big\rangle
\cong S_{\widehat\varepsilon}(W^\vee[-1]).
$$
For the ordinary quadratic dual defined by the annihilator of the relations, see \cite[Eq.~(7)]{Manin1987}.

In the left tensor models $W[1]=\mathbb Cs\otimes W$ and $W^\vee[-1]=\mathbb Cs^{-1}\otimes W^\vee$, we identify $W^\vee[-1]$ with $(W[1])^\vee$ by setting, for homogeneous $\lambda\in W^\vee$ and $w\in W$,
\begin{equation}\label{eq:shifted-dual-pairing}
\underline{\lambda}(\bar w)=(-1)^{|\lambda|}\lambda(w).
\end{equation}

\subsubsection{Symmetrization and pairing on symmetric powers}\label{subsec:pairing-symmetric-powers}

Let $W$ be a finite-dimensional $\widehat G$-graded vector space. For $r\ge0$, the sum of the braidings $\beta_\sigma$, $\sigma\in\mathfrak S_r$, induces an isomorphism of $\widehat G$-graded spaces
\begin{equation}\label{eq:symmetric-power-invariants}
\begin{gathered}
 S_{\widehat\varepsilon}^r(W)
 \xrightarrow{\;\sim\;}
 (W^{\otimes r})^{\mathfrak S_r},\\
 w_{[r]}^\odot\longmapsto
 \sum_{\sigma\in\mathfrak S_r}\beta_\sigma(w_{[r]}).
\end{gathered}
\end{equation}
Here $(W^{\otimes r})^{\mathfrak S_r}$ is the space of invariants under the braiding action of $\mathfrak S_r$. The inverse of \eqref{eq:symmetric-power-invariants} is $1/r!$ times the restriction of the quotient map $W^{\otimes r}\to S_{\widehat\varepsilon}^r(W)$.

On products of homogeneous $\lambda_i\in W^\vee$ and $w_i\in W$, the pairing
$$
 \langle-,-\rangle_r:
 S_{\widehat\varepsilon}^r(W^\vee)\otimes
 S_{\widehat\varepsilon}^r(W)\longrightarrow\mathbb C
$$
is given by
\begin{equation}\label{eq:hkr-permutation-pairing}
\bigl\langle\lambda_{[r]}^\odot,w_{[r]}^\odot\bigr\rangle_r =\lambda_{[r]}\left(
 \sum_{\sigma\in\mathfrak S_r}\beta_\sigma(w_{[r]})
 \right)
=\sum_{\sigma\in\mathfrak S_r}
 \epsilon_\beta(\sigma;w_{[r]})\,
 \lambda_{[r]}(w_{\sigma(1)}\otimes\cdots\otimes w_{\sigma(r)}),
\end{equation}
where $\lambda_{[r]}$ is evaluated by the Koszul rule \eqref{eq:tensor-product-of-maps}, with $\langle1,1\rangle_0=1$.

By \eqref{eq:symmetric-power-invariants}, the tensor $\sum_{\sigma\in\mathfrak S_r}\beta_\sigma(w_{[r]})$ is invariant under $\mathfrak S_r$ and depends only on $w_{[r]}^\odot$. For an adjacent transposition $\tau=(i\;\;i+1)\in\mathfrak S_r$, $1\le i<r$, the Koszul rule gives $(\beta_\tau\lambda_{[r]})(w_{[r]})=\lambda_{[r]}(\beta_\tau w_{[r]})$. Hence the pairing in \eqref{eq:hkr-permutation-pairing} also factors through $S_{\widehat\varepsilon}^r(W^\vee)$ in its first argument.

Let $w_1,\ldots,w_N$ be an ordered homogeneous basis of $W$, with dual basis $w_1^\vee,\ldots,w_N^\vee$. For PBW monomials of tensor length $r$ with exponents $\mathbf a=(a_i)$ and $\mathbf b=(b_i)$,
\begin{equation}\label{eq:pbw-monomial-pairing}
\left\langle(w_1^\vee)^{a_1}\cdots(w_N^\vee)^{a_N},\,
w_1^{b_1}\cdots w_N^{b_N}\right\rangle_r
=\delta_{\mathbf a,\mathbf b}
\left(\prod_{i=1}^N a_i!\right)
\prod_{i<j}\widehat\varepsilon(\deg w_i,\deg w_j)^{a_i a_j}.
\end{equation}
Since $w_i^\vee(w_j)=\delta_{ij}$, the pairing vanishes unless $\mathbf a=\mathbf b$. In that case the $\prod_i a_i!$ permutations of equal factors have Koszul scalar $1$ by \eqref{eq:ordered-pbw-basis}. The remaining factor is the scalar of tensor evaluation in \eqref{eq:tensor-product-of-maps}, with $\widehat\varepsilon(-\deg w_j,\deg w_i)=\widehat\varepsilon(\deg w_i,\deg w_j)$. The pairing is therefore perfect.

\subsection{Topological graded spaces and differential modules}\label{subsec:graded-differential-modules}
Let $\mathrm{grGMod}_{\mathbb C}^{\widehat\varepsilon}$ denote the category of $\widehat G$-graded vector spaces with complete, separated, linearly topologized homogeneous components. Its morphisms are componentwise continuous maps of degree $(0,0)$.

Denote by $\mathrm{grGMod}_{\mathbb C}^{\mathrm{lc},\widehat\varepsilon}$ the full subcategory whose objects have \textit{linearly compact} homogeneous components.
For each object $V$ of this category and each $a\in\widehat G$, there is a topological isomorphism $V^a\cong\prod_\mu\mathbb C$ for some index set, where $\mathbb C$ is discrete and the product has the product topology~\cite[\S2]{CantariniKac2007}.

\subsubsection{Continuous Hom}\label{subsec:continuous-hom}\label{subsec:dense-subspace-extension}

For $V,W\in \mathrm{grGMod}_{\mathbb C}^{\widehat\varepsilon}$ and $c\in\widehat G$, we write
$$
 \mathrm{Hom}_{\mathrm{cont}}(V,W)^c
 =\prod_{a\in\widehat G}\mathrm{Hom}_{\mathrm{cont}}(V^a,W^{a+c})
$$
for the vector space of continuous linear maps of degree $c$.
When $V$ and $W$ have linearly compact homogeneous components, we equip this space with the product topology,
where each factor $\mathrm{Hom}_{\mathrm{cont}}(V^a,W^{a+c})$ carries the compact-open topology~\cite[\S2]{CantariniKac2007}.
Since $V^a$ is linearly compact, the subspaces $\{f\mid f(V^a)\subseteq U\}$, as $U$ ranges over the open subspaces of $W^{a+c}$, form a neighborhood basis at zero in this factor.

A matrix $(T_{\nu\mu})$ is \textit{row-finite} if,
for every $\nu$, only finitely many $T_{\nu\mu}$ are nonzero.
For $V^a\cong\prod_\mu\mathbb C$ and $W^b\cong\prod_\nu\mathbb C$, the continuous linear maps from $V^a$ to $W^b$ are represented by row-finite matrices (cf.~\cite[Proposition~5.5]{Freni2026}).
With the compact-open topology on the space of maps, we obtain the topological isomorphism
\begin{equation}\label{eq:continuous-hom-matrices}
\mathrm{Hom}_{\mathrm{cont}}(V^a,W^b)
\cong \prod_\nu\left(\bigoplus_\mu\mathbb C\right),
\end{equation}
where each row space $\bigoplus_\mu\mathbb C$ is discrete and the product over $\nu$ carries the product topology.

For $V_1,V_2,V_3\in\mathrm{grGMod}_{\mathbb C}^{\mathrm{lc},\widehat\varepsilon}$ and $c,d\in\widehat G$, the matrix description shows that the composition map
\begin{equation}\label{eq:continuous-composition}
\mathrm{Hom}_{\mathrm{cont}}(V_2,V_3)^d\times\mathrm{Hom}_{\mathrm{cont}}(V_1,V_2)^c
\longrightarrow\mathrm{Hom}_{\mathrm{cont}}(V_1,V_3)^{c+d},\qquad (g,f)\longmapsto g\circ f
\end{equation}
is jointly continuous.

For graded left or right modules $M,N\in\mathrm{grGMod}_{\mathbb C}^{\widehat\varepsilon}$ over a graded algebra $E$, the spaces $\mathrm{Hom}_{E-,\mathrm{cont}}(M,N)^c$ and $\mathrm{Hom}_{-E,\mathrm{cont}}(M,N)^c$, respectively, consist of the continuous graded $E$-linear maps $M\to N$ of degree $c$. When $M,N$ have linearly compact homogeneous components, each carries the topology induced by $\mathrm{Hom}_{\mathrm{cont}}(M,N)^c$.

For $V\in\mathrm{grGMod}_{\mathbb C}^{\widehat\varepsilon}$, a graded subspace $W\subseteq V$ is \emph{dense} if $\overline{W^d}=V^d$ for every $d\in\widehat G$, where the closure is taken in $V^d$. We write $V^\circ$ for such a subspace.

\begin{lemma}\label{lem:continuous-dense-extension}
Let $V,W$ be complete, separated, linearly topologized
$\mathbb C$-vector spaces, and let $V^\circ\subseteq V$ be a dense
linear subspace with the induced topology. Restriction to $V^\circ$
induces an isomorphism of vector spaces
$\mathrm{Hom}_{\mathrm{cont}}(V,W)\cong\mathrm{Hom}_{\mathrm{cont}}(V^\circ,W)$.
\end{lemma}
\begin{proof}
Let $f\in\mathrm{Hom}_{\mathrm{cont}}(V^\circ,W)$. For each open linear subspace $U\subseteq W$, choose an open linear subspace $V'\subseteq V$ such that $f(V^\circ\cap V')\subseteq U$. Density identifies $V^\circ/(V^\circ\cap V')$ with $V/V'$, so $f\bmod U$ extends uniquely to a continuous linear map $V\to W/U$. These extensions are compatible as $U$ varies. Taking the inverse limit of these maps gives a continuous extension $V\to W=\varprojlim_U W/U$ by the
description of completion in \cite[Tag~07E7]{StacksProject}. Density of $V^\circ$ and separatedness of $W$ give uniqueness.
\end{proof}

\subsubsection{Differential \texorpdfstring{$\widehat G$}{G-hat}-graded modules}\label{subsec:differential-graded-modules}

A \emph{differential} on $V\in\mathrm{grGMod}_{\mathbb C}^{\widehat\varepsilon}$ is a continuous linear map $d_V\colon V\to V$ of degree $(0,1)$ satisfying $d_V^2=0$.
The pair $(V,d_V)$ is called a \emph{differential $\widehat G$-graded module}.
For differential $\widehat G$-graded modules $V,W$, the differential on the $\widehat G$-graded space $\mathrm{Hom}_{\mathrm{cont}}(V,W)$ is given in degree $(\alpha,t)$ by
$$
 d:\mathrm{Hom}_{\mathrm{cont}}(V,W)^{(\alpha,t)}
 \longrightarrow\mathrm{Hom}_{\mathrm{cont}}(V,W)^{(\alpha,t+1)},\qquad
 f\longmapsto d_W\circ f-(-1)^t f\circ d_V.
$$
A \emph{differential $\widehat G$-graded map} $f:V\to W$ is a continuous linear map of degree $(0,0)$ satisfying $d(f)=0$, or equivalently $d_W\circ f=f\circ d_V$.
We write $\mathrm{dgGMod}_{\mathbb C}^{\widehat\varepsilon}$ for the category of differential $\widehat G$-graded modules with these maps as morphisms and $\mathrm{dgGMod}_{\mathbb C}^{\mathrm{lc},\widehat\varepsilon}$ for its full subcategory on modules with linearly compact homogeneous components.

The \emph{mapping cone} of a differential $\widehat G$-graded map $f:V\to W$ is the differential $\widehat G$-graded module
\begin{equation}\label{eq:mapping-cone}
 \mathrm{Cone}(f)=W\oplus V[1],\qquad
 d_{\mathrm{Cone}(f)}(w,sv)=\bigl(d_W w+f(v),-s\,d_V v\bigr),
\end{equation}
where $w\in W$ and $v\in V$.

Let $E$ be a $\widehat G$-graded algebra. A \emph{differential $\widehat G$-graded left module} over $E$ is a graded left $E$-module $M$ equipped with a graded $E$-linear differential $d_M$. A differential $\widehat G$-graded right module over $E$ is defined similarly.

For $\widehat G$-graded algebras $E,D$, a \emph{differential $\widehat G$-graded $E$--$D$ bimodule} is a graded $E$--$D$ bimodule equipped with a differential that is graded $E$-linear on the left and graded $D$-linear on the right.

\subsubsection{Completed tensor products}\label{subsec:completed-tensors-and-sums}

For $V,W\in\mathrm{grGMod}_{\mathbb C}^{\widehat\varepsilon}$ and $a,b\in\widehat G$, let $V^a\widehat\otimes W^b$ denote the completion of $V^a\otimes W^b$ for Positselski's $!$-topology~\cite[\S12]{Positselski2024}.
The subspaces $V'\otimes W^b+V^a\otimes W'$, where $V'\subseteq V^a$ and $W'\subseteq W^b$ range over open linear subspaces, form a neighborhood basis at zero.
The \textit{completed tensor product} $V\widehat\otimes W$ has homogeneous components 
\begin{equation}\label{eq:completed-tensor-product}
(V\widehat\otimes W)^d
=\prod_{a+b=d}\bigl(V^a\widehat\otimes W^b\bigr)
=\prod_{a+b=d}\varprojlim_{V',W'}\bigl((V^a/V')\otimes(W^b/W')\bigr),
\end{equation}
with the product topology over $a+b=d$.

The completed tensor product in~\eqref{eq:completed-tensor-product} makes $\mathrm{grGMod}_{\mathbb C}^{\widehat\varepsilon}$ a symmetric monoidal category with unit $\mathbb C$.
Its symmetry is the continuous extension of the $\widehat\varepsilon$-braiding in~\eqref{eq:graded-braiding}.
Indeed, the completed $!$-tensor product of ungraded spaces is associative by \cite[Proposition~13.4(c)]{Positselski2024}.
For complete separated linearly topologized spaces $V_i$, $i\in I$, and $W$, the quotient of $\prod_{i\in I}V_i$ by a basic open subspace is a finite direct sum of quotients of the factors. Since tensor products distribute over finite direct sums, taking inverse limits gives
\begin{equation}\label{eq:completed-tensor-products-preserve-products}
 \Bigl(\prod_{i\in I}V_i\Bigr)\widehat\otimes W\cong\prod_{i\in I}(V_i\widehat\otimes W).
\end{equation}
By symmetry the completed $!$-tensor product preserves products in both variables. The construction for graded objects in \cite[\S3.5, item~3.13]{ArdizzoniGoyvaertsMenini} thus applies in the opposite category, where products become coproducts.

An algebra object $E$ in $(\mathrm{grGMod}_{\mathbb C}^{\widehat\varepsilon},\widehat\otimes)$ has multiplication $E\widehat\otimes E\to E$, and a left $E$-module object $M$ has action $E\widehat\otimes M\to M$. Both maps are continuous and of degree $(0,0)$, and the convention for right modules is analogous. For a unital algebra object $E$, the enveloping algebra is $E^e=E\widehat\otimes E^{\mathrm{op}_{\widehat\varepsilon}}$.

If $V$ and $W$ have linearly compact homogeneous components, so does $V\widehat\otimes W$. Thus the full subcategory $\mathrm{grGMod}_{\mathbb C}^{\mathrm{lc},\widehat\varepsilon}$ is closed under $\widehat\otimes$.

For $V_i,W_i\in\mathrm{grGMod}_{\mathbb C}^{\mathrm{lc},\widehat\varepsilon}$ and $c_i\in\widehat G$, $i=1,2$, the map
\begin{equation}\label{eq:continuous-tensor-product-maps}
\begin{gathered}
\mathrm{Hom}_{\mathrm{cont}}(V_1,W_1)^{c_1}
\times
\mathrm{Hom}_{\mathrm{cont}}(V_2,W_2)^{c_2}
\longrightarrow
\mathrm{Hom}_{\mathrm{cont}}
(V_1\widehat\otimes V_2,W_1\widehat\otimes W_2)^{c_1+c_2},\\
(f_1,f_2)\longmapsto f_1\widehat\otimes f_2
\end{gathered}
\end{equation}
is jointly continuous by \eqref{eq:continuous-hom-matrices}. Indeed, for $b_1,b_2\in\widehat G$, let $(T_{\nu\mu})$ and $(S_{\eta\lambda})$ represent $f_1|_{V_1^{b_1-c_1}}$ and $f_2|_{V_2^{b_2-c_2}}$, respectively. The restriction of $f_1\widehat\otimes f_2$ to $V_1^{b_1-c_1}\widehat\otimes V_2^{b_2-c_2}$, with values in $W_1^{b_1}\widehat\otimes W_2^{b_2}$, has matrix entry
$\widehat\varepsilon(c_2,b_1-c_1)T_{\nu\mu}S_{\eta\lambda}$
in row $(\nu,\eta)$ and column $(\mu,\lambda)$, by the Koszul rule.

For $V_1,\ldots,V_r\in\mathrm{grGMod}_{\mathbb C}^{\widehat\varepsilon}$ with dense graded subspaces $V_i^\circ\subseteq V_i$ and $d\in\widehat G$, the inclusion
$$
\bigoplus_{a_1+\cdots+a_r=d}\bigotimes_{i=1}^r(V_i^\circ)^{a_i}\hookrightarrow(V_1\widehat\otimes\cdots\widehat\otimes V_r)^d
$$
has dense image. Indeed, $(V_i^\circ)^{a_i}\to V_i^{a_i}/U_i$ is surjective for every open subspace $U_i\subseteq V_i^{a_i}$, and a basic open neighborhood in the product imposes conditions on only finitely many factors, indexed by tuples $(a_1,\ldots,a_r)$. By continuity, \eqref{eq:ordered-inverse-shifts} holds also for the completed tensor product of inverse shifts $s^{-\lambda_j}$, $1\le j\le r$.

For differential $\widehat G$-graded modules $V,W$, the differential on $V\widehat\otimes W$ is determined by continuity and the identity
$$
d_{V\widehat \otimes W}(v\otimes w)=d_V(v)\otimes w+(-1)^{|v|}v\otimes d_W(w)
$$
for homogeneous $v\in V$ and $w\in W$.  

\subsection{Completion with respect to an additional grading}\label{subsec:additional-grading-completion}
Let $r\ge 1$ and $G^a=G\oplus \mathbb Z^r$, with the commutation factor $\widehat\varepsilon^a$ pulled back from $\widehat\varepsilon$ as in \S\ref{subsec:degrees-and-shifts}.
For $M^\circ, N^\circ\in \mathrm{gr}G^a\mathrm{Mod}_{\mathbb C}^{\mathrm{lc},\widehat\varepsilon^a}$, $d=(\alpha,q)\in\widehat{G}$ and $\mathbf w\in \mathbb Z^r$, set $M_{(\mathbf w)}^d=(M^\circ)^{(\alpha,\mathbf w,q)}$ and $M_{(\mathbf w)}=\bigoplus_{d\in \widehat G}M_{(\mathbf w)}^d$, and use the same notation for $N^\circ$.

The completion functor from $\mathrm{gr}G^a\mathrm{Mod}_{\mathbb C}^{\mathrm{lc},\widehat\varepsilon^a}$ to $\mathrm{grGMod}_{\mathbb C}^{\mathrm{lc},\widehat\varepsilon}$ sends $M^\circ,N^\circ$ to $M,N$, respectively, and a morphism $f^\circ:M^\circ\to N^\circ$ to $f:M\to N$, where
\begin{equation}\label{eq:additional-grading-completion}
 M^d=\prod_{\mathbf w\in\mathbb Z^r}M_{(\mathbf w)}^d,\qquad
 f|_{M^d}=\prod_{\mathbf w\in\mathbb Z^r}\left(f^\circ|_{M_{(\mathbf w)}^d}\right).
\end{equation}
Each $M^d$ carries the product topology, in which $\bigoplus_{\mathbf w\in\mathbb Z^r}M_{(\mathbf w)}^d$ is dense.
The functor is exact, since products of continuously split short exact sequences of linearly compact spaces are exact.

Since the completed tensor product preserves products by \eqref{eq:completed-tensor-products-preserve-products}, \eqref{eq:completed-tensor-product} yields natural topological isomorphisms
\begin{equation}\label{eq:additional-grading-tensor}
        (M\widehat\otimes N)^d\cong\prod_{\substack{a+b=d\\ \mathbf u,\mathbf v\in \mathbb Z^r}}M_{(\mathbf u)}^a\widehat\otimes N_{(\mathbf{v})}^b\cong\prod_{\mathbf w\in\mathbb Z^r}(M^\circ\widehat\otimes N^\circ)_{(\mathbf w)}^d.
\end{equation}
These isomorphisms and the identity on $\mathbb C$ make completion a symmetric strong monoidal functor. Indeed, the coherence identities hold on homogeneous tensors and extend by continuity.

For $c=(\alpha,q)\in \widehat G$ and $\mathbf{u}\in \mathbb Z^r$, restriction to the homogeneous components gives a topological isomorphism
\begin{equation}\label{eq:additional-grading-hom}
    \mathrm{Hom}_{\mathrm{cont}}(M^\circ,N^\circ)^{(\alpha,\mathbf u,q)}
 \cong\prod_{\substack{d\in\widehat G\\\mathbf v\in\mathbb Z^r}}
 \mathrm{Hom}_{\mathrm{cont}}
 (M_{(\mathbf v)}^d,N_{(\mathbf v+\mathbf u)}^{d+c}).
\end{equation}
A homogeneous map $f^\circ\in\mathrm{Hom}_{\mathrm{cont}}(M^\circ,N^\circ)^{(\alpha,\mathbf u,q)}$ extends uniquely to a continuous map $f:M\to N$ of degree $c$, with
$$
f\bigl((x_{\mathbf v})_{\mathbf v\in\mathbb Z^r}\bigr)
=\bigl(f^\circ(x_{\mathbf w-\mathbf u})\bigr)_{\mathbf w\in\mathbb Z^r}
\qquad(d\in\widehat G,\ x_{\mathbf v}\in M_{(\mathbf v)}^d).
$$ Under this extension, the left-hand side of \eqref{eq:additional-grading-hom} is homeomorphic to the subspace of $\mathrm{Hom}_{\mathrm{cont}}(M,N)^c$ consisting of maps that send $M_{(\mathbf v)}$ into $N_{(\mathbf v+\mathbf u)}$ for every $\mathbf v\in\mathbb Z^r$. Since a basic open subspace of $N^{d+c}$ restricts only finitely many additional degrees, the induced topology is the product of the compact-open topologies in \eqref{eq:additional-grading-hom}. Take $K=\mathbb C$ with the discrete topology or $K=\mathbb C[[\hbar]]$ with the $\hbar$-adic topology.
In either case $K$ is concentrated in degree zero for both gradings. If $M^\circ,N^\circ$ are $K$-module
objects, the same assertions hold for continuous $K$-linear maps.

Since a continuous linear map from a product to the discrete space $\mathbb C$ depends on finitely many factors, restriction also gives
\begin{equation}\label{eq:additional-grading-continuous-dual}
 \mathrm{Hom}_{\mathrm{cont}}(M^d,\mathbb C)
 \cong\bigoplus_{\mathbf v\in\mathbb Z^r}
 \mathrm{Hom}_{\mathrm{cont}}(M_{(\mathbf v)}^d,\mathbb C),
\end{equation}
with the discrete topology on the right.

\subsubsection{Completed tensor products over an algebra}\label{subsec:completed-tensors-over-an-algebra}

In $(\mathrm{grGMod}_{\mathbb C}^{\widehat\varepsilon},\widehat\otimes)$, let $E$ be an algebra, $M$ a right $E$-module, and $N$ a left $E$-module.
The \emph{completed tensor product over $E$} of $M$ and $N$, denoted by $M\widehat\otimes_E N$, is the degreewise completion of $M\otimes_E N$. For each $d\in\widehat G$,
$$
(M\widehat\otimes_E N)^d=\varprojlim_U (M\otimes_E N)^d/U,
$$
where $U$ ranges over the open linear subspaces of $(M\otimes_E N)^d$ in the quotient topology induced by the subspace $(M\otimes N)^d\subseteq(M\widehat\otimes N)^d$.

More generally, for $n\ge2$, let $M_1$ be a right $E$-module, $M_n$ a left $E$-module, and $M_i$ an $E$-bimodule for $1<i<n$, all in the same category.
The iterated tensor product $M_1\widehat\otimes_E\cdots\widehat\otimes_E M_n$ is the degreewise completion of $M_1\otimes_E\cdots\otimes_E M_n$ in the quotient topology.
For $m_i\in M_i$, write $m_{E;[i,j]}=m_i\otimes_E\cdots\otimes_E m_j$, with $m_{E;[n]}=m_{E;[1,n]}$ and empty tensor $1_E$.

If $E,M,N$ have linearly compact homogeneous components, then $M\widehat\otimes_E N$ is the cokernel
\begin{equation}\label{eq:completed-relative-tensor-cokernel}
    M\widehat\otimes_E N\cong \mathrm{coker}(M\widehat\otimes E\widehat\otimes N\longrightarrow M\widehat\otimes N),
    \end{equation}
where $m\otimes e\otimes n$ maps to $me\otimes n-m\otimes en$.
The image is closed in each degree by linear compactness and equals the closure of the ordinary balancing relation by density of ordinary tensors.
The quotient is linearly compact in each degree and hence realizes the degreewise completion of $M\otimes_E N$.

Let $K$ be an algebra with linearly compact homogeneous components, placed in additional degree zero.
Let $M^\circ$ and $N^\circ$ be right and left $K$-modules, respectively, in the extended category of \S\ref{subsec:additional-grading-completion}, with completions $M,N$.
There are topological isomorphisms
\begin{equation}\label{eq:additional-grading-relative-tensor}
    (M\widehat\otimes_K N)^d\cong\prod_{\mathbf{w}\in \mathbb Z^r}(M^\circ\widehat\otimes_K N^\circ)_{(\mathbf{w})}^d,\quad
     (M^\circ\widehat\otimes_K N^\circ)_{(\mathbf{w})}^d\cong\prod_{\mathbf{u}+\mathbf{v}=\mathbf{w}}(M_{(\mathbf{u})}   \widehat\otimes_K N_{(\mathbf{v})})^d.
\end{equation}
The first follows from exactness of completion and \eqref{eq:additional-grading-tensor}, applied to \eqref{eq:completed-relative-tensor-cokernel}.
For the second, the arrow in \eqref{eq:completed-relative-tensor-cokernel} with $E=K$ preserves each pair of additional degrees $(\mathbf{u},\mathbf{v})$, and the products preserve its cokernel.
If only finitely many pairs contribute to a fixed $\mathbf{ w}$, the second product is a finite direct sum.

\subsubsection{Restriction to free generators}\label{subsec:restriction-to-free-generators}
Let $E,V,M\in\mathrm{grGMod}_{\mathbb C}^{\mathrm{lc},\widehat\varepsilon}$, where $E$ is a unital graded algebra and $M$ is a graded left $E$-module as in \S\ref{subsec:completed-tensors-and-sums}.
The free graded topological left $E$-module on $V$ is $E\widehat\otimes V$.
For each $c\in\widehat G$, restriction to $1_E\otimes V$ induces the topological isomorphism
\begin{equation}\label{eq:free-module-restriction}
\mathrm{Hom}_{E-,\mathrm{cont}}(E\widehat\otimes V,M)^c
\xrightarrow{\ \sim\ }
\mathrm{Hom}_{\mathrm{cont}}(V,M)^c,
\qquad F\longmapsto F(1_E\otimes-),
\end{equation}
with the topologies of \S\ref{subsec:continuous-hom}. The inverse $f\mapsto F$, given by $F(e\otimes v)=\widehat\varepsilon(c,\deg e)\,e f(v)$ for homogeneous $e\in E$ and $v\in V$, is continuous by \eqref{eq:continuous-tensor-product-maps} and postcomposition with the action of $E$ on $M$. Restriction is continuous by precomposition with $v\mapsto1_E\otimes v$, using \eqref{eq:continuous-composition}.

\subsubsection{The coproduct topology on direct sums}\label{subsec:direct-sums-over-length}

For each nonnegative integer $r$, let $P_r$ be an object of $\mathrm{grGMod}_{\mathbb C}^{\widehat\varepsilon}$, and let $P=\bigoplus_{r\geq 0}P_r$.
For $d\in\widehat G$, the \emph{coproduct topology} on $P^d=\bigoplus_{r\geq 0}P_r^d$ has a neighborhood basis at zero consisting of the subspaces $\bigoplus_{r\geq 0}U_r$, where each $U_r\subseteq P_r^d$ is an independently chosen open linear subspace.
By \cite[Lemma~1.2]{Positselski2024}, each $P^d$ is complete and separated in the coproduct topology.

Let $p,q\geq 0$ be integers and let $M_1,\ldots,M_p,N_1,\ldots,N_q$ be objects of the same category.
For $z\in P$, write $z=(z_r)_{r\geq 0}$.
The following multilinear map is jointly continuous on each product of homogeneous components:
\begin{equation}\label{eq:coproduct-tensor-map}
\begin{gathered}
\left(\prod_{i=1}^{p}M_i\right)\times P\times
\left(\prod_{j=1}^{q}N_j\right) \longrightarrow
\bigoplus_{r\geq 0}
\bigl(\widehat{\bigotimes}_{i=1}^{p}M_i
\widehat\otimes P_r
\widehat\otimes\widehat{\bigotimes}_{j=1}^{q}N_j\bigr),\\
(m_1,\ldots,m_p,z,n_1,\ldots,n_q) \longmapsto
\bigl(m_{[p]}\otimes z_r\otimes n_{[q]}\bigr)_{r\geq 0}.
\end{gathered}
\end{equation}

First suppose $p=1$ and $q=0$. For homogeneous components $M_1^a,P^d$, given a basic open subspace $\bigoplus_r V_r$ of $\bigoplus_r(M_1\widehat\otimes P_r)^{a+d}$, choose open $U_r\subseteq P_r^d$ with $M_1^a\otimes U_r\subseteq V_r$ by \eqref{eq:completed-tensor-product}. Since $z$ has finite support, choose an open subspace $U\subseteq M_1^a$ such that $U\otimes\mathbb C z_r\subseteq V_r$ for every $r$. Then \eqref{eq:coproduct-tensor-map} is constant modulo $\bigoplus_r V_r$ on $(m_1+U)\times(z+\bigoplus_r U_r)$. Exchanging the factors by the braiding \eqref{eq:graded-braiding} in each summand gives the case $p=0,q=1$. Iterating these two maps, with the ordered completed tensor products of the remaining factors, proves joint continuity of \eqref{eq:coproduct-tensor-map}.

Let $E$ be an algebra, and suppose that for every $r\geq 0$ the factors $M_1,\ldots,M_p,P_r,N_1,\ldots,N_q$ have the $E$-module structures specified in \S\ref{subsec:completed-tensors-over-an-algebra}.
Composition with the direct sum of the canonical maps to the completed tensor products over $E$ yields the following multilinear map, which is jointly continuous on each product of homogeneous components:
\begin{equation}\label{eq:coproduct-relative-tensor-map}
\begin{gathered}
\left(\prod_{i=1}^{p}M_i\right)\times P\times
\left(\prod_{j=1}^{q}N_j\right) \longrightarrow
\bigoplus_{r\geq 0}
\bigl(\widehat{\bigotimes}_{E,i=1}^{p}M_i
\widehat\otimes_E P_r
\widehat\otimes_E\widehat{\bigotimes}_{E,j=1}^{q}N_j\bigr),\\
(m_1,\ldots,m_p,z,n_1,\ldots,n_q) \longmapsto
\bigl(m_{E;[p]}\otimes_E z_r\otimes_E n_{E;[q]}\bigr)_{r\geq 0}.
\end{gathered}
\end{equation}

\subsection{Completed symmetric algebras and continuous extension}\label{subsec:topological-conventions}

\subsubsection{Completed symmetric algebras}\label{subsec:degreewise-completions}

Let $W$ be a finite-dimensional $\widehat G$-graded vector space.
The \emph{completed symmetric algebra} of $W$ is the commutative algebra object in $(\mathrm{grGMod}_{\mathbb C}^{\mathrm{lc},\widehat\varepsilon},\widehat\otimes)$ obtained by completing $S_{\widehat\varepsilon}(W)$ in tensor length in each $\widehat G$-degree:
\begin{equation}\label{eq:degreewise-symmetric-completion}
\widehat S_{\widehat\varepsilon}(W)
=\bigoplus_{d\in\widehat G}\prod_{n\geq0}
  \bigl(S_{\widehat\varepsilon}^{n}(W)\bigr)^d .
\end{equation}
Each $S_{\widehat\varepsilon}^n(W)$ is finite-dimensional and discrete, so the homogeneous components of $\widehat S_{\widehat\varepsilon}(W)$ are linearly compact in the product topology. With tensor length as the additional grading, $S_{\widehat\varepsilon}(W)$ is a commutative algebra object in the source category of \S\ref{subsec:additional-grading-completion}, since multiplication in each tensor length involves only finitely many pairs of lengths. Since the completion functor of \S\ref{subsec:additional-grading-completion} is symmetric strong monoidal
by \eqref{eq:additional-grading-tensor}, the multiplication and unit of $S_{\widehat\varepsilon}(W)$ extend to $\widehat S_{\widehat\varepsilon}(W)$.
Sheridan \cite[Definition~2.2.13]{SheridanHMS2015} uses the same degreewise completion for graded polynomial algebras.

\begin{example}
Take $W=\mathbb Cx$. If $\deg x=(0,0)$, all powers of $x$ lie in the same degree,
and~\eqref{eq:degreewise-symmetric-completion} gives $\mathbb C[[x]]$.
If $\deg x=(0,2)$, the powers of $x$ lie in distinct degrees, and~\eqref{eq:degreewise-symmetric-completion} gives $\mathbb C[x]$.
\end{example}

Let $\mathfrak B$ be the PBW basis~\eqref{eq:ordered-pbw-basis} associated to an ordered homogeneous basis of $W$.
For each $d\in\widehat G$, the inclusion
$$
S_{\widehat\varepsilon}(W)^d
=\bigoplus_{\substack{b\in\mathfrak B\\ \deg b=d}}\mathbb C b
\ \hookrightarrow\
\prod_{\substack{b\in\mathfrak B\\ \deg b=d}}\mathbb C b
=\widehat S_{\widehat\varepsilon}(W)^d
$$
has dense image. Thus we take $\bigl(\widehat S_{\widehat\varepsilon}(W)\bigr)^\circ=S_{\widehat\varepsilon}(W)$.

For $F\in\widehat S_{\widehat\varepsilon}(W)$ and $b\in\mathfrak B$, write $[b]F$ for the coefficient of $b$ in $F$.

\subsubsection{The PBW criterion for continuous extension}\label{subsec:pbw-extension-criterion}

Choose ordered homogeneous bases of the finite-dimensional $\widehat G$-graded vector spaces $W_1,\ldots,W_r$. For $Q\in\mathrm{grGMod}_{\mathbb C}^{\mathrm{lc},\widehat\varepsilon}$ and $c\in\widehat G$, let $g:\bigotimes_{i=1}^r S_{\widehat\varepsilon}(W_i)\to Q$ be a linear map of degree $c$. For each $d\in\widehat G$, fix a topological isomorphism $Q^{d+c}\cong\prod_\nu\mathbb C$.

By \S\S\ref{subsec:completed-tensors-and-sums} and \ref{subsec:degreewise-completions}, the homogeneous components of the completed tensor product of the $\widehat S_{\widehat\varepsilon}(W_i)$ are products indexed by tuples of PBW monomials. By the matrix description \eqref{eq:continuous-hom-matrices}, $g$ extends uniquely to a continuous linear map of degree $c$
$$
\widehat{\bigotimes}_{i=1}^{r}\widehat S_{\widehat\varepsilon}(W_i)
\longrightarrow Q
$$
if and only if, for each fixed pair $(d,\nu)$, $\bigl(g(b_1\otimes\cdots\otimes b_r)\bigr)_\nu=0$ for all but finitely many tuples of PBW monomials $b_i\in S_{\widehat\varepsilon}(W_i)$ with $\sum_i\deg b_i=d$.

\Needspace{10\baselineskip}
\subsection{Formal power series and complete filtered complexes}\label{subsec:formal-conventions}

\subsubsection{Formal power series and tensor products over \texorpdfstring{$\mathbb C[[\hbar]]$}{C[[hbar]]}}\label{subsec:formal-power-series-and-tensors}

For a $\widehat G$-graded vector space $M$ with linearly topologized homogeneous components, the topological graded $\mathbb C[[\hbar]]$-module $M[[\hbar]]$ of formal power series is given by
\begin{equation*}
 M[[\hbar]]=\bigoplus_{d\in\widehat G}\prod_{N\geq 0}\hbar^N M^d,
 \qquad \deg\hbar=(0,0),
\end{equation*}
with the product topology in each $\widehat G$-degree. For $f\in M[[\hbar]]$, $[\hbar^N]f$ denotes the coefficient of $\hbar^N$ in $f$.

Let $V,W\in\mathrm{grGMod}_{\mathbb C}^{\mathrm{lc},\widehat\varepsilon}$.
By \S\S\ref{subsec:completed-tensors-and-sums} and \ref{subsec:completed-tensors-over-an-algebra}, there is a natural isomorphism of topological graded $\mathbb C[[\hbar]]$-modules
\begin{equation}\label{eq:completed-tensor-product-over-c-hbar}
 V[[\hbar]]\widehat\otimes_{\mathbb C[[\hbar]]}W[[\hbar]]
 \xrightarrow{\ \sim\ }(V\widehat\otimes W)[[\hbar]],
\end{equation}
determined by $(vf)\otimes_{\mathbb C[[\hbar]]}(gw)\mapsto fg(v\otimes w)$ for $v\in V$, $w\in W$ and $f,g\in\mathbb C[[\hbar]]$.

For $d\in\widehat G$, the homogeneous components of both sides are identified with
$$
 \prod_{a+b=d}\varprojlim_{V',W',N}
 \left(
 (V^a/V')\otimes(W^b/W')
 \otimes\mathbb C[[\hbar]]/(\hbar^N)
 \right),
$$
where $V'\subseteq V^a$ and $W'\subseteq W^b$ range over open linear subspaces and $N\geq1$.

\subsubsection{Continuous Hom over \texorpdfstring{$\mathbb C[[\hbar]]$}{C[[hbar]]}}\label{subsec:formal-continuous-hom}

Let $E,V,M\in\mathrm{grGMod}_{\mathbb C}^{\mathrm{lc},\widehat\varepsilon}$. Suppose $E_\hbar$ is a unital graded topological $\mathbb C[[\hbar]]$-algebra with underlying graded topological module $E[[\hbar]]$, and $M$ is a graded topological left $E_\hbar$-module with scalar action $\lambda m=(\lambda1_{E_\hbar})m$.

By \S\S\ref{subsec:completed-tensors-and-sums}--\ref{subsec:completed-tensors-over-an-algebra}, $V[[\hbar]]\cong\mathbb C[[\hbar]]\widehat\otimes V$ and $E_\hbar\widehat\otimes_{\mathbb C[[\hbar]]}V[[\hbar]]\cong E_\hbar\widehat\otimes V$ as graded topological modules over $\mathbb C[[\hbar]]$ and $E_\hbar$, respectively.
For each $c\in\widehat G$, restriction to $1_{E_\hbar}\otimes V$ and restriction to constant series induce the following topological isomorphisms:
\begin{equation}\label{eq:formal-free-module-restriction}
\mathrm{Hom}_{E_\hbar-,\mathrm{cont}}(E_\hbar\widehat\otimes_{\mathbb C[[\hbar]]}V[[\hbar]],M)^c\xrightarrow{\sim}\mathrm{Hom}_{\mathrm{cont}}(V,M)^c\xleftarrow{\sim}\mathrm{Hom}_{\mathbb C[[\hbar]],\mathrm{cont}}(V[[\hbar]],M)^c.
\end{equation}
Both isomorphisms follow from \eqref{eq:free-module-restriction}, applied to $E_\hbar$ and $\mathbb C[[\hbar]]$, respectively.

For $W\in\mathrm{grGMod}_{\mathbb C}^{\mathrm{lc},\widehat\varepsilon}$ and $a,b\in\widehat G$, restriction to constant series and the product decomposition $W^b[[\hbar]]=\prod_{j\ge0}\hbar^jW^b$ induce an isomorphism of topological $\mathbb C[[\hbar]]$-modules
\begin{equation}\label{eq:formal-hom-coefficient-extraction}
\begin{gathered}
\mathrm{Hom}_{\mathbb C[[\hbar]],\mathrm{cont}}
(V^a[[\hbar]],W^b[[\hbar]])
\xrightarrow{\sim}
\prod_{j\ge0}\hbar^j\mathrm{Hom}_{\mathrm{cont}}(V^a,W^b),\\
F\longmapsto(\hbar^j f_j)_{j\ge0},
\end{gathered}
\end{equation}
where $f_j(v)=[\hbar^j]F(v)$ for $v\in V^a$. The source carries the compact-open topology and the target carries the product of the compact-open topologies on its factors.

Let $K=\mathbb C[[\hbar]]$ be concentrated in additional degree zero. Let $M$ be the completion of a
$K$-module $M^\circ$ with an additional $\mathbb Z^r$-grading as in
\S\ref{subsec:additional-grading-completion}. The argument of \eqref{eq:additional-grading-continuous-dual}, applied to continuous $K$-linear maps into $K/(\hbar^n)$, yields the topological isomorphism
\begin{equation}\label{eq:formal-additional-grading-dual}
 \mathrm{Hom}_{K,\mathrm{cont}}(M^d,K)
 \cong\varprojlim_{n\ge1}\bigoplus_{\mathbf v\in\mathbb Z^r}
 \mathrm{Hom}_{K,\mathrm{cont}}
 (M_{(\mathbf v)}^d,K/(\hbar^n)).
\end{equation}
Here the direct sums carry the discrete topology.

\subsubsection{Cohomology of complete filtered complexes}\label{subsec:complete-filtered-complexes}

For a cochain complex $C$ with a decreasing filtration $C=F^0C\supseteq F^1C\supseteq\cdots$ by subcomplexes, write $\mathrm{gr}_F^NC=F^NC/F^{N+1}C$ for $N\ge0$. The filtration $F^\bullet C$ is \emph{complete and separated} if the canonical map $C\longrightarrow\varprojlim_{N\ge1}C/F^NC$ is an isomorphism of cochain complexes.

\begin{lemma}\label{lem:complete-filtered-comparison}
Let $C$ be a cochain complex with a filtration $F^\bullet C$ as above.
\begin{enumerate}
\item[\textup{(i)}]
Suppose that $F^\bullet C$ is complete and separated. For every $n\in\mathbb Z$, if $H^n(\mathrm{gr}_F^NC)=0$ for every $N\ge0$, then $H^n(C)=0$.
\item[\textup{(ii)}]
Let $D$ be a cochain complex with a filtration $F^\bullet D$ as above and $f:C\to D$ a filtered cochain map. If $\mathrm{Cone}(f)$ is complete and separated for the filtration
$$
 F^N\mathrm{Cone}(f)=F^ND\oplus(F^NC)[1]
$$
and $\mathrm{gr}_F^N(f)$ is a quasi-isomorphism for every $N\ge0$, then $f$ is a quasi-isomorphism.
\end{enumerate}
\end{lemma}
\begin{proof}
For \textup{(i)}, let $z\in C^n$ be a cycle. We construct $w_N\in(C/F^NC)^{n-1}$ for $N\ge0$ such that $dw_N=z\bmod F^NC$ and $w_{N+1}$ maps to $w_N$ under $C/F^{N+1}C\to C/F^NC$. Start with $w_0=0$. Choose any lift of $w_N$ to $(C/F^{N+1}C)^{n-1}$. Subtracting its differential from $z\bmod F^{N+1}C$
gives a cycle in $(\mathrm{gr}_F^NC)^n$. Since $H^n(\mathrm{gr}_F^NC)=0$, adding a primitive of this cycle to the lift gives $w_{N+1}$. By completeness and separatedness, the compatible elements $w_N$ determine $w\in C^{n-1}$ with $dw=z$.

For \textup{(ii)}, the complexes $\mathrm{gr}_F^N\mathrm{Cone}(f)\cong\mathrm{Cone}(\mathrm{gr}_F^N f)$ are acyclic for every $N\ge0$, so $\mathrm{Cone}(f)$ is acyclic by \textup{(i)}.
\end{proof}

\begin{corollary}\label{lem:hbar-lifting}
Let $C_\hbar$ be a $\widehat G$-graded $\mathbb C[[\hbar]]$-module whose homogeneous components are linearly topologized over $\mathbb C$. Let its differential be continuous and $\mathbb C[[\hbar]]$-linear. Suppose that each $C_\hbar^d$ is $\hbar$-torsion-free and that the filtration $(\hbar^r C_\hbar^d)_{r\ge0}$ is complete and separated.
\begin{enumerate}
\item[\textup{(i)}]
For every $n\in\mathbb Z$, if $H^n(C_\hbar/\hbar C_\hbar)=0$, then $H^n(C_\hbar)=0$.
\item[\textup{(ii)}]
If $D_\hbar$ satisfies the same hypotheses, a continuous $\mathbb C[[\hbar]]$-linear map $f:C_\hbar\to D_\hbar$ of degree $(0,0)$ commuting with the differentials is a quasi-isomorphism whenever $f\bmod\hbar$ is a quasi-isomorphism.
\end{enumerate}
\end{corollary}
\begin{proof}
For $\alpha\in G$ and $r\ge0$, multiplication by $\hbar^r$ induces an isomorphism of cochain complexes
$$
 C_\hbar^{\alpha,\bullet}/\hbar C_\hbar^{\alpha,\bullet}
 \xrightarrow{\ \sim\ }
 \hbar^r C_\hbar^{\alpha,\bullet}/\hbar^{r+1}C_\hbar^{\alpha,\bullet}
$$
by the $\hbar$-torsion-freeness of $C_\hbar$. Part \textup{(i)} follows by applying Lemma~\ref{lem:complete-filtered-comparison}\textup{(i)} to $C_\hbar^{\alpha,\bullet}$ in each internal degree.

For \textup{(ii)}, the corresponding isomorphisms for $C_\hbar$ and $D_\hbar$ identify $\mathrm{gr}_F^r(f^{\alpha,\bullet})$ with $(f\bmod\hbar)^{\alpha,\bullet}$, where $F$ denotes the $\hbar$-adic filtration. The $\hbar$-adic filtration of $\mathrm{Cone}(f^{\alpha,\bullet})$ is complete and separated since each term is a finite direct sum of complete and separated modules. Lemma~\ref{lem:complete-filtered-comparison}\textup{(ii)} therefore applies to $f^{\alpha,\bullet}$ in every internal degree.
\end{proof}

\Needspace{10\baselineskip}
\subsection{\texorpdfstring{$A_\infty$}{A-infinity} algebras, bimodules and morphisms}\label{subsec:brane-conventions}\label{def:ainfty-bimodules-morphisms}

\subsubsection{The tensor coalgebra, coalgebra maps and coderivations}\label{subsec:tensor-coalgebra-conventions}\label{subsec:tensor-coalgebra-maps-coderivations}

Let $\mathcal O$ be a set and $V=(V(x,y))_{x,y\in\mathcal O}$ a family of $\widehat G$-graded vector spaces. The \emph{tensor coalgebra} of $V$ is
$$
T^c(V)=
\bigoplus_{r\ge0}
\bigoplus_{x_0,\ldots,x_r\in\mathcal O}
\bigotimes_{i=1}^r V(x_i,x_{i-1}).
$$
For $v_i\in V(x_i,x_{i-1})$, the deconcatenation coproduct is
$$
\Delta(v_{[r]})=\sum_{i=0}^r v_{[i]}\otimes v_{[i+1,r]},
$$
where the two factors at the $i$-th cut have the common object $x_i$. In tensor length zero there is a copy of $\mathbb C$ for each object. The counit sends $1$ in each such copy to $1$ and vanishes in positive tensor lengths.

For a single object with corresponding vector space $V$, this reduces to $T^c(V)=\bigoplus_{r\ge0}V^{\otimes r}$, with coaugmentation given by the inclusion of $\mathbb C$ in tensor length zero.

Let $W$ be a $\widehat G$-graded vector space and $\mathrm{pr}_W:T^c(W)\to W$ the projection onto tensors of length one. A family of maps $f_n:V^{\otimes n}\to W$ of degree $(0,0)$, $n\geq1$, determines a unique coaugmentation-preserving coalgebra map $\widetilde f:T^c(V)\to T^c(W)$ of degree $(0,0)$ such that $(\mathrm{pr}_W\circ\widetilde f)|_{V^{\otimes n}}=f_n$.

For $n\geq1$ and $v_1,\ldots,v_n\in V$,
\begin{equation}\label{eq:tensor-coalgebra-lifting}
\widetilde f(v_{[n]})
=\sum_{k=1}^{n}\ \sum_{0=i_0<i_1<\cdots<i_k=n}
\bigotimes_{j=1}^{k}
f_{i_j-i_{j-1}}\!\left(v_{[i_{j-1}+1,i_j]}\right).
\end{equation}

A homogeneous map $D:T^c(V)\to T^c(W)$ is a \emph{coderivation along $\widetilde f$} if
$$
\Delta D=(D\otimes\widetilde f+\widetilde f\otimes D)\Delta.
$$
A coderivation $D$ along $\widetilde f$ is uniquely determined by $\mathrm{pr}_W\circ D$.

For each $j\ge0$ and $x_0,\ldots,x_j\in\mathcal O$, let
$$
q_j:\bigotimes_{k=1}^j V(x_k,x_{k-1})
\longrightarrow V(x_j,x_0)
$$
be homogeneous, with the same degree for all $j$ and all choices of $x_0,\ldots,x_j$. These maps determine a unique coderivation $\widetilde q$ on $T^c(V)$ preserving the initial and terminal objects of the tensors, with corestriction given by the maps $q_j$. For homogeneous $v_k\in V(x_k,x_{k-1})$,
\begin{equation}\label{eq:taylor-coderivation-insertion}
\widetilde q(v_{[n]})
=\sum_{\substack{i,j\ge0\\i+j\le n}}
\widehat\varepsilon(\deg q_j,\deg v_{[i]})
v_{[i]}\otimes q_j(v_{[i+1,i+j]})
\otimes v_{[i+j+1,n]}.
\end{equation}
For $j=0$, the map $q_0:\mathbb C\to V(x_i,x_i)$ is inserted at $x_i$. The coderivation identity follows from deconcatenation, and uniqueness follows by induction on tensor length.

\subsubsection{\texorpdfstring{$A_\infty$}{A-infinity} categories and algebras}\label{subsec:ainfty-algebra-structures}\label{subsec:ainfty-algebra-morphisms}\label{subsec:strict-units}

An \emph{$A_\infty$ category} $\mathcal C$ consists of a set of objects, a $\widehat G$-graded vector space $\mathrm{Hom}_{\mathcal C}(x,y)$ for each pair of objects $x,y$, and a square-zero coderivation $\widetilde d_{\mathcal C}$ of degree $(0,1)$ on
$$
\mathcal B(\mathcal C)
:=T^c\bigl(\mathrm{Hom}_{\mathcal C}(-,-)[1]\bigr)
$$
such that $\widetilde d_{\mathcal C}$ preserves the initial and terminal objects of each tensor (cf. \cite[Definition~3.1]{CFFR}).

For $r\ge0$ and objects $x_0,\ldots,x_r$, projection onto tensors of length one gives the \emph{Taylor component}
$$
d_{\mathcal C}^r:
\bigotimes_{i=1}^r\mathrm{Hom}_{\mathcal C}(x_i,x_{i-1})[1]
\longrightarrow\mathrm{Hom}_{\mathcal C}(x_r,x_0)[1].
$$
The corresponding \emph{unsuspended Taylor component}
$$
d_r^{\mathcal C}:
\bigotimes_{i=1}^r\mathrm{Hom}_{\mathcal C}(x_i,x_{i-1})
\longrightarrow\mathrm{Hom}_{\mathcal C}(x_r,x_0)
$$
is determined by $d_{\mathcal C}^r=s\,d_r^{\mathcal C}(s^{-1})^{\otimes r}$, with $\deg d_r^{\mathcal C}=(0,2-r)$. The category is \emph{uncurved} if $d_0^{\mathcal C}=0$ at every object.

An \emph{$A_\infty$ algebra structure} on a $\widehat G$-graded vector space $E$ is an $A_\infty$ category structure on a single object with endomorphism space $E$. In this case, write $\mathcal B(E)=T^c(E[1])$, $\widetilde d_E$ for the coderivation, and $d_E^r,d_r^E$ for its suspended and unsuspended Taylor components, respectively.

Let $C,D$ be uncurved $A_\infty$ algebras. An \emph{$A_\infty$ morphism} $F:C\rightsquigarrow D$ is given by a coaugmentation-preserving coalgebra map $\widetilde F:\mathcal B(C)\to\mathcal B(D)$ of degree $(0,0)$ satisfying
$$
\widetilde d_D\widetilde F=\widetilde F\widetilde d_C
$$
(cf. \cite[\S3.6]{KellerAInfinity} for the $\mathbb Z$-graded case). For $r\geq1$, the Taylor component $F^r:C[1]^{\otimes r}\to D[1]$ of $\widetilde F$ and its unsuspended counterpart $F_r:C^{\otimes r}\to D$ are given by
$$
F^r =(\mathrm{pr}_{D[1]}\circ\widetilde F)|_{C[1]^{\otimes r}}
=sF_r(s^{-1})^{\otimes r},
\qquad \deg F_r=(0,1-r).
$$
The $A_\infty$ morphism $F$ is a \emph{quasi-isomorphism} if $F_1:C\to D$ induces an isomorphism on cohomology in each internal degree.

An element $1_E\in E^{(0,0)}$ of an uncurved $A_\infty$ algebra $E$ is a \emph{strict unit} if
$$
d_1^E(1_E)=0,\qquad d_2^E(1_E,u)=u=d_2^E(u,1_E)
$$
for all $u\in E$, and $d_r^E(u_{[r]})=0$ for $r\geq3$ whenever $u_i=1_E$ for some $i\in[r]$.

\subsubsection{Bicomodules over tensor coalgebras}\label{subsec:bicomodule-maps-coderivations}

Let $V,W,U,U'$ be $\widehat G$-graded vector spaces. The graded space $T^c(V)\otimes U\otimes T^c(W)$ is a $T^c(V)$--$T^c(W)$ bicomodule, with left and right coactions $\Delta\otimes\mathrm{id}$ and $\mathrm{id}\otimes\Delta$, respectively.

Let $\mathrm{pr}_{U'}:T^c(V)\otimes U'\otimes T^c(W)\to U'$ be the projection onto the summand $U'$ in tensor lengths $(0,0)$.
A family of maps $h_{p,q}:V^{\otimes p}\otimes U\otimes W^{\otimes q}\to U'$, $p,q\geq0$, of a common degree determines a unique bicomodule map
$$
\widetilde h:T^c(V)\otimes U\otimes T^c(W)
\longrightarrow T^c(V)\otimes U'\otimes T^c(W)
$$
of that degree over the identity maps of $T^c(V)$ and $T^c(W)$, satisfying $(\mathrm{pr}_{U'}\circ\widetilde h)|_{V^{\otimes p}\otimes U\otimes W^{\otimes q}}=h_{p,q}$. For homogeneous $v_i\in V$, $u\in U$ and $w_j\in W$,
\begin{equation}\label{eq:bicomodule-map-extension}
\begin{aligned}
\widetilde h(v_{[m]}\otimes u\otimes w_{[n]})
={}&\sum_{p=0}^{m}\sum_{q=0}^{n}
\widehat\varepsilon(\deg h_{p,q},\deg v_{[m-p]})\,v_{[m-p]}\\
&\quad\otimes h_{p,q}(v_{[m-p+1,m]}\otimes u\otimes w_{[q]})
\otimes w_{[q+1,n]}.
\end{aligned}
\end{equation}

Let $D_V,D_W$ be coderivations of a common degree on $T^c(V)$ and $T^c(W)$, respectively. A \emph{bicomodule coderivation} on $T^c(V)\otimes U\otimes T^c(W)$ compatible with $D_V$ on the left and $D_W$ on the right is an endomorphism of the form
$$
D_V\otimes\mathrm{id}_{U\otimes T^c(W)}
+\widetilde h+
\mathrm{id}_{T^c(V)\otimes U}\otimes D_W,
$$
where $\widetilde h$ is a bicomodule endomorphism of degree $\deg D_V=\deg D_W$.

\subsubsection{\texorpdfstring{$A_\infty$}{A-infinity} bimodules and morphisms}\label{subsec:bimodule-conventions}\label{subsec:ainfty-bimodule-morphisms}\label{subsec:strictly-unital-bimodules}

Let $C,D$ be $A_\infty$ algebras and $M$ a $\widehat G$-graded vector space. An \emph{$A_\infty$ $C$--$D$ bimodule structure} on $M$ is a square-zero coderivation $\widetilde d_M$ of degree $(0,1)$ on the bicomodule
$$
\mathcal B^c(C,M,D)=\mathcal B(C)\otimes M[1]\otimes\mathcal B(D),
$$
such that $\widetilde d_M$ is compatible with $\widetilde d_C$ on the left and $\widetilde d_D$ on the right.
For $p,q\geq0$, its Taylor component $d_M^{p,q}:C[1]^{\otimes p}\otimes M[1]\otimes D[1]^{\otimes q}\to M[1]$ and the unsuspended Taylor component $d_{p,q}^M:C^{\otimes p}\otimes M\otimes D^{\otimes q}\to M$ are related by
$$
d_M^{p,q} =(\mathrm{pr}_{M[1]}\circ\widetilde d_M)
|_{C[1]^{\otimes p}\otimes M[1]\otimes D[1]^{\otimes q}}
=s\,d_{p,q}^M(s^{-1})^{\otimes(p+q+1)},
$$
with $\deg d_{p,q}^M=(0,1-p-q)$.
For $u_i\in C$, $m\in M$ and $v_j\in D$, write $d_{p,q}^M(u_{[p]};m;v_{[q]})=d_{p,q}^M(u_{[p]}\otimes m\otimes v_{[q]})$. The same notation applies to bimodule morphisms and suspended components.

An $A_\infty$ $C$--$D$ bimodule $M$ determines an $A_\infty$ category $\mathrm{Cat}_\infty(C,D,M)$ with two objects $\mathbf c,\mathbf d$ and morphism spaces
$$
\begin{gathered}
\mathrm{Hom}(\mathbf c,\mathbf c)=C,\qquad
\mathrm{Hom}(\mathbf d,\mathbf d)=D,\quad
\mathrm{Hom}(\mathbf d,\mathbf c)=M,\quad
\mathrm{Hom}(\mathbf c,\mathbf d)=0.
\end{gathered}
$$
The decomposition of $\widehat G$-graded spaces
$$
\begin{aligned}
\mathcal B(\mathrm{Cat}_\infty(C,D,M))
=\mathcal B(C)\oplus\mathcal B(D)
\oplus\mathcal B^c(C,M,D)
\end{aligned}
$$
identifies the coderivation determined by $d_C^r,d_D^r,d_M^{p,q}$ with $\widetilde d_C\oplus\widetilde d_D\oplus\widetilde d_M$.

For $A_\infty$ $C$--$D$ bimodules $M,N$, an \emph{$A_\infty$ bimodule morphism} $F:M\rightsquigarrow N$ is specified by a bicomodule map
$$
\widetilde F:\mathcal B^c(C,M,D)\longrightarrow\mathcal B^c(C,N,D)
$$
of degree $(0,0)$ over the identity maps of $\mathcal B(C)$ and $\mathcal B(D)$, satisfying $\widetilde d_N\widetilde F=\widetilde F\widetilde d_M$.
For $p,q\geq0$, the Taylor component $F^{p,q}:C[1]^{\otimes p}\otimes M[1]\otimes D[1]^{\otimes q}\to
N[1]$ and its unsuspended counterpart $F_{p,q}:C^{\otimes p}\otimes M\otimes D^{\otimes q}\to N$ satisfy
$$
F^{p,q} =(\mathrm{pr}_{N[1]}\circ\widetilde F)
|_{C[1]^{\otimes p}\otimes M[1]\otimes D[1]^{\otimes q}}
=sF_{p,q}(s^{-1})^{\otimes(p+q+1)},
$$
with $\deg F_{p,q}=(0,-p-q)$.
When $C,D$ are uncurved, $F$ is a \emph{quasi-isomorphism} if $F_{0,0}:M\to N$ induces an isomorphism on cohomology in each internal degree.

Let $C,D$ be uncurved $A_\infty$ algebras with strict units $1_C,1_D$. An $A_\infty$ $C$--$D$ bimodule $M$ is \emph{strictly unital} if
$$
d_{1,0}^M(1_C;m)=m=d_{0,1}^M(m;1_D)
$$
for every $m\in M$, and $d_{p,q}^M(u_{[p]};m;v_{[q]})=0$ for $p+q\geq2$ whenever some $u_i=1_C$ or some $v_j=1_D$.

\subsection{\texorpdfstring{$\Lambda\mathrm{Lie}_\infty$}{Lambda Lie-infinity} algebras and morphisms}\label{subsec:lie-conventions}

\subsubsection{The reduced symmetric coalgebra, coalgebra maps and coderivations}\label{subsec:reduced-symmetric-coalgebra}\label{subsec:symmetric-coalgebra-maps-coderivations}

For a $\widehat G$-graded vector space $V$, the \emph{reduced symmetric coalgebra} of $V$ is
$$
\overline S^c_{\widehat\varepsilon}(V)
=\bigoplus_{n\geq1}S_{\widehat\varepsilon}^n(V).
$$
For homogeneous $v_1,\ldots,v_n\in V$, the unshuffle coproduct is
\begin{equation}\label{eq:unshuffle-coproduct}
\bar\Delta(v_{[n]}^\odot)
=\sum_{\substack{I\sqcup J=[n]\\ I,J\ne\varnothing}}
\epsilon_\beta(I,J;v)\,v_I^\odot\otimes v_J^\odot,
\end{equation}
where the sum runs over ordered pairs of nonempty complementary subsets.

Let $W$ be a $\widehat G$-graded vector space and $\mathrm{pr}_W:\overline S^c_{\widehat\varepsilon}(W)\to W$ the projection onto the first symmetric power. Maps $f_n:S_{\widehat\varepsilon}^n(V)\to W$ of degree $(0,0)$, $n\geq1$, determine a unique coalgebra map
$$
\widetilde f:\overline S^c_{\widehat\varepsilon}(V)
\longrightarrow\overline S^c_{\widehat\varepsilon}(W)
$$
of degree $(0,0)$ such that $(\mathrm{pr}_W\circ\widetilde f)|_{S_{\widehat\varepsilon}^n(V)}=f_n$. For homogeneous $v_1,\ldots,v_n\in V$,
$$
\widetilde f(v_{[n]}^\odot)
=\sum_{\{I_1,\ldots,I_k\}}
\epsilon_\beta(\sigma;v_{[n]})\,
f_{|I_1|}(v_{I_1}^\odot)\cdots f_{|I_k|}(v_{I_k}^\odot).
$$
The sum runs over partitions of $[n]$ into nonempty blocks, numbered by increasing least element. The permutation $\sigma$ lists the elements of each block in increasing order, beginning with $I_1$.

A coderivation $D$ along $\widetilde f$ is uniquely determined by $\mathrm{pr}_W\circ D$.

In particular, maps $q_m:S_{\widehat\varepsilon}^m(V)\to V$, $m\geq1$, of a common degree $c$ determine a unique coderivation $\widetilde q$ of degree $c$ on $\overline S^c_{\widehat\varepsilon}(V)$ such that $(\mathrm{pr}_V\circ\widetilde q)|_{S_{\widehat\varepsilon}^m(V)}=q_m$. For $n\geq1$,
$$
\widetilde q(v_{[n]}^\odot)
=\sum_{\substack{I\sqcup J=[n]\\I\ne\varnothing}}
\epsilon_\beta(I,J;v)\,q_{|I|}(v_I^\odot)\cdot v_J^\odot.
$$

\subsubsection{\texorpdfstring{$\Lambda\mathrm{Lie}_\infty$}{Lambda Lie-infinity} structures and morphisms}\label{subsec:lie-taylor-components}\label{subsec:lie-infty-morphisms}

Let $(L,d_L)$ be a differential $\widehat G$-graded module. With the grading convention of Dolgushev \cite[\S2.1]{DolgushevRationalFormality}, a \emph{$\Lambda\mathrm{Lie}_\infty$ structure} on $L$ is a square-zero coderivation $Q_L$ of degree $(0,1)$ on $\overline S^c_{\widehat\varepsilon}(L[2])$ satisfying $Q_L(s^2x)=s^2d_Lx$ for all $x\in L$.

For $n\geq1$, the $n$-th Taylor component of $Q_L$ is
$$
q_L^{\,n} =(\mathrm{pr}_{L[2]}\circ Q_L)
|_{S_{\widehat\varepsilon}^n(L[2])}
:S_{\widehat\varepsilon}^n(L[2])\to L[2].
$$

Let $L,M$ be $\Lambda\mathrm{Lie}_\infty$ algebras with structure coderivations $Q_L,Q_M$. A \emph{$\Lambda\mathrm{Lie}_\infty$ morphism} $F:L\rightsquigarrow M$ is given by a coalgebra map
$$
\widetilde F:\overline S^c_{\widehat\varepsilon}(L[2])
\longrightarrow\overline S^c_{\widehat\varepsilon}(M[2])
$$
of degree $(0,0)$ satisfying $Q_M\widetilde F=\widetilde FQ_L$.

For $n\geq1$, the Taylor component $F^{\,n}:S_{\widehat\varepsilon}^n(L[2])\to M[2]$ of $\widetilde F$ and the corresponding $\widehat\varepsilon$-symmetric \emph{unsuspended Taylor component} $F_n:L^{\otimes n}\to M$ are determined by
$$
F^{\,n}(s^2x_1\cdots s^2x_n)
=(\mathrm{pr}_{M[2]}\circ\widetilde F)(s^2x_1\cdots s^2x_n)
=s^2F_n(x_{[n]})
$$
for homogeneous $x_1,\ldots,x_n\in L$, with $\deg F_n=(0,2-2n)$.
In arity one, $Q_M\widetilde F=\widetilde FQ_L$ reads $d_MF_1=F_1d_L$. The $\Lambda\mathrm{Lie}_\infty$ morphism $F$ is a \emph{quasi-isomorphism} if $F_1:L\to M$ induces an isomorphism on cohomology in each internal degree.

\subsubsection{Continuity of Taylor components}\label{subsec:lie-taylor-continuity}\label{subsec:ainfty-continuity}

An $A_\infty$ structure or morphism as in \S\ref{subsec:brane-conventions} or a $\Lambda\mathrm{Lie}_\infty$ morphism as in \S\ref{subsec:lie-taylor-components} is \emph{continuous} if each of its unsuspended Taylor components is jointly continuous on every product of homogeneous components. When we use a Taylor component on a completed $!$-tensor product, we require in addition that it extend
continuously to that tensor product (see \cite[Remarks~12.2 and 13.6]{Positselski2024}).

\subsection{Bar complexes}\label{subsec:bar-conventions}

For ordinary graded algebras and modules, bar coalgebras, bar complexes and Koszul complexes are formed with $\otimes_K$ in place of $\widehat\otimes_K$.

\subsubsection{The relative left bar complex of an algebra}\label{subsec:one-sided-bar-koszul}

In $(\mathrm{grGMod}_{\mathbb C}^{\widehat\varepsilon},\widehat\otimes)$, let $K\to E$ be a unital algebra map and $M$ a left $E$-module. The \textit{left bar complex of $E$ relative to $K$} is the differential $\widehat G$-graded left $E$-module
$$
\mathcal B_K(E;M) =\bigoplus_{r\ge0}\mathcal B_{K,r}(E;M)
=\bigoplus_{r\ge0} E\widehat\otimes_K E[1]^{\widehat\otimes_K r}\widehat\otimes_K M.
$$
Write $\mathcal B(E;M)=\mathcal B_{\mathbb C}(E;M)$. The subscript $r$ denotes \textit{resolution degree}. In each $\widehat G$-degree the direct sum over $r$ carries the coproduct topology of \S\ref{subsec:direct-sums-over-length}.

The differential $d$ of $\mathcal B_K(E;M)$ vanishes in resolution degree zero. For $r\ge1$ and homogeneous $e_0,\ldots,e_r\in E$ and $m\in M$, it is given by
\begin{equation}\label{eq:left-bar-differential}
\begin{aligned}
d(e_0\otimes_K\bar e_{K;[r]}\otimes_K m)
={}&(-1)^{|e_0|}e_0e_1\otimes_K\bar e_{K;[2,r]}\otimes_K m\\
&+\sum_{i=1}^{r-1}(-1)^{|e_0|+|\bar e_{[i]}|}
  e_0\otimes_K\bar e_{K;[1,i-1]}\otimes_K\overline{e_i e_{i+1}}
\otimes_K\bar e_{K;[i+2,r]}\otimes_K m\\
&-(-1)^{|e_0|+|\bar e_{[r-1]}|}
  e_0\otimes_K\bar e_{K;[r-1]}\otimes_K e_r m.
\end{aligned}
\end{equation}

Give $M$ the zero differential. The augmentation $\epsilon:\mathcal B_K(E;M)\to M$ is a morphism of
differential $\widehat G$-graded left $E$-modules. It is given by $\epsilon(e\otimes_K m)=em$ in
resolution degree zero and vanishes in positive resolution degrees. It has the continuous left $K$-linear section $\eta:M\to\mathcal B_K(E;M)$, $m\mapsto1_E\otimes_K m$.

By the shifted $K$-actions \eqref{eq:shifted-module-actions}, the map $E\to E\widehat\otimes_K E[1]$, $e\mapsto1_E\otimes_K\bar e$, is a continuous graded $K$-bimodule map of degree $(0,-1)$. Applying this map to the first tensor factor in each resolution degree, we obtain a continuous graded left $K$-linear map $h:\mathcal B_K(E;M)\to\mathcal B_K(E;M)$ of the same degree:
$$
h(e_0\otimes_K\bar e_{K;[r]}\otimes_K m)
=1_E\otimes_K\bar e_0\otimes_K\bar e_{K;[r]}\otimes_K m.
$$
The map $h$ satisfies $dh+hd=\mathrm{id}-\eta\epsilon$ and contracts $\ker\epsilon$. Indeed, for $r\ge1$, write $d=\sum_{j=0}^r d_j$ on $\mathcal B_{K,r}(E;M)$, where $d_j$ is the signed term of the bar differential \eqref{eq:left-bar-differential} involving $e_je_{j+1}$ for $0\le j<r$ and $e_rm$ for $j=r$. By \eqref{eq:left-bar-differential} and $|\bar e_0|=|e_0|-1$, we have $d_0h=\mathrm{id}$ and $d_{j+1}h=-hd_j$ for $0\le j\le r$. In resolution degree zero, $dh(e_0\otimes_K m)=e_0\otimes_K m-1_E\otimes_K e_0m$. Moreover, $\epsilon h=0$.

\subsubsection{The normalized left bar complex of an algebra}\label{subsec:normalized-bar-contraction}\label{subsec:normalized-bar-comparison}

Suppose that the unital algebra map $K\to E$ admits a continuous graded algebra retraction $\epsilon_E:E\to K$. Write $E_K^+=\ker\epsilon_E$ and $e^+=e-\epsilon_E(e)1_E$ for $e\in E$. With the decomposition $E=K1_E\oplus E_K^+$ of topological graded $K$-bimodules, the normalized left bar complex of $E$ relative to $K$ with coefficients in $M$ is
$$
 \overline{\mathcal B}_K(E;M)
 =\bigoplus_{r\ge0}E\widehat\otimes_K(E_K^+[1])^{\widehat\otimes_K r}\widehat\otimes_K M
 \subseteq\mathcal B_K(E;M).
$$
Since $E_K^+$ is an ideal, $\overline{\mathcal B}_K(E;M)$ is a subcomplex of $\mathcal B_K(E;M)$. The continuous left $E$-linear retraction $P:\mathcal B_K(E;M)\to\overline{\mathcal B}_K(E;M)$ is defined by
\begin{equation}\label{eq:bar-normalization-projection}
 P(e_0\otimes_K\bar e_{K;[r]}\otimes_K m)
 =e_0\otimes_K\overline{e_1^+}\otimes_K\cdots\otimes_K\overline{e_r^+}\otimes_K m.
\end{equation}
Its kernel is the direct sum of the summands with at least one middle factor in $K[1]$.

The map $K[1]\to K[1]\widehat\otimes_K K[1]$, $\bar k\mapsto\bar1_E\otimes_K\bar k$, is a continuous graded $K$-bimodule map of degree $(0,-1)$ by \eqref{eq:shifted-module-actions}. Applying it to the first $K[1]$-factor in each summand of $\ker P$ and extending by zero on $\overline{\mathcal B}_K(E;M)$ defines a continuous graded left $E$-linear map $h_{\mathrm L}:\mathcal B_K(E;M)\to\mathcal B_K(E;M)$ of the same degree.

The map $h_{\mathrm L}$ satisfies
\begin{equation}\label{eq:bar-normalization-homotopy}
dh_{\mathrm L}+h_{\mathrm L}d=\mathrm{id}-P,
\end{equation}
where $P$ on the right-hand side denotes the retraction~\eqref{eq:bar-normalization-projection} followed by the inclusion.

Indeed, by the decomposition $E=K1_E\oplus E_K^+$ and balancing over $K$, homogeneous tensors $x=e_0\otimes_K\bar e_{K;[r]}\otimes_K m$ with $e_j\in E_K^+\cup\{1_E\}$ for $j\in[r]$ span a dense graded subspace of $\mathcal B_{K,r}(E;M)$ (\S\ref{subsec:completed-tensors-over-an-algebra}). For $e_i=1_E$ and $e_j\in E_K^+$ for $1\le j<i$, the Koszul rule \eqref{eq:tensor-product-of-maps} yields
$$
h_{\mathrm L}(x)=(-1)^{|e_0|+|\bar e_{[i-1]}|}e_0\otimes_K\bar e_{K;[i-1]}\otimes_K\bar1_E\otimes_K\bar e_{K;[i,r]}\otimes_K m.
$$
By \eqref{eq:left-bar-differential}, we have $d_{i-1}(x)+d_i(x)=0$, $d_{i-1}h_{\mathrm L}(x)=d_{i+1}h_{\mathrm L}(x)=x$, and $d_ih_{\mathrm L}(x)=-x$. Since $E_K^+$ is an ideal, \eqref{eq:left-bar-differential} and the formula for $h_{\mathrm L}$ also yield
$$
d_jh_{\mathrm L}(x)=-h_{\mathrm L}d_j(x)\quad(0\le j<i-1),\qquad
 d_{j+1}h_{\mathrm L}(x)=-h_{\mathrm L}d_j(x)\quad(i<j\le r).
$$
On $\overline{\mathcal B}_K(E;M)$, both sides of \eqref{eq:bar-normalization-homotopy} vanish. Continuity then establishes \eqref{eq:bar-normalization-homotopy} on $\mathcal B_K(E;M)$.

Since $d^2=0$, \eqref{eq:bar-normalization-homotopy} implies $Pd=dP$. The inclusion $\overline{\mathcal B}_K(E;M)\hookrightarrow\mathcal B_K(E;M)$ and $P$ are continuous left $E$-linear homotopy inverses.

On $\overline{\mathcal B}_K(E;M)$, we have $dPh+Phd=P(dh+hd)=\mathrm{id}-\eta\epsilon$, since $P\eta=\eta$. Thus $Ph$ contracts $\ker(\epsilon|_{\overline{\mathcal B}_K(E;M)})$.

\subsubsection{The normalized bar coalgebra}\label{subsec:normalized-bar-coalgebra}

For the augmented algebra $E\to K$, the normalized bar coalgebra has underlying differential graded $K$-bimodule
$$
 \overline{\mathcal B}(E)=\bigoplus_{r\ge0}\overline{\mathcal B}_r(E)
 =\bigoplus_{r\ge0}(E_K^+[1])^{\widehat\otimes_K r}.
$$
For $i,j\ge0$, the deconcatenation coproduct has continuous components $\Delta_{i,j}:\overline{\mathcal B}_{i+j}(E)\to\overline{\mathcal B}_i(E)\widehat\otimes_K\overline{\mathcal B}_j(E)$, given on $e_1,\ldots,e_{i+j}\in E_K^+$ by
\begin{equation}\label{eq:bar-deconcatenation}
\Delta_{i,j}(\bar e_{K;[i+j]})=\bar e_{K;[i]}\otimes_K\bar e_{K;[i+1,i+j]}.
\end{equation}
Write $\mu_E$ for the multiplication of $E$. The differential is the coderivation with binary component $d_E^2=s\,\mu_E(s^{-1})^{\otimes2}:(E_K^+[1])^{\widehat\otimes_K2}\to E_K^+[1]$ of degree $(0,1)$ and all other Taylor components zero. It consists of the internal multiplication terms of \eqref{eq:left-bar-differential} with the exterior factors omitted. The counit is the projection onto $K$ in resolution degree zero. The direct sum over resolution degrees carries the coproduct topology. In the ordinary case these formulas define a dg coalgebra in graded $K$-bimodules.

With $K$ an augmentation module on either side of $E$, the normalized left bar complex has terms $\overline{\mathcal B}_{K,r}(E;K)\cong E\widehat\otimes_K\overline{\mathcal B}_r(E)$. The isomorphism of topological graded $K$-modules
$$
K\widehat\otimes_E\overline{\mathcal B}_{K,r}(E;K)
\xrightarrow{\ \sim\ }\overline{\mathcal B}_r(E),
\qquad k\otimes_E(e\otimes_K c)\longmapsto k\epsilon_E(e)c,
$$
commutes with the differentials, since the exterior action terms vanish after applying the augmentations to the factors in $E_K^+$.

\Needspace{10\baselineskip}
\subsection{Comparison of resolutions}\label{subsec:resolution-comparisons}\label{subsec:comparison-of-resolutions}

Let $E$ be a unital algebra in $(\mathrm{grGMod}_{\mathbb C}^{\mathrm{lc},\widehat\varepsilon},\widehat\otimes)$ and $L$ a left $E$-module object. Let $P=\bigoplus_{r\ge0}P_r$ and $Q=\bigoplus_{r\ge0}Q_r$ be resolutions of $L$, with $P_r,Q_r$ in resolution degree $r$. The continuous left $E$-linear augmentations $\epsilon_P:P_0\to L$, $\epsilon_Q:Q_0\to L$ have degree $(0,0)$. The continuous graded left $E$-linear differentials $d_P:P\to P$, $d_Q:Q\to Q$ satisfy $d_P(P_r)\subseteq P_{r-1}$ and $d_Q(Q_r)\subseteq Q_{r-1}$, where $P_{-1}=Q_{-1}=0$. Suppose that each term of $P,Q$ is isomorphic as a topological graded left $E$-module to $E\widehat\otimes V$ for some $V\in\mathrm{grGMod}_{\mathbb C}^{\mathrm{lc},\widehat\varepsilon}$. Both resolutions carry the coproduct topology.

\begin{proposition}\label{prop:comparison-of-resolutions}
Let $f:P\to Q$ be a continuous left $E$-linear chain map of degree $(0,0)$ preserving resolution degree and lifting $\mathrm{id}_L$.

\textup{(i)} There exist a continuous left $E$-linear chain map $g:Q\to P$ of degree $(0,0)$ and continuous graded left $E$-linear maps $h_P:P\to P$, $h_Q:Q\to Q$ of degree $(0,-1)$, with $g(Q_r)\subseteq P_r$, $h_P(P_r)\subseteq P_{r+1}$ and $h_Q(Q_r)\subseteq Q_{r+1}$, such that
$$
 d_Ph_P+h_Pd_P=\mathrm{id}_P-gf,\qquad d_Qh_Q+h_Qd_Q=\mathrm{id}_Q-fg.
$$

\textup{(ii)} Let $E^\circ$ be a unital algebra in the extended grading of \S\ref{subsec:additional-grading-completion}, and let $P^\circ\to L^\circ\leftarrow Q^\circ$ be resolutions satisfying the preceding assumptions over $E^\circ$. Let $f^\circ:P^\circ\to Q^\circ$ satisfy the hypotheses of \textup{(i)} in the extended grading. Suppose that $E$ and $L$ are the completions of $E^\circ$ and $L^\circ$, respectively, and that the resolutions $P\to L\leftarrow Q$ and the map $f$ are obtained by completing $P^\circ\to L^\circ\leftarrow Q^\circ$ and $f^\circ$ in each resolution degree. Then $g,h_P,h_Q$ may be chosen to preserve the additional grading.
\end{proposition}

\begin{proof}
Short exact sequences in $\mathrm{grGMod}_{\mathbb C}^{\mathrm{lc},\widehat\varepsilon}$ split by duality~\cite[Proposition~5.5 and Theorem~5.8]{Freni2026}. Since $E\widehat\otimes-$ is exact, the category of left $E$-module objects is abelian, with kernels and cokernels formed in $\mathrm{grGMod}_{\mathbb C}^{\mathrm{lc},\widehat\varepsilon}$. Restriction to the free generators in \eqref{eq:free-module-restriction} shows that $E\widehat\otimes V$ is projective, since epimorphisms of left $E$-module objects split in the underlying category. Apply the comparison theorem~\cite[Tags~0649 and~064A]{StacksProject} to the desuspended projective
resolutions with terms $P_r[-r]$ and $Q_r[-r]$. Suspending the resulting maps gives $g,h_P,h_Q$. These maps are continuous for the coproduct topology.

Part \textup{(ii)} follows by applying \textup{(i)} in the extended grading and completing the resulting maps in each resolution degree as in \S\ref{subsec:additional-grading-completion}.
\end{proof}

For a left $E$-module object $M$ with zero differential, the precomposition map
$$
 f^*:\mathrm{Hom}_{E-,\mathrm{cont}}(Q,M)\longrightarrow\mathrm{Hom}_{E-,\mathrm{cont}}(P,M),\qquad \varphi\longmapsto\varphi\circ f
$$
is a homotopy equivalence by Proposition~\ref{prop:comparison-of-resolutions}\textup{(i)}, with homotopy inverse $g^*$. The homotopy on the target is $\varphi\mapsto(-1)^{|\varphi|}\varphi h_P$,
and that on the source is $\varphi\mapsto(-1)^{|\varphi|}\varphi h_Q$. These maps are continuous for the product topologies over resolution degrees by \eqref{eq:continuous-composition}, applied in each resolution degree.

\Needspace{10\baselineskip}
\subsection{Algebras, modules and Ext graded by Adams weight}\label{subsec:adams-graded-algebras-modules}\label{subsec:ext-categories}\label{subsec:graded-module-categories-and-shifts}

Let $K=\mathbb C$ or $\mathbb C[[\hbar]]$, with the discrete or $\hbar$-adic topology, respectively, and concentrated in degree $(0,0)$. Let $E^\circ=\bigoplus_{w\ge0}E_{(w)}$ be a $\widehat G$-graded $K$-algebra with an additional grading by Adams weight, $E_{(0)}=K$, and each $E_{(w)}$ finite free over $K$. By \eqref{eq:additional-grading-completion} and \eqref{eq:additional-grading-relative-tensor} of \S\ref{subsec:additional-grading-completion}, its completion
$$
E=\bigoplus_{d\in\widehat G}\prod_{w\ge0}E_{(w)}^d
$$
is a graded topological $K$-algebra. The projections onto weight zero are the augmentations $E^\circ\to K$ and $E\to K$.

\Needspace{4\baselineskip}
Consider the following categories of left modules graded by $\widehat G$ and Adams weight, with morphisms of degree zero in both gradings:
\begin{itemize}
\item $\mathrm{wg}_{+}\mathrm{LMod}_{E^\circ}$, with objects $M=\bigoplus_{v\ge v_0}M_{(v)}$, where each $M_{(v)}$ is finitely generated over $K$;
\item $\mathrm{wg}_{+}\mathrm{LMod}_{E}^{\mathrm{cpl}}$, with objects $M=\bigoplus_{d\in\widehat G}\prod_{v\ge v_0}M_{(v)}^d$, where each $M_{(v)}^d$ is linearly compact and each $M^d$ carries the product topology. The actions and morphisms are continuous.
\end{itemize}
In both categories the lower bound $v_0\in\mathbb Z$ may depend on $M$.

Both categories are abelian, with kernels and cokernels formed in each Adams weight and $\widehat G$-degree. 
In the first case, the category of finitely generated $K$-modules
is abelian since $K$ is Noetherian. 
In the second case, the category of linearly compact vector spaces is abelian~\cite[\S3, p.~14]{Positselski2024}, and the completion functor of
\S\ref{subsec:additional-grading-completion} is exact.

For $w\ge0$ and $(\alpha,q)\in\widehat G$, write $\Sigma_w^{(\alpha,q)}M=M[(\alpha,-w,q)]$. The shift conventions of \S\S\ref{subsec:degrees-and-shifts}--\ref{subsec:opposite-algebras-and-graded-modules} give
\begin{equation}\label{eq:ext-module-shifts}
 \bigl(\Sigma_w^{(\alpha,q)}M\bigr)_{(v)}^d
 =M_{(v-w)}^{d+(\alpha,q)},\qquad
 a\cdot_\Sigma x=\widehat\varepsilon\bigl((\alpha,q),\deg a\bigr)\,ax.
\end{equation}
In particular, $\Sigma_w^{(\alpha,q)}K$ is concentrated in Adams weight $w$ and degree $(-\alpha,-q)$.

Denote the Yoneda Ext groups in the abelian categories $\mathrm{wg}_{+}\mathrm{LMod}_{E^\circ}$ and $\mathrm{wg}_{+}\mathrm{LMod}_{E}^{\mathrm{cpl}}$ by $\mathrm{Ext}_{E^\circ-}^r(M,N)$ and $\mathrm{Ext}_{E-}^r(M,N)$, respectively.

For the augmentation module $K$, define the $\widehat G$-graded $K$-modules $\mathrm{Ext}_{E^\circ-}^{\bullet}(K,K)$ and $\mathrm{Ext}_{E-}^{\bullet}(K,K)$ by
\begin{equation}\label{eq:ext-totalizations}
\begin{gathered}
\bigl(\mathrm{Ext}_{E^\circ-}^{\bullet}(K,K)\bigr)^\gamma
:=\bigoplus_{r,w\ge0}\mathrm{Ext}_{E^\circ-}^r(K,\Sigma_w^{\gamma-(0,r)}K),\\
\bigl(\mathrm{Ext}_{E-}^{\bullet}(K,K)\bigr)^\gamma
:=\prod_{r,w\ge0}\mathrm{Ext}_{E-}^r(K,\Sigma_w^{\gamma-(0,r)}K)
\end{gathered}
\end{equation}
for $\gamma\in\widehat G$.

Let $f,g$ be homogeneous Ext classes of resolution degrees $r_f,r_g$ and Adams weights $w_f,w_g$, respectively. With $\circ$ denoting Yoneda composition, multiplication is defined by
\begin{equation}\label{eq:totalized-yoneda}
 fg=(-1)^{(|f|-r_f)r_g}\Sigma_{w_g}^{\deg g-(0,r_g)}(f)\circ g.
\end{equation}
For arbitrary classes $f,g$ in completed Ext, the component of $fg$ in resolution degree $r$ and Adams weight $w$ is
\begin{equation}\label{eq:completed-yoneda-product}
 (fg)_{r,w}=\sum_{\substack{r_f+r_g=r\\w_f+w_g=w}}f_{r_f,w_f}g_{r_g,w_g}.
\end{equation}
The product is associative because Yoneda composition is associative and the degrees entering the sign
and the shifts are additive. The unit is $\mathrm{id}_K$.

For right modules, the categories $\mathrm{wg}_{+}\mathrm{RMod}_{E^\circ}$ and $\mathrm{wg}_{+}\mathrm{RMod}_{E}^{\mathrm{cpl}}$ are obtained by passing to the opposite algebras. The shifted right action is $x\cdot_\Sigma a=xa$. We use the corresponding notations $\mathrm{Ext}_{-E^\circ}^{r}$, $\mathrm{Ext}_{-E}^{r}$, $\mathrm{Ext}_{-E^\circ}^{\bullet}$ and $\mathrm{Ext}_{-E}^{\bullet}$, with multiplication defined by the same formulas.

\subsection{Koszul complexes}\label{subsec:relative-and-two-sided-koszul}

\subsubsection{Bar complexes and Koszulity}\label{subsec:koszul-algebras}\label{subsec:koszulity-and-adams-weights}\label{subsec:koszulity-symmetric-algebra}

Let $K$ be a commutative algebra object in $(\mathrm{grGMod}_{\mathbb C}^{\mathrm{lc},\widehat\varepsilon},\allowbreak\widehat\otimes)$ and $E^\circ=\bigoplus_{w\ge0}E_{(w)}$ a $K$-algebra graded by Adams weight, with $E_{(0)}=K$ and each $E_{(w)}$ isomorphic to a finite direct sum of shifts of $K$ as a graded topological $K$-module.

By \eqref{eq:additional-grading-relative-tensor} in \S\ref{subsec:completed-tensors-over-an-algebra}, the
multiplication on $E^\circ$ extends to its completion $E$. For $r\ge1$ and $w\ge0$ the same formula gives
\begin{equation}\label{eq:finite-weight-tensor-powers}
(E^{\widehat\otimes_K r})_{(w)}\cong((E^\circ)^{\widehat\otimes_K r})_{(w)}\cong\bigoplus_{\substack{v_1+\cdots+v_r=w\\v_i\ge0}}E_{(v_1)}\otimes_K\cdots\otimes_K E_{(v_r)}.
\end{equation}
The sum is finite and its summands are complete finite free $K$-modules. The projections onto weight zero are the augmentations $E^\circ\to K$ and $E\to K$.

For $r,w\ge0$, the normalized bar coalgebra of $E^\circ$ in \S\ref{subsec:normalized-bar-coalgebra} has components
\begin{equation}\label{eq:normalized-bar-weight-components}
 \overline{\mathcal B}_r(E^\circ)_{(w)}
 =\bigoplus_{\substack{v_1+\cdots+v_r=w\\v_i\ge1}}
 E_{(v_1)}[1]\otimes_K\cdots\otimes_K E_{(v_r)}[1],
\end{equation}
where the empty tensor for $r=0$ is $K$ in weight zero. Thus $\overline{\mathcal B}(E^\circ)_{(w)}$ is a complex of finite free $K$-modules concentrated in resolution degrees $0\le r\le w$. By \eqref{eq:finite-weight-tensor-powers}, $\overline{\mathcal B}_r(E)^d\cong\prod_{w\ge0}\overline{\mathcal B}_r(E^\circ)_{(w)}^d$ for $d\in\widehat G$.

The maps $h,P,h_{\mathrm L}$ for the left bar complexes of $E^\circ$ and $E$ with coefficients in $K$ in \S\S\ref{subsec:one-sided-bar-koszul}--\ref{subsec:normalized-bar-contraction} preserve Adams weight. By \eqref{eq:normalized-bar-weight-components}, the terms $\overline{\mathcal B}_{K,r}(E^\circ;K)\cong E^\circ\otimes_K\overline{\mathcal B}_r(E^\circ)$ are graded free over $E^\circ$. The homotopy identity for $Ph$ in \S\ref{subsec:normalized-bar-contraction} shows that the desuspended complex with terms $\overline{\mathcal B}_{K,r}(E^\circ;K)[-r]$ resolves $K$. Applying $K\otimes_{E^\circ}-$ and the identification of \S\ref{subsec:normalized-bar-coalgebra} yields
$$
\mathrm{Tor}^{E^\circ}_r(K,K)_{(w)}\cong H_r(\overline{\mathcal B}(E^\circ)_{(w)})[-r].
$$
The algebra $E^\circ$ is \textit{Koszul with respect to Adams weight} if $\mathrm{Tor}^{E^\circ}_r(K,K)_{(w)}=0$ for $r\ne w$ (cf.~\cite[\S2, pp.~42--43]{Priddy}). For $K=\mathbb C$, this is equivalent to the existence of a graded projective resolution of $\mathbb C$ with generators in weight $r$ in resolution degree $r$~\cite[Definition~1.1.2 and Proposition~2.1.3]{Beilinson1996}.

The algebra $E$ is Koszul with respect to Adams weight if $H_r(\overline{\mathcal B}(E))$ is concentrated in weight $r$. By exactness of products, this is equivalent to Koszulity of $E^\circ$.

\subsubsection{Koszul dual coalgebras}\label{subsec:koszul-dual-coalgebra}

Define the graded $K$-submodule $E^{\text{¡}}$ of $\overline{\mathcal B}(E^\circ)$ by
\begin{equation}\label{eq:koszul-dual-coalgebra}
\begin{gathered}
E^{\text{¡}} =\bigoplus_{w\ge0}(E^{\text{¡}})_{(w)},\quad
(E^{\text{¡}})_{(w)} =\ker\bigl(d:\overline{\mathcal B}_w(E^\circ)_{(w)}
 \to\overline{\mathcal B}_{w-1}(E^\circ)_{(w)}\bigr)
\end{gathered}
\end{equation}
for $w\ge1$, with $(E^{\text{¡}})_{(0)}=K$. Since adjacent multiplication terms of $d$ on $(E_{(1)}[1])^{\otimes_K w}$ have distinct weight sequences,
\begin{equation}\label{eq:koszul-dual-coalgebra-kernels}
 (E^{\text{¡}})_{(w)}
 =\bigcap_{i=1}^{w-1}
 \ker(\mathrm{id}^{\otimes_K(i-1)}\otimes_K d_E^2
 \otimes_K\mathrm{id}^{\otimes_K(w-i-1)})\qquad(w\ge2).
\end{equation}
Suppose that these kernels $(E^{\text{¡}})_{(w)}$ of the bar differential are graded direct summands of $(E_{(1)}[1])^{\otimes_K w}$, with continuous graded $K$-linear retractions. For $K=\mathbb C$ or $\mathbb C[[\hbar]]$ concentrated in degree $(0,0)$, the splitting follows because the image of the bar differential is finite free in each degree over the principal ideal domain $K$. The resulting retractions are continuous maps between finite free modules. For $i,j\ge1$, the kernel description \eqref{eq:koszul-dual-coalgebra-kernels} and the freeness of $E_{(1)}$ over $K$ give
$$
\begin{aligned}
\Delta_{i,j}((E^{\text{¡}})_{(i+j)})\subseteq{}&
\bigl((E^{\text{¡}})_{(i)}\otimes_K(E_{(1)}[1])^{\otimes_K j}\bigr)\cap\bigl((E_{(1)}[1])^{\otimes_K i}\otimes_K(E^{\text{¡}})_{(j)}\bigr).
\end{aligned}
$$
By the splittings, the intersection is $(E^{\text{¡}})_{(i)}\otimes_K(E^{\text{¡}})_{(j)}$. The same inclusion for $i=0$ or $j=0$ follows from the deconcatenation formula \eqref{eq:bar-deconcatenation}. Thus $E^{\text{¡}}\subseteq\overline{\mathcal B}(E^\circ)$ is a subcoalgebra with zero differential.
If $E^\circ$ is quadratic, this subcoalgebra is the Koszul dual
coalgebra of $E^\circ$ (cf.~\cite[Proposition~3.3.1]{LodayVallette}).

\subsubsection{The relative Koszul complex}\label{subsec:relative-koszul-complex}\label{subsec:adams-koszul-complexes}

For a topological graded left $E$-module $M$, define the relative Koszul complex by
\begin{equation}\label{eq:koszul-coalgebra-differentials}
 \mathcal K_K(E;M)=\bigoplus_{r\ge0}\mathcal K_{K,r}(E;M)
 =\bigoplus_{r\ge0}E\widehat\otimes_K(E^{\text{¡}})_{(r)}\widehat\otimes_K M
 \subseteq\overline{\mathcal B}_K(E;M).
\end{equation}
The inclusion $(E^{\text{¡}})_{(r)}\hookrightarrow\overline{\mathcal B}_r(E)$ has a continuous graded retraction obtained by projecting onto weight $r$ and applying the retraction of \S\ref{subsec:koszul-dual-coalgebra}. The retraction is a $K$-bimodule map, since it is graded left $K$-linear and the right actions are induced by the braiding. Tensoring this retraction over $K$ with $E$ and $M$ shows that the inclusion in \eqref{eq:koszul-coalgebra-differentials} is split in the category of continuous graded left $E$-modules.

For $r\ge2$, the internal multiplication terms of \eqref{eq:left-bar-differential} vanish on $(E^{\text{¡}})_{(r)}$ by \eqref{eq:koszul-dual-coalgebra-kernels}. For $r\ge1$, the first and last terms of \eqref{eq:left-bar-differential} preserve $\mathcal K_K(E;M)$ by the inclusion $\Delta_{1,r-1}((E^{\text{¡}})_{(r)})\subseteq(E^{\text{¡}})_{(1)}\otimes_K(E^{\text{¡}})_{(r-1)}$ and the corresponding inclusion for $\Delta_{r-1,1}$. Thus $\mathcal K_K(E;M)$ inherits the differential and augmentation of $\overline{\mathcal B}_K(E;M)$.

For the augmentation module $M=K$, $\mathcal K_{K,r}(E;K)\cong E\widehat\otimes_K(E^{\text{¡}})_{(r)}$, and only the first term of \eqref{eq:left-bar-differential} contributes to the differential. If $E^\circ$ is Koszul, the inclusion $E^{\text{¡}}\hookrightarrow\overline{\mathcal B}(E^\circ)$ is a quasi-isomorphism. In Adams weight $w$, filter the ordinary Koszul and normalized left bar complexes of $E^\circ$ by the subcomplexes with first-factor weight at least $v$, $0\le v\le w$. The first term of \eqref{eq:left-bar-differential} raises the first-factor weight, while the internal multiplication terms preserve it. The inclusion $\mathcal K_K(E^\circ;K)\hookrightarrow\overline{\mathcal B}_K(E^\circ;K)$ induces the associated graded maps
$$
 E_{(v)}\otimes_K(E^{\text{¡}})_{(w-v)}
 \hookrightarrow E_{(v)}\otimes_K\overline{\mathcal B}(E^\circ)_{(w-v)}
 \qquad(0\le v\le w).
$$
Since each $E_{(v)}$ is free over $K$, the associated graded maps are quasi-isomorphisms. In Adams weight $w$, the inclusion of the Koszul complex into the normalized left bar complex is therefore a quasi-isomorphism by Lemma~\ref{lem:complete-filtered-comparison}\textup{(ii)}, since the filtration on its cone is finite. The normalized left bar complex $\overline{\mathcal B}_K(E^\circ;K)$ resolves $K$ by \S\ref{subsec:normalized-bar-contraction}, so the ordinary Koszul complex resolves $K$. Completion preserves exactness in each resolution degree by \S\ref{subsec:additional-grading-completion}. Hence the completed Koszul complex also resolves $K$.

\subsubsection{Koszul complexes of symmetric algebras}\label{subsec:classical-koszul-complexes}

Let $K$ be a commutative algebra object as in \S\ref{subsec:koszul-algebras} and $W$ a finite-dimensional $\widehat G$-graded vector space. In the symmetric $K$-algebra $E^\circ=S_K(K\otimes W)\cong K\otimes S_{\widehat\varepsilon}(W)$, assign Adams weight zero to $K$ and weight one to $W$. Write $E=\widehat S_K(K\otimes W)$ for its completion.

For $v\ge0$, the isomorphism of graded $K$-modules $K\otimes S^v_{\widehat\varepsilon}(W)[1]\cong E_{(v)}[1]$ is given on homogeneous $k\in K$ and $u\in S^v_{\widehat\varepsilon}(W)$ by $k\otimes\bar u\mapsto(-1)^{|k|}\overline{ku}$. Under the induced identification of tensor squares, the kernel of
$$
d_E^2:(E_{(1)}[1])^{\otimes_K2}\longrightarrow E_{(2)}[1]
$$
corresponds to $K\otimes s^{\otimes2}R_W$. Since $s^{\otimes2}\beta_{W,W}=-\beta_{W[1],W[1]}s^{\otimes2}$, we have $s^{\otimes2}R_W=\ker(1-\beta_{W[1],W[1]})$. By \S\ref{subsec:koszul-dual-coalgebra}, the Koszul dual coalgebra $E^{\text{¡}}$ has components
\begin{equation}\label{eq:symmetric-koszul-dual-coalgebra}
(E^{\text{¡}})_{(r)}
\cong K\otimes((W[1])^{\otimes r})^{\mathfrak S_r}
\cong K\otimes S^r_{\widehat\varepsilon}(W[1]).
\end{equation}
The second isomorphism is the inverse of the symmetrization map~\eqref{eq:symmetric-power-invariants} for $W[1]$, extended to $K$. Under $(E_{(1)}[1])^{\otimes_K r}\cong K\otimes(W[1])^{\otimes r}$, the projection $\mathrm{id}_K\otimes\bigl(\frac1{r!}\sum_{\sigma\in\mathfrak S_r}\beta_\sigma\bigr)$ is a continuous graded $K$-linear retraction onto $(E^{\text{¡}})_{(r)}$.

For $i,j>0$, grouping the permutations in the symmetrization according to the subset of factors placed in the first $i$ positions identifies $\Delta_{i,j}$ with the corresponding component of the unshuffle coproduct \eqref{eq:unshuffle-coproduct} on $\overline S^c_{\widehat\varepsilon}(W[1])$, extended to $K$. For $c\in(E^{\text{¡}})_{(r)}$, we have $\Delta_{0,r}(c)=1\otimes_K c$ and $\Delta_{r,0}(c)=c\otimes_K1$.

For $K=\mathbb C$, equip $\bigoplus_{r\ge0}((E^{\text{¡}})_{(r)})^\vee$ with the convolution product
$$
(\varphi*\psi)(c)=(\varphi\otimes\psi)\Delta_{i,j}(c),
$$
where $\varphi\in((E^{\text{¡}})_{(i)})^\vee$, $\psi\in((E^{\text{¡}})_{(j)})^\vee$ and $c\in(E^{\text{¡}})_{(i+j)}$. Under the identification $W^\vee[-1]\cong(W[1])^\vee$ in \eqref{eq:shifted-dual-pairing}, the pairings of \S\ref{subsec:pairing-symmetric-powers} induce an isomorphism of $\widehat G$-graded algebras preserving Adams weight,
$$
\begin{gathered}
S_{\widehat\varepsilon}(W^\vee[-1])
\xrightarrow{\sim}
\bigoplus_{r\ge0}((E^{\text{¡}})_{(r)})^\vee,\quad
\underline\lambda_{[r]}^\odot
\longmapsto
\underline\lambda_{[r]}|_{(E^{\text{¡}})_{(r)}},
\end{gathered}
$$
for homogeneous $\lambda_1,\ldots,\lambda_r\in W^\vee$. Multiplicativity follows from \eqref{eq:bar-deconcatenation}, since $(\underline\lambda_{[i]}\otimes\underline\lambda_{[i+1,r]})\Delta_{i,r-i}(c)=\underline\lambda_{[r]}(c)$ for $c\in(E^{\text{¡}})_{(r)}$ and $0\le i\le r$.

Let $K$ again be as in \S\ref{subsec:koszul-algebras}. Denote the augmentation ideal of $S_{\widehat\varepsilon}(W)$ by $S^+_{\widehat\varepsilon}(W)$ and its completion by $\widehat S^+_{\widehat\varepsilon}(W)$. By the definitions of the normalized bar and relative Koszul complexes in \S\ref{subsec:normalized-bar-contraction} and \S\ref{subsec:relative-koszul-complex}, the identification of $E_{(v)}[1]$ above and \eqref{eq:symmetric-koszul-dual-coalgebra} induce isomorphisms of graded topological left $E$-modules
\begin{equation}\label{eq:classical-koszul-bar-free-modules}
\begin{gathered}
\mathcal K_{K,r}(E;K)\cong E\widehat\otimes S^r_{\widehat\varepsilon}(W[1]),\quad
\overline{\mathcal B}_{K,r}(E;K)\cong E\widehat\otimes
(\widehat S^+_{\widehat\varepsilon}(W)[1])^{\widehat\otimes r}.
\end{gathered}
\end{equation}
The corresponding isomorphisms of graded left $E^\circ$-modules before completion use $E^\circ$, $S^+_{\widehat\varepsilon}(W)$ and ordinary tensor products.

\begin{proposition}\label{prop:classical-koszul-resolution}
The Koszul complexes $\mathcal K_K(E^\circ;K)$ and $\mathcal K_K(E;K)$ resolve the left augmentation module $K$ over $E^\circ$ and $E$, respectively.
\end{proposition}

\begin{proof}
Under the identification of $\mathcal K_K(E^\circ;K)$ with $K\otimes S_{\widehat\varepsilon}(W\oplus W[1])$, the differential is the derivation determined by $d|_{E^\circ}=0$ and $d(\bar w)=w$, by \S\ref{subsec:relative-koszul-complex} and \eqref{eq:unshuffle-coproduct}.

Let $h$ be the derivation of degree $(0,-1)$ determined by $h|_K=0$, $h(w)=\bar w$ and $h(\bar w)=0$. Then $dh+hd=m\,\mathrm{id}$ in Adams weight $m$ (cf.~Etingof~\cite[proof of Proposition~2.6]{Etingof}). Thus on each component of Adams weight $m>0$, the map $h/m$ contracts the kernel of the augmentation. Since $h$ preserves Adams weight and acts continuously on each $K\otimes S^m_{\widehat\varepsilon}(W\oplus W[1])$, completion in each resolution degree as in \S\ref{subsec:additional-grading-completion} extends the contraction continuously to the kernel of $\mathcal K_K(E;K)\to K$.
\end{proof}

\begin{corollary}\label{cor:classical-koszul}
The algebras $E^\circ$ and $E$ are Koszul with respect to Adams weight.
\end{corollary}

\begin{proof}
Applying $K\otimes_{E^\circ}-$ to the desuspended Koszul resolution of $K$ yields a complex with zero differential and terms $K\otimes S^r_{\widehat\varepsilon}(W[1])[-r]$ concentrated in Adams weight $r$. The assertion follows from \S\ref{subsec:koszul-algebras}.
\end{proof}

\begin{proposition}\label{prop:classical-koszul-bar-comparison}
The inclusions
$$
\begin{gathered}
\mathcal K_K(E^\circ;K)\hookrightarrow\overline{\mathcal B}_K(E^\circ;K),\quad
\mathcal K_K(E;K)\hookrightarrow\overline{\mathcal B}_K(E;K)
\end{gathered}
$$
are homotopy equivalences of graded left modules over $E^\circ$ and $E$, respectively, with homotopy inverses and homotopies preserving Adams weight. In the completed case, these maps are continuous.
\end{proposition}

\begin{proof}
The normalized left bar complexes resolve $K$ by \S\ref{subsec:normalized-bar-contraction}. The terms of $\mathcal K_K(E^\circ;K)$ and $\overline{\mathcal B}_K(E^\circ;K)$ are free graded topological left $E^\circ$-modules in the extended grading. Since their inclusion preserves Adams weight and lifts $\mathrm{id}_K$, Proposition~\ref{prop:comparison-of-resolutions}\textup{(i)--(ii)} applies.
\end{proof}

\section{Schouten bracket and directed graphs}\label{sec:schouten}
\label{sec:graph-operators}
In this section, we construct the Schouten bracket on polyvector fields and associate continuous operators to finite directed graphs. The algebra of polyvector fields and its completion are formed as in \S\S\ref{subsec:symmetric-algebras-pbw-bases} and~\ref{subsec:degreewise-completions}. 
To prove continuity, we use the completed tensor products of \S\ref{subsec:completed-tensors-and-sums} and the description of maps of fixed additional degree in \eqref{eq:additional-grading-hom} of \S\ref{subsec:additional-grading-completion}.

The two graphs $1\to2$ and $2\to1$ represent the two summands in the Schouten bracket formula~\eqref{eq:edge-schouten}.
To insert one graph operator into another, we sum over all ways of reattaching the ends of the edges incident to the chosen vertex.

\subsection{The Schouten bracket}
\label{subsec:polyvectors}
The algebra of polyvector fields on $X$ and its degreewise completion are
$$
\begin{gathered}
\mathcal T_{\mathrm{poly},\varepsilon}(X) = S_{\widehat\varepsilon}(X^\vee\oplus X[-1]),\\
\widehat{\mathcal T}_{\mathrm{poly},\varepsilon}(X) = \widehat S_{\widehat\varepsilon}(X^\vee\oplus X[-1]),
\qquad
\widehat{\mathcal T}_{\mathrm{poly},\varepsilon}(X)^\circ
 =\mathcal T_{\mathrm{poly},\varepsilon}(X).
\end{gathered}
$$
For an ordered homogeneous basis $(e_i)_{i\in I}$ of $X$, indexed by $I=\{i_1<\cdots<i_m\}$, write
$$
 x_i=e_i^\vee\in(X^\vee)^{-\deg e_i},\qquad
 \theta_i=s^{-1}e_i\in(X[-1])^{\deg e_i+(0,1)}.
$$
For the monomial basis of \S\ref{subsec:symmetric-algebras-pbw-bases}, we order the generators by
$$
x_{i_1}<\theta_{i_1}<\cdots<x_{i_m}<\theta_{i_m}.
$$
The generators $x_i$ and $\theta_i$ of $\mathcal T_{\mathrm{poly},\varepsilon}(X)$ are assigned degrees $(1,0)$ and $(0,1)$, respectively, for an additional $\mathbb Z^2$-grading. The first and second components of this grading are called the \emph{polynomial degree} and the \emph{polyvector degree} on $X$, respectively. As in \S\ref{subsec:degrees-and-shifts}, this grading is included in the internal grading by replacing $G$ with $G\oplus\mathbb Z^2$ and pulling back the commutation factor along $G\oplus\mathbb Z^2\to G$.

For each $d\in\widehat G$, the degree-$d$ component of the completion of $\mathcal T_{\mathrm{poly},\varepsilon}(X)$ is
$$
\widehat{\mathcal T}_{\mathrm{poly},\varepsilon}(X)^d
\cong
\prod_{u,v\ge0}
\left(
S_{\widehat\varepsilon}^{u}(X^\vee)
\cdot
S_{\widehat\varepsilon}^{v}(X[-1])
\right)^d,
$$
with the product topology of \S\ref{subsec:degreewise-completions}. A monomial $F$ of polynomial degree $u$ and polyvector degree $v$ has \emph{weight} $\mathrm{wt}(F)=u-v$. A series in $\widehat{\mathcal T}_{\mathrm{poly},\varepsilon}(X)$ has weight $w$ if every monomial with nonzero coefficient has weight $w$.

For $i\in I$, the left coordinate derivatives $\partial_{x_i}$ and $\partial_{\theta_i}$ on $\mathcal T_{\mathrm{poly},\varepsilon}(X)$ are graded $\mathbb C$-derivations of degrees
$$
(\deg_G e_i,-1,0,|e_i|),\qquad
(-\deg_G e_i,0,-1,-|e_i|-1)
$$
in $(G\oplus\mathbb Z^2)\oplus\mathbb Z_{\mathrm{coh}}$, respectively. On the generators $x_j,\theta_j$ with $j\in I$, they satisfy
\begin{equation*}
\partial_{x_i}(x_j)=\partial_{\theta_i}(\theta_j)=\delta_{ij},
\qquad
\partial_{x_i}(\theta_j)=\partial_{\theta_i}(x_j)=0.
\end{equation*}
For $z\in\{x_i,\theta_i:i\in I\}$ and homogeneous $F,G\in\mathcal T_{\mathrm{poly},\varepsilon}(X)$, the left Leibniz rule reads
\begin{equation*}
\partial_z(FG)
=(\partial_zF)G+
\widehat\varepsilon(\deg\partial_z,\deg F)F(\partial_zG).
\end{equation*}
The graded $\mathbb C$-derivations of $S_{\widehat\varepsilon}(X^\vee)$ form a free left module over this algebra with basis $(\partial_{x_i})_{i\in I}$. With respect to the $\widehat G$-grading, the generator $\theta_i=s^{-1}e_i$ represents the shifted constant vector field $s^{-1}\partial_{x_i}$.

The components of fixed polynomial and polyvector degrees are finite-dimensional. By \eqref{eq:additional-grading-hom} in \S\ref{subsec:additional-grading-completion}, $\partial_z$ therefore extends uniquely to a continuous linear map on $\widehat{\mathcal T}_{\mathrm{poly},\varepsilon}(X)$ with the same degree in the extended grading. The same Leibniz rule holds by density, since both sides are continuous maps on $\widehat{\mathcal T}_{\mathrm{poly},\varepsilon}(X)\widehat\otimes\widehat{\mathcal T}_{\mathrm{poly},\varepsilon}(X)$.

The Schouten bracket $\{-,-\}_{\mathrm{Sch},\varepsilon}$ (also written $\{-,-\}$) on $\mathcal T_{\mathrm{poly},\varepsilon}(X)$ is bilinear of degree $(0,-1)$. It is determined by graded symmetry, the Leibniz rule and its values on pairs of generators:
\begin{equation}\label{eq:schouten-generators}
\{\theta_i,x_j\}=\delta_{ij},\qquad
\{x_i,\theta_j\}=\widehat\varepsilon(\deg x_i,\deg\theta_i)\delta_{ij},
\qquad
\{x_i,x_j\}=\{\theta_i,\theta_j\}=0.
\end{equation}
For homogeneous $F,G,H\in\mathcal T_{\mathrm{poly},\varepsilon}(X)$, graded symmetry and the Leibniz rule take the form
\begin{equation}
\{F,G\} =\widehat\varepsilon(\deg F,\deg G)\{G,F\},
\label{eq:schouten-symmetry}
\end{equation}
\begin{equation}
\{F,GH\} =\{F,G\}H
+(-1)^{|G|}
\widehat\varepsilon(\deg F,\deg G)G\{F,H\}.
\label{eq:schouten-right}
\end{equation}
For the classical Schouten bracket, see Laurent-Gengoux, Pichereau and Vanhaecke~\cite[Proposition~3.7]{laurent2012poisson}.

\subsection{Directed edges and finite graphs}
\label{subsec:finite-graph-operators}
By \S\ref{subsec:completed-tensors-and-sums}, the product decomposition of $\widehat{\mathcal T}_{\mathrm{poly},\varepsilon}(X)$ in \S\ref{subsec:polyvectors} extends to its completed tensor powers. In each $\widehat G$-degree, the subspaces of fixed polynomial and polyvector degrees (separately in each factor or summed over the factors) or fixed weight are closed, and tensors of monomials of the prescribed degrees or weight span dense subspaces.

For $N\ge1$, $v\in[N]$, and $z\in\{x_i,\theta_i:i\in I\}$, denote by $\partial_z^{(v)}$ the continuous linear operator on $\widehat{\mathcal T}_{\mathrm{poly},\varepsilon}(X)^{\widehat\otimes N}$ defined by $\mathrm{id}^{\widehat\otimes(v-1)}\widehat\otimes\partial_z\widehat\otimes\mathrm{id}^{\widehat\otimes(N-v)}$, with the tensor product rule of \eqref{eq:tensor-product-of-maps}.

For $i\in I$ and $J\subseteq I$, we associate the following \emph{directed edge operators} to an edge $u\to v$ with distinct endpoints in $[N]$.
\begin{equation}\label{eq:directed-edge}
\tau_{u\to v}^{i}
 :=\partial_{x_i}^{(v)}\circ\partial_{\theta_i}^{(u)},
\qquad
\tau_{u\to v}^{J}:=\sum_{i\in J}\tau_{u\to v}^{i}.
\end{equation}
For $v\in[N]$ and $J\subseteq I$, the operator corresponding to a loop at $v$ is given by
$$
\Delta_v^J
:=\sum_{i\in J}\partial_{x_i}^{(v)}\circ\partial_{\theta_i}^{(v)}.
$$
For $N=1$, write $\Delta^J=\Delta_1^J$. The operators $\tau_{u\to v}^{i},\tau_{u\to v}^{J}$ and $\Delta_v^J$ are continuous linear maps of degree $(0,-1,-1,-1)$ in $(G\oplus\mathbb Z^2)\oplus\mathbb Z_{\mathrm{coh}}$.

\begin{remark*}
For $u\ne v$, the Koszul rule for the two tensor factors yields
$$
\partial_{\theta_i}^{(u)}\circ\partial_{x_i}^{(v)}
=
\varepsilon(\deg_G e_i,\deg_G e_i)\,
\partial_{x_i}^{(v)}\circ\partial_{\theta_i}^{(u)}.
$$
The cohomological degrees $-|e_i|-1$ and $|e_i|$ have opposite parity. The two compositions therefore agree in the classical $\mathbb Z$-graded case and agree up to the internal sign $\varepsilon(\deg_G e_i,\deg_G e_i)$ in general.
\end{remark*}

Let $\Gamma$ be a finite directed graph with ordered vertices $1,\ldots,N$, ordered edges $e_1,\ldots,e_r$ and source and target maps $s,t:E(\Gamma)\to V(\Gamma)$. Loops and parallel edges are allowed. Index the tensor factors of $\widehat{\mathcal T}_{\mathrm{poly},\varepsilon}(X)^{\widehat\otimes N}$ by the ordered vertices of $\Gamma$. For each edge $e$, fix $I_e\subseteq I$ and set
$$
\tau_e=
\begin{cases}
\tau_{s(e)\to t(e)}^{I_e},&s(e)\ne t(e),\\
\Delta_{s(e)}^{I_e},&s(e)=t(e).
\end{cases}
$$
For $F_1,\ldots,F_N\in\widehat{\mathcal T}_{\mathrm{poly},\varepsilon}(X)$, suppose $F_v$ has polynomial degree $u$ and polyvector degree $w$. By \eqref{eq:directed-edge}, each nonzero summand of $(\tau_{e_r}\circ\cdots\circ\tau_{e_1})(F_{[N]})$ has polynomial and polyvector degrees in its $v$-th factor $u-|t^{-1}(v)|$ and $w-|s^{-1}(v)|$, respectively. In particular,
\begin{equation}\label{eq:edge-factor-degrees}
(\tau_{e_r}\circ\cdots\circ\tau_{e_1})(F_{[N]})=0
\quad\text{if}\quad
|t^{-1}(v)|>u\ \text{or}\ |s^{-1}(v)|>w.
\end{equation}

Let $\mu$ denote multiplication in $\widehat{\mathcal T}_{\mathrm{poly},\varepsilon}(X)$ and $\mu^{(N)}$ its ordered $N$-fold product, with $\mu^{(1)}=\mathrm{id}$. The \emph{graph operator} of $\Gamma$ is the continuous linear map of degree $(0,-r,-r,-r)$
\begin{equation}\label{eq:graph-operator}
\Phi_\Gamma
\mathrel{{:=}}\mu^{(N)}\circ\tau_{e_r}\circ\cdots\circ\tau_{e_1}:
\widehat{\bigotimes}_{v\in V(\Gamma)}
\widehat{\mathcal T}_{\mathrm{poly},\varepsilon}(X)
\longrightarrow
\widehat{\mathcal T}_{\mathrm{poly},\varepsilon}(X).
\end{equation}
For $r=0$, $\Phi_\Gamma=\mu^{(N)}$. For all $r\ge0$, we have $\Phi_\Gamma(\mathcal T_{\mathrm{poly},\varepsilon}(X)^{\otimes N})\subseteq\mathcal T_{\mathrm{poly},\varepsilon}(X)$, since the coordinate derivations preserve polynomial polyvector fields.

By the commutation relations of the coordinate derivatives and the tensor product rule~\eqref{eq:tensor-product-of-maps}, $\tau_e\circ\tau_{e'}=-\tau_{e'}\circ\tau_e$ for $e,e'\in E(\Gamma)$. Thus reordering the edges by $\pi\in\mathfrak S_r$ multiplies $\Phi_\Gamma$ by $\mathrm{sgn}(\pi)$. In particular, $\Phi_\Gamma=0$ if two distinct edges $e,e'$ have the same source, the same target, and $I_e=I_{e'}$.

\subsection{Reattachment}
Let $\Gamma_1,\Gamma_2$ be finite directed graphs with ordered vertices and edges. As in \S\ref{subsec:finite-graph-operators}, number the vertices of each graph in their given order and let $I_e\subseteq I$ be the subset assigned to each edge $e$. For $v\in V(\Gamma_1)$, the insertion of $\Phi_{\Gamma_2}$ into $\Phi_{\Gamma_1}$ at $v$ is the continuous linear map
$$
\begin{gathered}
\Phi_{\Gamma_1}\circ_v\Phi_{\Gamma_2} :\widehat{\mathcal T}_{\mathrm{poly},\varepsilon}(X)^{\widehat\otimes
     (|V(\Gamma_1)|+|V(\Gamma_2)|-1)}
   \longrightarrow\widehat{\mathcal T}_{\mathrm{poly},\varepsilon}(X),\\
\Phi_{\Gamma_1}\circ_v\Phi_{\Gamma_2} :=\Phi_{\Gamma_1}\circ
 \bigl(\mathrm{id}^{\widehat\otimes(v-1)}\widehat\otimes\Phi_{\Gamma_2}
 \widehat\otimes\mathrm{id}^{\widehat\otimes(|V(\Gamma_1)|-v)}\bigr).
\end{gathered}
$$
The map $\Phi_{\Gamma_1}\circ_v\Phi_{\Gamma_2}$ has degree $(0,-|E(\Gamma_1)|-|E(\Gamma_2)|)$ in $\widehat G$ and lowers both the polynomial degree and the polyvector degree by $|E(\Gamma_1)|+|E(\Gamma_2)|$.

To insert $\Gamma_2$ at $v$, replace $v$ in the ordered list of vertices of $\Gamma_1$ by the ordered list of vertices of $\Gamma_2$.
Each edge end of $\Gamma_1$ incident to $v$ is reattached to a vertex of $\Gamma_2$, with the two endpoints of a loop at $v$ chosen independently. Write $\mathscr R_v(\Gamma_1,\Gamma_2)$ for the set of these assignments and $\Gamma_1\circ_\rho\Gamma_2$ for the graph corresponding to $\rho\in\mathscr R_v(\Gamma_1,\Gamma_2)$. For this reattachment of edges in graph operads, see Dolgushev~\cite[\S2.2]{DolgushevRationalFormality} and Willwacher~\cite[\S3, Fig.~1]{WillwacherGraphComplex2015}.

In $\Gamma_1\circ_\rho\Gamma_2$, all other endpoints are fixed, and each edge retains its direction and its subset $I_e$. The edges of $\Gamma_2$ precede those of $\Gamma_1$, with the order within each graph preserved.

\begin{lemma}\label{lem:edge-general-reattachment}
For $v\in V(\Gamma_1)$,
\begin{equation}\label{eq:graph-reattachment}
\Phi_{\Gamma_1}\circ_v\Phi_{\Gamma_2}
=\sum_{\rho\in\mathscr R_v(\Gamma_1,\Gamma_2)}
\Phi_{\Gamma_1\circ_\rho\Gamma_2}.
\end{equation}
\end{lemma}
\begin{proof}
Let $m=|V(\Gamma_2)|$ and let $s$ be the number of edge ends of $\Gamma_1$ incident to $v$. Fix $i_e\in I_e$ for each $e\in E(\Gamma_1)$, and write $D_1,\ldots,D_s$ for the corresponding coordinate derivatives at $v$, in their order of application. Applying the iterated left Leibniz rule to the multiplication $\mu^{(m)}$ in $\Phi_{\Gamma_2}$, we obtain
\begin{equation}\label{eq:ordered-derivative-product}
D_s\cdots D_1\circ\mu^{(m)}
 =\sum_{(a_1,\ldots,a_s)\in[m]^s}
   \mu^{(m)}\circ D_s^{(a_s)}\cdots D_1^{(a_1)}.
\end{equation}
The chosen order of the incident edge ends identifies $\mathscr R_v(\Gamma_1,\Gamma_2)$ with $[m]^s$ by listing the assigned vertices $(a_1,\ldots,a_s)$. 

In $\Phi_{\Gamma_1\circ_\rho\Gamma_2}$ the edge operators of $\Gamma_2$ act first. Their total $\widehat G$-degree is $(0,-|E(\Gamma_2)|)$, so the Koszul rule gives the same sign from the factors preceding $v$ as for the insertion of $\Phi_{\Gamma_2}$. Summing over $\rho$ and the indices $i_e$ proves \eqref{eq:graph-reattachment} on algebraic tensors, hence on the completion by continuity.
\end{proof}

\begin{lemma}\label{lem:edge-schouten}\label{lem:candidate-schouten-jacobi}
The Schouten bracket on $\mathcal T_{\mathrm{poly},\varepsilon}(X)$ extends uniquely to a continuous linear map of degree $(0,-1,-1,-1)$ in the extended grading of \S\ref{subsec:polyvectors}:
$$
 \{-,-\}_{\mathrm{Sch},\varepsilon}:
 \widehat{\mathcal T}_{\mathrm{poly},\varepsilon}(X)^{\widehat\otimes2}
 \longrightarrow\widehat{\mathcal T}_{\mathrm{poly},\varepsilon}(X).
$$
For $F,G\in\widehat{\mathcal T}_{\mathrm{poly},\varepsilon}(X)$,
\begin{equation}\label{eq:edge-schouten}
\{F,G\}_{\mathrm{Sch},\varepsilon}
=\mu\bigl(\tau_{1\to2}^{I}+\tau_{2\to1}^{I}\bigr)
(F\otimes G).
\end{equation}
For homogeneous $F,G,H\in\widehat{\mathcal T}_{\mathrm{poly},\varepsilon}(X)$, the Jacobi identity takes the form
\begin{equation}\label{eq:jacobi-identity}
\{\{F,G\},H\}
+\widehat\varepsilon(\deg G,\deg H)\{\{F,H\},G\}
+\widehat\varepsilon(\deg F,\deg G+\deg H)
\{\{G,H\},F\}=0.
\end{equation}
\end{lemma}
\begin{proof}
On $\mathcal T_{\mathrm{poly},\varepsilon}(X)^{\otimes2}$, the composite $\mu\circ(\tau^I_{1\to2}+\tau^I_{2\to1})$ has the values~\eqref{eq:schouten-generators} on pairs of generators and satisfies~\eqref{eq:schouten-symmetry} and~\eqref{eq:schouten-right}. It therefore agrees with the Schouten bracket on this tensor product. By the construction of the graph operators, $\mu\circ(\tau^I_{1\to2}+\tau^I_{2\to1})$ is continuous of degree $(0,-1,-1,-1)$ and hence is the unique continuous extension of the Schouten bracket.

By the reattachment formula~\eqref{eq:graph-reattachment} and the $\widehat\varepsilon$-braiding, the left-hand side of~\eqref{eq:jacobi-identity} is
$$
\sum_{(i,j,k)} \mu^{(3)}\circ
\bigl(
\tau_{i\to k}^I+\tau_{k\to i}^I
+\tau_{j\to k}^I+\tau_{k\to j}^I
\bigr)
\circ
\bigl(\tau_{i\to j}^I+\tau_{j\to i}^I\bigr)
(F\otimes G\otimes H),
$$
where the sum runs over $(1,2,3),(1,3,2),(2,3,1)$. 
Fix two directed edges $e,e'$ joining distinct pairs of vertices. Each of the two orders of composition occurs exactly once in the sum.
The two terms cancel by the relation $\tau_e\tau_{e'}+\tau_{e'}\tau_e=0$ in \S\ref{subsec:finite-graph-operators}.
\end{proof}

Take $\Gamma_1$ to have one vertex and a single loop with associated subset $J\subseteq I$, and $\Gamma_2$ to have two ordered vertices and no edges. Then $\Phi_{\Gamma_1}=\Delta^J$ and $\Phi_{\Gamma_2}=\mu$. For homogeneous $F,G\in\widehat{\mathcal T}_{\mathrm{poly},\varepsilon}(X)$, summing over the four reattachments of the loop ends gives
\begin{equation}\label{eq:edge-subset-product-rule}
\Delta^J(FG)
=\Delta^J(F)G+(-1)^{|F|}F\Delta^J(G)
+\mu\bigl(\tau_{1\to2}^J+\tau_{2\to1}^J\bigr)(F\otimes G).
\end{equation}

\section{Two-brane graph constructions and bimodules}\label{sec:two-brane}
We construct the continuous strictly unital $A_\infty$ $A$--$B$ bimodule structure on $K$ from the graph operators of \S\ref{subsec:finite-graph-operators}. The algebras $A,B,K$ are completed symmetric algebras as in \S\ref{subsec:degreewise-completions}, and the $A_\infty$ identities and strict unitality are taken in the conventions of \S\ref{subsec:bimodule-conventions}.

The augmentations $A\to K$ and $B\to K$ define the left $A$-action
and the right $B$-action on $K$. The higher operations are sums of graph operators weighted by integrals over configuration spaces.

\subsection{The algebras \texorpdfstring{$A,B$}{A,B} and the bimodule \texorpdfstring{$K$}{K}}\label{subsec:two-brane-data}

Let $U,V\subseteq X$ be graded subspaces and let
$$
\begin{gathered}
 A=\widehat S_{\widehat\varepsilon}\bigl(U^\vee\oplus(X/U)[-1]\bigr),
 \qquad B=\widehat S_{\widehat\varepsilon}\bigl(V^\vee\oplus(X/V)[-1]\bigr),\\
 K=\widehat S_{\widehat\varepsilon}
       \bigl((U\cap V)^\vee\oplus(X/(U+V))[-1]\bigr).
\end{gathered}
$$
To identify $A,B,K$ with closed graded subalgebras of $\widehat{\mathcal T}_{\mathrm{poly},\varepsilon}(X)$, choose a decomposition of $X$ into graded subspaces
$$
 X=X_{++}\oplus X_{+-}\oplus X_{-+}\oplus X_{--}
$$
such that $U=X_{++}\oplus X_{+-}$ and $V=X_{++}\oplus X_{-+}$.
Fix an ordered homogeneous basis $(e_i)_{i\in I}$ adapted to this
decomposition, and write $I_\nu=\{i\in I:e_i\in X_\nu\}$ for
$\nu\in\{++,+-,-+,--\}$.

The decomposition identifies $X/U$ with $X_{-+}\oplus X_{--}$, $X/V$ with $X_{+-}\oplus X_{--}$, and $X/(U+V)$ with $X_{--}$. Extension by zero on the complementary summands gives inclusions of $U^\vee,V^\vee$ and $(U\cap V)^\vee$ into $X^\vee$. Thus $A,B,K$ are identified with the closed graded subalgebras of $\widehat{\mathcal T}_{\mathrm{poly},\varepsilon}(X)$ generated by the coordinates $x_i=e_i^\vee$ and $\theta_i=s^{-1}e_i$ with indices in the respective rows of the following table.
\begin{equation}\label{eq:brane-generator-indices}
\begin{array}{c|cc}
 &x_i&\theta_i\\ \hline
 A&I_{++}\sqcup I_{+-}&I_{-+}\sqcup I_{--}\\
 B&I_{++}\sqcup I_{-+}&I_{+-}\sqcup I_{--}\\
 K&I_{++}&I_{--}
\end{array}
\end{equation}
For $E=A,B,K$, write
$\mathrm{pr}_E:\widehat{\mathcal T}_{\mathrm{poly},\varepsilon}(X)\to E$
for the continuous graded algebra projection fixing the generators in the
row for $E$ and sending the others to zero.

Over the common subalgebra
$K=\widehat S_{\widehat\varepsilon}(X_{++}^\vee\oplus X_{--}[-1])$,
multiplication identifies $A$ and $B$ with $\widehat S_K(K\otimes W_A)$
and $\widehat S_K(K\otimes W_B)$, respectively. Here $\widehat S_K$ denotes the symmetric $K$-algebra completed in tensor length in each $\widehat G$-degree, and
$$
 W_A=X_{+-}^\vee\oplus X_{-+}[-1],
 \qquad
 W_B=X_{-+}^\vee\oplus X_{+-}[-1].
$$
The augmentations $\epsilon_A:A\to K$ and $\epsilon_B:B\to K$ are the restrictions
$\epsilon_A=\mathrm{pr}_K|_A$ and $\epsilon_B=\mathrm{pr}_K|_B$.
For $a\in A$, $k\in K$ and $b\in B$, the left $A$-action and right $B$-action on $K$ are given by $a\cdot k=\epsilon_A(a)k$ and $k\cdot b=k\epsilon_B(b)$.

\begin{remark}\label{rem:interchanging-the-branes}
Interchanging $U$ and $V$ exchanges the augmented $K$-algebras $A$
and $B$ and fixes $K$. When we treat only one of the two cases, that
of left $A$-modules or that of right $B$-modules, the other follows
by this interchange, with tensor factors reordered by the
$\widehat\varepsilon$-braiding when necessary.
\end{remark}

\subsection{Colors and graph operators}\label{subsec:colored-graph-operators}

Following the graph conventions of
\cite[\S6.2, Remark~6.4]{CFFR}, a \emph{graph of type}
$(n,m)$, $n,m\ge0$, is a finite directed graph with ordered edges and
vertex set $[n]\sqcup[m]$. We call the vertices in the first set
\emph{Type~I vertices} and those in the second set \emph{Type~II vertices}.
The vertex order is the order on $[n]$ followed by that on $[m]$.
We allow parallel edges in either direction between distinct vertices and
loops only at Type~I vertices. For $r\ge0$, let $\mathcal G_{n,m}^{[r]}$
denote a set of representatives of the graphs of type $(n,m)$ with $r$
edges, up to reordering of the edges.

Let $\mathfrak C=\{\mathfrak c,\mathfrak a,\mathfrak b,\mathfrak k\}$ be a set of four distinct symbols, which we call \emph{colors}. Denote the corresponding algebras by $E_{\mathfrak c}=\widehat{\mathcal T}_{\mathrm{poly},\varepsilon}(X)$, $E_{\mathfrak a}=A$, $E_{\mathfrak b}=B$ and $E_{\mathfrak k}=K$.

Write $\mathfrak c^{\times n}$ for $n$ consecutive copies of $\mathfrak c$, with the same convention for the other colors. For $n,m\ge0$ and $\boldsymbol o=(\mathfrak o_0;\mathfrak o_1,\ldots,\mathfrak o_m)\in(\mathfrak C\setminus\{\mathfrak c\})^{m+1}$, the \emph{profile} $(n,\boldsymbol o)$ is called \emph{admissible} if $(\mathfrak o_0;\mathfrak c^{\times n},\mathfrak o_1,\ldots,\mathfrak o_m)$ has one of the forms
\begin{equation}\label{eq:admissible-profiles}
\begin{gathered}
(\mathfrak a;\mathfrak c^{\times n},\mathfrak a^{\times m}),\qquad
   (\mathfrak b;\mathfrak c^{\times n},\mathfrak b^{\times m}),\\
(\mathfrak k;\mathfrak c^{\times n},
   \mathfrak a^{\times p},\mathfrak k,\mathfrak b^{\times q}),
   \qquad p,q\ge0,\quad m=p+1+q .
\end{gathered}
\end{equation}
For $n=0$, the profiles index the structure maps $d_m^A,d_m^B,d_{p,q}^K$ of
\S\ref{subsec:bimodule-structure}. For $n\ge1$, they index the components of the Hochschild cochains
$\mathcal U_n^\varepsilon(F_{[n]})$ of \S\ref{sec:formality}.

For a graph $\Gamma$ of type $(n,m)$ with ordered edges $e_1<\cdots<e_r$ and an admissible profile $(n,\boldsymbol o)$, the Type~I vertices have color $\mathfrak c$, the $j$-th Type~II vertex has color $\mathfrak o_j$, and the output has color $\mathfrak o_0$. The completed tensor product of the algebras at the vertices, taken in vertex order, is denoted by
$$
\mathscr P_{n,\boldsymbol o}
 =E_{\mathfrak c}^{\widehat\otimes n}\widehat\otimes
   \widehat{\bigotimes}_{j=1}^{m}E_{\mathfrak o_j}.
$$
The $j$-th Type~II vertex thus corresponds to the $(n+j)$-th tensor factor.

For $e\in E(\Gamma)$ and $\nu\in\{++,+-,-+,--\}$, the edge operator $\tau_e$ of \S\ref{subsec:finite-graph-operators} with $I_e=I_\nu$ restricts to a continuous linear endomorphism $\tau_e^\nu$ of $\mathscr P_{n,\boldsymbol o}$ of degree $(0,-1,-1,-1)$. For a loop $e:v\to v$, we have $\tau_e^\nu=\Delta_v^{I_\nu}$ on $\mathscr P_{n,\boldsymbol o}$.

For an edge $e:s(e)\to t(e)$ with distinct endpoints, the summand $\tau_{s(e)\to t(e)}^i$, $i\in I_\nu$, can be nonzero only if $\theta_i$ is a generator of the algebra at $s(e)$ and $x_i$ is a generator of the algebra at $t(e)$. From the table~\eqref{eq:brane-generator-indices} in \S\ref{subsec:two-brane-data}, we observe that $\tau_e^\nu$ vanishes unless the colors of its endpoints are among those listed below.
\begin{equation}\label{eq:four-block-incidence}
\begin{array}{c|c|c}
 \nu&\text{color at }s(e)&\text{color at }t(e)\\ \hline
 ++&\mathfrak c&\mathfrak c,\mathfrak a,\mathfrak b,\mathfrak k\\
 +-&\mathfrak c,\mathfrak b&\mathfrak c,\mathfrak a\\
 -+&\mathfrak c,\mathfrak a&\mathfrak c,\mathfrak b\\
 --&\mathfrak c,\mathfrak a,\mathfrak b,\mathfrak k&\mathfrak c
\end{array}
\end{equation}
In particular, $\tau_e^{++}$ vanishes unless $s(e)$ is of Type~I,
and $\tau_e^{--}$ vanishes unless $t(e)$ is of Type~I.

An \emph{edge decoration} of $\Gamma$ is a map $\lambda:E(\Gamma)\to\{++,+-,-+,--\}$. For $n+m\ge1$, let $\Phi_\Gamma$ be the graph operator of \S\ref{subsec:finite-graph-operators} with $I_e=I_{\lambda(e)}$ for each edge $e$. The projection $\mathrm{pr}_{E_{\mathfrak o_0}}$ has degree $(0,0,0,0)$. The \emph{graph operator} of $(\Gamma,\lambda)$ with profile $(n,\boldsymbol o)$ is the continuous linear map from $\mathscr P_{n,\boldsymbol o}$ to $E_{\mathfrak o_0}$ of degree $(0,-r,-r,-r)$ given by
\begin{equation}\label{eq:colored-graph-operator}
\Phi_{\Gamma,\lambda}^{\varepsilon} :=\mathrm{pr}_{E_{\mathfrak o_0}}
   \circ\bigl(\Phi_\Gamma|_{\mathscr P_{n,\boldsymbol o}}\bigr)
=\mathrm{pr}_{E_{\mathfrak o_0}}\circ\mu^{(n+m)}
   \circ\tau_{e_r}^{\lambda(e_r)}\circ\cdots\circ\tau_{e_1}^{\lambda(e_1)}.
\end{equation}
For $n=m=0$, take $\Phi_{\Gamma,\lambda}^{\varepsilon}$ to be the unit map $\mathbb C\to E_{\mathfrak o_0}$.

\subsection{Configuration spaces, propagators and graph integrals}
\label{subsec:configuration-integrals}

\subsubsection{Configuration spaces and orientations}\label{subsec:configuration-spaces-and-orientations}

Recall the compactified configuration spaces in the upper half-plane
\cite[\S5.1]{CFFR} and in the quadrant \cite[\S3.1.2]{CattaneoRossiTorossian}.
Integration over these spaces determines the coefficients accompanying the graph operators of \S\ref{subsec:colored-graph-operators}.
In the proofs of the $A_\infty$ identities and the $\Lambda\mathrm{Lie}_\infty$
morphism identity, Stokes' theorem expresses the boundary integral as a sum
over the codimension-one faces of these spaces.

Write $\mathbb H=\{z\in\mathbb C:\mathrm{Im}z>0\}$ for the upper half-plane.
For $n,m\geq 0$ with $2n+m\geq 2$, consider the configuration space of $n$ distinct points in the upper half-plane and $m$ ordered points on the real axis
$$
\mathrm{Conf}^+_{n,m}:=
\left\{
(z_1,\ldots,z_n;x_1,\ldots,x_m)\in\mathbb H^n\times\mathbb R^m:
z_i\ne z_j\ (i\ne j),\quad x_1<\cdots<x_m
\right\}.
$$
The group $\mathbb R_{>0}\ltimes\mathbb R$ of positive dilations and real translations acts freely by
$(a,b)\cdot(z_i;x_j)=(az_i+b;ax_j+b)$. The quotient $C^+_{n,m}:=\mathrm{Conf}^+_{n,m}/(\mathbb R_{>0}\ltimes\mathbb R)$ is a smooth real manifold of dimension $2n+m-2$. Its Fulton--MacPherson
compactification $\overline C^+_{n,m}$, obtained by successive real blow-ups,
is a smooth manifold with corners \cite[\S5.1]{CFFR}.

The orientation form on $\mathrm{Conf}^+_{n,m}$ is
\begin{equation}\label{eq:upper-half-plane-orientation-form}
\left(\bigwedge_{i=1}^n
d(\mathrm{Re}z_i)\wedge d(\mathrm{Im}z_i)\right)
\wedge dx_1\wedge\cdots\wedge dx_m.
\end{equation}
In local product coordinates, the orientation $db\wedge da$ of
$\mathbb R_{>0}\ltimes\mathbb R$, followed by the orientation of
$C^+_{n,m}$, agrees with the orientation of $\mathrm{Conf}^+_{n,m}$.
This determines the orientation of $C^+_{n,m}$ and hence of its
compactification $\overline C^+_{n,m}$.
When $2n+m=2$, the space $C^+_{n,m}$ is a single point,
with $\int_{C^+_{n,m}}1=1$.

For $n,p,q\geq 0$ with $2n+p+q\geq 1$, let $C^+_{n,p,q}$ be the space of
configurations of distinct points $u_1,\ldots,u_n$ in the open first quadrant
$\mathbb H^+=\{z\in\mathbb C:\mathrm{Re}z>0,\ \mathrm{Im}z>0\}$,
points $it_1,\ldots,it_p$ on the imaginary axis with $t_1>\cdots>t_p>0$,
and points $y_1,\ldots,y_q$ on the real axis with $0<y_1<\cdots<y_q$,
modulo simultaneous positive rescaling.
The $\mathbb R_{>0}$-action is free, and $C^+_{n,p,q}$ is a smooth real
manifold of dimension $2n+p+q-1$. Its Fulton--MacPherson compactification
$\overline C^+_{n,p,q}$ is a smooth manifold with corners \cite[\S3.1.2]{CattaneoRossiTorossian}.

For an admissible profile $(n,\boldsymbol o)$ with $2n+m\geq 2$, the corresponding configuration space is denoted by
$$
C^+_{n,\boldsymbol o}:=
\begin{cases}
C^+_{n,m}, & \mathfrak o_0\in\{\mathfrak a,\mathfrak b\},\\
C^+_{n,p,q}, & \mathfrak o_0=\mathfrak k,\quad m=p+1+q,
\end{cases}
$$
with compactification $\overline C^+_{n,\boldsymbol o}$.
For a finite set $T$ with $|T|=n$, let $C^+_{T,\boldsymbol o}$
denote the configuration space in which the Type~I points are labelled
by $T$ and the Type~II points retain their labels $1,\ldots,m$.
Write $\overline C^+_{T,\boldsymbol o}$ for its Fulton--MacPherson compactification.

\begin{convention}\label{conv:configuration-vertex-colors}
Let $\Gamma$ be a graph of type $(n,m)$ with admissible profile
$(n,\boldsymbol o)$, where $2n+m\geq 2$. In the upper half-plane model,
the Type~I vertex $i$ labels the point $z_i\in\mathbb H$, of color
$\mathfrak c$, and the Type~II vertex $j$ labels the point $x_j\in\mathbb R$,
of color $\mathfrak o_j$, with $x_1<\cdots<x_m$.

For $\mathfrak o_0=\mathfrak k$, the points labelled by vertices of
colors $\mathfrak c,\mathfrak a,\mathfrak b$ lie in the open quadrant
$\mathbb H^+$, on the positive imaginary axis $i\mathbb R_{>0}$, and
on the positive real axis $\mathbb R_{>0}$, respectively. The vertex
$p+1$ of color $\mathfrak k$, called the \textit{distinguished Type~II vertex},
labels the point $x_{p+1}$, which corresponds to the origin in the quadrant model.
\end{convention}

For $z\in\mathbb H$, take $\sqrt z\in\mathbb H^+$.
For $m=p+1+q$, the change of coordinates from the upper half-plane to the quadrant
\cite[Eq.~(1)]{CattaneoRossiTorossian} and its inverse are
\begin{equation}\label{eq:configuration-quadrant-coordinates}
\begin{gathered}
C^+_{n,p+1+q}
\ \rightleftarrows\ C^+_{n,p,q},\\[2pt]
[(z_1,\ldots,z_n;x_1,\ldots,x_m)]
\,\longmapsto\,
\left[\left(
(\sqrt{z_i-x_{p+1}})_{i=1}^{n};
(i\sqrt{x_{p+1}-x_j})_{j=1}^{p};
(\sqrt{x_j-x_{p+1}})_{j=p+2}^{m}
\right)\right],\\[2pt]
[(u_1^2,\ldots,u_n^2;-t_1^2,\ldots,-t_p^2,0,y_1^2,\ldots,y_q^2)]
\,\mathrel{\longleftarrow\!\vert}\,
[(u_1,\ldots,u_n;it_1,\ldots,it_p;y_1,\ldots,y_q)].
\end{gathered}
\end{equation}
On $\overline C^+_{n,p,q}$ we take the orientation for which the
square-root map $C^+_{n,p+1+q}\to C^+_{n,p,q}$ is orientation-preserving.

For $T\subseteq[n]$ with $|T|\ge2$, consider the configuration space of distinct points in $\mathbb C$ modulo positive dilations and complex translations,
$$
C_T:=\frac{\{(z_i)_{i\in T}\in\mathbb C^T:z_i\ne z_j\text{ for }i\ne j\}}
{\mathbb R_{>0}\ltimes\mathbb C},
$$
where $(a,b)$ acts by $(z_i)_{i\in T}\mapsto(az_i+b)_{i\in T}$.
Write $\overline C_T$ for the Fulton--MacPherson compactification of $C_T$.

To fix the orientation of $C_T$, let $i_1<i_2$ be the first two labels in $T$ and choose the representative with $z_{i_1}=0$ and $|z_{i_2}|=1$.
Writing $z_{i_2}=e^{i\theta}$ and $z_j=a_j+ib_j$ for the remaining labels, we orient $C_T$ by
$$
d\theta\wedge\bigwedge_{j\in T\setminus\{i_1,i_2\}}(da_j\wedge db_j),
$$
with the factors in increasing label order, as in \cite[\S~I.2.1]{ArnalManchonMasmoudi}.

\subsubsection{Codimension-one faces}\label{subsec:configuration-codimension-one-faces}

In the upper half-plane model, each codimension-one face of $\overline C^+_{n,\boldsymbol o}$ corresponds to a collision either on $\mathbb R$ or in $\mathbb H$. The colliding points form the \textit{collapsing cluster}. A point on the face determines an \textit{inner configuration}, which records their relative positions, and an \textit{outer configuration}, in which the cluster is replaced by a single \textit{collapsed point} $*$.

Suppose first that the Type~I points indexed by $T\subseteq[n]$ and the Type~II points indexed by a consecutive block $J$ of $[m]$ collide on $\mathbb R$. Denote the corresponding face by $\partial_{T,J}\overline C^+_{n,\boldsymbol o}$, where
$$
2|T|+|J|\ge2,\qquad 2(n-|T|)+m-|J|+1\ge2.
$$
The collapsed point $*$ is of Type~II. Write $[m]=I\sqcup_{\mathrm{ord}}J\sqcup_{\mathrm{ord}}L$, where $I$ and $L$ index the real points to the left and right of $*$, respectively. When $J=\varnothing$, the position of $*$ among the ordered real points is part of the choice of face.

Suppose instead that the Type~I points indexed by $T\subseteq[n]$ collide at a point of $\mathbb H$. Denote the corresponding face by $\partial_T\overline C^+_{n,\boldsymbol o}$, where $|T|\ge2$ and $2(n-|T|+1)+m\ge2$. Here the collapsed point $*$ is of Type~I, and the relative positions of the points in the collapsing cluster are parametrized by $C_T$.

For the face $\partial_{T,J}\overline C^+_{n,\boldsymbol o}$, let $\mathfrak o_{\mathrm{in}}$ denote the color of the collapsed point $*$. If $\mathfrak o_0\in\{\mathfrak a,\mathfrak b\}$, then $\mathfrak o_{\mathrm{in}}=\mathfrak o_0$. If $\mathfrak o_0=\mathfrak k$, a collision to the left of $x_{p+1}$, at $x_{p+1}$, or to its right has $\mathfrak o_{\mathrm{in}}=\mathfrak a,\mathfrak k,\mathfrak b$, respectively. With $\mathfrak o_I,\mathfrak o_J,\mathfrak o_L$ denoting the ordered lists of colors on $I,J,L$, the profiles of the inner and outer configurations are $(|T|,\boldsymbol o_{\mathrm{in}})$ and $(n-|T|,\boldsymbol o_{\mathrm{out}})$, respectively, where
\begin{equation}\label{eq:profile-insertion}
\begin{gathered}
\boldsymbol o_{\mathrm{in}} :=(\mathfrak o_{\mathrm{in}};\mathfrak o_J),\quad
\boldsymbol o_{\mathrm{out}} :=(\mathfrak o_0;\mathfrak o_I,\mathfrak o_{\mathrm{in}},\mathfrak o_L).
\end{gathered}
\end{equation}
By \S\ref{subsec:colored-graph-operators}, $\mathfrak o_{\mathrm{in}}$ is the unique color for which both profiles are admissible.

For these two families of faces there are diffeomorphisms of manifolds with corners (see \cite[Eqs.~(16)--(17)]{CFFR} and \cite[\S3.1.2]{CattaneoRossiTorossian})
\begin{equation}\label{eq:configuration-face-products}
\begin{gathered}
\partial_{T,J}\overline C^+_{n,\boldsymbol o} \cong \overline C^+_{T,\boldsymbol o_{\mathrm{in}}}
\times\overline C^+_{[n]\setminus T,\boldsymbol o_{\mathrm{out}}},\quad
\partial_T\overline C^+_{n,\boldsymbol o} \cong \overline C_T\times\overline C^+_{([n]\setminus T)\sqcup\{*\},\boldsymbol o}.
\end{gathered}
\end{equation}
Write $\mathrm{pr}_{\mathrm{in}}$ and $\mathrm{pr}_{\mathrm{out}}$ for the projections in \eqref{eq:configuration-face-products} onto the inner and outer configuration spaces, respectively.

\begin{lemma}
\label{lem:configuration-boundary-orientations}
For an admissible profile $(n,\boldsymbol o)$ with $2n+m\ge2$, the boundary orientations under the above diffeomorphisms, with the inner factor first, are
$$
\begin{gathered}
\Omega_{\partial_{T,J}\overline C^+_{n,\boldsymbol o}} =(-1)^{(|I|+1)(|J|+1)-1}
\cdot\Omega_{\overline C^+_{T,\boldsymbol o_{\mathrm{in}}}}
\wedge\Omega_{\overline C^+_{[n]\setminus T,\boldsymbol o_{\mathrm{out}}}},\\
\Omega_{\partial_T\overline C^+_{n,\boldsymbol o}} =-\Omega_{\overline C_T}
\wedge\Omega_{\overline C^+_{([n]\setminus T)\sqcup\{*\},\boldsymbol o}},
\end{gathered}
$$
where $\Omega_Y$ denotes the orientation of $Y$.
\end{lemma}

The proof is given in Appendix~\ref{app:boundary-propagators}.

\subsubsection{Propagators and graph integrals}\label{subsec:propagators-and-graph-integrals}

The two-colored and four-colored \textit{propagators} are smooth closed
one-forms on $\overline C^+_{2,0}$ and $\overline C^+_{2,0,0}$, respectively
(see \cite[Lemma~5.2]{CFFR} and \cite[Lemma~3.4]{CattaneoRossiTorossian}).
The I-cube $\overline C^+_{2,1}$ is depicted in \cite[Fig.~2]{CFFR}. The square-root
map~\eqref{eq:configuration-quadrant-coordinates} is a diffeomorphism from its interior $C^+_{2,1}$ to
$C^+_{2,0,0}$ \cite[\S3.1.3]{CattaneoRossiTorossian}.
For distinct $z,w\in\mathbb H$, the two half-plane propagators
$\omega^+$ and $\omega^-$ are defined by
\begin{equation}\label{eq:two-colored-propagators}
\omega^+(z,w):=\frac{1}{2\pi}d\arg\frac{z-w}{\bar z-w},
\qquad
\omega^-(z,w):=\frac{1}{2\pi}d\arg\frac{w-z}{\bar w-z}.
\end{equation}
Both forms descend to $C^+_{2,0}$ and extend to $\overline C^+_{2,0}$
\cite[Lemma~5.2]{CFFR}. For $z\in\mathbb H$ and $w\in\mathbb R$,
their boundary values are obtained directly from these formulas
(cf.~\cite[Lemma~5.2(ii)]{CFFR}):
$$
\omega^+(z,w)=\omega^-(w,z)=\frac1\pi d\arg(z-w),
\qquad
\omega^-(z,w)=\omega^+(w,z)=0.
$$

Let $t:\overline C^+_{1,1}\to[0,\pi]$ be the smooth extension of
the angle coordinate $t([(z;x)])=\arg(z-x)$ on $C^+_{1,1}$
\cite[Remark~5.3]{CFFR}. Write $\rho:=dt/(2\pi)$ for the resulting
one-form on $\overline C^+_{1,1}$. Then
$\int_{\overline C^+_{1,1}}\rho=1/2$.

For distinct $u,v\in\mathbb H^+$, let $\omega^{++}$ and $\omega^{--}$
be the pullbacks of $\omega^+$ and $\omega^-$, respectively, along
$(u,v)\mapsto(u^2,v^2)$. The other two quadrant propagators are denoted by $\omega^{+-}$ and
$\omega^{-+}$. In the square-root coordinates of \cite[\S3.2.2, p.~219]{CattaneoRossiTorossian}, they are given by
$$
\omega^{+-}(u,v):=\frac1{2\pi}d\arg\frac{(u-v)(\bar u-v)}{(\bar u+v)(u+v)},
 \qquad \omega^{-+}(u,v):=\frac1{2\pi}d\arg\frac{(u-v)(\bar u+v)}{(\bar u-v)(u+v)}.
$$
The four forms descend to $C^+_{2,0,0}$ and extend to
$\overline C^+_{2,0,0}$ \cite[Lemma~3.4]{CattaneoRossiTorossian}.

Fix an admissible profile $(n,\boldsymbol o)$ with $2n+m\ge 2$ and a graph
$\Gamma$ of type $(n,m)$. For each edge $e\in E(\Gamma)$ and
$\nu\in\{++,+-,-+,--\}$, we define the \textit{edge form}
$\omega_e^{\mathfrak o_0,\nu}$ on $\overline C^+_{n,\boldsymbol o}$
as follows. Consider first an edge $e:s(e)\to t(e)$ with distinct
endpoints. When $\mathfrak o_0=\mathfrak k$, assume for now that neither
endpoint is the distinguished Type~II vertex $p+1$.

Let $\iota_{\mathfrak a},\iota_{\mathfrak b}\colon
\overline C^+_{2,0}\to\overline C^+_{2,0,0}$ denote the inclusions of the two faces where the points collide on the positive imaginary axis $i\mathbb
R_{>0}$ and the positive real axis $\mathbb R_{>0}$, respectively.
For $\mathfrak o_0\in\{\mathfrak a,\mathfrak b\}$, take
$\pi_e^{\mathfrak o_0}$ to be the composite
$$
\overline C^+_{n,m}\longrightarrow\overline C^+_{2,0}
\xrightarrow{\ \iota_{\mathfrak o_0}\ }\overline C^+_{2,0,0},
$$
where the first map projects a configuration onto the points labelled by
$s(e)$ and $t(e)$, in that order. If one endpoint is of Type~II, its
point lies on $\mathbb R$. If both are of Type~II, their order on
$\mathbb R$ specifies the corner of $\overline C^+_{2,0}$
\cite[\S5.3.1, Fig.~1]{CFFR}.

For $\mathfrak o_0=\mathfrak k$, consider the projection
$$
\pi_e^{\mathfrak k}\colon
\overline C^+_{n,p,q}\longrightarrow\overline C^+_{2,0,0}
$$
taking a quadrant configuration, with $p+1$ at the origin, to the ordered pair of points labelled by $s(e)$ and $t(e)$. In particular, if $s(e)$ and $t(e)$ have colors $\mathfrak a$ and $\mathfrak b$, respectively, the ordered pair lies in $i\mathbb R_{>0}\times\mathbb R_{>0}$ (Convention~\ref{conv:configuration-vertex-colors} and~\cite[\S\S3.1.2 and~3.3.2]{CattaneoRossiTorossian}).

\begin{subequations}\label{eq:output-block-propagators}
With $\pi_e^{\mathfrak o_0}$ as above, set
\begin{equation}\label{eq:edge-form}
\omega_e^{\mathfrak o_0,\nu}
:=(\pi_e^{\mathfrak o_0})^*\omega^\nu
\in\Omega^1(\overline C^+_{n,\boldsymbol o}).
\end{equation}
By \cite[Lemma~3.4(ii)]{CattaneoRossiTorossian}, the pullbacks along the face inclusions for outputs $\mathfrak a$ and $\mathfrak b$ satisfy
the following identities for $\sigma_1,\sigma_2\in\{+,-\}$
\begin{equation}\label{eq:output-block-propagators-ab}
\iota_{\mathfrak a}^*\omega^{\sigma_1\sigma_2}=\omega^{\sigma_1},
\qquad
\iota_{\mathfrak b}^*\omega^{\sigma_1\sigma_2}=\omega^{\sigma_2}.
\end{equation}
\end{subequations}

For $\mathfrak o_0=\mathfrak k$ and each Type~I vertex $v$, let
$\pi_v\colon\overline C^+_{n,p,q}\to\overline C^+_{1,1}$
denote the smooth extension of the map sending a configuration with
$v$-th point $u_v\in\mathbb H^+$ to $[(u_v^2;0)]$.
Thus $\pi_v^*t=2\arg u_v$ on $C^+_{n,p,q}$.

Now suppose that $e$ joins the distinguished Type~II vertex $p+1$ to a
Type~I vertex $v$. With $\rho=dt/(2\pi)$, the edge form for $e$ is
\begin{equation}\label{eq:k-endpoint-edge-forms}
\omega_e^{\mathfrak k,\nu}
:=
\begin{cases}
2\,\pi_v^*\rho,& e:v\to p+1 \text{ and }\nu=++,\\
2\,\pi_v^*\rho,& e:p+1\to v \text{ and }\nu=--,\\
0,&\text{otherwise}.
\end{cases}
\end{equation}
If $e$ joins $p+1$ to another Type~II vertex, set
$\omega_e^{\mathfrak k,\nu}=0$ for every $\nu$.

For a loop $\ell$ at a Type~I vertex $v$, set
$\omega_\ell^{\mathfrak a,\nu}=\omega_\ell^{\mathfrak b,\nu}=0$.
For $\mathfrak o_0=\mathfrak k$, the short-loop construction of
Cattaneo--Rossi--Torossian
\cite[\S3.3.2 and proof of Theorem~3.5]{CattaneoRossiTorossian}
takes the following form in the coordinate $u_v=\sqrt{z_v-x_{p+1}}$:
\begin{equation}\label{eq:short-loop-form}
\omega_\ell^{\mathfrak k,\nu}
:=
\begin{cases}
 \tfrac12\,\pi_v^*\rho,&\nu\in\{++,--\},\\[2pt]
-\tfrac12\,\pi_v^*\rho,&\nu\in\{+-,-+\}.
\end{cases}
\end{equation}
All the edge forms are smooth and closed on $\overline C^+_{n,\boldsymbol o}$.

To each edge $e\in E(\Gamma)$, associate the \textit{superpropagator}
$\varpi_e^{\mathfrak o_0}$, a one-form on $\overline C^+_{n,\boldsymbol o}$
with values in the continuous endomorphisms of
$\mathscr P_{n,\boldsymbol o}$:
$$
\varpi_e^{\mathfrak o_0}
:=
\sum_{\nu\in\{++,+-,-+,--\}}
\omega_e^{\mathfrak o_0,\nu}\otimes\tau_e^\nu,
$$
where $\tau_e^\nu$ is the edge operator associated to $I_\nu$ in \S\ref{subsec:colored-graph-operators}.
On a boundary face, the one-form in each summand is the pullback of
$\omega_e^{\mathfrak o_0,\nu}$ along the inclusion of the face.
The operator $\tau_e^\nu$ still acts at the vertices $s(e)$ and $t(e)$
of the original graph \cite[Eqs.~(6)--(8)]{CattaneoRossiTorossian}.

For a loop $\ell$ at $v$, recall that $\tau_\ell^\nu=\Delta_v^{I_\nu}$.
The \textit{short-loop operator} at $v$ is
\begin{equation}\label{eq:short-loop-operator}
\Delta_v^{\mathrm{sl}}
:=
\tfrac12\bigl(
\Delta_v^{I_{++}}+\Delta_v^{I_{--}}
-\Delta_v^{I_{+-}}-\Delta_v^{I_{-+}}
\bigr)
.
\end{equation}
The three superpropagators of $\ell$ are then
\begin{equation}\label{eq:loop-superpropagators}
\varpi_\ell^{\mathfrak a}=\varpi_\ell^{\mathfrak b}=0,
\qquad
\varpi_\ell^{\mathfrak k}=\pi_v^*\rho\otimes\Delta_v^{\mathrm{sl}}.
\end{equation}

For $2n+m\ge2$, write $\mathcal G_{n,m}=\mathcal G_{n,m}^{[2n+m-2]}$: these are the graphs for which the wedge of the edge forms has degree $\dim\overline C^+_{n,\boldsymbol o}=2n+m-2$. For $2n+m<2$, set $\mathcal G_{n,m}=\varnothing$.
For $\Gamma\in\mathcal G_{n,m}$, order its edges as $e_1,\ldots,e_r$.
For distinct vertices $u,v$, let $r_{uv}$ be the number of edges
from $u$ to $v$.

For an edge decoration $\lambda:E(\Gamma)\to\{++,+-,-+,--\}$, define
the operator $\mathcal O_{\Gamma,\lambda}^{\mathfrak o_0,\varepsilon}$
from $\mathscr P_{n,\boldsymbol o}$ to $E_{\mathfrak o_0}$, and write
$\mathcal O_\Gamma^{\mathfrak o_0,\varepsilon}$ for its sum over all edge
decorations:
\begin{equation}\label{eq:integrated-graph-operation}
\begin{gathered}
\mathcal O_{\Gamma,\lambda}^{\mathfrak o_0,\varepsilon} :=
\left(
  \prod_{\substack{u,v\in V(\Gamma)\\u\ne v}}\frac{1}{r_{uv}!}
\right)
\left(
  \int_{\overline C^+_{n,\boldsymbol o}}
  \bigwedge_{j=1}^{r}\omega_{e_j}^{\mathfrak o_0,\lambda(e_j)}
\right)
\Phi_{\Gamma,\lambda}^{\varepsilon},\\
\mathcal O_{\Gamma}^{\mathfrak o_0,\varepsilon} :=
\sum_{\lambda:E(\Gamma)\to\{++,+-,-+,--\}}
\mathcal O_{\Gamma,\lambda}^{\mathfrak o_0,\varepsilon}.
\end{gathered}
\end{equation}
The factorials account for edge multiplicities separately for each ordered pair of
distinct vertices, as in Cattaneo--Rossi--Torossian
\cite[\S3.3.3, after Eqs.~(9)--(11)]{CattaneoRossiTorossian}.
By \S\ref{subsec:colored-graph-operators}, the maps $\mathcal O_{\Gamma,\lambda}^{\mathfrak o_0,\varepsilon}$ and $\mathcal O_\Gamma^{\mathfrak o_0,\varepsilon}$ are continuous of degree $(0,2-2n-m,2-2n-m,2-2n-m)$ in the extended grading of \S\ref{subsec:polyvectors}.

To express~\eqref{eq:integrated-graph-operation} in terms of the superpropagators,
recall that for homogeneous forms $\alpha,\beta$ on $\overline C^+_{n,\boldsymbol o}$ and homogeneous continuous endomorphisms $P,Q$ of $\mathscr P_{n,\boldsymbol o}$, the product is
$$
(\alpha\otimes P)(\beta\otimes Q)
=
(-1)^{|P|\deg_{\mathrm{dR}}\beta}
(\alpha\wedge\beta)\otimes(P\circ Q).
$$

By the anticommutation of the edge operators in \S\ref{subsec:finite-graph-operators}, the sign from reversing their order cancels the sign $(-1)^{\binom r2}$ from the tensor product multiplication. Thus, for each decoration $\lambda$,
$$
\prod_{j=1}^{r}
\left(
\omega_{e_j}^{\mathfrak o_0,\lambda(e_j)}
\otimes\tau_{e_j}^{\lambda(e_j)}
\right)
=
\left(
\bigwedge_{j=1}^{r}
\omega_{e_j}^{\mathfrak o_0,\lambda(e_j)}
\right)
\otimes
\left(
\tau_{e_r}^{\lambda(e_r)}
\circ\cdots\circ
\tau_{e_1}^{\lambda(e_1)}
\right).
$$
If we interchange two consecutive edges $e_j,e_{j+1}$ while keeping $\lambda$ fixed on each edge, both
the wedge product of forms and the composition of edge operators change sign. Hence $\mathcal O_{\Gamma,\lambda}^{\mathfrak o_0,\varepsilon}$ and $\mathcal O_\Gamma^{\mathfrak o_0,\varepsilon}$ are independent of the order of the edges.

Summing over $\lambda$ in the above identity and applying~\eqref{eq:integrated-graph-operation}, we obtain
$$
\mathcal O_\Gamma^{\mathfrak o_0,\varepsilon}
=
\left(
  \prod_{\substack{u,v\in V(\Gamma)\\u\ne v}}
  \frac{1}{r_{uv}!}
\right)
\mathrm{pr}_{E_{\mathfrak o_0}}\circ\mu^{(n+m)}\circ
\left(
  \int_{\overline C^+_{n,\boldsymbol o}}
  \varpi_{e_1}^{\mathfrak o_0}\cdots
  \varpi_{e_r}^{\mathfrak o_0}
\right)
 \colon \mathscr P_{n,\boldsymbol o}\longrightarrow E_{\mathfrak o_0}.
$$

If $\Gamma$ has two loops at the same vertex $v$, then
$\mathcal O_{\Gamma,\lambda}^{\mathfrak o_0,\varepsilon}=0$.
For outputs $\mathfrak a,\mathfrak b$, the loop forms vanish individually. For output $\mathfrak k$,
their wedge product vanishes because $(\pi_v^*\rho)\wedge(\pi_v^*\rho)=0$.

Let $\Gamma\in\mathcal G_{n,m}$ have an admissible profile $(n,\boldsymbol o)$. Interchange $U$ and $V$. Let $\Gamma'$ be obtained from $\Gamma$ by reversing the order of the Type~II
vertices and keeping the edge order fixed. Denote the corresponding profile by $(n,\boldsymbol o')$, obtained by reversing the Type II colors and interchanging $\mathfrak a$ and $\mathfrak b$. Let $\sigma$ be the permutation fixing $[n]$ and reversing the Type~II labels, so that $\sigma(n+j)=n+m+1-j$ for $j\in[m]$. Then

\begin{equation}\label{eq:graph-brane-interchange}
\mathcal O_{\Gamma'}^{\mathfrak o'_0,\varepsilon}
\circ\beta_\sigma
=(-1)^{n+\binom m2+1}
\mathcal O_\Gamma^{\mathfrak o_0,\varepsilon}.
\end{equation}

Indeed, the reflection $(z_i;x_j)\mapsto(-\bar z_i;-x_{m+1-j})$ has orientation sign $(-1)^{n+m+\binom m2+1}$ on $C^+_{n,m}$. In the quadrant, the reflection $u\mapsto i\bar u$ interchanges the two axes and pulls back $\omega^{++},\omega^{--},\omega^{+-},\omega^{-+}$ to $-\omega^{++},-\omega^{--},-\omega^{-+},-\omega^{+-}$, respectively. For edges incident to the distinguished Type~II vertex and for loops, the change of sign of the edge forms follows from $t\mapsto\pi-t$. With $I_{+-}$ and $I_{-+}$ interchanged, $\beta_\sigma$ identifies the edge operators $\tau_e^\nu$ at the corresponding vertices. The orientation sign and the signs of the $2n+m-2$ edge forms in \eqref{eq:integrated-graph-operation} thus multiply to $(-1)^{n+m+\binom m2+1}(-1)^{2n+m-2}=(-1)^{n+\binom m2+1}$.

Fix an admissible profile $(n,\boldsymbol o)$ with $d=2n+m-2>0$. For each $\Gamma\in\mathcal G_{n,m}^{[d-1]}$, write $e_1,\ldots,e_{d-1}$ for its ordered edges and sum over all edge decorations $\lambda$ as in \eqref{eq:integrated-graph-operation}. With the induced orientation on the boundary of $\overline C^+_{n,\boldsymbol o}$, Stokes' theorem and the closedness of the edge forms give
\begin{equation}\label{eq:positive-stokes-boundary}
\sum_{\Gamma\in\mathcal G_{n,m}^{[d-1]}}\ \sum_\lambda
\left(\prod_{\substack{u,v\in V(\Gamma)\\u\ne v}}
\frac{1}{r_{uv}(\Gamma)!}\right)
\left(
\int_{\partial\overline C^+_{n,\boldsymbol o}}
\bigwedge_{a=1}^{d-1}\omega_{e_a}^{\mathfrak o_0,\lambda(e_a)}
\right)
\Phi_{\Gamma,\lambda}^{\varepsilon}=0.
\end{equation}
For $d=1$, the empty wedge is $1$.

For $\Gamma\in\mathcal G_{n,m}$ with $d=2n+m-2>0$ and an edge decoration $\lambda$, suppose that the tensor factor at a Type~II vertex $j$ is $1_A$ for color $\mathfrak a$ or $1_B$ for color $\mathfrak b$. The unit has polynomial and polyvector degrees zero. By \eqref{eq:edge-factor-degrees}, $\Phi_{\Gamma,\lambda}^{\varepsilon}$ vanishes on such tensors unless $s^{-1}(j)=t^{-1}(j)=\varnothing$.

If $j$ is isolated, all the edge forms on $C^+_{n,\boldsymbol o}$ are pulled back along the forgetful map $C^+_{n,\boldsymbol o}\longrightarrow C^+_{n,(\mathfrak o_0;\mathfrak o_{[m]\setminus\{j\}})}$. For output $\mathfrak k$, the distinguished vertex $p+1$ is retained. Since $\dim C^+_{n,(\mathfrak o_0;\mathfrak o_{[m]\setminus\{j\}})}=d-1$, the wedge of the $d$ edge forms vanishes on $C^+_{n,\boldsymbol o}$ and hence on $\overline C^+_{n,\boldsymbol o}$ by smoothness. Thus $\mathcal O_{\Gamma,\lambda}^{\mathfrak o_0,\varepsilon}$ vanishes on such tensors.

\subsection{The \texorpdfstring{$A_\infty$}{A-infinity}
bimodule structure on \texorpdfstring{$K$}{K}}
\label{subsec:bimodule-structure}

For each admissible profile $(0,\boldsymbol o)$ of arity $m$, the corresponding operation is the continuous linear map
\begin{equation}\label{eq:zero-type-i-operations}
d_{{\boldsymbol{o}}}
\mathrel{{:=}}\sum_{\Gamma\in\mathcal G_{0,m}}
\mathcal O_\Gamma^{{\mathfrak o}_0,\varepsilon}:\mathscr P_{0,{\boldsymbol{o}}}\longrightarrow E_{{\mathfrak o}_0}[2-m].
\end{equation}
The sum is finite, and $d_{\boldsymbol o}=0$ for $m<2$. In the extended grading of \S\ref{subsec:polyvectors}, the unsuspended map $\mathscr P_{0,\boldsymbol o}\to E_{\mathfrak o_0}$ has degree $(0,2-m,2-m,2-m)$. For the three types of admissible profiles we write
$$
\begin{gathered}
 d_m^A:=d_{(\mathfrak a;\mathfrak a^{\times m})}
:A^{\widehat\otimes m}\longrightarrow A[2-m],
 \qquad d_m^B:=d_{(\mathfrak b;\mathfrak b^{\times m})}
:B^{\widehat\otimes m}\longrightarrow B[2-m],\\
 d_{p,q}^K:=d_{(\mathfrak k;\mathfrak a^{\times p},\mathfrak k,\mathfrak b^{\times q})}
:A^{\widehat\otimes p}\widehat\otimes K\widehat\otimes B^{\widehat\otimes q}
\longrightarrow K[1-p-q],
\end{gathered}
$$
where $m=p+1+q$ for $d_{p,q}^K$.

When $n=0$, the edge operator $\tau_e^\nu$ vanishes unless $e$ goes from a vertex of color $\mathfrak a$ to one of color $\mathfrak b$ with $\nu=-+$, or from a vertex of color $\mathfrak b$ to one of color $\mathfrak a$ with $\nu=+-$, by~\eqref{eq:four-block-incidence}. In either case, $\tau_e^\nu$ lowers the tensor lengths in $W_A$ and $W_B$ by one and does not differentiate the generators of $K$.

For monomials $a_1,\ldots,a_p\in A$ and $b_1,\ldots,b_q\in B$, let $u$ count the occurrences of generators from $W_A$ in $a_{[p]}$ and $v$ those of generators from $W_B$ in $b_{[q]}$. Since each graph $\Gamma\in\mathcal G_{0,p+q+1}$ has $p+q-1$ edges and $\mathrm{pr}_K$ annihilates the generators in $W_A$ and $W_B$, for $k\in K$ we have
\begin{equation}\label{eq:bimodule-operation-support}
d_{p,q}^K(a_{[p]};k;b_{[q]})=0
\qquad\text{unless}\qquad
u=v=p+q-1.
\end{equation}

For $d_r^A,d_s^B,d_{p,0}^K$ and $d_{0,q}^K$, only the edgeless
graph at arity two contributes, and $\int_{\overline C^+_{0,\boldsymbol o}}1=1$.
Hence for $a_1,a_2\in A$ and $b_1,b_2\in B$,
\begin{equation}\label{eq:zero-type-i-products}
d_2^A(a_1,a_2)=a_1a_2,\qquad
d_2^B(b_1,b_2)=b_1b_2,\qquad
d_r^A=0\ (r\ne2),\qquad
d_s^B=0\ (s\ne2).
\end{equation}
For output $\mathfrak k$, recall from \S\ref{subsec:two-brane-data} that
$\mathrm{pr}_K|_A=\epsilon_A$ and $\mathrm{pr}_K|_B=\epsilon_B$.
Thus for $a\in A$, $k\in K$ and $b\in B$,
\begin{equation}\label{eq:one-sided-augmentations}
d_{1,0}^K(a;k)=\epsilon_A(a)k,\qquad
d_{0,1}^K(k;b)=k\epsilon_B(b),\qquad
d_{p,0}^K=0\ (p\ne1),\qquad
d_{0,q}^K=0\ (q\ne1).
\end{equation}

\begin{proposition}
\label{prop:two-brane-bimodule}
Equip $A$ and $B$ with the multiplications $d_2^A$ and $d_2^B$ of~\eqref{eq:zero-type-i-products}.
The maps $d_{p,q}^K$ endow $K$ with a continuous $A_\infty$
$A$--$B$ bimodule structure.
\end{proposition}

\begin{proof}
Fix an admissible profile $(0,\boldsymbol o)$ and homogeneous elements
$u_j\in E_{\mathfrak o_j}$. We must show that
\begin{equation}\label{eq:ainfty-identities}
\sum_{I\sqcup_{\mathrm{ord}}J\sqcup_{\mathrm{ord}}L=[m]}^{\mathrm{adm}}
(-1)^{|I||J|+|L|+|J||u_I|}
d_{\boldsymbol o_{\mathrm{out}}}
\bigl(u_I,d_{\boldsymbol o_{\mathrm{in}}}(u_J),u_L\bigr)=0,
\end{equation}
where $|u_I|=\sum_{i\in I}|u_i|$. The sum runs over consecutive blocks $I,J,L$ for which the profiles $(0,\boldsymbol o_{\mathrm{in}})$ and $(0,\boldsymbol o_{\mathrm{out}})$ in~\eqref{eq:profile-insertion} are admissible. When $J=\varnothing$, the blocks $I,L$ specify the insertion position. For output $\mathfrak a$ or
$\mathfrak b$, this reduces to associativity. For output $\mathfrak k$,
the nullary and unary operations vanish, so only blocks with
$2\le |J|\le m-1$ can contribute.

For $\mathfrak o_0=\mathfrak k$ and $m\ge3$, take $n=0$ in the Stokes formula~\eqref{eq:positive-stokes-boundary}, as in~\cite[Proposition~6.5]{CFFR}.
By Lemma~\ref{lem:real-face-comparison} and~\eqref{eq:zero-type-i-operations},
the sum over graphs and edge decorations for the face
$\partial_{\varnothing,J}\overline C^+_{0,\boldsymbol o}$, computed with
the product orientation, is the composite
$$
d_{\boldsymbol o_{\mathrm{out}}}\circ_{|I|+1}d_{\boldsymbol o_{\mathrm{in}}}.
$$
Since $d_{\boldsymbol o_{\mathrm{in}}}$ has degree $(0,2-|J|)$, the boundary orientation of Lemma~\ref{lem:configuration-boundary-orientations} and the passage of $d_{\boldsymbol o_{\mathrm{in}}}$ past $u_I$ contribute
$$
(-1)^{(|I|+1)(|J|+1)-1}(-1)^{|J||u_I|}
=
(-1)^m(-1)^{|I||J|+|L|+|J||u_I|}.
$$
Summing over $J$ in~\eqref{eq:positive-stokes-boundary} and cancelling
the common factor $(-1)^m$ proves~\eqref{eq:ainfty-identities}.
\end{proof}

\begin{proposition}
\label{prop:two-brane-strict-unitality}
The $A_\infty$ $A$--$B$ bimodule structure on $K$ given by
$d_{p,q}^K$ is strictly unital.
\end{proposition}

\begin{proof}
By~\eqref{eq:one-sided-augmentations},
$d_{1,0}^K(1_A;k)=k=d_{0,1}^K(k;1_B)$ for $k\in K$.
For $p+q\ge2$, the configuration space $\overline C^+_{0,p,q}$ has
dimension $p+q-1>0$. By \S\ref{subsec:propagators-and-graph-integrals}, $d_{p,q}^K$ vanishes whenever an $A$-argument is
$1_A$ or a $B$-argument is $1_B$.
\end{proof}

\section{Hochschild cochains and Keller's condition}
\label{sec:keller-hochschild}
In this section, we prove that the following projections from the continuous Hochschild cochains of the two-object $A_\infty$ category $\mathrm{Cat}_\infty(A,B,K)$ are quasi-isomorphisms:
$$
\mathcal C^\bullet(A,A)
\xleftarrow[\sim]{p_A}
\mathcal C^\bullet
\bigl(\mathrm{Cat}_\infty(A,B,K)\bigr)
\xrightarrow[\sim]{p_B}
\mathcal C^\bullet(B,B).
$$

To verify Keller's condition for $K$, we compare its bar and Koszul resolutions as a left $A$-module and
as a right $B$-module by continuous homotopy equivalences as in \S\ref{subsec:resolution-comparisons}.
The kernels of $p_A$ and $p_B$ identify with $\mathrm{Cone}((R_B)_*)[-1]$ and
$\mathrm{Cone}((L_A)_*)[-1]$, respectively. To prove that these cones are acyclic, we use the arity
filtration and Lemma~\ref{lem:complete-filtered-comparison}\textup{(ii)} to show that the maps $(R_B)_*$
and $(L_A)_*$ induced by the derived actions are quasi-isomorphisms.

\subsection{Hochschild cochains}
\label{subsec:hochschild-cochains}
As in \S\ref{subsec:bimodule-conventions}, the algebras $A,B$ and the $A_\infty$ $A$--$B$ bimodule $K$ of \S\ref{subsec:bimodule-structure} determine the two-object $A_\infty$ category $\mathrm{Cat}_\infty(A,B,K)$ (see \cite[Example~3.3]{CFFR} and, in the dg case, \cite[\S4.5]{KellerDerivedInvariance}).
The $A_\infty$ structure is given by the family of unsuspended Taylor components $\mu_\varepsilon=(d_2^A,d_2^B,(d_{p,q}^K)_{p,q\ge0})$, where $d_2^A,d_2^B$ are the products on $A,B$ and $d_{p,q}^K$ are the bimodule operations of Proposition~\ref{prop:two-brane-bimodule}. All other unsuspended Taylor components vanish.

The $\widehat G$-graded space of continuous Hochschild cochains of $\mathrm{Cat}_\infty(A,B,K)$ is
$$
\mathcal C^\bullet\bigl(\mathrm{Cat}_\infty(A,B,K)\bigr)
=
\prod_{m\ge0}
\ \prod_{\substack{(0,\boldsymbol o)\ \mathrm{admissible}\\
                    \mathrm{of\ arity}\ m}}
\mathrm{Hom}_{\mathrm{cont}}
  \bigl(\mathscr P_{0,\boldsymbol o},E_{\mathfrak o_0}\bigr)[-m],
$$
with admissible profiles as in \eqref{eq:admissible-profiles}. Each $\widehat G$-degree carries the product of the topologies on the corresponding homogeneous components of the Hom spaces (\S\ref{subsec:continuous-hom}). Grouping the factors by output colors $\mathfrak a,\mathfrak b,\mathfrak k$ gives an isomorphism of graded spaces which is a homeomorphism in each $\widehat G$-degree:
\begin{align}\label{eq:decomposition-of-C}
    \mathcal C^\bullet\bigl(\mathrm{Cat}_\infty(A,B,K)\bigr)
\cong
\mathcal C^\bullet(A,A)\times
\mathcal C^\bullet(B,B)\times
\mathcal C^\bullet(A,K,B).
\end{align}
Here $\mathcal C^\bullet(E,E)$ denotes the continuous Hochschild cochains of $E=A,B$, and $\mathcal C^\bullet(A,K,B)$ denotes the space of mixed $K$-valued cochains. The $(p,q)$-component of a mixed cochain has arity $p+1+q$. Explicitly,
\begin{equation}\label{eq:two-brane-hochschild-cochains}
\begin{gathered}
\mathcal C^\bullet(E,E) =
\prod_{r\ge0}
\mathrm{Hom}_{\mathrm{cont}}
  (E^{\widehat\otimes r},E)[-r],\\
\mathcal C^\bullet(A,K,B) =
\prod_{p,q\ge0}
\mathrm{Hom}_{\mathrm{cont}}
  (A^{\widehat\otimes p}\widehat\otimes K
   \widehat\otimes B^{\widehat\otimes q},K)[-p-q-1].
\end{gathered}
\end{equation}

Let $\varphi,\psi$ be homogeneous Hochschild cochains. Suppose that each has at most one nonzero
component, of arity $m$ for $\varphi$ and $n$ for $\psi$. If $(0,\boldsymbol o)$ indexes the component of $\varphi$, the underlying map $\varphi:\mathscr P_{0,\boldsymbol o}\to E_{\mathfrak o_0}$ has degree $\deg\varphi-(0,m)$. Similarly, the underlying map of $\psi$ has degree $\deg\psi-(0,n)$. The Gerstenhaber bracket has degree $(0,-1)$ and is given by
\begin{equation}\label{eq:gerstenhaber-bracket}
\begin{aligned}
[\varphi,\psi]_{\mathrm{Ger},\varepsilon}
 ={}&\sum_{i=0}^{m-1}
 (-1)^{|\varphi|+(m-1)(|\psi|-1)+i(n-1)}\varphi\circ
 \bigl(\mathrm{id}^{\widehat\otimes i}\widehat\otimes\psi
 \widehat\otimes\mathrm{id}^{\widehat\otimes(m-i-1)}\bigr)\\
 &\quad+(-1)^{|\varphi|+|\psi|}\,\widehat\varepsilon(\deg\varphi,\deg\psi)
 \sum_{j=0}^{n-1}(-1)^{|\varphi|+(n-1)(|\varphi|-1)+j(m-1)}
 \\&\qquad\psi\circ
 \bigl(\mathrm{id}^{\widehat\otimes j}\widehat\otimes\varphi
 \widehat\otimes\mathrm{id}^{\widehat\otimes(n-j-1)}\bigr).
\end{aligned}
\end{equation}
A summand is taken to be zero unless the output color of the inserted cochain agrees with the color at the insertion position. Each nonzero summand has arity $m+n-1$. On algebraic tensors, $s\varphi(s^{-1})^{\otimes m}$ and $s\psi(s^{-1})^{\otimes n}$ determine the coderivations $\widetilde\varphi$ and $\widetilde\psi$, respectively, by \S\ref{subsec:tensor-coalgebra-maps-coderivations}. Their commutator is related to $[\varphi,\psi]_{\mathrm{Ger},\varepsilon}$ by~\eqref{eq:gerstenhaber-coderivation-commutator} in Appendix~\ref{app:taylor-suspensions}.

\phantomsection
\label{rem:gerstenhaber-continuity}
For arbitrary homogeneous cochains $\varphi,\psi$, only finitely many such insertions contribute to each
fixed arity of $[\varphi,\psi]_{\mathrm{Ger},\varepsilon}$. Hence the Gerstenhaber bracket is jointly continuous in each pair of $\widehat G$-degrees by \S\S\ref{subsec:continuous-hom} and~\ref{subsec:completed-tensors-and-sums}.

The family $\mu_\varepsilon$ is an element of $\mathcal C^\bullet(\mathrm{Cat}_\infty(A,B,K))^{(0,2)}$, and the $A_\infty$ identities of \S\ref{subsec:bimodule-structure} take the form of the Maurer--Cartan equation $[\mu_\varepsilon,\mu_\varepsilon]_{\mathrm{Ger},\varepsilon}=0$. The Hochschild differential is $\partial_\mu=-[\mu_\varepsilon,-]_{\mathrm{Ger},\varepsilon}$. The space $\mathcal C^\bullet(\mathrm{Cat}_\infty(A,B,K))[1]$ is a differential graded Lie algebra with commutation factor $\widehat\varepsilon$ and the following differential and bracket:
$$
d(s\varphi)=-s\partial_\mu\varphi=[s\mu_\varepsilon,s\varphi],\qquad
[s\varphi,s\psi]=(-1)^{|\varphi|}s[\varphi,\psi]_{\mathrm{Ger},\varepsilon}.
$$

For $E=A,B$, consider the projection onto the factor $\mathcal C^\bullet(E,E)$ in \eqref{eq:decomposition-of-C}:
$$
p_E:\mathcal C^\bullet(\mathrm{Cat}_\infty(A,B,K))
\longrightarrow\mathcal C^\bullet(E,E),\qquad
(\varphi_A,\varphi_B,h)\longmapsto\varphi_E .
$$
For an admissible profile $(0,\boldsymbol o)$ with $\mathfrak o_0=\mathfrak a$ or $\mathfrak b$, all the colors $\mathfrak o_j$ agree with $\mathfrak o_0$. Hence $p_E[\varphi,\psi]_{\mathrm{Ger},\varepsilon}=[p_E\varphi,p_E\psi]_{\mathrm{Ger},\varepsilon}$. As $p_E\mu_\varepsilon=d_2^E$, the projection $p_E$ is a continuous surjective cochain map of degree $(0,0)$ for the Hochschild differential $\partial_E=-[d_2^E,-]_{\mathrm{Ger},\varepsilon}$. Thus the mixed Hochschild cochains $\mathcal C^\bullet(A,K,B)=\ker p_A\cap\ker p_B$ form a subcomplex, whose differential is continuous in each $\widehat G$-degree for the subspace topology.

\subsection{Endomorphism cochains and derived actions}
\label{subsec:endomorphism-actions}

Recall from \S\ref{subsec:bimodule-structure} that $d_{p,0}^K=0$ for $p\ne1$ and $d_{0,q}^K=0$ for $q\ne1$, with $d_{1,0}^K(a;k)=\epsilon_A(a)k$ and $d_{0,1}^K(k;b)=k\epsilon_B(b)$ for $a\in A$, $k\in K$ and $b\in B$.

The endomorphism dg algebras of the left $A_\infty$ $A$-module $K$ and the right $A_\infty$ $B$-module $K$ have underlying $\widehat G$-graded spaces
\begin{equation*}
\begin{gathered}
\mathrm{End}_{A-}^{\infty}(K) =\prod_{p\geq0}\mathrm{Hom}_{\mathrm{cont}}
       (A^{\widehat\otimes p}\widehat\otimes K,K)[-p],\\
\mathrm{End}_{-B}^{\infty}(K) =\prod_{q\geq0}\mathrm{Hom}_{\mathrm{cont}}
       (K\widehat\otimes B^{\widehat\otimes q},K)[-q],
\end{gathered}
\end{equation*}
where the products are taken in each $\widehat G$-degree, with the product topology of the Hom spaces of \S\ref{subsec:continuous-hom}.

Consider the left $\mathcal B(A)$-comodule $\mathcal B^c(A,K)=\mathcal B(A)\otimes K[1]$. For homogeneous $f=(f_p)_{p\ge0}\in\mathrm{End}_{A-}^{\infty}(K)$, put $f^p=s f_p(s^{-1})^{\otimes(p+1)}$, of degree $\deg f$. By \S\ref{subsec:bicomodule-maps-coderivations}, the restrictions of the $f^p$ to $A[1]^{\otimes p}\otimes K[1]$ determine a unique comodule endomorphism $\widetilde f$ of $\mathcal B^c(A,K)$.

The left $A_\infty$ $A$-module structure on $K$ determines a square-zero coderivation $\widetilde d_{A,K}$ of degree $(0,1)$ on $\mathcal B^c(A,K)$, with Taylor components $d_K^{p,0}$. This coderivation is compatible with $\widetilde d_A$.

On $\mathrm{End}_{A-}^{\infty}(K)$, the product is induced by composition and the differential by the
negative of the graded commutator with $\widetilde d_{A,K}$. For homogeneous $f,g$,
\begin{equation}\label{eq:left-end-cofree-operations}
\begin{gathered}
\widetilde{f\circ g} =\widetilde f\circ\widetilde g,\quad
\widetilde{d_{\mathrm{End}}f} =-\widetilde d_{A,K}\widetilde f
 +(-1)^{|f|}\widetilde f\widetilde d_{A,K}.
\end{gathered}
\end{equation}

Let $n\ge0$, and let $a_1,\ldots,a_n\in A$ and $k\in K$ be homogeneous. The $n$-th component of $f\circ g$ is
\begin{equation}\label{eq:left-end-composition}
(f\circ g)_n(a_{[n]};k)
=\sum_{\substack{r+j=n\\r,j\ge0}}
\epsilon^\circ f_r(a_{[r]};g_j(a_{[r+1,n]};k)),
\end{equation}
where $\epsilon^\circ=(-1)^{r|g|+j|a_{[r]}|+rj}\widehat\varepsilon(\deg g,\deg a_{[r]})$.

By \S\ref{subsec:bicomodule-maps-coderivations}, the term indexed by $r,j$ in the projection of $\widetilde f\widetilde g(\bar a_{[n]}\otimes\bar k)$ to $K[1]$ carries the scalar $\widehat\varepsilon(\deg g,\deg\bar a_{[r]})$. In $s(f\circ g)_n(s^{-1})^{\otimes(n+1)}$, $j$ more inverse suspensions pass $\bar a_{[r]}$ than in the insertion of $g^j$ into the last argument of $f^r$. Thus
$$
\widehat\varepsilon(\deg g,\deg\bar a_{[r]})
(-1)^{j|\bar a_{[r]}|}=\epsilon^\circ.
$$

Since the only nonzero operations on $A$ and on $K$ as a left $A_\infty$ $A$-module are $d_2^A$ and $d_{1,0}^K$, the differential satisfies $(d_{\mathrm{End}}f)_0=0$ and, for $n\ge1$,
\begin{equation}\label{eq:left-end-differential}
\begin{aligned}
(d_{\mathrm{End}}f)_n(a_{[n]};k)
={}&\epsilon^d\epsilon_A(a_1)f_{n-1}(a_{[2,n]};k)\\
&+\sum_{i=1}^{n-1}(-1)^{|f|+n-i}
 f_{n-1}(a_{[i-1]},a_i a_{i+1},a_{[i+2,n]};k)\\
&+(-1)^{|f|}f_{n-1}(a_{[n-1]};\epsilon_A(a_n)k),
\end{aligned}
\end{equation}
where $\epsilon^d=(-1)^{|f|+(n-1)|a_1|+n}\widehat\varepsilon(\deg f,\deg a_1)$.

On the right $\mathcal B(B)$-comodule $K[1]\otimes\mathcal B(B)$, let $\widetilde d_{K,B}$ be the square-zero coderivation of degree $(0,1)$ with Taylor components $d_K^{0,q}$, compatible with $\widetilde d_B$. For homogeneous $f=(f_q)_{q\ge0}\in\mathrm{End}_{-B}^{\infty}(K)$, the maps

$$
f^q=sf_q(s^{-1})^{\otimes(q+1)}
:K[1]\otimes B[1]^{\otimes q}\longrightarrow K[1]
$$

of degree $\deg f$ determine a unique right $\mathcal B(B)$-comodule endomorphism $\widetilde f$. On $\mathrm{End}_{-B}^{\infty}(K)$, the product is induced by composition and the differential by the
graded commutator with $\widetilde d_{K,B}$.

$$
\begin{gathered}
\widetilde{f\circ g}=\widetilde f\circ\widetilde g,\quad
\widetilde{d_{\mathrm{End}}f}
=\widetilde d_{K,B}\widetilde f
-(-1)^{|f|}\widetilde f\widetilde d_{K,B}.
\end{gathered}
$$

\phantomsection
\label{rem:endomorphism-continuity}
On $\mathrm{End}_{A-}^{\infty}(K)$ and $\mathrm{End}_{-B}^{\infty}(K)$, the product and differential are given by finite sums of insertions in each arity. By \S\S\ref{subsec:continuous-hom} and~\ref{subsec:completed-tensors-and-sums}, the products are jointly continuous in each pair of $\widehat G$-degrees, and the differentials are continuous in each $\widehat G$-degree.

The bimodule operations $d_{p,q}^K$ determine the continuous $A_\infty$ morphisms

$$
\begin{gathered}
L_A:A\rightsquigarrow\mathrm{End}_{-B}^{\infty}(K),\quad
R_B:B\rightsquigarrow
\mathrm{End}_{A-}^{\infty}(K)^{\mathrm{op}_{\widehat\varepsilon}},
\end{gathered}
$$
called the \emph{derived left action} and the \emph{derived right action} on $K$, respectively.

The unsuspended Taylor components $L_{A,p}$, $p\ge1$, and $R_{B,q}$, $q\ge1$, have degrees $(0,1-p)$ and $(0,1-q)$, respectively. For homogeneous $a_i\in A$, $k\in K$ and $b_j\in B$,

\begin{equation}\label{eq:derived-left-action-components}
\begin{aligned}
(L_{A,p}(a_{[p]}))_q(k;b_{[q]})
={}&(-1)^{q(|a_{[p]}|-p)}
d_{p,q}^K(a_{[p]};k;b_{[q]}),
\end{aligned}
\end{equation}
for $p\ge1,\ q\ge0$, and
\begin{equation}\label{eq:derived-right-action-components}
(R_{B,q}(b_{[q]}))_p(a_{[p]};k)
=\epsilon^{R_B}d_{p,q}^K(a_{[p]};k;b_{[q]}),
\end{equation}
for $p\ge0,\ q\ge1$, where $\epsilon^{R_B}=(-1)^{(p+1)|b_{[q]}|}\widehat\varepsilon(\deg b_{[q]},\deg a_{[p]}+\deg k)$.

Since $d_{p,q}^K$ is continuous on $A^{\widehat\otimes p}\widehat\otimes K\widehat\otimes B^{\widehat\otimes q}$, the matrix description of \S\ref{subsec:continuous-hom} gives the continuous extensions of $L_{A,p}$ and $R_{B,q}$ to $A^{\widehat\otimes p}$ and $B^{\widehat\otimes q}$, respectively. The $A_\infty$-morphism identities for $R_B$ are proved in Appendix~\ref{app:cochain-currying}.

\begin{remark}\label{rem:opposite-derived-actions} By \eqref{eq:graph-brane-interchange} and the suspension convention of \S\ref{subsec:degrees-and-shifts}, the Taylor components satisfy

$$
\begin{gathered}
d_A^r\circ\beta_\sigma=-d_B^r,\qquad
d_B^r\circ\beta_\sigma=-d_A^r,\qquad
d_K^{q,p}\circ\beta_\sigma=-d_K^{p,q},
\end{gathered}
$$

where the Taylor components on the left are formed for $(V,U)$, those on the right for $(U,V)$, and $\sigma$ reverses all the suspended tensor factors.

Conjugation by the braidings that reverse the order of the tensor factors in $K[1]\otimes\mathcal B(B)$ induces an isomorphism of dg algebras

$$
\mathrm{End}_{-B}^{\infty}(K)
\xrightarrow{\sim}
\mathrm{End}_{B^{\mathrm{op}_{\widehat\varepsilon}}-}^{\infty}(K).
$$

Under this isomorphism, for homogeneous $c\in A[1]^{\otimes p}$, $p\ge1$, the component $s^{-1}R_B^p(\beta_\sigma c)$ for $(V,U)$ corresponds to $(-1)^{|c|+1}s^{-1}L_A^p(c)$ for $(U,V)$. The map $c\mapsto(-1)^{|c|}\beta_\sigma c$ from $\mathcal B(A)$ for $(U,V)$ to $\mathcal B(B)$ for $(V,U)$ intertwines the coderivations by the identities above and exchanges the two factors of deconcatenation by the braiding. Since $R_B$ takes values in the opposite algebra of $\mathrm{End}_{A-}^{\infty}(K)$, the $A_\infty$-morphism identities for $L_A$ follow from those for $R_B$.
\end{remark}

\subsection{Keller's condition}\label{subsec:keller-condition}
To verify Keller's condition for $K$, we show that the first unsuspended Taylor components $R_{B,1}$ and
$L_{A,1}$ of the derived actions are quasi-isomorphisms (see \cite[\S4.3]{CFFR} and
\cite[Ch.~6, Definition~18]{FerrarioThesis}).
By Remark \ref{rem:opposite-derived-actions}, it suffices to treat $R_{B,1}$.

Assign Adams weight zero to $K$ and Adams weight one to $W_A$ and $W_B$. By \S\ref{subsec:two-brane-data}, multiplication induces isomorphisms of graded topological $K$-modules for each $w\ge0$:
$$
 A_{(w)}\cong K\widehat\otimes S_{\widehat\varepsilon}^w(W_A),
 \qquad B_{(w)}\cong K\widehat\otimes S_{\widehat\varepsilon}^w(W_B).
$$
Take $G^a=G\oplus\mathbb Z$ as in \S\ref{subsec:additional-grading-completion}, assigning additional internal degrees $w$ and $-w$ to $A_{(w)}$ and $B_{(w)}$, respectively.

A cochain with values in $K$ has Adams weight $w$ if it is supported on tensors of total Adams weight $w$. Denote the corresponding subspaces of endomorphism cochains by $\bigl(\mathrm{End}_{A-}^{\infty}(K)\bigr)_{(w)}$ and $\bigl(\mathrm{End}_{-B}^{\infty}(K)\bigr)_{(w)}$. As linear maps, cochains in these two subspaces have additional internal degrees $-w$ and $w$, respectively. Since the multiplications in $A,B$ and their actions on $K$ preserve Adams weight, so do the differentials on $\mathrm{End}_{A-}^{\infty}(K)$ and $\mathrm{End}_{-B}^{\infty}(K)$.

By \S\ref{subsec:restriction-to-free-generators}, restriction to $1_A\otimes(A[1]^{\widehat\otimes n}\widehat\otimes K)$ in each resolution degree $n$ and desuspension of the factors $A[1]$ induce an isomorphism of $\widehat G$-graded spaces
\begin{equation}\label{eq:keller-bar-Hom-restriction}
\mathrm{res}_A:
\mathrm{Hom}_{A-,\mathrm{cont}}\bigl(\mathcal B(A;K),K\bigr)
\xrightarrow{\;\sim\;}
\mathrm{End}_{A-}^{\infty}(K).
\end{equation}
The map $\mathrm{res}_A$ preserves Adams weight and is a homeomorphism in each $\widehat G$-degree.

For homogeneous $f\in\mathrm{Hom}_{A-,\mathrm{cont}}(\mathcal B(A;K),K)$, put $f_A=\mathrm{res}_A(f)$. By~\eqref{eq:ordered-inverse-shifts} in \S\ref{subsec:degrees-and-shifts} and graded $A$-linearity, for homogeneous $a_0,\ldots,a_n\in A$, $k\in K$ and $n\ge0$,
\begin{equation}\label{eq:left-handed-hom}
f(a_0\otimes\bar a_{[n]}\otimes k)
=(-1)^{\sum_{i=1}^{n}(n-i)(|a_i|-1)}
\widehat\varepsilon(\deg f,\deg a_0)
\epsilon_A(a_0)(f_A)_n(a_{[n]};k).
\end{equation}

Substitution of \eqref{eq:left-bar-differential} into $d_{\mathrm{Hom}}f=(-1)^{|f|+1}f\,d_{\mathcal B(A;K)}$, using \eqref{eq:left-handed-hom} at $a_0=1_A$, gives $\mathrm{res}_A d_{\mathrm{Hom}}=d_{\mathrm{End}}\mathrm{res}_A$ by \eqref{eq:left-end-differential}.

For $E=A,\ W=W_A$, denote the inclusion of the Koszul complex into the normalized left bar complex of \S\ref{subsec:classical-koszul-complexes} by $\iota_A$. Consider the composite
$$
 \mathcal K_K(A;K)\xrightarrow{\iota_A}\overline{\mathcal B}_K(A;K)
 \xrightarrow{i_A^{\mathrm{bar}}}\mathcal B(A;K),
$$
where, using \eqref{eq:classical-koszul-bar-free-modules}, the continuous left $A$-linear map $i_A^{\mathrm{bar}}$ is determined by the assignment $a_0\otimes_K\bar u_{K;[n]}\mapsto a_0\otimes\bar u_{[n]}\otimes1_K$ for $u_j\in\widehat S^+_{\widehat\varepsilon}(W_A)$. The map $i_A^{\mathrm{bar}}$ preserves Adams weight. It commutes with the differentials because $\epsilon_A(u_n)=0$ for $n\ge1$.

To obtain a homotopy inverse and homotopies preserving Adams weight, regard $A^\circ=\bigoplus_{w\ge0}A_{(w)}\cong K\otimes S_{\widehat\varepsilon}(W_A)$, with the additional internal grading fixed above, as an algebra in $(\mathrm{gr}G^a\mathrm{Mod}_{\mathbb C}^{\mathrm{lc},\widehat\varepsilon^a},\widehat\otimes)$. Decomposing the tensor products in \eqref{eq:classical-koszul-bar-free-modules} and in $\mathcal B_r(A;K)=A\widehat\otimes A[1]^{\widehat\otimes r}\widehat\otimes K$ by Adams weight, as in \eqref{eq:additional-grading-tensor}, yields the following isomorphisms of graded topological left $A^\circ$-modules in this category:
\begin{equation}\label{eq:keller-free-modules-Adams}
\begin{gathered}
\bigoplus_w(\mathcal K_{K,r}(A;K))_{(w)} \cong A^\circ\widehat\otimes S_{\widehat\varepsilon}^r(W_A[1]),\\
\bigoplus_w(\mathcal B_r(A;K))_{(w)} \cong A^\circ\widehat\otimes(A^\circ[1])^{\widehat\otimes r}\widehat\otimes K.
\end{gathered}
\end{equation}
By the augmentation formulas, $i_A^{\mathrm{bar}}\iota_A$ lifts $\mathrm{id}_K$ between the resolutions of \S\S\ref{subsec:classical-koszul-complexes} and~\ref{subsec:one-sided-bar-koszul}. By Proposition~\ref{prop:comparison-of-resolutions}\textup{(ii)}, it admits a continuous graded left $A$-linear homotopy inverse $\pi_A:\mathcal B(A;K)\to\mathcal K_K(A;K)$ and continuous graded left $A$-linear homotopies on both resolutions, all preserving Adams weight. 

By \eqref{eq:brane-generator-indices}, take the ordered bases $(a_i)$ and $(b_i)$ of $W_A$ and $W_B$, respectively, where $(a_i,b_i)=(x_i,\theta_i)$ for $i\in I_{+-}$ and $(a_i,b_i)=(\theta_i,x_i)$ for $i\in I_{-+}$. In both bases, $I_{+-}$ precedes $I_{-+}$, with the original order within each set. The identification $W_B\cong(W_A[1])^\vee$ is determined by $b_i(\bar a_j)=\delta_{ij}$. In these orders write $b_\nu=\prod_i b_i^{\nu_i}$ and $\bar a_\mu=\prod_i(\bar a_i)^{\mu_i}$ for PBW monomials in $S_{\widehat\varepsilon}(W_B)$ and $S_{\widehat\varepsilon}(W_A[1])$, respectively.

The perfect pairings \eqref{eq:hkr-permutation-pairing} for $W=W_A[1]$ (see \eqref{eq:pbw-monomial-pairing}), together with the inverse of the restriction isomorphism of \S\ref{subsec:restriction-to-free-generators} applied to $\mathcal K_{K,n}(A;K)$ in \S\ref{subsec:classical-koszul-complexes}, induce an isomorphism of $\widehat G$-graded spaces preserving Adams weight,
$$
 \vartheta_B:B\xrightarrow{\sim}\mathrm{Hom}_{A-,\mathrm{cont}}(\mathcal K_K(A;K),K).
$$
For $b=\sum_\nu r_\nu b_\nu\in B^\gamma$, $r_\nu\in K$, and homogeneous $a\in A,\ w_i\in W_A$,
\begin{equation}\label{eq:keller-pairing-map}
 \vartheta_B(b)(a\otimes\bar w_{[n]}^\odot)
 =\widehat\varepsilon(\gamma,\deg a)\epsilon_A(a)
 \sum_{\sum_i\nu_i=n}r_\nu\langle b_\nu,\bar w_{[n]}^\odot\rangle_n.
\end{equation}
The map $\vartheta_B$ is a homeomorphism in each $\widehat G$-degree by the product topologies over Adams weights on $B$ and over resolution degrees on $\mathrm{Hom}_{A-,\mathrm{cont}}(\mathcal K_K(A;K),K)$. Both differentials are zero ($d_1^B=0,\ \epsilon_A(W_A)=0$).

Define the continuous morphism of differential $\widehat G$-graded modules $\mathsf P_B:\mathrm{End}_{A-}^{\infty}(K)\to B$ by
\begin{equation}\label{eq:keller-comparison-composites}
\mathsf P_B
=\vartheta_B^{-1}\circ(i_A^{\mathrm{bar}}\iota_A)^*
 \circ\mathrm{res}_A^{-1}.
\end{equation}

\begin{lemma}\label{lem:keller-comparison}
The map $\mathsf P_B$ is a continuous homotopy equivalence through maps and homotopies preserving Adams weight. The composite $\mathsf P_BR_{B,1}:B\to B$ is an isomorphism of differential $\widehat G$-graded modules preserving Adams weight and a homeomorphism in each $\widehat G$-degree.
\end{lemma}

\begin{proof}
By \S\ref{subsec:comparison-of-resolutions}, $\mathrm{res}_A\circ\pi_A^*\circ\vartheta_B$ is a continuous homotopy inverse of $\mathsf P_B$. Both maps and the homotopies preserve Adams weight.

The map $R_{B,1}$ preserves Adams weight by~\eqref{eq:bimodule-operation-support} in \S\ref{subsec:bimodule-structure} and~\eqref{eq:derived-right-action-components} in \S\ref{subsec:endomorphism-actions}. By~\eqref{eq:keller-star-evaluation} of Appendix~\ref{app:keller-details}, $(\mathsf P_BR_{B,1})^2(ub_\nu)=ub_\nu$ for each PBW monomial $u$ of $K$ and each $b_\nu$. By continuity and density,
$$
 (\mathsf P_BR_{B,1})^2=\mathrm{id}_B.
$$
\end{proof}

\begin{corollary}[{Variant of \cite[Proposition~7.5]{CFFR}}]\label{cor:keller-condition}
The derived actions $R_B$ and $L_A$ are continuous $A_\infty$-algebra quasi-isomorphisms. For each $w\ge0$, their first unsuspended Taylor components restrict to quasi-isomorphisms of complexes
$$
\begin{gathered}
\left.R_{B,1}\right|_w:B_{(w)} \longrightarrow \bigl(\mathrm{End}_{A-}^{\infty}(K)\bigr)_{(w)},\quad
\left.L_{A,1}\right|_w:A_{(w)} \longrightarrow \bigl(\mathrm{End}_{-B}^{\infty}(K)\bigr)_{(w)}.
\end{gathered}
$$
\end{corollary}

\begin{proof}
By Lemma~\ref{lem:keller-comparison} and the two-out-of-three property, $R_{B,1}$ is a quasi-isomorphism on the full complexes and in each Adams weight.
For $L_A$, apply Lemma~\ref{lem:keller-comparison} after interchanging $U$ and $V$ as in Remark~\ref{rem:opposite-derived-actions}.
\end{proof}

Appendices~\ref{app:relative-bar-bimodule-unital} and~\ref{app:relative-bar-bimodule-koszul-comparison} give the relative bar complex $\mathcal B_K(A;K)$ and the Koszul complex $\mathcal K_K(A;K)$ their respective bimodule structures. Composing $\iota_A$ with the inclusion $\overline{\mathcal B}_K(A;K)\hookrightarrow\mathcal B_K(A;K)$ gives the strict continuous $A_\infty$ $A$--$B$ bimodule quasi-isomorphism $\iota_{A,K}$ of Proposition~\ref{prop:relative-ainfty}.

\subsection{Hochschild cochains with values in endomorphism algebras}
\label{subsec:endomorphism-cochains}

The derived actions $R_B$ and $L_A$ make $\mathrm{End}_{A-}^{\infty}(K)^{\mathrm{op}_{\widehat\varepsilon}}$ and $\mathrm{End}_{-B}^{\infty}(K)$ into $A_\infty$ bimodules over $B$ and $A$, respectively. To describe $\ker p_A$ in \S\ref{subsec:component-projections}, consider the Hochschild cochain space
$$
\mathcal C^\bullet(B,\mathrm{End}_{A-}^{\infty}(K)^{\mathrm{op}_{\widehat\varepsilon}})
=\prod_{q\ge0}\mathrm{Hom}_{\mathrm{cont}}(
B^{\widehat\otimes q},\mathrm{End}_{A-}^{\infty}(K)^{\mathrm{op}_{\widehat\varepsilon}})[-q].
$$

A cochain $\varphi\in\mathcal C^\bullet(B,\mathrm{End}_{A-}^{\infty}(K)^{\mathrm{op}_{\widehat\varepsilon}})^\gamma$ belongs to the subspace $\mathcal C^\bullet(B,\mathrm{End}_{A-}^{\infty}(K)^{\mathrm{op}_{\widehat\varepsilon}})'$ if, for every $p,q\ge0$, the assignment
$a_{[p]}\otimes k\otimes b_{[q]}\mapsto(\varphi_q(b_{[q]}))_p(a_{[p]};k)$,
for $a_i\in A$, $k\in K$ and $b_j\in B$, extends to a continuous linear map $A^{\widehat\otimes p}\widehat\otimes K\widehat\otimes B^{\widehat\otimes q}\to K$.

By \S\ref{subsec:pbw-extension-criterion}, this is equivalent to requiring, for each $d\in\widehat G$ and each PBW monomial $m\in K^{d+\gamma-(0,p+q)}$,
\begin{equation}\label{eq:whole-row-support}
[m]\bigl((\varphi_q(b_{[q]}))_p(a_{[p]};k)\bigr)=0
\end{equation}
for all but finitely many tuples of PBW monomials $(a_{[p]};k;b_{[q]})$ satisfying $\deg a_{[p]}+\deg k+\deg b_{[q]}=d$.
The subspace $\mathcal C^\bullet(A,\mathrm{End}_{-B}^{\infty}(K))'$ is defined analogously.

By the matrix description in \S\ref{subsec:continuous-hom}, evaluation identifies the degree-$\gamma$ component of each of the two subspaces with
\begin{equation}\label{eq:endomorphism-cochain-evaluation}
\prod_{p,q\ge0}
\mathrm{Hom}_{\mathrm{cont}}\bigl(
A^{\widehat\otimes p}\widehat\otimes K\widehat\otimes
B^{\widehat\otimes q},K\bigr)^{\gamma-(0,p+q)}.
\end{equation}
We transport the product of the Hom topologies of \S\ref{subsec:continuous-hom} to these components.

Denote the Hochschild differentials induced by $R_B$ and $L_A$ by $\delta_{R_B}$ and $\delta_{L_A}$, respectively. For homogeneous $\varphi\in\mathcal C^\bullet(B,\mathrm{End}_{A-}^{\infty}(K)^{\mathrm{op}_{\widehat\varepsilon}})'$, $q\ge0$ and homogeneous $b_1,\ldots,b_q\in B$,
\begin{equation}\label{eq:right-cochain-differential}
\begin{aligned}
(\delta_{R_B}\varphi)_q(b_{[q]})
={}&-d_{\mathrm{End}}\bigl(\varphi_q(b_{[q]})\bigr)
+\sum_{i=1}^{q-1}(-1)^{|\varphi|+q-i}
\varphi_{q-1}(b_{[i-1]},b_ib_{i+1},b_{[i+2,q]})\\
&-\sum_{\substack{r+s=q\\r\ge1,\ s\ge0}}
(-1)^{r|\varphi|+s|b_{[r]}|+rs}
\widehat\varepsilon(\deg\varphi,\deg b_{[r]}) R_{B,r}(b_{[r]})\cdot_{\mathrm{op}}\varphi_s(b_{[r+1,q]})\\
&+\sum_{\substack{r+s=q\\r\ge1,\ s\ge0}}
(-1)^{|\varphi|+(r+1)(|b_{[s]}|-s)}\varphi_s(b_{[s]})\cdot_{\mathrm{op}}R_{B,r}(b_{[s+1,q]}).
\end{aligned}
\end{equation}

For homogeneous $h\in\mathcal C^\bullet(A,K,B)$, we have $\deg h_{p,q}=\deg h-(0,p+q+1)$. The currying maps of degree $(0,0)$,

\begin{equation}\label{eq:cochain-currying-maps}
\begin{gathered}
\mathrm{curry}_A:
\mathcal C^\bullet(A,K,B)
\longrightarrow
\mathcal C^\bullet(A,\mathrm{End}_{-B}^{\infty}(K))'[-1],\\
\mathrm{curry}_B:
\mathcal C^\bullet(A,K,B)
\longrightarrow
\mathcal C^\bullet(B,\mathrm{End}_{A-}^{\infty}(K)^{\mathrm{op}_{\widehat\varepsilon}})'[-1],
\end{gathered}
\end{equation}
are given, for $p,q\ge0$ and homogeneous $a_i\in A$, $k\in K$ and $b_j\in B$, by
\begin{equation}\label{eq:cochain-currying-components}
\begin{gathered}
((\mathrm{curry}_Ah)_p(a_{[p]}))_q(k;b_{[q]})
=(-1)^{|h|+q(|a_{[p]}|-p)}h_{p,q}(a_{[p]};k;b_{[q]}),\\
((\mathrm{curry}_Bh)_q(b_{[q]}))_p(a_{[p]};k)
=\epsilon^{R_B}h_{p,q}(a_{[p]};k;b_{[q]}),
\end{gathered}
\end{equation}
where $\epsilon^{R_B}$ is as in \S\ref{subsec:endomorphism-actions}.

Under the interchange of $U$ and $V$, a homogeneous cochain $\varphi\in\mathcal C^\bullet(\mathrm{Cat}_\infty(A,B,K))$ corresponds to the cochain determined by $(-1)^{|\varphi|}\beta_\sigma\widetilde\varphi\beta_\sigma^{-1}$, with $\sigma$ reversing the suspended tensor factors. For $\psi\in\mathcal C^\bullet(A,\mathrm{End}_{-B}^{\infty}(K))'$, write $\psi^p=s\psi_p(s^{-1})^{\otimes p}:A[1]^{\otimes p}\to\mathrm{End}_{-B}^{\infty}(K)[1]$ for its suspended component, $p\ge0$. Denote by $\psi'$ the corresponding cochain in $\mathcal C^\bullet(B,\mathrm{End}_{A-}^{\infty}(K)^{\mathrm{op}_{\widehat\varepsilon}})'$ for $(V,U)$. Under the conjugation of Remark~\ref{rem:opposite-derived-actions}, $s^{-1}(\psi')^p(\beta_\sigma c)$ for $(V,U)$ corresponds to $(-1)^{|c|}s^{-1}\psi^p(c)$ for $(U,V)$, where $c\in A[1]^{\otimes p}$ is homogeneous.

\begin{lemma}[{Variant of \cite[Lemma~4.7]{CFFR}}]\label{lem:cochain-currying}
The maps $\mathrm{curry}_A$ and $\mathrm{curry}_B$ are isomorphisms of differential $\widehat G$-graded modules and homeomorphisms in each $\widehat G$-degree. In particular,
$$
\mathrm{curry}_A(\partial_\mu h)=-\delta_{L_A}\mathrm{curry}_A(h),
\qquad
\mathrm{curry}_B(\partial_\mu h)=-\delta_{R_B}\mathrm{curry}_B(h).
$$
\end{lemma}

\begin{proof}
Under the evaluation identification~\eqref{eq:endomorphism-cochain-evaluation}, the formulas~\eqref{eq:cochain-currying-components} multiply the entries of each discrete row in~\eqref{eq:continuous-hom-matrices} by nonzero scalars. Thus both currying maps are homeomorphisms in each $\widehat G$-degree.

Appendix~\ref{app:cochain-currying} proves $\mathrm{curry}_B(\partial_\mu h)=-\delta_{R_B}\mathrm{curry}_B h$ on algebraic tensors. Since $\partial_\mu h\in\mathcal C^\bullet(A,K,B)$ by \S\ref{subsec:hochschild-cochains}, the evaluations of $\mathrm{curry}_B(\partial_\mu h)$ are continuous on the completed domains in~\eqref{eq:endomorphism-cochain-evaluation} and uniquely extend those of $-\delta_{R_B}\mathrm{curry}_B h$. Hence $\delta_{R_B}$ preserves $\mathcal C^\bullet(B,\mathrm{End}_{A-}^{\infty}(K)^{\mathrm{op}_{\widehat\varepsilon}})'$, and the same identity holds on these completed domains.
\end{proof}

\subsection{Induced cochain maps and component projections}
\label{subsec:component-projections}

The derived right action $R_B$ induces a continuous
cochain map of degree $(0,0)$,
$$
(R_B)_*:{\mathcal{C}}^\bullet(B,B)\longrightarrow
{\mathcal{C}}^\bullet\bigl(
B,\mathrm{End}_{A-}^{\infty}(K)^{
\mathrm{op}_{\widehat\varepsilon}}
\bigr)'.
$$
For homogeneous $\varphi_B\in {\mathcal{C}}^\bullet(B,B)$ of degree
$\gamma$, $q\ge0$ and homogeneous $b_1,\ldots,b_q\in B$, it is given by
\begin{equation}\label{eq:right-induced-cochain-map-components}
\bigl((R_B)_*\varphi_B\bigr)_q(b_{[q]})
=\sum_{\substack{i,\ell,j\ge0\\i+\ell+j=q}}
 \epsilon''\cdot
 R_{B,i+1+j}
 \bigl(b_{[i]},(\varphi_B)_\ell(b_{[i+1,i+\ell]}),
 b_{[i+\ell+1,q]}\bigr).
\end{equation}
Here $\epsilon''=(-1)^{i(\ell-1)+(i+j)(|\varphi_B|-1)}
 \widehat\varepsilon\bigl(\gamma-(0,\ell),\deg b_{[i]}\bigr)$. For $\ell=0$, the value $(\varphi_B)_0(1)$ is inserted after
$b_1,\ldots,b_i$, with $0\le i\le q$.

The derived left action induces the cochain map
$$
(L_A)_*:\mathcal C^\bullet(A,A)
\longrightarrow
\mathcal C^\bullet(A,\mathrm{End}_{-B}^{\infty}(K))'.
$$
For homogeneous $\varphi_A\in\mathcal C^\bullet(A,A)$ and $a_1,\ldots,a_p\in A$, the component $((L_A)_*\varphi_A)_p(a_{[p]})$ is given by \eqref{eq:right-induced-cochain-map-components} with $A,L_A,\varphi_A,p,a_{[p]}$ in place of $B,R_B,\varphi_B,q,b_{[q]}$, respectively.

\begin{lemma}\label{lem:induced-cochain-cones}
The following maps are continuous isomorphisms
of differential $\widehat G$-graded modules of degree $(0,0)$,
with continuous inverses:
$$
\begin{gathered}
\ker p_A \xrightarrow{\;\cong\;}
\mathrm{Cone}((R_B)_*)[-1], \qquad (0,\varphi_B,h) \longmapsto(\mathrm{curry}_B h,\varphi_B),\\
\ker p_B \xrightarrow{\;\cong\;}
\mathrm{Cone}((L_A)_*)[-1], \qquad (\varphi_A,0,h) \longmapsto(\mathrm{curry}_A h,\varphi_A).
\end{gathered}
$$
\end{lemma}

\begin{proof}[Proof for $\ker p_A$]
For a homogeneous $B$-cochain $\varphi_B$, the mixed component of $\partial_\mu(0,\varphi_B,0)$ consists of insertions of $(\varphi_B)_\ell$ into the $(i+1)$-st $B$-argument of $d^K_{p,i+1+j}$, with $i+\ell+j=q$. Since $\partial_\mu=-[\mu_\varepsilon,-]_{\mathrm{Ger},\varepsilon}$, the currying formula \eqref{eq:cochain-currying-components} and the coefficient $\epsilon''$ in \eqref{eq:right-induced-cochain-map-components} yield
$$
\mathrm{curry}_B\bigl((\partial_\mu(0,\varphi_B,0))_K\bigr)=-(R_B)_*\varphi_B.
$$
By this identity, \S\ref{subsec:hochschild-cochains} and Lemma~\ref{lem:cochain-currying}, the map $(R_B)_*$ is continuous for the topology of~\eqref{eq:endomorphism-cochain-evaluation}. On mixed cochains, $\mathrm{curry}_B(\partial_\mu h)=-\delta_{R_B}\mathrm{curry}_B(h)$ by Lemma~\ref{lem:cochain-currying}. In the coordinates $(\mathrm{curry}_B h,\varphi_B)$, the differential on $\ker p_A$ is therefore given by
$$
 \begin{pmatrix}
 -\delta_{R_B}&-(R_B)_*\\
 0&\partial_B
 \end{pmatrix}.
$$
Since $\partial_\mu^2=0$, the upper right entry of the square shows that $(R_B)_*$ is a cochain map. The assertion now follows from \eqref{eq:mapping-cone} and Lemma~\ref{lem:cochain-currying}.
\end{proof}

\begin{lemma}
\label{lem:induced-cochain-qis}
The cochain maps $(R_B)_*$ and $(L_A)_*$
are continuous quasi-isomorphisms.
\end{lemma}

\begin{proof}[Proof for $(R_B)_*$]
Write $E=\mathrm{End}_{A-}^{\infty}(K)^{\mathrm{op}_{\widehat\varepsilon}}$.
Filter both cochain complexes by $F^r=\{\varphi\mid\varphi_q=0\text{ for }q<r\}$, $r\ge0$. The complexes $\mathcal C^\bullet(B,B)$ and $\mathcal C^\bullet(B,E)'$ are products over arities, so the induced filtration on $\mathrm{Cone}((R_B)_*)$ is complete and separated. By Lemma~\ref{lem:complete-filtered-comparison}\textup{(ii)}, it suffices to prove that $\mathrm{gr}^r((R_B)_*)$ is a quasi-isomorphism for every $r\ge0$.

In \eqref{eq:right-induced-cochain-map-components}, only the term with $i=j=0$ preserves arity, giving
$$
\begin{gathered}
\mathrm{gr}^r((R_B)_*)\colon
 \mathrm{Hom}_{\mathrm{cont}}(B^{\widehat\otimes r},B)[-r] \longrightarrow \mathrm{gr}^r(\mathcal C^\bullet(B,E)'),\\
\varphi_r \longmapsto R_{B,1}\circ\varphi_r.
\end{gathered}
$$
The terms in the Hochschild differential coming from multiplication in $B$ raise arity by one, and the terms involving $R_{B,j}$ in \eqref{eq:right-cochain-differential} raise it by $j\ge1$. The differential on $\mathrm{gr}^r\mathcal C^\bullet(B,B)$ is therefore zero, and that on $\mathrm{gr}^r(\mathcal C^\bullet(B,E)')$ is $\psi_r\mapsto-d_E\circ\psi_r$.

Use the identification by evaluation in~\eqref{eq:endomorphism-cochain-evaluation} of
\S\ref{subsec:endomorphism-cochains} and the isomorphisms $\mathrm{res}_A,\vartheta_B$ of
\S\ref{subsec:keller-condition}. Under these identifications, postcomposition with $\mathsf P_B$ corresponds to precomposition with $(i_A^{\mathrm{bar}}\iota_A)\widehat\otimes\mathrm{id}_{B^{\widehat\otimes r}}$ on the products over resolution degrees of
$$
\mathrm{Hom}_{A-,\mathrm{cont}}
(-\widehat\otimes B^{\widehat\otimes r},K),
$$
with the grading shifted by $[-r]$ and differential $-d_{\mathrm{Hom}}$.

In each resolution degree, tensor the homotopies of \S\ref{subsec:keller-condition} with
$\mathrm{id}_{B^{\widehat\otimes r}}$. By \S\ref{subsec:comparison-of-resolutions}, precomposition with
$\pi_A\widehat\otimes\mathrm{id}_{B^{\widehat\otimes r}}$ gives a continuous homotopy inverse. We reverse
the signs of the homotopies on the Hom complexes because the differential is $-d_{\mathrm{Hom}}$. Thus $\mathsf P_B\circ-$ is a continuous homotopy equivalence.

By Lemma~\ref{lem:keller-comparison}, $(\mathsf P_BR_{B,1})\circ-$ is an isomorphism. Hence $\mathrm{gr}^r((R_B)_*)$ is a quasi-isomorphism.
\end{proof}

\begin{corollary}[{Variant of \cite[Theorem~4.9]{CFFR}}]
\label{cor:hochschild-component-projections}
The cochain maps $p_A$ and $p_B$ are quasi-isomorphisms.
\end{corollary}

\begin{proof}[Proof for $p_A$]
Lemma~\ref{lem:induced-cochain-cones} identifies $\ker p_A$ with $\mathrm{Cone}((R_B)_*)[-1]$, which is acyclic since $(R_B)_*$ is a quasi-isomorphism.
Since $p_A$ is surjective in each degree, it is a quasi-isomorphism.
\end{proof}

\section{Two-brane formality}\label{sec:formality}
\label{sec:taylor}

We adapt the two-brane formulas of \cite[Eqs.~(36)--(39)]{CFFR},
with the short-loop correction of \cite[\S3.3.2]{CattaneoRossiTorossian},
to the $\widehat\varepsilon$-braiding and the degreewise completions.
We prove the morphism identity by Stokes' theorem. Collisions of two interior points give the Schouten
bracket, while collisions on the real boundary give the terms involving the Hochschild differential and
the Gerstenhaber bracket.

By Corollary~\ref{cor:hochschild-component-projections}, the projection
$p_A$ is a quasi-isomorphism. Let $\Psi_J$ be the Fourier transform of \S\ref{subsec:fourier-transform} for $A$. To show that the first
unsuspended Taylor component $\mathcal U_1^\varepsilon$ is a quasi-isomorphism, we compare $p_A\mathcal
U_1^\varepsilon\Psi_J^{-1}$ with the continuous Hochschild--Kostant--Rosenberg map for $A$.

\subsection{The maps \texorpdfstring{$\mathcal U_n^\varepsilon$}{U sub n, superscript epsilon} and the morphism identity}
\label{subsec:taylor-morphism}

Write $Q_T$ and $Q_D$ for the structure coderivations of $\widehat{\mathcal T}_{\mathrm{poly},\varepsilon}(X)$ and $\mathcal C^\bullet(\mathrm{Cat}_\infty(A,B,K))$, respectively. For $n\ge1$, denote their $n$-th Taylor components by $q_T^n,q_D^n$.
We have $q_T^n=q_D^n=0$ for $n>2$. For homogeneous polyvector fields
$F,G$ and homogeneous Hochschild cochains $\varphi,\psi$, the unary
and binary components are
\begin{equation}\label{eq:lambda-lie-infty-structure-components}
\begin{gathered}
{q_T^1} {=0,} \qquad {q_T^2(s^2F{\cdot} s^2G)} {=-s^2\{F,G\}_{\mathrm{Sch},\varepsilon},}\\
{q_D^1(s^2\varphi)} {=s^2\partial_\mu\varphi,} \qquad {q_D^2(s^2\varphi{\cdot} s^2\psi)} {=-s^2[\varphi,\psi]_{\mathrm{Ger},\varepsilon}.}
\end{gathered}
\end{equation}

Fix $n\geq1$ and homogeneous polyvector fields
$F_1,\ldots,F_n\in\widehat{\mathcal T}_{\mathrm{poly},\varepsilon}(X)$.
For each admissible profile $(n,\boldsymbol o)$, with
$\boldsymbol o=(\mathfrak o_0;\mathfrak o_1,\ldots,\mathfrak o_m)$,
define the $\boldsymbol o$-component of the Hochschild cochain
$\mathcal U_n^\varepsilon(F_{[n]})$ on homogeneous elements
$u_j\in E_{\mathfrak o_j}$ by
\begin{equation}\label{eq:unsuspended-taylor-components}
 \bigl(\mathcal U_n^\varepsilon(F_{[n]})\bigr)_{{\boldsymbol{o}}}(u_{[m]})
 :=(-1)^{m|F_{[n]}|}
 \sum_{\Gamma\in\mathcal G_{n,m}}
 \mathcal O_\Gamma^{{\mathfrak o}_0,\varepsilon}
 (F_{[n]};u_{[m]}),
\end{equation}
where $\mathcal O_\Gamma^{\mathfrak o_0,\varepsilon}$ is the sum over edge decorations in~\eqref{eq:integrated-graph-operation}.

By \S\ref{subsec:propagators-and-graph-integrals}, formula~\eqref{eq:unsuspended-taylor-components} defines a continuous linear map $\mathscr P_{n,\boldsymbol o}\to E_{\mathfrak o_0}$ of degree $(0,2-2n-m,2-2n-m,2-2n-m)$ in the extended grading of \S\ref{subsec:polyvectors}. With the shift $[-m]$ in the space of Hochschild cochains of arity $m$ in \S\ref{subsec:hochschild-cochains}, the resulting map
$$
\mathcal U_n^\varepsilon:
\widehat{\mathcal T}_{\mathrm{poly},\varepsilon}(X)^{\widehat\otimes n}
\longrightarrow
\mathcal C^\bullet(\mathrm{Cat}_\infty(A,B,K))
$$
has $\widehat G$-degree $(0,2-2n)$.

\begin{proposition}[{Variant of \cite[Theorem~7.2]{CFFR}}]
\label{prop:taylor-morphism}
The maps $(\mathcal U_n^\varepsilon)_{n\ge1}$ of
\eqref{eq:unsuspended-taylor-components} determine a continuous
$\Lambda\mathrm{Lie}_\infty$ morphism
$$
 \mathcal U^\varepsilon:
 {\widehat{\mathcal T}_{\mathrm{poly},\varepsilon}}(X)
 \rightsquigarrow{{\mathcal{C}}^\bullet(\mathrm{Cat}_\infty(A,B,K))}.
$$
\end{proposition}
\begin{proof}
For each admissible profile, the matrix of $\mathcal O_\Gamma^{\mathfrak o_0,\varepsilon}$ in the PBW bases is row-finite in each $\widehat G$-degree. Hence
$$
E_{\mathfrak c}^{\widehat\otimes n}
\longrightarrow \mathrm{Hom}_{\mathrm{cont}}\bigl(\mathscr P_{0,\boldsymbol o},E_{\mathfrak o_0}\bigr),
 \qquad F_{[n]} \longmapsto \mathcal O_\Gamma^{\mathfrak o_0,\varepsilon}(F_{[n]};-)
$$
is continuous for the compact-open topology. The finite sum in~\eqref{eq:unsuspended-taylor-components} is therefore continuous for each profile, and $\mathcal U_n^\varepsilon$ is continuous for the product topology over profiles.

Interchanging Type~I labels $i$ and $i+1$, $1\leq i<n$, preserves the orientation of $\overline C^+_{n,\boldsymbol o}$ and permutes the graphs in the sum~\eqref{eq:unsuspended-taylor-components}.
Since $\mathcal O_\Gamma^{\mathfrak o_0,\varepsilon}$ is independent of the edge order, interchanging $F_i,F_{i+1}$ contributes only $\widehat\varepsilon(\deg F_i,\deg F_{i+1})$.
The shift by two preserves this scalar. The assignments
$s^2F_1\cdots s^2F_n\mapsto s^2\mathcal U_n^\varepsilon(F_{[n]})$
thus determine a coalgebra map of degree $(0,0)$
$$
\widetilde{\mathcal U}^{\varepsilon}:
\overline S^c_{\widehat\varepsilon}
\bigl(\widehat{\mathcal T}_{\mathrm{poly},\varepsilon}(X)[2]\bigr)
\longrightarrow
\overline S^c_{\widehat\varepsilon}
\bigl(\mathcal C^\bullet(\mathrm{Cat}_\infty(A,B,K))[2]\bigr).
$$

Set $\mathcal U_0^\varepsilon(1)=\mu_\varepsilon$. By Lemma~\ref{lem:insertion-coefficients}, the
equality $Q_D\circ\widetilde{\mathcal U}^{\varepsilon}=\widetilde{\mathcal U}^{\varepsilon}\circ Q_T$
holds if and only if the following identity holds for every admissible profile $(n,\boldsymbol o)$ with
$n\ge1$ and all homogeneous $F_i\in E_{\mathfrak c}$ and $u_j\in E_{\mathfrak o_j}$.
\begin{equation}\label{eq:lambda-lie-infty-morphism-identity}
\begin{aligned}
0={}&\sum_{1\le i<j\le n}\epsilon_1
 \bigl(\mathcal U_{n-1}^\varepsilon
 (\{F_i,F_j\}_{\mathrm{Sch},\varepsilon},F_{T_{ij}})\bigr)_{{\boldsymbol{o}}}(u_{[m]})\\
&+\sum_{S\sqcup T=[n]}
 \sum_{I\sqcup_{\mathrm{ord}}J\sqcup_{\mathrm{ord}}L=[m]}^{\mathrm{adm}}
 \epsilon_2\,
 \bigl(\mathcal U_{|S|}^\varepsilon(F_S)\bigr)_{{\boldsymbol{o}}_{\mathrm{out}}}
 \left(u_I,
   \bigl(\mathcal U_{|T|}^\varepsilon(F_T)\bigr)_{{\boldsymbol{o}}_{\mathrm{in}}}(u_J),
   u_L\right).
\end{aligned}
\end{equation}
Here $T_{ij}=[n]\setminus\{i,j\}$, and $S,T$ carry their induced orders. The sum marked $\mathrm{adm}$ runs over consecutive blocks $I,J,L$ for which the profiles $(|T|,\boldsymbol o_{\mathrm{in}})$ and $(|S|,\boldsymbol o_{\mathrm{out}})$ determined by~\eqref{eq:profile-insertion} are admissible. When $J=\varnothing$, the blocks $I,L$ specify the insertion position. The coefficients are
\begin{equation}\label{eq:lambda-lie-infty-identity-coefficients}
\begin{gathered}
\epsilon_1 =(-1)^{1+m+m(|F_{[n]}|-1)}
 \epsilon_\beta(\{i,j\},T_{ij};F),\\
\epsilon_2 =(-1)^{|I||J|+|L|+|J|(|F_S|+|u_I|)
       +(|I|+1+|L|)|F_S|+|J||F_T|}
 \epsilon_\beta(S,T;F)
 \left(\prod_{\substack{t\in T\\i\in I}}
 \widehat\varepsilon(\deg F_t,\deg u_i)\right).
\end{gathered}
\end{equation}

Suppose $d=2n+m-2>0$. Evaluate \eqref{eq:positive-stokes-boundary} on $F_{[n]}\otimes u_{[m]}$ and multiply by $(-1)^m$.

\textbf{Collisions in the interior.}
Consider the face $\partial_T\overline C^+_{n,\boldsymbol o}$ with the product decomposition \eqref{eq:configuration-face-products}. Represent the inner configuration by $(z_i)_{i\in T}$, using the upper half-plane coordinates for outputs $\mathfrak a,\mathfrak b$ and the quadrant coordinates for output $\mathfrak k$. For an edge $e:i\to j$ with $i,j\in T$ and $i\ne j$, we have
$$
 \left.\omega_e^{\mathfrak o_0,\nu}\right|_{\partial_T}
 =\mathrm{pr}_{\mathrm{in}}^*\frac{d\arg(z_i-z_j)}{2\pi}
 +\mathrm{pr}_{\mathrm{out}}^*\omega_\ell^{\mathfrak o_0,\nu},
$$
where $\ell$ is the loop at the collapsed point $*$.
All other edge forms are pulled back from the outer configuration (see \cite[Eqs.~(45)--(46)]{CFFR} and \cite[Lemma~3.4(i)]{CattaneoRossiTorossian}).

The integral of $2|T|-3$ angle forms over $\overline C_T$ vanishes for $|T|\ge3$ by \cite[Lemma~6.4]{Kontsevich}. For $T=\{i,j\}$, the integral is $1$, and summing over the two directions and decorations of the contracted edge gives the Schouten bracket \eqref{eq:edge-schouten}. The remaining edges are treated by \eqref{eq:graph-reattachment} with the factorial count in Lemma~\ref{lem:real-face-comparison}, and the short-loop terms for output $\mathfrak k$ by Lemma~\ref{lem:two-type-i-short-loop}.

The boundary orientation contributes $-1$ by Lemma~\ref{lem:configuration-boundary-orientations}. We
multiply this sign by $(-1)^m$, the Koszul scalar of the permutation, and the sign in
\eqref{eq:unsuspended-taylor-components}. The resulting coefficient is $(-1)^{1+m+m(|F_{[n]}|-1)}\epsilon_\beta(\{i,j\},T_{ij};F)=\epsilon_1$. This gives the summand indexed by $i,j$ in \eqref{eq:lambda-lie-infty-morphism-identity}.

\textbf{Collisions on $\mathbb R$.}
For the face $\partial_{T,J}\overline C^+_{n,\boldsymbol o}$, write $S=[n]\setminus T$ and $[m]=I\sqcup_{\mathrm{ord}}J\sqcup_{\mathrm{ord}}L$ as in \S\ref{subsec:configuration-codimension-one-faces}. With the product orientation, Lemma~\ref{lem:real-face-comparison} identifies the sum of graph integrals with the compositions at $*$ in \eqref{eq:real-boundary-target}.

By Lemma~\ref{lem:configuration-boundary-orientations}, the boundary orientation multiplied by $(-1)^m$ has sign $(-1)^{|I||J|+|L|}$. To obtain the remaining factors of $\epsilon_2$ in \eqref{eq:lambda-lie-infty-identity-coefficients}, we
reorder the arguments as $F_S,u_I,F_T,u_J,u_L$, move the inner operation of degree $(0,2-2|T|-|J|)$ past
$F_S\otimes u_I$, and include the two signs from \eqref{eq:unsuspended-taylor-components}. This gives the summand indexed by $S,T,I,J,L$ in \eqref{eq:lambda-lie-infty-morphism-identity}.

By \eqref{eq:zero-type-i-operations}, the inner operation is a component of $\mu_\varepsilon$ when $T=\varnothing$, and the outer operation is a component of $\mu_\varepsilon$ when $S=\varnothing$. A term has no corresponding face only if $T=\varnothing$ and $|J|\le1$, or if $S=\varnothing$ and $J=[m]$. All such terms vanish because the nullary and unary components of $\mu_\varepsilon$ vanish. The Stokes formula therefore proves \eqref{eq:lambda-lie-infty-morphism-identity} for $d>0$.

The remaining profiles have $n=1$, $m=0$, and output $\mathfrak a$ or $\mathfrak b$. In these profiles,~\eqref{eq:lambda-lie-infty-morphism-identity} follows from $d_0^A=d_1^A=d_0^B=d_1^B=0$.
\end{proof}
\subsection{Fourier transform}\label{subsec:fourier-transform}

For each of $A$ and $B$, choose $W$ and $J$ from the appropriate row of the table below, so that the
algebra in that row is $\widehat S_{\widehat\varepsilon}(W)$.
$$
\begin{array}{c|cc}
  & W & J\\ \hline
A & U^\vee\oplus(X/U)[-1] & I_{++}\sqcup I_{+-}\\
B & V^\vee\oplus(X/V)[-1] & I_{++}\sqcup I_{-+}
\end{array}.
$$
In the adapted basis of \S\ref{subsec:two-brane-data}, let $y_i=x_i$ for $i\in J$ and $y_i=\theta_i$ otherwise. Write $(s\xi_i)_{i\in I}$ for the basis of $W^\vee$ dual to the ordered basis $(y_i)_{i\in I}$ of $W$. With $W$ identified with $W^{\vee\vee}$, we have
$$
\widehat{\mathcal T}_{\mathrm{poly},\varepsilon}(W^\vee)
=
\widehat S_{\widehat\varepsilon}(W\oplus W^\vee[-1]).
$$
As in \S\ref{subsec:polyvectors}, let $\partial_{y_i}$ and $\partial_{\xi_i}$ denote the continuous left coordinate derivatives on $\widehat{\mathcal T}_{\mathrm{poly},\varepsilon}(W^\vee)$. The polynomial and polyvector degrees on $W^\vee$ are determined by assigning $(1,0)$ and $(0,1)$ to $y_i$ and $\xi_i$, respectively.

\begin{lemma}[Fourier transform]\label{lem:fourier-transform}
The assignments
\begin{equation}\label{eq:coordinate-exchange}
(\Psi_J(x_i),\Psi_J(\theta_i))=
\begin{cases}
(y_i,\xi_i),&i\in J,\\
\bigl(\widehat\varepsilon(\deg x_i,\deg\theta_i)\xi_i,y_i\bigr),&i\notin J
\end{cases}
\end{equation}
induce a continuous isomorphism of $\widehat G$-graded algebras of degree $(0,0)$ preserving the Schouten bracket,
$$
\Psi_J:
\widehat{\mathcal T}_{\mathrm{poly},\varepsilon}(X)
\xrightarrow{\sim}
\widehat{\mathcal T}_{\mathrm{poly},\varepsilon}(W^\vee).
$$
For $N\ge2$, distinct $u,v\in[N]$ and $i\in I$, the edge operator $\tau_{u\to v}^i=\partial_{x_i}^{(v)}\circ\partial_{\theta_i}^{(u)}$ satisfies
\begin{equation}\label{eq:fourier-edge-direction}
\Psi_J^{\widehat\otimes N}
\circ\tau_{u\to v}^i
\circ(\Psi_J^{-1})^{\widehat\otimes N}
=
\begin{cases}
\partial_{y_i}^{(v)}\circ\partial_{\xi_i}^{(u)},&i\in J,\\
\partial_{y_i}^{(u)}\circ\partial_{\xi_i}^{(v)},&i\notin J.
\end{cases}
\end{equation}
For the Fourier transform of polyvector fields in the graded case, see \cite[Theorem~4.1]{CFRelative}.
\end{lemma}

\begin{proof}
The change of generators and its inverse preserve the $\widehat G$-grading and tensor length, so the isomorphism extends to the degreewise completions.

For $i\in J$, we have $\Psi_J\partial_{x_i}\Psi_J^{-1}=\partial_{y_i}$ and $\Psi_J\partial_{\theta_i}\Psi_J^{-1}=\partial_{\xi_i}$. For $i\notin J$,
$$
\begin{gathered}
\Psi_J\partial_{x_i}\Psi_J^{-1} =\widehat\varepsilon(\deg x_i,\deg\theta_i)^{-1}
\partial_{\xi_i},\quad
\Psi_J\partial_{\theta_i}\Psi_J^{-1} =\partial_{y_i}.
\end{gathered}
$$
Interchanging $\partial_{\xi_i}^{(v)}$ and $\partial_{y_i}^{(u)}$ contributes $\widehat\varepsilon(\deg x_i,\deg\theta_i)$, proving the second case of~\eqref{eq:fourier-edge-direction}. For $N=2$, sum over $i$ and over both edge directions, then multiply the two tensor factors.
By~\eqref{eq:edge-schouten}, the resulting identity says that $\Psi_J$ preserves the Schouten bracket.
\end{proof}

Although $\Psi_J$ preserves tensor length, it need not preserve the polynomial and polyvector degrees when passing from $X$ to $W^\vee$. For $J=I$, $\Psi_J$ preserves both degrees, whereas for $J=\varnothing$, it interchanges the polynomial and polyvector degrees. For every $J$, the conjugated edge operator in~\eqref{eq:fourier-edge-direction} has degree $(0,-1,-1,-1)$ in the extended grading of $\widehat{\mathcal T}_{\mathrm{poly},\varepsilon}(W^\vee)^{\widehat\otimes N}$.

Take $W,J$ as in the row for $A$, and consider an admissible profile $(n,\boldsymbol o)$ with $n\ge1$ and $\boldsymbol o=(\mathfrak a;\mathfrak a^{\times m})$. The restriction of $\Psi_J$ to $A$ identifies $A$ with the subalgebra $\widehat S_{\widehat\varepsilon}(W)$ of $\widehat{\mathcal T}_{\mathrm{poly},\varepsilon}(W^\vee)$. Thus the restriction of $\Psi_J^{\widehat\otimes(n+m)}$ induces a continuous isomorphism
$$
\mathscr P_{n,\boldsymbol o}
\xrightarrow{\sim}
\widehat{\mathcal T}_{\mathrm{poly},\varepsilon}(W^\vee)^{\widehat\otimes n}
\widehat\otimes A^{\widehat\otimes m}.
$$

After multiplication, projection to $A$ corresponds under $\Psi_J$ to evaluation at $\xi_i=0$ for all $i\in I$:
$$
(\Psi_J|_A)\circ\mathrm{pr}_A\circ\mu^{(n+m)}
=
\left.
\bigl(\mu^{(n+m)}
\circ\Psi_J^{\widehat\otimes(n+m)}\bigr)
\right|_{\xi_i=0,\ i\in I}.
$$
For $J=I_{++}\sqcup I_{-+}$, projection to $B$ likewise corresponds to evaluation at $\xi_i=0$ for all $i\in I$.

\subsection{The Kontsevich formality map}

Take $W,J$ as in the row for $A$ in \S\ref{subsec:fourier-transform}. For $n\ge1$ and $m\ge0$, we compare $p_A\mathcal U_n^\varepsilon\circ(\Psi_J^{-1})^{\widehat\otimes n}$ with the $n$-th Taylor component of the graded Kontsevich formality map.

Following the convention for ordering edges in \cite[\S\S6.1--6.2]{Kontsevich}, for each $u\in[n]$ choose an integer $k_u\ge0$ and
an ordered list $(v_{u,1},\ldots,v_{u,k_u})$ of vertices in $([n]\sqcup[m])\setminus\{u\}$. Entries in a
list may repeat, and we require $\sum_u k_u=2n+m-2$. For each pair $(u,j)$ draw an edge $u\to v_{u,j}$ in
$\Gamma$. Order the edges lexicographically by these pairs.

Apply the constructions of \S\ref{subsec:finite-graph-operators} and \S\ref{subsec:propagators-and-graph-integrals} with $X=W^\vee$, $U=V=W^\vee$, and the ordered basis $(s\xi_i)_{i\in I}$. The graph operator of $\Gamma$ with $I_e=I$ for every edge restricts to the continuous map
$$
 \Phi_\Gamma:
 \widehat{\mathcal T}_{\mathrm{poly},\varepsilon}(W^\vee)^{\widehat\otimes n}
 \widehat\otimes A^{\widehat\otimes m}
 \longrightarrow\widehat{\mathcal T}_{\mathrm{poly},\varepsilon}(W^\vee).
$$
For an edge $u\to v$ with $u$ of Type~I, denote the superpropagator for output $\mathfrak a$ in this construction by
\begin{equation}\label{eq:kontsevich-superpropagator}
 \varpi^A_{u\to v}
 =
 \omega^+(u,v)\otimes
 \sum_{i\in I}\partial_{y_i}^{(v)}\circ\partial_{\xi_i}^{(u)}.
\end{equation}
For $W,J$ chosen for $B$, denote the corresponding superpropagator for output $\mathfrak b$ by $\varpi^B_{u\to v}$.

Let $r_{uv}$ count the occurrences of $v$ in the list at $u$. For fixed multiplicities, there are $k_u!/\prod_{v\ne u}r_{uv}!$ possible lists at $u$. By \S\ref{subsec:propagators-and-graph-integrals}, permuting the edges changes the wedge product of the edge forms and the graph operator by the same sign. Giving each choice of lists weight $1/\prod_{u=1}^n k_u!$ therefore yields the coefficient $\prod_{u=1}^n\prod_{v\ne u}1/r_{uv}!$ in~\eqref{eq:integrated-graph-operation}.

\begin{proposition}\label{prop:fourier-all}
For $n\ge1$, $m\ge0$, and homogeneous $F_i\in\widehat{\mathcal T}_{\mathrm{poly},\varepsilon}(W^\vee)$ and $a_j\in A$,
\begin{equation}\label{eq:fourier-fixed-row}
\begin{aligned}
&\bigl(p_A\mathcal U_n^\varepsilon
 ((\Psi_J^{-1})^{\widehat\otimes n}F_{[n]})\bigr)_m(a_{[m]})\\
&\quad=(-1)^{m|F_{[n]}|}
 \sum_\Gamma\frac1{\prod_{u=1}^n k_u!}
 \left(\int_{{\overline{C}}^+_{n,m}}
       \bigwedge_{e:u\to v}\omega^+(u,v)\right)
 \left.\Phi_\Gamma(F_{[n]}\otimes a_{[m]})\right|_{\xi_i=0,\ i\in I}.
\end{aligned}
\end{equation}
Each choice of the $n$ ordered lists occurs once, with the wedge factors in the edge order of $\Gamma$.
As a map to $\mathrm{Hom}_{\mathrm{cont}}(A^{\widehat\otimes m},A)[-m]$, the arity-$m$ component is continuous and has degree $(0,2-2n)$.
For $W,J$ as in the row for $B$ in \S\ref{subsec:fourier-transform} and homogeneous $b_j\in B$, $\bigl(p_B\mathcal U_n^\varepsilon((\Psi_J^{-1})^{\widehat\otimes n}F_{[n]})\bigr)_m(b_{[m]})$ is given by \eqref{eq:fourier-fixed-row} with $b_{[m]}$ in place of $a_{[m]}$.
\end{proposition}
\begin{proof}[Proof for $p_A$]
Conjugating the operator factors of the superpropagators by $\Psi_J^{\widehat\otimes(n+m)}$, we obtain from \eqref{eq:output-block-propagators-ab} and \eqref{eq:fourier-edge-direction}
$$
 \varpi_{u\to v}^{\mathfrak a}\longmapsto
 \omega^+(u,v)\otimes\sum_{i\in J}\partial_{y_i}^{(v)}\circ\partial_{\xi_i}^{(u)}
 +\omega^-(u,v)\otimes\sum_{i\notin J}\partial_{y_i}^{(u)}\circ\partial_{\xi_i}^{(v)} .
$$
Since $\omega^-(v,u)=\omega^+(u,v)$, summing over both directions gives $\varpi^A_{u\to v}+\varpi^A_{v\to
u}$ when both vertices are of Type~I. If $u$ is of Type~I and $v$ of Type~II, only $\varpi^A_{u\to v}$
remains, since $\partial_{\xi_i}^{(v)}$ vanishes on $A$.

For two distinct Type~I vertices $u,v$ joined by $N$ edges, the commutativity of the superpropagators (\S\ref{subsec:propagators-and-graph-integrals}) yields
\begin{equation}\label{eq:fourier-regrouping}
\begin{aligned}
\sum_{r+s=N}
\frac{(\varpi_{u\to v}^{\mathfrak a})^r(\varpi_{v\to u}^{\mathfrak a})^s}{r!\,s!}
&=\frac{(\varpi_{u\to v}^{\mathfrak a}+\varpi_{v\to u}^{\mathfrak a})^N}{N!}\\
&\longmapsto
\frac{(\varpi^A_{u\to v}+\varpi^A_{v\to u})^N}{N!}
=\sum_{p+q=N}\frac{(\varpi^A_{u\to v})^p(\varpi^A_{v\to u})^q}{p!\,q!}.
\end{aligned}
\end{equation}
For a Type~I vertex $u$ and a Type~II vertex $v$, the corresponding sum under conjugation is $(\varpi^A_{u\to v})^N/N!$, which vanishes for $N\ge2$. Loops have zero edge forms by \S\ref{subsec:propagators-and-graph-integrals}, and the operators associated to edges between two Type~II vertices vanish by~\eqref{eq:four-block-incidence}.

Taking products over unordered pairs and summing over multiplicities gives the coefficients of the ordered lists calculated above. In \eqref{eq:unsuspended-taylor-components}, projection now evaluates at $\xi_i=0$ by \S\ref{subsec:fourier-transform}, and the sign is unchanged because $\Psi_J$ preserves cohomological degree. The continuity and degree follow from \S\ref{subsec:taylor-morphism}.

For $B$, the same argument applies with $J=I_{++}\sqcup I_{-+}$ and $\iota_{\mathfrak b}^*\omega^{\sigma_1\sigma_2}=\omega^{\sigma_2}$.
\end{proof}

\subsection{The first unsuspended Taylor component and Hochschild cohomology}\label{subsec:first-component}

Take $W$ and $J$ as in the row for $A$ in \S\ref{subsec:fourier-transform}. For homogeneous $\lambda\in W^\vee$, let $\partial_\lambda$ be the continuous left derivation of $A$ of degree $\deg\lambda$ determined by $\partial_\lambda(w)=\lambda(w)$ for $w\in W$. In particular, $\partial_{s\xi_i}=\left.\partial_{y_i}\right|_A$.

The Hochschild--Kostant--Rosenberg formula determines the maps
$$
\mathrm{HKR}_{A,r}^\varepsilon: A\widehat\otimes S_{\widehat\varepsilon}^r(W^\vee[-1])
\longrightarrow
\mathrm{Hom}_{\mathrm{cont}}(A^{\widehat\otimes r},A)[-r].
$$
In arity zero, $\mathrm{HKR}_{A,0}^\varepsilon(a)=a$. For $r\ge1$ and homogeneous $a,f_1,\ldots,f_r\in A$ and $\lambda_1,\ldots,\lambda_r\in W^\vee$,
\begin{equation}\label{eq:hkr}
\mathrm{HKR}_{A,r}^\varepsilon
 \bigl(a\,\underline{\lambda}_{[r]}^\odot\bigr)(f_{[r]})
=
 \frac1{r!}\sum_{\sigma\in\mathfrak S_r}
 \epsilon_{\mathrm{HKR}}(\sigma;\lambda_{[r]})\,
 a\,\mu_A^{(r)}
 \bigl((\partial_{\lambda_{\sigma(1)}}\otimes\cdots\otimes
        \partial_{\lambda_{\sigma(r)}})(f_{[r]})\bigr),
\end{equation}
where $\mu_A^{(r)}$ denotes $r$-fold multiplication in $A$ and
\begin{equation}\label{eq:hkr-coefficient}
\epsilon_{\mathrm{HKR}}(\sigma;\lambda_{[r]})
=
(-1)^{\sum_{j=1}^r j|\lambda_j|}
\mathrm{sgn}(\sigma)
\epsilon_\beta(\sigma;\lambda_{[r]}).
\end{equation}
Under the identification $W^\vee[-1]\cong(W[1])^\vee$ in \eqref{eq:shifted-dual-pairing}, Appendix~\ref{app:first-component-stars} relates~\eqref{eq:hkr-coefficient} to the symmetrization of $\underline\lambda_{[r]}^\odot$ in \S\ref{subsec:pairing-symmetric-powers}.

\begin{proposition}\label{prop:projected-hkr}
The HKR formula extends to a continuous morphism of differential $\widehat G$-graded modules of degree $(0,0)$,
$$
\mathrm{HKR}_A^\varepsilon:
\bigl(\widehat{\mathcal T}_{\mathrm{poly},\varepsilon}(W^\vee),0\bigr)
\longrightarrow\mathcal C^\bullet(A,A).
$$
For $F\in A\widehat\otimes S_{\widehat\varepsilon}^r(W^\vee[-1])$,
\begin{equation}\label{eq:projected-hkr}
\bigl(p_A\mathcal U_1^\varepsilon\Psi_J^{-1}(F)\bigr)_m
=
\begin{cases}
(-1)^r\mathrm{HKR}_{A,r}^\varepsilon(F),&m=r,\\
0,&m\ne r.
\end{cases}
\end{equation}
With $W$ and $J$ chosen for $B$ as in \S\ref{subsec:fourier-transform}, the same identity holds for $p_B\mathcal U_1^\varepsilon\Psi_J^{-1}$ and $\mathrm{HKR}_{B,r}^\varepsilon$ on $B\widehat\otimes S_{\widehat\varepsilon}^r(W^\vee[-1])$. For the description of the first component by Fourier transform and HKR in relative formality, see \cite[Theorem~4.8]{CFRelative}.
\end{proposition}

\begin{proof}
In \eqref{eq:fourier-fixed-row} with $n=1$, projection onto polyvector degree zero leaves only $m=r$: the edge operators lower the degree by $m$ and vanish for $m>r$. The empty graph has value $F$ for $r=0$. For $r>0$, the surviving graph is the star with one edge $z\to t_j$ for each $j\in[r]$. The coefficients
of the $r!$ ordered lists sum to one before integration.

On the section $(\mathrm i;t_1,\ldots,t_r)$ of $C^+_{1,r}$, with $t_1<t_2<\cdots<t_r$, let $\alpha_j=\arg(\mathrm i-t_j)$. The orientation is $dt_1\wedge\cdots\wedge dt_r$ and $\omega^+(\mathrm i,t_j)=d\alpha_j/\pi$. Thus
\begin{equation}\label{eq:star-integral}
\int_{\overline C^+_{1,r}}\bigwedge_{j=1}^r\omega^+(\mathrm i,t_j)
=
\frac1{\pi^r}\int_{0<\alpha_1<\cdots<\alpha_r<\pi}
d\alpha_1\cdots d\alpha_r
=\frac1{r!}.
\end{equation}
Take $F=a\,\underline\lambda_{[r]}^\odot$ with $a\in A$ homogeneous and $\lambda_j=s\xi_{i_j}$. For $m=r$, consider the term indexed by $\sigma\in\mathfrak S_r$ in the Leibniz expansion of the star graph. By Appendix~\ref{app:first-component-stars} and the star integral \eqref{eq:star-integral}, its coefficient is $(-1)^r\allowbreak\epsilon_{\mathrm{HKR}}(\sigma;\lambda_{[r]})/r!$. This proves \eqref{eq:projected-hkr}. On the degreewise product over polyvector degrees, the map $(F_r)_r\mapsto p_A\mathcal U_1^\varepsilon\Psi_J^{-1}(((-1)^rF_r)_r)$ is continuous. By \eqref{eq:projected-hkr}, this map agrees with HKR on the dense direct sum.
\end{proof}

For the HKR quasi-isomorphism on graded supermanifolds, see~\cite[Lemma~A.2]{CFRelative}.

\begin{proposition}\label{prop:hkr}
The maps $\mathrm{HKR}_A^\varepsilon,\mathrm{HKR}_B^\varepsilon$ and $p_A\mathcal U_1^\varepsilon,p_B\mathcal U_1^\varepsilon$ are continuous quasi-isomorphisms of differential $\widehat G$-graded modules of degree $(0,0)$.
\end{proposition}

\begin{proof}
For $A=\widehat S_{\widehat\varepsilon}(W)$, write
$\mathcal B^e(A)=\mathcal B(A;A)$ for the bar complex with coefficients in
the regular bimodule $A$, and
$\mathcal K^e(A)=\mathcal K_{\mathbb C}(A;A)\subseteq\mathcal B^e(A)$
for its Koszul subcomplex. Since $A$ is commutative for
$\widehat\varepsilon$, its enveloping algebra is $A^e=A\widehat\otimes A$.
Move the last factor $A$ past the suspended factors by the braiding. For the Koszul subcomplex, use~\eqref{eq:symmetric-koszul-dual-coalgebra} to identify the invariant tensors with $S^r_{\widehat\varepsilon}(W[1])$. In resolution degree $r$ this gives the following isomorphisms of graded topological left $A^e$-modules.
$$
 \mathcal B_r^e(A)\cong A^e\widehat\otimes A[1]^{\widehat\otimes r},\qquad \mathcal K_r^e(A)\cong A^e\widehat\otimes S^r_{\widehat\varepsilon}(W[1]).
$$
By \S\ref{subsec:one-sided-bar-koszul}, $\mathcal B^e(A)$ resolves $A$.

Identify $\mathcal K^e(A)$ with the braided tensor product algebra $A^e\otimes S_{\widehat\varepsilon}(W[1])$. The differential is the derivation determined by $d|_{A^e}=0$ and $d(sw)=w\otimes1-1\otimes w$. Indeed, the internal
multiplication terms of \eqref{eq:left-bar-differential} vanish, and the
first and last terms use the $(1,r-1)$- and $(r-1,1)$-components of
deconcatenation for $r\ge1$, which correspond to unshuffle sums under
the symmetrization.
By \eqref{eq:additional-grading-tensor} and
\eqref{eq:degreewise-symmetric-completion}, completion in total tensor length
in each $\widehat G$-degree gives an isomorphism of graded topological algebras
$$
 \widehat S_A(A\otimes W)\xrightarrow{\sim}A^e,\qquad
 a\mapsto1\otimes a,\quad 1_A\otimes w\mapsto w\otimes1-1\otimes w.
$$
Under this isomorphism, multiplication $A^e\to A$ is the augmentation of $\widehat S_A(A\otimes W)$ sending $1_A\otimes W$ to zero. The map induced by $\bar w\mapsto s(w\otimes1-1\otimes w)$ on the free generators is an isomorphism of complexes of graded topological left $A^e$-modules $\mathcal K^e(A)\cong\mathcal K_A(A^e;A)$, by \eqref{eq:classical-koszul-bar-free-modules} in \S\ref{subsec:classical-koszul-complexes} and the formulas for the differentials. Hence $\mathcal K^e(A)$ resolves $A$ by Proposition~\ref{prop:classical-koszul-resolution}. By Proposition~\ref{prop:comparison-of-resolutions}\textup{(i)}, the inclusion
$\alpha_A:\mathcal K^e(A)\hookrightarrow\mathcal B^e(A)$, which lifts
$\mathrm{id}_A$, is a continuous graded left $A^e$-linear chain
homotopy equivalence.

To identify the map induced by HKR on cohomology, consider the composite
\begin{equation}\label{eq:hkr-composite}
\bigl(\widehat{\mathcal T}_{\mathrm{poly},\varepsilon}(W^\vee),0\bigr) \xrightarrow{\ \mathrm{HKR}_A^\varepsilon\ }
  \mathcal C^\bullet(A,A)
\xrightarrow{\ \sim\ }
  \mathrm{Hom}_{A^e,\mathrm{cont}}(\mathcal B^e(A),A)
 \xrightarrow{\ -\circ\alpha_A\ }
  \mathrm{Hom}_{A^e,\mathrm{cont}}(\mathcal K^e(A),A).
\end{equation}
The middle arrow sends a homogeneous cochain $f$ supported in arity $r$ to the
continuous graded left $A^e$-linear map
\begin{equation}\label{eq:hkr-cochain-extension}
\widetilde f
=\mu_A^{(3)}\circ
 \bigl(\mathrm{id}_A\widehat\otimes
       (f\circ(s^{-1})^{\otimes r})
       \widehat\otimes\mathrm{id}_A\bigr)
\end{equation}
on $\mathcal B_r^e(A)$, with $\widetilde f=0$ on all other resolution
degrees. By \eqref{eq:free-module-restriction} and the suspension identities of
\S\ref{subsec:degrees-and-shifts}, the inverse in arity $r$ is given by
$f(a_{[r]})=(-1)^{\binom r2}\widetilde f(1_A\otimes s^{\otimes r}(a_{[r]})\otimes1_A)$
for $a_i\in A$, and both maps are continuous in each degree. On the generators
$1_A\otimes A[1]^{\widehat\otimes(r+1)}\otimes1_A$, the two insertions of
$f$ into the multiplication in $\partial_A f=-[d_2^A,f]_{\mathrm{Ger},\varepsilon}$
correspond to the first and last terms of \eqref{eq:left-bar-differential};
the insertions of the multiplication into $f$ correspond to the internal
terms. Using \eqref{eq:gerstenhaber-coderivation-commutator} and
\eqref{eq:ordered-inverse-shifts} gives
$\widetilde{\partial_A f}=(-1)^{|f|+1}\widetilde f\circ d_{\mathcal B^e(A)}$.
The middle arrow is thus an isomorphism of complexes. By \S\ref{subsec:comparison-of-resolutions}, precomposition with $\alpha_A$ is a continuous homotopy
equivalence. The differential on $\mathrm{Hom}_{A^e,\mathrm{cont}}(\mathcal K^e(A),A)$ vanishes because
$w\otimes1-1\otimes w$ annihilates $A$.

Let $a\in A$, $\xi\in S_{\widehat\varepsilon}^r(W^\vee[-1])$, and set
$f=\mathrm{HKR}_{A,r}^\varepsilon(a\otimes\xi)$. For
$\xi=\underline\lambda_{[r]}^\odot$, the restriction of
$f\circ(s^{-1})^{\otimes r}$ to $W[1]^{\otimes r}$ is given by
$$
v\longmapsto
\frac{a}{r!}
\sum_{\sigma\in\mathfrak S_r}
(\beta_\sigma\underline\lambda_{[r]})(v)
$$
by~\eqref{eq:hkr} and Appendix~\ref{app:first-component-stars}.
The inclusion $\alpha_A$ is given on $S^r_{\widehat\varepsilon}(W[1])$
by the symmetrization \eqref{eq:symmetric-power-invariants}. Since its image
consists of invariant tensors under the braiding action of $\mathfrak S_r$,
\eqref{eq:hkr-permutation-pairing} gives
$$
(\widetilde f\circ\alpha_A)
(1_A\otimes u\otimes1_A)
=
a\langle\xi,u\rangle_r
$$
for $u\in S_{\widehat\varepsilon}^r(W[1])$.

By the perfect pairing \eqref{eq:hkr-permutation-pairing} and \eqref{eq:free-module-restriction},
the composite \eqref{eq:hkr-composite} restricts in polyvector degree $r$
to an isomorphism of graded topological spaces
$$
 A\widehat\otimes S_{\widehat\varepsilon}^r(W^\vee[-1])
 \xrightarrow{\sim}\mathrm{Hom}_{A^e,\mathrm{cont}}(\mathcal K_r^e(A),A).
$$
Taking products over $r$ in each $\widehat G$-degree shows that
\eqref{eq:hkr-composite} is an isomorphism of complexes. This proves that $\mathrm{HKR}_A^\varepsilon$
and $\mathrm{HKR}_B^\varepsilon$ are quasi-isomorphisms, with $W$
chosen for $A$ and $B$, respectively. Equation~\eqref{eq:projected-hkr}
and the Fourier isomorphisms $\Psi_J$ then imply that
$p_A\mathcal U_1^\varepsilon$ and $p_B\mathcal U_1^\varepsilon$ are
quasi-isomorphisms.
\end{proof}

\subsection{Two-brane formality}
\label{subsec:formality}
We now use the quasi-isomorphism $p_A\mathcal U_1^\varepsilon$
to prove the two-brane formality theorem.
\begin{theorem}[{Variant of \cite[Theorem~7.2]{CFFR} and \cite[Theorem~3.5]{CattaneoRossiTorossian}}]
\label{thm:A}
Let $X$ be a finite-dimensional $\widehat G$-graded vector space,
and let $U,V\subseteq X$ be graded subspaces.
Choose a decomposition $X=X_{++}\oplus X_{+-}\oplus X_{-+}\oplus X_{--}$
into $\widehat G$-graded subspaces with $U=X_{++}\oplus X_{+-}$ and
$V=X_{++}\oplus X_{-+}$, and an adapted ordered homogeneous basis, as in
\S\ref{subsec:two-brane-data}.
The underlying spaces of the algebras $A,B$ and the $A$--$B$ bimodule $K$ are
$$
\begin{gathered}
A =\widehat S_{\widehat\varepsilon}(U^\vee\oplus(X/U)[-1]), \qquad B =\widehat S_{\widehat\varepsilon}(V^\vee\oplus(X/V)[-1]),\\
K =\widehat S_{\widehat\varepsilon}\bigl((U\cap V)^\vee\oplus(X/(U+V))[-1]\bigr).
\end{gathered}
$$
The unsuspended Taylor components $(\mathcal U_n^\varepsilon)_{n\geq1}$ in~\eqref{eq:unsuspended-taylor-components} define a continuous $\Lambda\mathrm{Lie}_\infty$ quasi-isomorphism
$$
 \mathcal U^\varepsilon:
 {\widehat{\mathcal T}_{\mathrm{poly},\varepsilon}}(X)
 \rightsquigarrow {{\mathcal{C}}^\bullet(\mathrm{Cat}_\infty(A,B,K))},
$$
where the source and target carry the $\Lambda\mathrm{Lie}_\infty$ structures of~\eqref{eq:lambda-lie-infty-structure-components}.
\end{theorem}
\begin{proof}
Proposition~\ref{prop:taylor-morphism} shows that $\mathcal U^\varepsilon$
is a continuous $\Lambda\mathrm{Lie}_\infty$ morphism. Proposition~\ref{prop:hkr} shows that $p_A\mathcal U_1^\varepsilon$ is a quasi-isomorphism. Since $p_A$
is a quasi-isomorphism by Corollary~\ref{cor:hochschild-component-projections}, so is $\mathcal
U_1^\varepsilon$.
\end{proof}

\section{Koszul duality and deformation quantization}
\label{sec:formal-koszul}

We use the formality morphism $\mathcal U^\varepsilon$ of
Theorem~\ref{thm:A} to deform $A$, $B$, and the $A_\infty$
$A$--$B$ bimodule $K$ by Maurer--Cartan twisting.
When $U=X$, $V=0$, and $\pi_\hbar$ is a formal quadratic Poisson
bivector, the graded algebras $A_\hbar^\circ$ and $B_\hbar^\circ$
are Koszul algebras and are Koszul dual to each other (Theorem~\ref{thm:B}).

\subsection{Weights and Maurer--Cartan twisting}\label{subsec:maurer-cartan-twisting}

By \S\ref{subsec:polyvectors}, the weight-zero subspace of the homogeneous component of degree $d\in\widehat G$ is
$$
\left(\widehat{\mathcal T}_{\mathrm{poly},\varepsilon}(X)^d\right)^{\mathrm{wt}=0}
\cong
\prod_{r\ge0}
\left(S_{\widehat\varepsilon}^r(X^\vee)\cdot S_{\widehat\varepsilon}^r(X[-1])\right)^d.
$$

For graded subspaces $U,V\subseteq X$ as in Theorem~\ref{thm:A}, a Hochschild cochain $f\in\mathcal C^\bullet(\mathrm{Cat}_\infty(A,B,K))$
\emph{has weight $w\in\mathbb Z$} if, for every admissible profile
$(0,\boldsymbol{o})$ of arity $m$ and all $v_1,\ldots,v_m\in\mathbb Z$,
$$
 f_{\boldsymbol{o}}\bigl(
 E_{\mathfrak o_1}^{\mathrm{wt}=v_1}
 \widehat\otimes\cdots\widehat\otimes
 E_{\mathfrak o_m}^{\mathrm{wt}=v_m}\bigr)
 \subseteq E_{\mathfrak o_0}^{\mathrm{wt}=w+\sum_{j=1}^m v_j}.
$$
\begin{lemma}\label{lem:taylor-weight}
The cochain $\mu_\varepsilon$ has weight zero. For $n\ge1$ and
$F_1,\ldots,F_n\in\widehat{\mathcal T}_{\mathrm{poly},\varepsilon}(X)$
homogeneous in the $\widehat G$-grading and in weight, $\mathcal U_n^\varepsilon(F_{[n]})$ has weight $\sum_{i=1}^n\mathrm{wt}(F_i)$.

The Schouten and Gerstenhaber brackets add weights, so
$\partial_\mu=-[\mu_\varepsilon,-]_{\mathrm{Ger},\varepsilon}$ preserves weight.
On the weight-zero subspaces with the induced topologies, the restriction of $\mathcal U^\varepsilon$ is a continuous $\Lambda\mathrm{Lie}_\infty$ morphism
$$
 \left.\mathcal U^\varepsilon\right|_{\mathrm{wt}=0}\colon
 \widehat{\mathcal T}_{\mathrm{poly},\varepsilon}(X)^{\mathrm{wt}=0}
 \rightsquigarrow
 \mathcal C^\bullet(\mathrm{Cat}_\infty(A,B,K))^{\mathrm{wt}=0}.
$$
\end{lemma}

\begin{proof}
The maps in \S\S\ref{subsec:bimodule-structure} and~\ref{subsec:taylor-morphism} change polynomial degree
and polyvector degree by the same amount. 
Therefore they preserve the difference of the two degrees, which is the weight.
The Schouten bracket and Hochschild insertion formulas add weights, so the morphism identities restrict to weight zero.
\end{proof}

\begin{definition}\label{def:graded-quadratic-poisson}
A \emph{graded quadratic Poisson structure} on $X$ is a polyvector field $\pi\in\widehat{\mathcal T}_{\mathrm{poly},\varepsilon}(X)$ of degree $(0,2)$ such that $\{\pi,\pi\}_{\mathrm{Sch},\varepsilon}=0$ and every monomial occurring in $\pi$ with nonzero
coefficient has equal polynomial and polyvector degrees.
For the $\mathbb Z$-graded case, see \cite[\S1.2]{KhoroshkinMerkulov}.

A \emph{formal graded quadratic Poisson structure} on $X$ is a series
$$
 \pi_\hbar=\sum_{j\ge1}\hbar^j\pi_j
 \;\in\;
 \hbar\Bigl(
   \widehat{\mathcal T}_{\mathrm{poly},\varepsilon}(X)^{(0,2)}
 \Bigr)^{\mathrm{wt}=0}[[\hbar]]
$$
satisfying $\{\pi_\hbar,\pi_\hbar\}_{\mathrm{Sch},\varepsilon}=0$.
We call $\pi_\hbar$ a \emph{formal quadratic Poisson bivector} if every coefficient $\pi_j$ has polynomial degree $2$ and polyvector degree $2$.
\end{definition}

Extend the Taylor components $\mathcal U_r^\varepsilon$ of \S\ref{subsec:taylor-morphism} to formal power series by $\mathbb C[[\hbar]]$-multilinearity and $\hbar$-adic continuity. For a formal graded quadratic Poisson structure $\pi_\hbar$, we follow \cite[\S8]{CFFR} and define the twist
of $\mu_\varepsilon$ by $\pi_\hbar$ to be
\begin{equation}\label{eq:mc-structure}
\mu_{\varepsilon,\hbar}
=\mu_\varepsilon+\sum_{n\geq1}\frac{1}{n!}
\mathcal U_n^\varepsilon(\pi_\hbar^{\otimes n}).
\end{equation}
For $k\geq1$ and $F_1,\ldots,F_k\in\widehat{\mathcal T}_{\mathrm{poly},\varepsilon}(X)[[\hbar]]$, the $k$-th twisted Taylor component is
$$
\mathcal U_k^{\varepsilon,\pi_\hbar}(F_{[k]})
=\sum_{n\geq0}\frac{1}{n!}
\mathcal U_{n+k}^\varepsilon
(\pi_\hbar^{\otimes n}\otimes F_{[k]}).
$$

\begin{proposition}\label{prop:twist}
Let $\pi_\hbar$ be a formal graded quadratic Poisson structure. The series defining $\mu_{\varepsilon,\hbar}$ and $\mathcal U_k^{\varepsilon,\pi_\hbar}(F_{[k]})$ converge in the product topology over powers of $\hbar$ in each $\widehat G$-degree. The cochain $\mu_{\varepsilon,\hbar}$ has degree $(0,2)$ and defines an $A_\infty$ deformation of $\mu_\varepsilon$. For $k\geq1$, the map $\mathcal U_k^{\varepsilon,\pi_\hbar}$ is continuous and $\mathbb
C[[\hbar]]$-multilinear of degree $(0,2-2k)$. These maps are the Taylor components of a
$\Lambda\mathrm{Lie}_\infty$ morphism
$$
\mathcal U^{\varepsilon,\pi_\hbar}:
\bigl(\widehat{\mathcal T}_{\mathrm{poly},\varepsilon}(X)[[\hbar]],
      -\{\pi_\hbar,-\}_{\mathrm{Sch},\varepsilon}\bigr)
\rightsquigarrow
\bigl(\mathcal C^\bullet(\mathrm{Cat}_\infty(A,B,K))[[\hbar]],
      -[\mu_{\varepsilon,\hbar},-]_{\mathrm{Ger},\varepsilon}\bigr).
$$
\end{proposition}

\begin{proof}
The coefficient of $\hbar^N$ in either series is a finite sum of continuous multilinear maps ($n\le N$). This proves convergence and continuity in the coefficient topology. Since $\widehat\varepsilon((0,2),\deg F_i)=1$, the twisting formulas~\cite[Eqs.~(2.12), (2.14)--(2.15)]{DolgushevRogersEnhancement} apply coefficientwise to $\mathcal U^\varepsilon$ and the Maurer--Cartan element $\pi_\hbar$, giving the claimed structure and morphism.
\end{proof}

The identities of Remark \ref{rem:opposite-derived-actions} between the suspended Taylor components remain valid under the interchange

$$
(U,V,\pi_\hbar)\longmapsto(V,U,-\pi_\hbar).
$$

Indeed, by \eqref{eq:graph-brane-interchange} and the suspension convention of \S\ref{subsec:degrees-and-shifts}, the contribution from graphs with $n$ Type I vertices changes by $(-1)^{n+1}$, while replacing $\pi_\hbar$ by $-\pi_\hbar$ contributes $(-1)^n$. 
The proof of Proposition~\ref{prop:twist} and the interchange above apply to any Maurer--Cartan element $\pi_\hbar$ with vanishing constant term, without a weight restriction.

If $\pi_\hbar$ has weight zero, then so does $\mu_{\varepsilon,\hbar}$ by Lemma~\ref{lem:taylor-weight}. If, in addition, $U=X$ and $V=0$, the curvatures $d_0^{E,\hbar}(1)$ vanish for $E=A,B$, since they have degree $(0,2)$ and lie in the weight-zero component $\mathbb C[[\hbar]]$, concentrated in degree $(0,0)$ (cf.~\cite[\S4.2]{KhoroshkinMerkulov}).

\subsection{Algebras graded by Adams weight and an \texorpdfstring{$A_\infty$}{A-infinity} bimodule}
\label{subsec:quadratic-algebras-adams-weight}
Let $\pi_\hbar$ be a formal quadratic Poisson bivector, with $U=X,\ V=0$. Then $A=\widehat S_{\widehat\varepsilon}(X^\vee)$, $B=\widehat S_{\widehat\varepsilon}(X[-1])$, $K=\mathbb C$. Write $A_\hbar,B_\hbar$ for the $A_\infty$ algebras defined by $\mu_{\varepsilon,\hbar}$ on
$A[[\hbar]],B[[\hbar]]$, respectively, and $K_\hbar$ for the corresponding $A_\infty$ bimodule on
$K[[\hbar]]$. Denote its mixed operations by $d_{p,q}^{K,\hbar}$. The Adams weight components are
$$
 A_{(w)}=S_{\widehat\varepsilon}^w(X^\vee)=A^{\mathrm{wt}=w},
 \qquad
 B_{(w)}=S_{\widehat\varepsilon}^w(X[-1])=B^{\mathrm{wt}=-w}.
$$
For $E=A,B$, set $E_{\hbar,(w)}=E_{(w)}[[\hbar]]$ and $E_\hbar^\circ=\bigoplus_{w\ge0}E_{\hbar,(w)}$. Thus $\sum_{j\ge0}\hbar^j e_j\in E_\hbar^\circ$ precisely when all $e_j$ lie in a common finite direct sum of the $E_{(w)}$. The module $K_\hbar^\circ=K_\hbar=\mathbb C[[\hbar]]$ has weight zero.

By \S\S\ref{subsec:formal-power-series-and-tensors},~\ref{subsec:formal-continuous-hom}, the coefficients of $\mu_{\varepsilon,\hbar}$ define continuous $K_\hbar$-linear maps $(\mu_{\varepsilon,\hbar})_{\boldsymbol o}:\mathscr P_{0,\boldsymbol o}[[\hbar]]\to E_{\mathfrak o_0}[[\hbar]]$ on the relative completed tensor products. In the extended grading of \S\ref{subsec:polyvectors}, each coefficient of $\pi_\hbar$ has degree $(0,2,2,2)$. The degree of $(\mu_{\varepsilon,\hbar})_{\boldsymbol o}$ in arity $m$ is therefore $(0,2-m,2-m,2-m)$ by \S\S\ref{subsec:bimodule-structure},~\ref{subsec:taylor-morphism}.

\begin{lemma}\label{lem:binary-support}
For $E=A,B$, the unsuspended Taylor components satisfy $d_m^{E,\hbar}=0$ for $m\ne2$, and $d_2^{E,\hbar}$ is a continuous associative $\mathbb C[[\hbar]]$-bilinear product on $E_\hbar$ with unit $1_E$. The product preserves Adams weight and restricts to $E_\hbar^\circ$.
\end{lemma}

\begin{proof}
The polyvector degree is zero on $A_\hbar$ and the polynomial degree is zero on $B_\hbar$. Thus $d_m^{E,\hbar}$, of degree $(0,2-m,2-m,2-m)$, vanishes for $m\ne2$. The arity-three $A_\infty$ identity is then associativity of $d_2^{E,\hbar}$. By \eqref{eq:zero-type-i-products} and the vanishing on units of the positive-dimensional graph integrals in \S\ref{subsec:propagators-and-graph-integrals}, $d_2^{E,\hbar}(1_E,a)=a=d_2^{E,\hbar}(a,1_E)$. The degree $(0,0,0,0)$ of $d_2^{E,\hbar}$ implies $d_2^{E,\hbar}(E_{\hbar,(v)},E_{\hbar,(w)})\subseteq E_{\hbar,(v+w)}$.
\end{proof}

Projection onto $E_{\hbar,(0)}=K_\hbar1_E$ defines the continuous augmentation $\epsilon_{E,\hbar}:E_\hbar\to K_\hbar$ by Lemma~\ref{lem:binary-support}. 

\begin{lemma}\label{lem:formal-augmentation}
The unsuspended Taylor components $d_{p,q}^{K,\hbar}$, $p,q\geq 0$,
restrict to an $A_\infty$ $A_\hbar^\circ$--$B_\hbar^\circ$
bimodule structure on $K_\hbar^\circ$.
For $a_i\in A_{\hbar,(u_i)}$, $b_j\in B_{\hbar,(v_j)}$ and $k\in K_\hbar$,
\begin{equation}\label{eq:formal-bimodule-weight-support}
d_{p,q}^{K,\hbar}(a_{[p]};k;b_{[q]})=0
\qquad\text{unless}\qquad
\sum_{i=1}^{p}u_i=p+q-1=\sum_{j=1}^{q}v_j .
\end{equation}
For $a\in A_\hbar$, $b\in B_\hbar$ and $k\in K_\hbar$,
\begin{equation}\label{eq:formal-one-sided-augmentations}
\begin{gathered}
d_{1,0}^{K,\hbar}(a;k) =\epsilon_{A,\hbar}(a)k, \qquad d_{p,0}^{K,\hbar} =0\quad(p\ne1),\\
d_{0,1}^{K,\hbar}(k;b) =k\epsilon_{B,\hbar}(b), \qquad d_{0,q}^{K,\hbar} =0\quad(q\ne1).
\end{gathered}
\end{equation}
\end{lemma}

\begin{proof}
The first assertion follows from Lemma~\ref{lem:binary-support}. If the value of a mixed operation is nonzero, it has polynomial degree $\sum_i u_i+1-p-q$ and polyvector
degree $\sum_j v_j+1-p-q$. Both degrees must be zero because the value lies in $K_\hbar$. For $q=0$, only $p=1,u_1=0$ is possible. By continuity, $d_{1,0}^{K,\hbar}(a;k)=d_{1,0}^{K,\hbar}(\epsilon_{A,\hbar}(a)1_A;k)$. The contributions from positive-dimensional configuration spaces vanish at $1_A$, so $d_{1,0}^{K,\hbar}(1_A;k)=k$ by \eqref{eq:one-sided-augmentations}.
\end{proof}

\subsection{The derived actions on \texorpdfstring{$K_\hbar$}{K-hbar}}
\label{subsec:formal-keller}

\subsubsection{Keller's condition}\label{subsubsec:formal-keller-condition}

Take $(U,V)=(X,0)$ or $(0,X)$, and $\pi_\hbar\in\hbar\widehat{\mathcal T}_{\mathrm{poly},\varepsilon}(X)^{(0,2)}[[\hbar]]$ with $\{\pi_\hbar,\pi_\hbar\}_{\mathrm{Sch},\varepsilon}=0$. Write $A_\hbar=A[[\hbar]]$, $B_\hbar=B[[\hbar]]$ and $K_\hbar=K[[\hbar]]$ for the $A_\infty$ algebras and their $A_\infty$ bimodule defined by \eqref{eq:mc-structure}. 
Here $K=\mathbb C$.

For $E=A,B$ and $w\ge0$, put $E_{\hbar,(w)}=S^w_{\widehat\varepsilon}(W_E)[[\hbar]]$, with $W_A,W_B$ as in \S\ref{subsec:two-brane-data}. Denote by $\epsilon_{E,\hbar}:E_\hbar\to K_\hbar$ the projection onto $E_{\hbar,(0)}=K_\hbar1_E\cong K_\hbar$.

The spaces of endomorphism cochains of \S\ref{subsec:endomorphism-actions} over $K_\hbar$ admit isomorphisms of graded topological $K_\hbar$-modules
$$
\begin{gathered}
\mathrm{End}_{A_\hbar-}^{\infty}(K_\hbar)
\cong\mathrm{End}_{A-}^{\infty}(K)[[\hbar]],\quad
\mathrm{End}_{-B_\hbar}^{\infty}(K_\hbar)
\cong\mathrm{End}_{-B}^{\infty}(K)[[\hbar]]
\end{gathered}
$$
by \eqref{eq:completed-tensor-product-over-c-hbar} and \eqref{eq:formal-hom-coefficient-extraction}. The products given by composition of cochains are jointly continuous in each pair of $\widehat G$-degrees.

If $d_0^{B,\hbar}=0$, the restriction of $\widetilde d_{K_\hbar}$ to $\mathcal B(A_\hbar)\otimes K_\hbar[1]$ determines the differential on $\mathrm{End}_{A_\hbar-}^{\infty}(K_\hbar)$ by the negative graded commutator of \S\ref{subsec:endomorphism-actions}. If $d_0^{A,\hbar}=0$, the restriction of $\widetilde d_{K_\hbar}$ to $K_\hbar[1]\otimes\mathcal B(B_\hbar)$ determines the differential on $\mathrm{End}_{-B_\hbar}^{\infty}(K_\hbar)$ by the graded commutator of \S\ref{subsec:endomorphism-actions}. The differentials are continuous in each $\widehat G$-degree, since their components involve finitely many insertions in each arity and at each power of $\hbar$.

Write $\mathrm{End}_{A_\hbar-}^{\infty}(K_\hbar)_{\mathrm{norm}}$ for the cochains $f$ satisfying $f_r(a_{[r]};k)=0$ whenever some $a_i=1_A$, and $\mathrm{End}_{-B_\hbar}^{\infty}(K_\hbar)_{\mathrm{norm}}$ for the cochains $g$ satisfying $g_r(k;b_{[r]})=0$ whenever some $b_i=1_B$. We use the same subscript $\mathrm{norm}$ over $K$. Since the normalization conditions hold
coefficientwise, the preceding isomorphisms restrict to the normalized submodules.

For $E=A,B$ and $v\ge0$, put $E_{(v)}^\vee=\mathrm{Hom}_{\mathrm{cont}}(E_{(v)},K)$ and $E_{\hbar,(v)}^\vee=\mathrm{Hom}_{K_\hbar,\mathrm{cont}}(E_{\hbar,(v)},K_\hbar)\cong E_{(v)}^\vee[[\hbar]]$. There is an isomorphism of graded topological $K_\hbar$-modules
\begin{equation}\label{eq:normalized-cochain-weight-decomposition}
 \mathrm{End}_{A_\hbar-}^{\infty}(K_\hbar)_{\mathrm{norm}}
 \cong\bigoplus_{d\in\widehat G}\prod_{r\ge0}
 \left(\bigoplus_{w\ge r}(\overline{\mathcal B}_r(A^\circ)_{(w)})^\vee\right)^d[[\hbar]].
\end{equation}
The duals are over $K$ and the inner direct sums are discrete. For $f\in\mathrm{End}_{A-}^{\infty}(K)_{\mathrm{norm}}$, the functional on $\overline{\mathcal B}_r(A^\circ)_{(w)}$ is $c\mapsto(\mathrm{res}_A^{-1}f)(1_A\otimes c\otimes1_K)$ by \eqref{eq:left-handed-hom}. By \S\ref{subsec:koszul-algebras}, $\overline{\mathcal B}_r(A)$ is the completion of $\overline{\mathcal B}_r(A^\circ)$ with respect to Adams weight. The isomorphism follows from \eqref{eq:additional-grading-continuous-dual} in \S\ref{subsec:additional-grading-completion} and \eqref{eq:formal-hom-coefficient-extraction} in \S\ref{subsec:formal-continuous-hom}. For each cochain $f$ in \eqref{eq:normalized-cochain-weight-decomposition}, each $r\geq0$ and each $N\geq1$, the reduction of $f_r$ modulo $\hbar^N$ has finite support in Adams weight.

For $v\ge1$, identify $A_{\hbar,(v)}^\vee[-1]$ with the summand of \eqref{eq:normalized-cochain-weight-decomposition} for $r=1$ and $w=v$. For $v_1,\ldots,v_r\ge1$, composition of cochains as in~\eqref{eq:left-end-composition} identifies $A_{\hbar,(v_1)}^\vee[-1]\otimes_{K_\hbar}\cdots\otimes_{K_\hbar}A_{\hbar,(v_r)}^\vee[-1]$ with the summand $(A_{(v_1)}[1]\otimes\cdots\otimes A_{(v_r)}[1])^\vee[[\hbar]]$ in \eqref{eq:normalized-cochain-weight-decomposition} via
$$
 \varphi_1\otimes_{K_\hbar}\cdots\otimes_{K_\hbar}\varphi_r \longmapsto\varphi_1\circ\cdots\circ\varphi_r.
$$

\begin{proposition}\label{prop:formal-keller}
\begin{enumerate}
\item[\textup{(i)}] Suppose that
\begin{equation}\label{eq:formal-keller-one-sided-conditions}
 d_m^{B,\hbar}=0\quad(m\ne2),\qquad
 d_{1,0}^{K,\hbar}(a;k)=\epsilon_{A,\hbar}(a)k,\qquad d_{p,0}^{K,\hbar}=0\quad(p\ne1).
\end{equation}
Then $\mathrm{End}_{A_\hbar-}^{\infty}(K_\hbar)_{\mathrm{norm}}$ is a dg subalgebra with differential $\delta_{A,\hbar}$, and \eqref{eq:derived-right-action-components} defines the continuous $A_\infty$ morphism
$$
 R_{B,\hbar}:B_\hbar\rightsquigarrow
 \mathrm{End}_{A_\hbar-}^{\infty}(K_\hbar)_{\mathrm{norm}}^{\mathrm{op}_{\widehat\varepsilon}}.
$$
The following maps are quasi-isomorphisms of complexes:
\begin{equation}\label{eq:formal-keller-normalized-factorization}
 B_\hbar\xrightarrow{R_{B,\hbar,1}}
 \mathrm{End}_{A_\hbar-}^{\infty}(K_\hbar)_{\mathrm{norm}}^{\mathrm{op}_{\widehat\varepsilon}}
 \hookrightarrow\mathrm{End}_{A_\hbar-}^{\infty}(K_\hbar)^{\mathrm{op}_{\widehat\varepsilon}}.
\end{equation}
\item[\textup{(ii)}] Suppose that
$$
 d_m^{A,\hbar}=0\quad(m\ne2),\qquad
 d_{0,1}^{K,\hbar}(k;b)=k\epsilon_{B,\hbar}(b),\qquad d_{0,q}^{K,\hbar}=0\quad(q\ne1).
$$
Then $\mathrm{End}_{-B_\hbar}^{\infty}(K_\hbar)_{\mathrm{norm}}$ is a dg subalgebra with differential $\delta_{B,\hbar}$. The derived left action $L_{A,\hbar}:A_\hbar\rightsquigarrow\mathrm{End}_{-B_\hbar}^{\infty}(K_\hbar)_{\mathrm{norm}}$ is a continuous $A_\infty$ morphism, and the maps
$$
 A_\hbar\xrightarrow{L_{A,\hbar,1}}\mathrm{End}_{-B_\hbar}^{\infty}(K_\hbar)_{\mathrm{norm}}
 \hookrightarrow\mathrm{End}_{-B_\hbar}^{\infty}(K_\hbar)
$$
are quasi-isomorphisms of complexes.
\end{enumerate}
For the formal quadratic Poisson bivector of \S\ref{subsec:quadratic-algebras-adams-weight}, Lemmas~\ref{lem:binary-support} and~\ref{lem:formal-augmentation} verify the hypotheses of both parts. Hence $K_\hbar$ satisfies Keller's condition.
\end{proposition}

\begin{proof}
Assume the hypotheses of \textup{(i)}. Let $f,g$ be homogeneous normalized cochains. If $a_j=1_A$, then $(f\circ g)_n(a_{[n]};k)=0$ by \eqref{eq:left-end-composition}.

In \eqref{eq:left-end-cofree-operations}, each insertion of $d_m^{A,\hbar}$ with $m\ne2$ either vanishes or leaves $1_A$ among the arguments of $f$, by the vanishing on units established in \S\ref{subsec:propagators-and-graph-integrals}. Only the terms involving $d_2^{A,\hbar}$ or $d_{1,0}^{K,\hbar}$ that remove $a_j=1_A$ can therefore contribute. We have $d_2^{A,\hbar}(1_A,a)=a=d_2^{A,\hbar}(a,1_A)$ by \eqref{eq:zero-type-i-products} and the vanishing on units, while the module action is given by \eqref{eq:formal-keller-one-sided-conditions}. With the coefficients in \eqref{eq:left-end-differential}, we obtain
$$
 (d_{\mathrm{End}}f)_n(a_{[n]};k)=\bigl((-1)^{|f|+n-j+1}+(-1)^{|f|+n-j}\bigr)f_{n-1}(a_{[j-1]},a_{[j+1,n]};k)=0.
$$

By \eqref{eq:derived-right-action-components} and \S\ref{subsec:propagators-and-graph-integrals}, for $q\ge1$,
$$
 (R_{B,\hbar,q}(b_{[q]}))_p(a_{[p]};k)=0\qquad(a_i=1_A\text{ for some }i).
$$
Since $d_0^{B,\hbar}=0$, the proof of the $A_\infty$ identities in Appendix~\ref{app:cochain-currying} applies to $K_\hbar$. Continuity of the Taylor components follows from \S\ref{subsec:endomorphism-actions} and \eqref{eq:formal-hom-coefficient-extraction} in \S\ref{subsec:formal-continuous-hom}.

Modulo $\hbar$, the inclusion in \eqref{eq:formal-keller-normalized-factorization} identifies under $\mathrm{res}_A$ with precomposition by the normalization projection \eqref{eq:bar-normalization-projection}, by \eqref{eq:left-handed-hom}.
It is therefore a homotopy equivalence by \eqref{eq:bar-normalization-homotopy}.
The composite reduces to $R_{B,1}$, a quasi-isomorphism by Corollary~\ref{cor:keller-condition}.
Thus both arrows are quasi-isomorphisms modulo $\hbar$.

All three complexes are degreewise formal power series modules, with normalization imposed coefficientwise. Their $\hbar$-adic filtrations are therefore complete and separated in each degree, and the terms are $\hbar$-torsion-free.
Corollary~\ref{lem:hbar-lifting}\textup{(ii)} now gives \textup{(i)} (cf.~\cite[\S8.1]{CFFR}). Part (ii) follows from part (i) under the interchange $(U,V,\pi_\hbar)\mapsto(V,U,-\pi_\hbar)$ of \S\ref{subsec:maurer-cartan-twisting}.
\end{proof}

\subsubsection{Adams weights and the derived actions}\label{subsubsec:adams-weights-derived-right-action}

Return to a formal quadratic Poisson bivector $\pi_\hbar$. For $(U,V)=(0,X)$, Lemmas \ref{lem:binary-support} and \ref{lem:formal-augmentation} follow from the corresponding lemmas for $(U,V)=(X,0)$ by the interchange of \S\ref{subsec:maurer-cartan-twisting}. Equations~\eqref{eq:derived-left-action-components}, \eqref{eq:derived-right-action-components} and \eqref{eq:formal-bimodule-weight-support} show that both derived actions preserve Adams weight in every arity. We consider their first unsuspended Taylor components. By the interchange of \S\ref{subsec:maurer-cartan-twisting}, it suffices to treat $R_{B,\hbar,1}$ for both choices of $(U,V)$.
As in \S\ref{subsec:keller-condition}, the cochains in $\bigl(\mathrm{End}_{A_\hbar-}^{\infty}(K_\hbar)\bigr)_{(w)}$ have Adams weight $w$ and additional internal degree $-w$ as linear maps. For a cochain $f$, write $f_{(w)}$ for its component of Adams weight $w$. For $a_i\in A_{\hbar,(v_i)}$
and $k\in K_\hbar$, we have
\begin{equation}\label{eq:cochain-adams-weight-projection}
(f_{(w)})_r(a_{[r]};k)=
\begin{cases}f_r(a_{[r]};k),&\sum_i v_i=w,\\0,&\sum_i v_i\ne w.\end{cases}
\end{equation}
By \eqref{eq:additional-grading-relative-tensor} and \eqref{eq:finite-weight-tensor-powers}, the projection onto tensors of total Adams weight $w$ is continuous in each arity. Hence the projection $f\mapsto f_{(w)}$ is continuous by \eqref{eq:continuous-composition} and preserves normalization since $1_A$ has weight zero. By Lemma~\ref{lem:binary-support} and \eqref{eq:formal-one-sided-augmentations}, \eqref{eq:left-end-differential} gives $(d_{\mathrm{End}}f)_{(w)}=d_{\mathrm{End}}(f_{(w)})$.

Restriction to the free generators and desuspension as in \eqref{eq:keller-bar-Hom-restriction} induce an isomorphism of differential $\widehat G$-graded $K_\hbar$-modules preserving Adams weight:
$$
 \mathrm{res}_A:\mathrm{Hom}_{A_\hbar-,\mathrm{cont}}(\mathcal B_{K_\hbar}(A_\hbar;K_\hbar),K_\hbar)\xrightarrow{\sim}\mathrm{End}_{A_\hbar-}^{\infty}(K_\hbar).
$$
In each resolution degree, both $\mathrm{res}_A$ and its inverse are continuous by \eqref{eq:formal-free-module-restriction} in \S\ref{subsec:formal-continuous-hom}. With multiplication $d_2^{A,\hbar}$ and action $d_{1,0}^{K,\hbar}$, the computation in \S\ref{subsec:keller-condition} yields $\mathrm{res}_A d_{\mathrm{Hom}}=d_{\mathrm{End}}\mathrm{res}_A$.

For each $w\ge0$, the first arrow below is a quasi-isomorphism of differential $\widehat G$-graded
$K_\hbar$-modules and the second is an isomorphism. We take the dual over $K_\hbar$.
\begin{equation}\label{eq:formal-keller-weight-comparison}
 B_{\hbar,(w)}\xrightarrow{\left.R_{B,\hbar,1}\right|_w}\bigl(\mathrm{End}_{A_\hbar-}^{\infty}(K_\hbar)_{\mathrm{norm}}\bigr)_{(w)}\xrightarrow{\sim}(\overline{\mathcal B}(A_\hbar^\circ)_{(w)})^\vee.
\end{equation}
The isomorphism in \eqref{eq:formal-keller-weight-comparison} is the restriction of \eqref{eq:normalized-cochain-weight-decomposition} to Adams weight $w$, using \eqref{eq:normalized-bar-weight-components} in \S\ref{subsec:koszul-algebras} over $K_\hbar$. It commutes with the differentials by the identity for $\mathrm{res}_A$ above and the application of $\epsilon_{A,\hbar}$ to the first factor as in \S\ref{subsec:normalized-bar-coalgebra}.

By \eqref{eq:formal-bimodule-weight-support} and \eqref{eq:derived-right-action-components}, for $b\in B_{\hbar,(w)}$, $a_i\in A_{\hbar,(v_i)}$ and $k\in K_\hbar$ homogeneous in $\widehat G$-degree,
$$
 (R_{B,\hbar,1}(b))_r(a_{[r]};k)\ne0\quad\Longrightarrow\quad \sum_{i=1}^r v_i=r=w.
$$
For $b\in B_\hbar^\circ$, writing $b_{(w)}$ for its Adams weight-$w$ component, we obtain $(R_{B,\hbar,1}(b))_{(w)}=R_{B,\hbar,1}(b_{(w)})$. This identity extends to $B_\hbar$ by density and continuity. Since the weight projections commute with the differentials, the cones of the restrictions to weight $w$
in \eqref{eq:formal-keller-normalized-factorization} are direct summands, as complexes, of the
corresponding acyclic cones.

\subsection{Koszulity and Koszul resolutions}\label{subsec:deformed-koszulity}\label{subsec:bar-resolutions-tor-ext}

Let $\pi_\hbar$ be the formal quadratic Poisson bivector of \S\ref{subsec:quadratic-algebras-adams-weight}. For $E=A,B$ and $w\ge0$, the module $E_{\hbar,(w)}=E_{(w)}[[\hbar]]$ is finite free over $K_\hbar=\mathbb C[[\hbar]]$.

\begin{proposition}\label{prop:tor-diagonal}\label{prop:deformed-koszul-resolutions}
For $E=A,B$, the algebras $E_\hbar^\circ$ and $E_\hbar$ are Koszul with respect to Adams weight. Their Koszul complexes resolve the augmentation modules. In resolution degree $r$, the module of
generators $(E_\hbar^{\text{¡}})_{(r)}$ is finite free over $K_\hbar$ and concentrated in Adams weight
$r$.
\end{proposition}
\begin{proof}
Fix $E\in\{A,B\}$, $w\geq0$ and $d=(\alpha,q)\in\widehat G$.
Since the bar differential preserves $\deg c+(0,r)$ for homogeneous elements $c$ of resolution degree $r$, the components
\[
 C_{w,d}^{q-r}
 =
 \overline{\mathcal B}_r(E_\hbar^\circ)_{(w)}^{d-(0,r)}
\]
form a cochain complex.
By \eqref{eq:normalized-bar-weight-components}, this complex is bounded and its terms are finite free
$K_\hbar$-modules. Equations~\eqref{eq:zero-type-i-products} and \eqref{eq:mc-structure} identify its
reduction modulo $\hbar$ with the corresponding subcomplex of $\overline{\mathcal B}(E^\circ)_{(w)}$.
Since $E^\circ$ is Koszul by Corollary~\ref{cor:classical-koszul}, we have $H^{q-r}(C_{w,d}/\hbar C_{w,d})=0$ for $r\ne w$.
Corollary~\ref{lem:hbar-lifting}\textup{(i)} therefore gives $H^{q-r}(C_{w,d})=0$ for $r\ne w$.
Varying $d$, we obtain
 $H_r(\overline{\mathcal B}(E_\hbar^\circ)_{(w)})=0$
for $ r\ne w$.
Thus $E_\hbar^\circ$ is Koszul.

For the comparison with right modules, let $\sigma(i)=r+1-i$. Reversing the suspended factors gives the graded isomorphisms
$$
\beta_\sigma:\overline{\mathcal B}_r(B_\hbar^\circ)_{(w)}
\xrightarrow{\sim}\overline{\mathcal B}_r((B_\hbar^{\mathrm{op}_{\widehat\varepsilon}})^\circ)_{(w)}.
$$
The identity $d_{B_\hbar^{\mathrm{op}_{\widehat\varepsilon}}}^{2}\circ\beta_{B_\hbar[1],B_\hbar[1]}=-d_{B_\hbar}^{2}$ implies $\widetilde d_{B_\hbar^{\mathrm{op}_{\widehat\varepsilon}}}\beta_\sigma=-\beta_\sigma\widetilde d_{B_\hbar}$, where the reversals on the left and right act in resolution degrees $r$ and $r-1$, respectively. Thus $(B_\hbar^{\mathrm{op}_{\widehat\varepsilon}})^\circ$ is Koszul.

By \eqref{eq:koszul-dual-coalgebra} in \S\ref{subsec:koszul-dual-coalgebra}, $\beta_\sigma$ restricts for $r\ge0$ to an isomorphism of $\widehat G$-graded $K_\hbar$-modules
$$
 (B_\hbar^{\text{¡}})_{(r)}
 \xrightarrow{\;\sim\;}((B_\hbar^{\mathrm{op}_{\widehat\varepsilon}})^{\text{¡}})_{(r)},
$$
which is the identity on $K_\hbar$ for $r=0$.

For $E=A,B$, Koszulity of $E_\hbar^\circ$ implies Koszulity of $E_\hbar$ by \S\ref{subsec:koszul-algebras}. Since $K_\hbar$ is a principal ideal domain, $(E_\hbar^{\text{¡}})_{(r)}$ is finite free over $K_\hbar$, and the inclusion in $\overline{\mathcal B}_r(E_\hbar^\circ)_{(r)}$ admits a continuous graded $K_\hbar$-linear retraction by \S\ref{subsec:koszul-dual-coalgebra}. The ordinary and completed Koszul complexes therefore resolve the augmentation modules by \S\ref{subsec:adams-koszul-complexes}. For right modules, take the relative left Koszul complexes over the opposite algebras.
\end{proof}

Write $\iota_{A_\hbar,K_\hbar}$ for the inclusion $\mathcal K_{K_\hbar}(A_\hbar;K_\hbar)\subseteq\mathcal B_{K_\hbar}(A_\hbar;K_\hbar)$.

\subsection{Ordinary and completed Ext}\label{subsec:ordinary-completed-ext}

The Koszul resolution of \S\ref{subsec:deformed-koszulity}, with terms $\mathcal K_{K_\hbar,r}(A_\hbar;K_\hbar)[-r]$, is a projective resolution in the completed category of \S\ref{subsec:ext-categories}. Taking the direct sum of the Adams weight components in each resolution degree gives the projective resolution in the ordinary category. For projectivity, the images of a finite homogeneous $K_\hbar$-basis of $(A_\hbar^{\text{¡}})_{(r)}[-r]$ lift along epimorphisms in Adams weight $r$ and the corresponding $\widehat G$-degrees. The maps on the free generators extend by the module action, continuously in the completed category.

\subsubsection{Ext and continuous cochains}\label{subsec:continuous-cochains-and-completed-ext}\label{subsec:bar-resolutions-ext-fixed-weight}

The Koszul resolutions induce isomorphisms of $\widehat G$-graded $K_\hbar$-modules
\begin{equation}\label{eq:koszul-ext-decomposition}
\begin{gathered}
\mathrm{Ext}_{A_\hbar^\circ-}^{\bullet}(K_\hbar^\circ,K_\hbar^\circ)
\cong\bigoplus_{w\ge0}((A_\hbar^{\text{¡}})_{(w)})^\vee,\\
\mathrm{Ext}_{A_\hbar-}^{\bullet}(K_\hbar,K_\hbar)
\cong\mathrm{Hom}_{A_\hbar-,\mathrm{cont}}(\mathcal K_{K_\hbar}(A_\hbar;K_\hbar),K_\hbar)
\cong\bigoplus_{\gamma\in\widehat G}\prod_{w\ge0}
\bigl(((A_\hbar^{\text{¡}})_{(w)})^\vee\bigr)^\gamma.
\end{gathered}
\end{equation}
The duals are over $K_\hbar$. The Hom differentials vanish by \S\ref{subsec:adams-koszul-complexes}, since $\epsilon_{A,\hbar}(A_{\hbar,(1)})=0$. The generators $(A_\hbar^{\text{¡}})_{(r)}[-r]$ have Adams weight $r$, so only $r=w$ contributes to \eqref{eq:ext-totalizations}.

Under these isomorphisms, a homogeneous functional $\varphi\in(((A_\hbar^{\text{¡}})_{(w)})^\vee)^\gamma$ corresponds to the Ext class represented on the generators by
\begin{equation}\label{eq:bar-cochain-desuspension}
(-1)^{(|\gamma|-w)w}\varphi:
(A_\hbar^{\text{¡}})_{(w)}[-w]\longrightarrow\Sigma_w^{\gamma-(0,w)}K_\hbar.
\end{equation}
The completed Ext and the continuous Hom space carry the product of the $\hbar$-adic topologies over $w$ in each $\widehat G$-degree.

We define multiplication on $\mathrm{Hom}_{A_\hbar-,\mathrm{cont}}(\mathcal
K_{K_\hbar}(A_\hbar;K_\hbar),K_\hbar)$ by restricting the maps to the generators and taking their
convolution
$$
(\varphi*\psi)(c)=(\varphi\otimes_{K_\hbar}\psi)\Delta(c),
\qquad c\in A_\hbar^{\text{¡}}.
$$
For homogeneous $f\in\mathrm{End}_{A_\hbar-}^{\infty}(K_\hbar)$, write $\varphi_f(c)=(\mathrm{res}_A^{-1}f)(1_A\otimes_{K_\hbar}c)$.

\begin{proposition}\label{prop:koszul-derived-comparison}
\textup{(i)} The map
\begin{equation}\label{eq:koszul-end-restriction}
 \iota_{A_\hbar,K_\hbar}^*\mathrm{res}_A^{-1}\colon \mathrm{End}_{A_\hbar-}^{\infty}(K_\hbar)\longrightarrow \mathrm{Hom}_{A_\hbar-,\mathrm{cont}}(\mathcal K_{K_\hbar}(A_\hbar;K_\hbar),K_\hbar)
\end{equation}
is a continuous quasi-isomorphism of differential $\widehat G$-graded $K_\hbar$-algebras. It induces a homeomorphism on cohomology in each $\widehat G$-degree.

\textup{(ii)} The first unsuspended Taylor component $R_{B,\hbar,1}$ induces an isomorphism of $\widehat G$-graded $K_\hbar$-algebras
\[
 B_\hbar\xrightarrow{\sim}\mathrm{Hom}_{A_\hbar-,\mathrm{cont}}(\mathcal K_{K_\hbar}(A_\hbar;K_\hbar),K_\hbar)^{\mathrm{op}_{\widehat\varepsilon}},\qquad b\longmapsto\iota_{A_\hbar,K_\hbar}^*\mathrm{res}_A^{-1}\bigl(R_{B,\hbar,1}(b)\bigr).
\]
This isomorphism preserves Adams weight and is a homeomorphism in each $\widehat G$-degree.
\end{proposition}
\begin{proof}
\textup{(i)} By \S\S\ref{subsec:formal-power-series-and-tensors}--\ref{subsec:formal-continuous-hom}, we have
\[
 \mathcal B_{K_\hbar,r}(A_\hbar;K_\hbar)\cong A_\hbar\widehat\otimes A[1]^{\widehat\otimes r}
\]
as graded topological left $A_\hbar$-modules. The terms of the Koszul resolution are finite free over $A_\hbar$ by Proposition~\ref{prop:tor-diagonal}. Since $\iota_{A_\hbar,K_\hbar}$ lifts $\mathrm{id}_{K_\hbar}$, precomposition with $\iota_{A_\hbar,K_\hbar}$ is a continuous homotopy equivalence by \S\ref{subsec:comparison-of-resolutions}. By \S\ref{subsubsec:adams-weights-derived-right-action}, so is \eqref{eq:koszul-end-restriction}. Hence \eqref{eq:koszul-end-restriction} induces a homeomorphism on cohomology in each $\widehat G$-degree for the quotient topology.

For homogeneous $f,g\in\mathrm{End}_{A_\hbar-}^{\infty}(K_\hbar)$, substitution of \eqref{eq:left-end-composition} into \eqref{eq:left-handed-hom} at $a_0=1_A$ and $k=1_{K_\hbar}$ gives
\begin{equation}\label{eq:koszul-restriction-convolution}
 \varphi_{f\circ g}=(\varphi_f\otimes_{K_\hbar}\varphi_g)\Delta=\varphi_f*\varphi_g.
\end{equation}
Indeed, for $n=r+j$, the factor $(-1)^{j|\bar a_{[r]}|}$ from the inverse suspensions cancels the corresponding factor in $\epsilon^\circ$, leaving precisely the factor in the Koszul rule~\eqref{eq:tensor-product-of-maps}. The coproduct on $A_\hbar^{\text{¡}}$ is the restriction of \eqref{eq:bar-deconcatenation}.

\textup{(ii)} By \eqref{eq:formal-keller-normalized-factorization} and the arity-two identity for $R_{B,\hbar}$, the map $b\mapsto[R_{B,\hbar,1}(b)]$ gives an algebra isomorphism
\[
 B_\hbar\xrightarrow{\sim}H^\bullet\bigl(\mathrm{End}_{A_\hbar-}^{\infty}(K_\hbar)\bigr)^{\mathrm{op}_{\widehat\varepsilon}}.
\]
By \textup{(i)}, the isomorphism on cohomology induced by \eqref{eq:koszul-end-restriction} is also an isomorphism of the corresponding opposite algebras. Since the target of \eqref{eq:koszul-end-restriction} has zero differential, the composite is the map in \textup{(ii)}.

By \eqref{eq:cochain-adams-weight-projection}, $\varphi_f(c)=\varphi_{f_{(w)}}(c)$ for $c\in(A_\hbar^{\text{¡}})_{(w)}$. Since $R_{B,\hbar,1}$ commutes with the Adams weight projections by \S\ref{subsubsec:adams-weights-derived-right-action}, so does the map in \textup{(ii)}. Hence, for each $w\geq0$, it restricts to an isomorphism
\begin{equation}\label{eq:koszul-dual-weight-comparison}
 B_{\hbar,(w)}\xrightarrow{\sim}((A_\hbar^{\text{¡}})_{(w)})^\vee,\qquad b\longmapsto\left.\varphi_{R_{B,\hbar,1}(b)}\right|_{(A_\hbar^{\text{¡}})_{(w)}}.
\end{equation}
Both modules are finite free over $K_\hbar$ with their $\hbar$-adic topologies, so each of these isomorphisms is a homeomorphism. Taking the product over $w$ in each $\widehat G$-degree gives the desired homeomorphism by \eqref{eq:koszul-ext-decomposition}.
\end{proof}

\subsubsection{Multiplication on Ext}\label{subsubsec:composition-yoneda-product}
We next express the Yoneda product in terms of the coproduct on $A_\hbar^{\text{¡}}$.
\begin{lemma}\label{lem:completed-bar-ext}\label{lem:completed-ext-assembly}
Under the identifications in \eqref{eq:koszul-ext-decomposition}, convolution agrees with the Yoneda product on ordinary and completed Ext.
\end{lemma}
\begin{proof}
Let $f\in((A_\hbar^{\text{¡}})_{(i)})^\vee$ and $g\in((A_\hbar^{\text{¡}})_{(j)})^\vee$ be homogeneous.
For $n\ge j$, define $\widetilde g$ on the free generators of the Koszul complex
$\mathcal K_{K_\hbar}(A_\hbar;K_\hbar)$ by
$$
\widetilde g_n(1_A\otimes_{K_\hbar}c)
=1_A\otimes_{K_\hbar}\bigl((\mathrm{id}\otimes_{K_\hbar}g)\circ\Delta_{n-j,j}\bigr)(c),
\qquad c\in(A_\hbar^{\text{¡}})_{(n)}.
$$
For $n<j$ we take the zero map.
In each resolution degree the module of generators is finite free over $K_\hbar$ by Proposition~\ref{prop:tor-diagonal}.
Hence $\widetilde g$ extends uniquely to a continuous graded left $A_\hbar$-linear endomorphism of total degree $\deg g$ lowering both resolution degree and Adams weight by $j$.

By graded $A_\hbar$-linearity, it suffices to verify $d\widetilde g=(-1)^{|g|}\widetilde g\,d$ on the free generators.
On the Koszul complex of the augmentation module, only the first term of \eqref{eq:left-bar-differential} contributes to the differential (\S\ref{subsec:relative-koszul-complex}).
For $n>j$, interchanging this differential with evaluation by $g$ on the last $j$ factors contributes the sign $(-1)^{|g|}$ by coassociativity of deconcatenation and the tensor product rule \eqref{eq:tensor-product-of-maps}.
At $n=j$, the target differential and $\widetilde g_{j-1}$ both vanish.

Put $P_n=\mathcal K_{K_\hbar,n}(A_\hbar;K_\hbar)[-n]$ for $n\ge0$ and $P_n=0$ for $n<0$.
Then $\widetilde g_n:P_n\to P_{n-j}$ has degree $\deg g-(0,j)$, as in \eqref{eq:ext-totalizations}.
For the shift in resolution degree, put $(P\langle j\rangle_{\mathrm{res}})_n=P_{n-j}$ with differential $(-1)^jd_P$.
The cochain corresponding to $g$ lifts to the chain map
\begin{equation}\label{eq:koszul-yoneda-lift}
P_\bullet\longrightarrow\Sigma_j^{\deg g-(0,j)}(P_\bullet\langle j\rangle_{\mathrm{res}}),
\qquad x\longmapsto(-1)^{(|g|-j)n}\widetilde g_n(x)\quad(x\in P_n).
\end{equation}
By \eqref{eq:shifted-module-actions} and \eqref{eq:ext-module-shifts}, its components are $A_\hbar$-linear of degree zero and preserve Adams weight.
Consecutive factors in \eqref{eq:koszul-yoneda-lift} differ by $(-1)^{|g|-j}$, changing the commutation sign from $(-1)^{|g|}$ to $(-1)^j$.
In resolution degree $j$, composition with the shifted augmentation gives $(-1)^{(|g|-j)j}g$ on the free generators, as in \eqref{eq:bar-cochain-desuspension}.

For the Yoneda product, compose \eqref{eq:koszul-yoneda-lift} in degree $i+j$ with the $\Sigma_j^{\deg g-(0,j)}$-shift of \eqref{eq:bar-cochain-desuspension} for $f$.
For $c\in(A_\hbar^{\text{¡}})_{(i+j)}$, formulas \eqref{eq:tensor-product-of-maps} and \eqref{eq:totalized-yoneda} give
$$
(-1)^{(|f|-i)j+(|g|-j)(i+j)+(|f|-i)i}(f\otimes_{K_\hbar}g)\Delta_{i,j}(c)=(-1)^{(|f|+|g|-i-j)(i+j)}(f*g)(c).
$$
With $w=i+j$, this is precisely the representative of $f*g$ in \eqref{eq:bar-cochain-desuspension}.

The lifts restrict to the ordinary Koszul resolution.
Each summand in \eqref{eq:completed-yoneda-product} is $K_\hbar$-bilinear on finite free $K_\hbar$-modules, hence $\hbar$-adically continuous.
On completed Ext, multiplication is jointly continuous in each pair of $\widehat G$-degrees, since the sums over $i+j=w$ are finite.
\end{proof}

\begin{remark}\label{rem:right-bar-desuspension}
Reversing the tensor factors by the braiding in the left bar and Koszul resolutions of $K_\hbar$ over $B_\hbar^{\mathrm{op}_{\widehat\varepsilon}}$ yields the right resolutions over $B_\hbar$. The right bar complex $\mathcal B_{K_\hbar}(K_\hbar;B_\hbar)$ has terms

$$
\mathcal B_{K_\hbar,r}(K_\hbar;B_\hbar)
=(B_\hbar[1])^{\widehat\otimes_{K_\hbar}r}
\widehat\otimes_{K_\hbar}B_\hbar.
$$

Under the interchange $(U,V,\pi_\hbar)\mapsto(V,U,-\pi_\hbar)$, the conjugation of Remark~\ref{rem:opposite-derived-actions} and the formula \eqref{eq:left-handed-hom} for $\mathrm{res}_A^{-1}$ yield an isomorphism of differential $\widehat G$-graded $K_\hbar$-modules

$$
\mathrm{End}_{-B_\hbar}^{\infty}(K_\hbar)
\xrightarrow{\sim}
\mathrm{Hom}_{-B_\hbar,\mathrm{cont}}
(\mathcal B_{K_\hbar}(K_\hbar;B_\hbar),K_\hbar),
\qquad f\longmapsto\varphi_f.
$$
For $r\ge0$ and $f^r=sf_r(s^{-1})^{\otimes(r+1)}$, we have
\begin{equation}\label{eq:right-bar-desuspension}
\varphi_f(\bar b_{K_\hbar;[r]}\otimes_{K_\hbar}b_0)
=s^{-1}f^r(s1_{K_\hbar};\bar b_{[r]})
\epsilon_{B,\hbar}(b_0).
\end{equation}

For homogeneous $f,g\in\mathrm{End}_{-B_\hbar}^{\infty}(K_\hbar)$, the reversal of the suspended tensor factors in \S\ref{subsec:deformed-koszulity} exchanges the two factors of deconcatenation by the braiding. Thus, on $B_\hbar^{\text{¡}}$,

\begin{equation}\label{eq:right-koszul-convolution}
\varphi_{f\circ g}(-\otimes1_B)
=\widehat\varepsilon(\deg f,\deg g)
\bigl(\varphi_g(-\otimes1_B)*\varphi_f(-\otimes1_B)\bigr).
\end{equation}

Since the equivalence of module categories in \S\ref{subsec:ext-categories} commutes with $\Sigma_w^{(\alpha,q)}$, we may apply Lemma~\ref{lem:completed-bar-ext} over the opposite algebras. Under the reversal of the suspended tensor factors in \S\ref{subsec:deformed-koszulity}, the Yoneda product on ordinary and completed Ext for right modules corresponds to the opposite product in the convolution algebra of functionals on $B_\hbar^{\text{¡}}$, as in \eqref{eq:right-koszul-convolution}. Applying Proposition~\ref{prop:koszul-derived-comparison} after the interchange of \S\ref{subsec:maurer-cartan-twisting} gives the continuous algebra isomorphism $A_\hbar\xrightarrow{\sim}\mathrm{Ext}_{-B_\hbar}^{\bullet}(K_\hbar,K_\hbar)$ induced by $L_{A,\hbar,1}$.
\end{remark}

\subsection{Derived actions and Koszul duality}
\label{subsec:derived-koszul}
We can now use the derived actions to prove Koszul duality
both before and after completion.
\begin{theorem}[{Variant of \cite[Theorem~8.6]{CFFR}}]
\label{thm:B}
Let $\pi_\hbar$ be the formal quadratic Poisson bivector of \S\ref{subsec:quadratic-algebras-adams-weight}, with $U=X$ and $V=0$. The algebras $A_\hbar^\circ$ and $B_\hbar^\circ$ are Koszul with respect to Adams weight.

The first unsuspended Taylor components $L_{A,\hbar,1}$ and $R_{B,\hbar,1}$ induce the following isomorphisms of $\widehat G$-graded $K_\hbar$-algebras preserving Adams weight:
\begin{enumerate}
\item[\textup{(i)}] by restriction to $A_\hbar^\circ$ and $B_\hbar^\circ$, respectively,
\begin{equation}\label{eq:ordinary-ext}
 A_\hbar^\circ\xrightarrow{\ \sim\ }
  \mathrm{Ext}^{\bullet}_{-B_\hbar^\circ}
  (K_\hbar^\circ,K_\hbar^\circ),
  \qquad B_\hbar^\circ\xrightarrow{\ \sim\ }
  \mathrm{Ext}^{\bullet}_{A_\hbar^\circ-}
  (K_\hbar^\circ,K_\hbar^\circ)^{\mathrm{op}_{\widehat\varepsilon}};
\end{equation}
\item[\textup{(ii)}] by completion with respect to Adams weight in each $\widehat G$-degree,
\begin{equation}\label{eq:complete-ext}
 A_\hbar\xrightarrow{\ \sim\ }
  \mathrm{Ext}^{\bullet}_{-B_\hbar}(K_\hbar,K_\hbar),
  \qquad B_\hbar\xrightarrow{\ \sim\ }
  \mathrm{Ext}^{\bullet}_{A_\hbar-}(K_\hbar,K_\hbar)^{\mathrm{op}_{\widehat\varepsilon}}.
\end{equation}
\end{enumerate}
The isomorphisms in \textup{(ii)} are homeomorphisms in each $\widehat G$-degree for the product topologies over Adams weights.
\end{theorem}

\begin{proof}
Koszulity follows from Proposition~\ref{prop:tor-diagonal}. We first prove \textup{(ii)}. Proposition~\ref{prop:koszul-derived-comparison} and
Lemma~\ref{lem:completed-bar-ext} give the isomorphism in \eqref{eq:complete-ext} induced by
$R_{B,\hbar,1}$. Remark~\ref{rem:right-bar-desuspension} gives the isomorphism induced by
$L_{A,\hbar,1}$. The units $1_A$ and $1_B$ correspond to the augmentation classes $[\epsilon_{B,\hbar}]$ and $[\epsilon_{A,\hbar}]$, respectively. Since these isomorphisms preserve Adams weight, taking direct sums over $w$ in \eqref{eq:complete-ext} yields \eqref{eq:ordinary-ext}.
\end{proof}

\section{Generators and relations}
\label{sec:quadratic-presentations}

For $U=X$ and $V=0$, the derived actions $R_{B,\hbar}$ and $L_{A,\hbar}$ lead to presentations by generators and relations under the polynomial hypotheses below. The construction follows the cobar method of Calaque--Felder--Rossi~\cite[Lemma~2.5 and Theorem~2.7]{CFR}. In the formal quadratic case, these presentations are quadratic for both the ordinary and completed algebras.

\subsection{Presentations for polynomial Poisson bivectors}
\label{subsec:polynomial-poisson-presentations}

Let $\pi_\hbar=\sum_{j\ge1}\hbar^j\pi_j$ and $A_\hbar,B_\hbar,K_\hbar$ be as in \S\ref{subsubsec:formal-keller-condition}. For every $j\ge1$, suppose that

$$
\pi_j\in
\begin{cases}
S_{\widehat\varepsilon}^2(X^\vee)\cdot S_{\widehat\varepsilon}(X[-1]),
& (U,V)=(X,0),\\
S_{\widehat\varepsilon}(X^\vee)\cdot S_{\widehat\varepsilon}^2(X[-1]),
& (U,V)=(0,X).
\end{cases}
$$

For $(U,V)=(X,0)$, this condition is equivalent to $\Psi_\varnothing(\pi_j)$ being a polynomial bivector, where $\Psi_\varnothing$ is the Fourier transform of \S\ref{subsec:fourier-transform} for $W=X[-1]$.
Consider the polynomial degree when $(U,V)=(X,0)$ and the polyvector degree when $(U,V)=(0,X)$. In either
case, the chosen degree agrees with Adams weight on $A_\hbar$ and vanishes on $B_\hbar$. The degree formula following \eqref{eq:unsuspended-taylor-components} in \S\ref{subsec:taylor-morphism} yields $d_m^{B,\hbar}=0$ for $m\ne2$ and
\begin{equation}\label{eq:polynomial-a-operation-weight}
 d_m^{A,\hbar}(A_{\hbar,(v_1)},\ldots,A_{\hbar,(v_m)})
 \subseteq A_{\hbar,(\sum_i v_i+2-m)}\qquad(m\ge0).
\end{equation}
For $a_i\in A_{\hbar,(u_i)}$, $k\in K_\hbar$ and $b_j\in B_\hbar$,
$$
 d_{p,q}^{K,\hbar}(a_{[p]};k;b_{[q]})=0
 \qquad\text{unless}\qquad \sum_i u_i=p+q-1.
$$
For $q=0$, this condition excludes $p=0$, forces $u_1=0$ for $p=1$ and requires a weight-zero input for $p\ge2$. Since $A_{\hbar,(0)}=K_\hbar1_A$ and $d_{1,0}^{K,\hbar}(1_A;k)=k$, the vanishing of positive-dimensional graph integrals on units in \S\ref{subsec:propagators-and-graph-integrals} gives \eqref{eq:formal-keller-one-sided-conditions} by continuity. Thus, by Proposition~\ref{prop:formal-keller}\textup{(i)}, $D=\mathrm{End}_{A_\hbar-}^{\infty}(K_\hbar)_{\mathrm{norm}}$ is a dg subalgebra with differential $\delta_{A,\hbar}$.

Write $D_j\subseteq D$ for the cochains supported in \emph{syzygy degree} $r-w=j$, where $r$ is the arity and $w$ the Adams weight. The projection $\mathrm{pr}_j$ onto $D_j$ is given by $(\mathrm{pr}_j f)_r=(f_{(r-j)})_r$ as in \eqref{eq:cochain-adams-weight-projection}, with $f_{(w)}=0$ for $w<0$. By \eqref{eq:normalized-cochain-weight-decomposition}, $D_j=0$ for $j>0$.

On inputs of positive Adams weight, $d_{1,0}^{K,\hbar}$ vanishes, so only insertions of $d_m^{A,\hbar}$ contribute to the differential in \eqref{eq:left-end-cofree-operations}. By \eqref{eq:polynomial-a-operation-weight}, these insertions change $(r,w)$ to $(r+m-1,w+m-2)$ and hence raise the syzygy degree by one. Arity-zero cochains are scalar multiples of the identity and have zero differential. Thus
\begin{equation}\label{eq:normalized-cochain-diagonal-differential}
 \left.\delta_{A,\hbar}\right|_{D_0}=0,\qquad \mathrm{pr}_0\delta_{A,\hbar}=\delta_{A,\hbar}\mathrm{pr}_{-1}.
\end{equation}

For a finite free $\widehat G$-graded $K_\hbar$-module $M$, its completed tensor algebra is
$$
 \widehat T_{K_\hbar}(M)
 =\bigoplus_{d\in\widehat G}\prod_{r\ge0}
 \bigl(M^{\otimes_{K_\hbar}r}\bigr)^d,
$$
with the product of the $\hbar$-adic topologies in each $\widehat G$-degree.
Taking $w=r$ in \eqref{eq:normalized-cochain-weight-decomposition}, composition of cochains as in \S\ref{subsubsec:formal-keller-condition} induces an isomorphism of graded topological $K_\hbar$-algebras
$$
 \widehat T_{K_\hbar}(A_{\hbar,(1)}^\vee[-1])\xrightarrow{\sim}D_0.
$$

For a homogeneous normalized cochain $\psi\in A_{\hbar,(2)}^\vee[-1]$ of arity one and $a_i\in A_{\hbar,(1)}$, \eqref{eq:left-end-cofree-operations} gives
\begin{equation}\label{eq:cobar-transposes}
 (\delta_{A,\hbar}\psi)_m(a_{[m]};1_K)
 =(-1)^{|\psi|+1}\psi\!\left(d_m^{A,\hbar}(a_{[m]})\right),
 \qquad m\ge0.
\end{equation}
For $m=0$, $(\delta_{A,\hbar}\psi)_0(1_K)=(-1)^{|\psi|+1}\psi(d_0^{A,\hbar}(1))$.

\begin{proposition}\label{prop:polynomial-poisson-presentation}
The first unsuspended Taylor component $R_{B,\hbar,1}$ induces an isomorphism of $\widehat G$-graded $K_\hbar$-algebras
\begin{equation}\label{eq:polynomial-b-presentation}
 B_\hbar\xrightarrow{\;\sim\;}
 \left(
 \frac{\widehat T_{K_\hbar}(A_{\hbar,(1)}^\vee[-1])}
 {\overline{\langle\delta_{A,\hbar}(A_{\hbar,(2)}^\vee[-1])\rangle}}
 \right)^{\mathrm{op}_{\widehat\varepsilon}},
 \qquad b\longmapsto[R_{B,\hbar,1}(b)],
\end{equation}
where the closure is taken in each $\widehat G$-degree of $\widehat T_{K_\hbar}(A_{\hbar,(1)}^\vee[-1])$.
\end{proposition}
\begin{proof}
By Proposition~\ref{prop:formal-keller}\textup{(i)} and the arity-two identity for $R_{B,\hbar}$, the map $b\mapsto[R_{B,\hbar,1}(b)]$ induces an algebra isomorphism
$$
 B_\hbar\xrightarrow{\sim}H^\bullet(D)^{\mathrm{op}_{\widehat\varepsilon}}.
$$
By \eqref{eq:derived-right-action-components} and the weight condition on $d_{p,q}^{K,\hbar}$ with $q=1$, the arity-$r$ component of $R_{B,\hbar,1}(b)$ is supported in weight $r$. Thus the natural algebra map $D_0\to H^\bullet(D)$ is surjective, and by \eqref{eq:normalized-cochain-diagonal-differential} its kernel is
$$
 D_0\cap\mathrm{im}\,\delta_{A,\hbar}
 =\mathrm{pr}_0\delta_{A,\hbar}(D)
 =\delta_{A,\hbar}(D_{-1}).
$$

For $w=r+1$, exactly one of the weights in \eqref{eq:normalized-bar-weight-components} is two and all the others are one. By \eqref{eq:normalized-cochain-weight-decomposition} and composition of cochains, the elements $u\psi v$ with $u,v\in D_0$ and $\psi\in A_{\hbar,(2)}^\vee[-1]$ span a dense submodule of $D_{-1}$. As in~\cite[Theorem~2.7]{CFR}, the Leibniz rule gives
$$
 \delta_{A,\hbar}(u\psi v)=(-1)^{|u|}u\,\delta_{A,\hbar}(\psi)\,v
$$
for homogeneous $u,\psi,v$. In each $\widehat G$-degree, $D_{-1}$ is a product of finite free $K_\hbar$-modules, hence linearly compact. Its image is closed by continuity of $\delta_{A,\hbar}$. Thus by density,
$$
 \delta_{A,\hbar}(D_{-1})
 =\overline{\langle\delta_{A,\hbar}(A_{\hbar,(2)}^\vee[-1])\rangle}.
$$
The claim follows upon identifying $D_0$ with $\widehat T_{K_\hbar}(A_{\hbar,(1)}^\vee[-1])$.
\end{proof}

Suppose now that $(U,V)=(X,0)$ and that $\pi_j\in S_{\widehat\varepsilon}(X^\vee)\cdot S_{\widehat\varepsilon}^2(X[-1])$ for every $j\ge1$. Apply \eqref{eq:polynomial-b-presentation} to $(V,U,-\pi_\hbar)$ and take opposite algebras on both sides. Remark~\ref{rem:opposite-derived-actions}, applied to the deformed actions as in \S\ref{subsec:maurer-cartan-twisting}, then gives

\begin{equation}\label{eq:polynomial-a-presentation}
A_\hbar\xrightarrow{\sim}
\frac{\widehat T_{K_\hbar}(B_{\hbar,(1)}^\vee[-1])}
{\overline{\langle\delta_{B,\hbar}
(B_{\hbar,(2)}^\vee[-1])\rangle}},
\qquad a\longmapsto[L_{A,\hbar,1}(a)],
\end{equation}

where $\delta_{B,\hbar}$ is the differential on $\mathrm{End}_{-B_\hbar}^{\infty}(K_\hbar)_{\mathrm{norm}}$ of Proposition \ref{prop:formal-keller}(ii).

\subsection{Quadratic presentations}
\label{subsec:quadratic-cobar-presentations}

Suppose now that $\pi_\hbar$ is a formal quadratic Poisson bivector as in \S\ref{subsec:quadratic-algebras-adams-weight}.
\phantomsection\label{par:cobar-bar-comparison-b}
Let $E=A$ or $B$, and let $\phi_1,\phi_2\in E_{\hbar,(1)}^\vee[-1]$. Using the composition of cochains
from \S\ref{subsubsec:formal-keller-condition} and Remark~\ref{rem:right-bar-desuspension}, we identify
$\phi_1\otimes_{K_\hbar}\phi_2$ with the normalized cochain $\phi_1\circ\phi_2$. For $E=B$, $\phi_2$ acts on the first argument.

By Lemma \ref{lem:binary-support}, $d_m^{E,\hbar}=0$ for $m\ne2$. Applying \eqref{eq:cobar-transposes} for $E=A$ and using the interchange of \S\ref{subsec:maurer-cartan-twisting} for $E=B$, we have
$$
\delta_{E,\hbar}(E_{\hbar,(2)}^\vee[-1])
\subseteq
(E_{\hbar,(1)}^\vee[-1])^{\otimes_{K_\hbar}2},
\qquad E=A,B,
$$
(cf.~\cite[Proposition~2.4 and Lemma~2.5]{CFR}).

The isomorphisms in \eqref{eq:polynomial-a-presentation} and \eqref{eq:polynomial-b-presentation} preserve Adams weight by \S\ref{subsubsec:adams-weights-derived-right-action}. Their restrictions to weight one are isomorphisms of $\widehat G$-graded $K_\hbar$-modules
\begin{equation}\label{eq:cobar-weight-one-actions}
\begingroup
\setlength{\arraycolsep}{3pt}
\resizebox{0.9\linewidth}{!}{$\displaystyle
\begin{array}{rcl@{\quad}rcl}
\left.L_{A,\hbar,1}\right|_1\colon A_{\hbar,(1)}
& \xrightarrow{\sim} & B_{\hbar,(1)}^\vee[-1]
&
\left.R_{B,\hbar,1}\right|_1\colon B_{\hbar,(1)}
& \xrightarrow{\sim} & A_{\hbar,(1)}^\vee[-1]
\\
a
& \longmapsto &
[b\longmapsto(L_{A,\hbar,1}(a))_1(1_K;b)]
&
b
& \longmapsto &
[a\longmapsto(R_{B,\hbar,1}(b))_1(a;1_K)].
\end{array}
$}
\endgroup
\end{equation}
For $E=A,B$, let $R_{E,\hbar}^{(2)}$ be the kernel of the multiplication
$$
 d_2^{E,\hbar}:E_{\hbar,(1)}^{\otimes_{K_\hbar}2}\longrightarrow E_{\hbar,(2)}.
$$
By \S\ref{subsec:koszul-dual-coalgebra}, $s^{\otimes2}R_{E,\hbar}^{(2)}=(E_\hbar^{\text{¡}})_{(2)}$.

\begin{theorem}\label{thm:relations}
\begin{subequations}
For each $E\in\{A,B\}$, multiplication induces an isomorphism of $\widehat G$-graded $K_\hbar$-algebras preserving Adams weight:
\begin{equation}\label{eq:quadratic-kernel-presentation}
 \frac{T_{K_\hbar}(E_{\hbar,(1)})}{\langle R_{E,\hbar}^{(2)}\rangle}
 \xrightarrow{\sim}E_\hbar^\circ.
\end{equation}
Moreover, the maps $\left.L_{A,\hbar,1}\right|_1$ and $\left.R_{B,\hbar,1}\right|_1$ satisfy
\begin{equation}\label{eq:cobar-kernel-bridge}
\begin{gathered}
 \bigl(\left.L_{A,\hbar,1}\right|_1\bigr)^{\otimes_{K_\hbar}2}(R_{A,\hbar}^{(2)})
 =\delta_{B,\hbar}(B_{\hbar,(2)}^\vee[-1]),\\[6pt]
 \bigl(\left.R_{B,\hbar,1}\right|_1\bigr)^{\otimes_{K_\hbar}2}(R_{B,\hbar}^{(2)})
 =\beta\bigl(\delta_{A,\hbar}(A_{\hbar,(2)}^\vee[-1])\bigr).
\end{gathered}
\end{equation}
\end{subequations}
Here $\beta$ is the $\widehat\varepsilon$-braiding on the tensor square over $K_\hbar$ of $A_{\hbar,(1)}^\vee[-1]$.
\end{theorem}
\begin{proof}
Let $M$ be a finite free $\widehat G$-graded $K_\hbar$-module of Adams weight one and $N\subseteq M^{\otimes_{K_\hbar}2}$ a graded submodule. The closure of the ideal $\langle N\rangle\subseteq T_{K_\hbar}(M)$ in each degree $d\in\widehat G$ satisfies
\begin{equation}\label{eq:quadratic-ideal-completion}
 \overline{\langle N\rangle^d}=\prod_{w\ge0}\langle N\rangle_{(w)}^d.
\end{equation}
Indeed, each $\langle N\rangle_{(w)}^d$ is a finitely generated submodule of $(M^{\otimes_{K_\hbar}w})^d$, hence closed by \S\ref{subsec:graded-module-categories-and-shifts}, and the direct sum of these submodules is dense in their product. By continuity of multiplication and density of $T_{K_\hbar}(M)$, the degreewise closure of $\langle N\rangle$ is the closed ideal generated by $N$ in $\widehat T_{K_\hbar}(M)$.

The identity on $M$ induces an isomorphism $T_{K_\hbar}(M)\xrightarrow{\sim}T_{K_\hbar}(M)^{\mathrm{op}_{\widehat\varepsilon}}$ whose restriction to weight two is the $\widehat\varepsilon$-braiding $\beta_{M,M}$ on $M\otimes_{K_\hbar}M$. Hence
$$
 \left(\frac{T_{K_\hbar}(M)}{\langle N\rangle}\right)^{\mathrm{op}_{\widehat\varepsilon}}
 \cong\frac{T_{K_\hbar}(M)}{\langle\beta_{M,M}(N)\rangle}.
$$

Taking the direct sums over Adams weight in \eqref{eq:polynomial-a-presentation} and \eqref{eq:polynomial-b-presentation}, and using \eqref{eq:quadratic-ideal-completion} and the preceding quotient isomorphism, we obtain
$$
\begin{gathered}
 A_\hbar^\circ\xrightarrow{\sim}
 \frac{T_{K_\hbar}(B_{\hbar,(1)}^\vee[-1])}{\langle\delta_{B,\hbar}(B_{\hbar,(2)}^\vee[-1])\rangle},\quad
 B_\hbar^\circ\xrightarrow{\sim}
 \frac{T_{K_\hbar}(A_{\hbar,(1)}^\vee[-1])}{\langle\beta(\delta_{A,\hbar}(A_{\hbar,(2)}^\vee[-1]))\rangle}.
\end{gathered}
$$
In weight one, the two isomorphisms above are the maps in \eqref{eq:cobar-weight-one-actions}. Their
tensor squares carry $R_{A,\hbar}^{(2)}$ and $R_{B,\hbar}^{(2)}$ onto the respective kernels of the
quotient maps in weight two. These kernels are precisely the submodules generating the two displayed
ideals. This proves \eqref{eq:cobar-kernel-bridge}. The inverses of the weight-one isomorphisms then induce \eqref{eq:quadratic-kernel-presentation}, since the two ideals are generated in weight two.
\end{proof}

\begin{corollary}
\label{cor:complete-quadratic-presentations}
For $E=A,B$, multiplication induces an isomorphism of $\widehat G$-graded $K_\hbar$-algebras
\begin{equation}\label{eq:complete-quadratic-quotient}
 \frac{\widehat T_{K_\hbar}(E_{\hbar,(1)})}{\displaystyle\bigoplus_{d\in\widehat G}\overline{\langle R_{E,\hbar}^{(2)}\rangle^d}}
 \xrightarrow{\sim}E_\hbar,
\end{equation}
where, for each $d\in\widehat G$, the closure is taken in $\widehat T_{K_\hbar}(E_{\hbar,(1)})^d$ and the induced map is a homeomorphism for the quotient topology.
\end{corollary}

\begin{proof}
Complete \eqref{eq:quadratic-kernel-presentation} in Adams weight by the exact completion functor of \S\ref{subsec:additional-grading-completion}. With $M=E_{\hbar,(1)}$ and $N=R_{E,\hbar}^{(2)}$, \eqref{eq:quadratic-ideal-completion} identifies the completed ideal with the degreewise closure in \eqref{eq:complete-quadratic-quotient}.
\end{proof}

\subsection{Quantum planes}\label{subsec:quantum-planes}
We apply Theorem~\ref{thm:relations} to determine the defining
relations of $A_\hbar^\circ$ and $B_\hbar^\circ$ for two choices
of the commutation factor.
\begin{example}\label{ex:quantum-plane}
Let $G=\mathbb Z^2$ with standard basis $e_1,e_2$, and let $q\in\mathbb C^\times\setminus\{\pm1\}$.
Take the commutation factor $\varepsilon_q((m,n),(r,s))=q^{ms-nr}$.
Let $x,y$ be a basis of $X^\vee$ of degrees $(e_1,0),(e_2,0)$, and let $\theta_x,\theta_y\in X[-1]$ have degrees $(-e_1,1),(-e_2,1)$, with $s\theta_x,s\theta_y$ forming the dual basis in $X$.

For $\lambda\in\mathbb C$, set $\pi_\lambda=-q^{-1}\lambda xy\theta_x\theta_y$. Then
$\pi_\hbar=\hbar\pi_\lambda$ is a formal quadratic Poisson bivector.
There is a unique $q_\hbar\in K_\hbar^\times$ such that $d_2^{A,\hbar}(x,y)=q_\hbar d_2^{A,\hbar}(y,x)$, and $q_\hbar=q(1-\lambda\hbar)+O(\hbar^2)$.
Multiplication induces the graded $K_\hbar$-algebra isomorphisms
\begin{equation}\label{eq:quantum-plane-presentations}
 K_\hbar\langle x,y\rangle/(xy-q_\hbar yx) \xrightarrow{\;\sim\;} A_\hbar^\circ,\qquad
 K_\hbar\langle\theta_x,\theta_y\rangle/(\theta_x^2,\theta_y^2,\theta_x\theta_y+q_\hbar\theta_y\theta_x) \xrightarrow{\;\sim\;} B_\hbar^\circ.
\end{equation}
At $\hbar=0$ these are the coordinate algebras of Manin's even and odd quantum planes
at parameters $q^{-1}$ and $q$, respectively \cite[Eqs.~(1)--(2)]{Manin1987}.
The algebra $B_\hbar^\circ/\hbar B_\hbar^\circ$ is the shifted quadratic dual of $A_\hbar^\circ/\hbar A_\hbar^\circ$ by \S\ref{subsec:shifted-quadratic-duals}.
\end{example}
\begin{proof}
Since $\theta_x y=q^{-1}y\theta_x$, we have $\pi_\lambda=-\lambda(x\theta_x)(y\theta_y)$.
By \eqref{eq:schouten-generators}, \eqref{eq:schouten-symmetry} and \eqref{eq:schouten-right},
$$
 \{x\theta_x,x\theta_x\}=\{y\theta_y,y\theta_y\}=\{x\theta_x,y\theta_y\}=0,
$$
and hence $\{\pi_\lambda,\pi_\lambda\}=0$.

The monomials $x^2,xy,y^2$ form a $K_\hbar$-basis of $A_{\hbar,(2)}$.
By \eqref{eq:mc-structure} and \eqref{eq:projected-hkr}, the coefficient of $\hbar$ in $d_2^{A,\hbar}$ is $\mathrm{HKR}_{A,2}^\varepsilon(\pi_\lambda)$. Evaluating \eqref{eq:hkr} gives
$$
 d_2^{A,\hbar}(x,y)=\bigl(1-\tfrac{\lambda}{2}\hbar+O(\hbar^2)\bigr)xy,\qquad
 d_2^{A,\hbar}(y,x)=q^{-1}\bigl(1+\tfrac{\lambda}{2}\hbar+O(\hbar^2)\bigr)xy.
$$
The coefficient of $xy$ in $d_2^{A,\hbar}(y,x)$ is a unit, and the ratio of the two coefficients gives $q_\hbar=q(1-\lambda\hbar)+O(\hbar^2)$. Multiplication on each of the rank-one components generated by $x\otimes x$ and $y\otimes y$ is an isomorphism modulo $\hbar$, so
$$
 R_{A,\hbar}^{(2)}=K_\hbar(x\otimes y-q_\hbar y\otimes x).
$$

To determine $R_{B,\hbar}^{(2)}$, let $f=R_{B,\hbar,1}(\theta_x)$ and $g=R_{B,\hbar,1}(\theta_y)$.
By \eqref{eq:cobar-weight-one-actions} and the degrees of $f,g$, the values $f_1(x;1_K)$ and $g_1(y;1_K)$ are units, while $f_1(y;1_K)=g_1(x;1_K)=0$.
By \eqref{eq:cobar-transposes}, evaluation on $(x,y;1_K)$ and $(y,x;1_K)$ identifies the degree $(-e_1-e_2,2)$ component of $\delta_{A,\hbar}(A_{\hbar,(2)}^\vee[-1])$ with $K_\hbar(q_\hbar,1)\subseteq K_\hbar^2$.
Under the identification $\phi_1\otimes_{K_\hbar}\phi_2\mapsto\phi_1\circ\phi_2$ in \S\ref{subsec:quadratic-cobar-presentations}, the tensor $\beta(f\otimes g+q_\hbar g\otimes f)$ corresponds to the cochain $-q\,g\circ f-q_\hbar q^{-1}f\circ g$. By \eqref{eq:left-end-composition}, evaluating this cochain on the same two inputs gives
$$
 -f_1(x;1_K)g_1(y;1_K)(q_\hbar,1).
$$
By \eqref{eq:cobar-kernel-bridge}, this determines the component of $R_{B,\hbar}^{(2)}$ of degree $(-e_1-e_2,2)$. Since $B_{\hbar,(2)}^{(-2e_1,2)}=B_{\hbar,(2)}^{(-2e_2,2)}=0$, we obtain
$$
 R_{B,\hbar}^{(2)}=K_\hbar\theta_x^{\otimes2}\oplus K_\hbar(\theta_x\otimes\theta_y+q_\hbar\theta_y\otimes\theta_x)\oplus K_\hbar\theta_y^{\otimes2}.
$$
The presentations \eqref{eq:quantum-plane-presentations} follow from \eqref{eq:quadratic-kernel-presentation}.
\end{proof}

\begin{example}\label{ex:mixed-quantum-plane}
Keep the bases and degrees of Example~\ref{ex:quantum-plane}, but take the commutation factor $\varepsilon((m,n),(r,s))=(-1)^{ns}q^{ms-nr}$ on $G=\mathbb Z^2$, with $q\in\mathbb C^\times$. In this case $\varepsilon(e_1,e_1)=1$ and $\varepsilon(e_2,e_2)=-1$. Thus $y^2=0$ and $x^2\ne0$ in $S_{\widehat\varepsilon}(X^\vee)$, while $\theta_x^2=0$ and $\theta_y^2\ne0$ in $S_{\widehat\varepsilon}(X[-1])$.

For $\lambda\in\mathbb C$, put $\pi_\hbar=-\hbar q^{-1}\lambda xy\theta_x\theta_y$. As in Example~\ref{ex:quantum-plane}, we have $\{\pi_\hbar,\pi_\hbar\}_{\mathrm{Sch},\varepsilon}=0$, so that $\pi_\hbar$ is a formal quadratic Poisson bivector.

Let $q_\hbar\in K_\hbar^\times$ be determined by $d_2^{A,\hbar}(x,y)=q_\hbar d_2^{A,\hbar}(y,x)$.
The commutation factors $\varepsilon$ and $\varepsilon_q$ agree on $\{\pm e_1\}\times\{\pm e_2\}$ and $\{\pm e_2\}\times\{\pm e_1\}$. In the computation of the mixed relations in Example~\ref{ex:quantum-plane}, only these pairs enter the braiding and the nonzero terms of \eqref{eq:hkr} and \eqref{eq:left-end-composition}. Hence for every $q\ne0$ we obtain $q_\hbar=q(1-\lambda\hbar)+O(\hbar^2)$ and $\theta_x\theta_y+q_\hbar\theta_y\theta_x=0$.

We have $(A_{\hbar,(2)})^{2\deg y}=0$ and $(B_{\hbar,(2)})^{2\deg\theta_x}=0$.
Multiplication induces isomorphisms $K_\hbar x^{\otimes2}\xrightarrow{\sim}K_\hbar x^2$ and $K_\hbar\theta_y^{\otimes2}\xrightarrow{\sim}K_\hbar\theta_y^2$, since both reduce to isomorphisms modulo $\hbar$.
Thus
$$
 R_{A,\hbar}^{(2)}=K_\hbar y^{\otimes2}\oplus K_\hbar(x\otimes y-q_\hbar y\otimes x),\qquad
 R_{B,\hbar}^{(2)}=K_\hbar\theta_x^{\otimes2}\oplus K_\hbar(\theta_x\otimes\theta_y+q_\hbar\theta_y\otimes\theta_x).
$$
By \eqref{eq:quadratic-kernel-presentation}, multiplication induces the graded $K_\hbar$-algebra isomorphisms
$$
 K_\hbar\langle x,y\rangle/(y^2,xy-q_\hbar yx)\xrightarrow{\;\sim\;}A_\hbar^\circ,\qquad
 K_\hbar\langle\theta_x,\theta_y\rangle/(\theta_x^2,\theta_x\theta_y+q_\hbar\theta_y\theta_x)\xrightarrow{\;\sim\;}B_\hbar^\circ.
$$
\end{example}

\appendix
\section{Sign calculations}\label{app:sign-calculations}

We prove the relation~\eqref{eq:gerstenhaber-coderivation-commutator} between the Gerstenhaber bracket and the commutator of coderivations and compute the coefficients in the morphism identity~\eqref{eq:lambda-lie-infty-morphism-identity}. The final subsection computes the sign of the star graph in \S\ref{subsec:first-component}.

\subsection{Coderivations and the Gerstenhaber bracket}
\label{app:taylor-suspensions}

Let $\varphi,\psi$ be homogeneous Hochschild cochains. As in \S\ref{subsec:hochschild-cochains}, their
suspended components on algebraic tensors determine coderivations $\widetilde\varphi,\widetilde\psi$ on
$\mathcal B(\mathrm{Cat}_\infty(A,B,K))$ of degrees $\deg\varphi-(0,1)$ and $\deg\psi-(0,1)$,
respectively. Then
\begin{equation}\label{eq:gerstenhaber-coderivation-commutator}
\widetilde{[\varphi,\psi]_{\mathrm{Ger},\varepsilon}}
=(-1)^{|\varphi|}
[\widetilde\varphi,\widetilde\psi],
\end{equation}
where $[\widetilde\varphi,\widetilde\psi]=\widetilde\varphi\widetilde\psi-\widehat\varepsilon(\deg\widetilde\varphi,\deg\widetilde\psi)\widetilde\psi\widetilde\varphi$.

Since $[\widetilde\varphi,\widetilde\psi]$ is a coderivation preserving the initial and terminal objects, it suffices to compare the corestrictions. The insertion formulas of \S\ref{subsec:tensor-coalgebra-conventions} and \eqref{eq:gerstenhaber-bracket} reduce this comparison to cochains $\varphi,\psi$ with only one possibly nonzero component each, of arities $m,n$, respectively. Write $\varphi^m=s\varphi(s^{-1})^{\otimes m}$ and $\psi^n=s\psi(s^{-1})^{\otimes n}$.

For $m+n\ge1$ and $0\le i<m$, the admissible insertion of $\psi^n$ into $\varphi^m$ satisfies
$$
\begin{aligned}
&\varphi^m\circ
(\mathrm{id}^{\otimes i}\otimes\psi^n
\otimes\mathrm{id}^{\otimes(m-i-1)})\\
&=(-1)^{(m-i-1)(|\psi|-1)}
s\varphi\circ\bigl(
(s^{-1})^{\otimes i}\otimes(s^{-1}\circ\psi^n)
\otimes(s^{-1})^{\otimes(m-i-1)}
\bigr)\\
&=(-1)^{i(n-1)+(m-1)(|\psi|-1)}
s\varphi\circ
(\mathrm{id}^{\otimes i}\otimes\psi
\otimes\mathrm{id}^{\otimes(m-i-1)})
\circ(s^{-1})^{\otimes(m+n-1)}.
\end{aligned}
$$
By the tensor product rule \eqref{eq:tensor-product-of-maps}, the $m-i-1$ desuspensions to the right of $\psi^n$ give the sign in the first equality, since $|\psi^n|=|\psi|-1$ and $\deg_G s^{-1}=0$. For the second equality, substitute $s^{-1}\circ\psi^n=\psi\circ(s^{-1})^{\otimes n}$. Since the underlying map $\psi$ has degree $\deg\psi-(0,n)$, the tensor product rule gives the exponent
$$
(m-i-1)(|\psi|-1)+i(|\psi|-n)\equiv i(n-1)+(m-1)(|\psi|-1)\pmod2.
$$
Summing over $i$ gives the corestriction of $\widetilde\varphi\widetilde\psi$, and interchanging $\varphi$ and $\psi$ gives that of $\widetilde\psi\widetilde\varphi$. By \eqref{eq:gerstenhaber-bracket}, the corestriction of $(-1)^{|\varphi|}[\widetilde\varphi,\widetilde\psi]$ is
$$
s[\varphi,\psi]_{\mathrm{Ger},\varepsilon}(s^{-1})^{\otimes(m+n-1)}.
$$

For $m=n=0$, both compositions increase tensor length by two, so their corestrictions vanish, as does the Gerstenhaber bracket. This proves \eqref{eq:gerstenhaber-coderivation-commutator}.

The sign $(-1)^{|\varphi|}$ arises from the suspension convention of Loday and Vallette~\cite[\S13.3.10]{LodayVallette}, adapted to cohomological grading.

\subsection{Coefficients of the morphism identity}
We next compute the signs in the morphism identity for the
unsuspended Taylor components.
\begin{lemma}
\label{lem:insertion-coefficients}
In the notation of \S\ref{subsec:taylor-morphism}, the identity $Q_D\widetilde{\mathcal U}^{\varepsilon}=\widetilde{\mathcal U}^{\varepsilon}Q_T$ is equivalent to \eqref{eq:lambda-lie-infty-morphism-identity} with coefficients \eqref{eq:lambda-lie-infty-identity-coefficients} for all admissible profiles $(n,\boldsymbol o)$ with $n\ge1$.
\end{lemma}

\begin{proof}
The difference $\widetilde{\mathcal U}^{\varepsilon}Q_T-Q_D\widetilde{\mathcal U}^{\varepsilon}$ is a coderivation along $\widetilde{\mathcal U}^{\varepsilon}$. By \S\ref{subsec:symmetric-coalgebra-maps-coderivations}, it vanishes precisely when its corestriction to the first symmetric power vanishes. Write $s^2\varphi$ for the value of this corestriction on $s^2F_1\cdots s^2F_n$. We show that the right-hand side of \eqref{eq:lambda-lie-infty-morphism-identity} in \S\ref{subsec:taylor-morphism} equals $(-1)^{m|F_{[n]}|}\varphi_{\boldsymbol o}(u_{[m]})$.

For each admissible profile $(n,\boldsymbol o)$, consider the map
$$
(\mathcal U_n^\varepsilon)_{\boldsymbol o}\colon
\mathscr P_{n,\boldsymbol o}\longrightarrow E_{\mathfrak o_0}
$$
of degree $(0,2-2n-m)$ given by $F_{[n]}\otimes u_{[m]}\mapsto(\mathcal U_n^\varepsilon(F_{[n]}))_{\boldsymbol o}(u_{[m]})$. The Koszul rule gives
$$
\begin{aligned}
&s\circ(\mathcal U_n^\varepsilon)_{\boldsymbol o}
\circ\bigl((s^{-2})^{\otimes n}\otimes(s^{-1})^{\otimes m}\bigr)
\bigl((s^2F)_{[n]}\otimes(su)_{[m]}\bigr)\\
&=(-1)^{m|F_{[n]}|}
s\circ(\mathcal U_n^\varepsilon(F_{[n]}))_{\boldsymbol o}
\circ(s^{-1})^{\otimes m}((su)_{[m]}).
\end{aligned}
$$
The factor $(-1)^{m|F_{[n]}|}$ comes from the $m$ desuspensions passing through $(s^2F)_{[n]}$.

In the Schouten bracket terms, $q_T^2(s^2F_i\cdot s^2F_j)=-s^2\{F_i,F_j\}_{\mathrm{Sch},\varepsilon}$, with $\deg q_T^2=(0,1)$. Moving $q_T^2$ past the tensor product of the $m$ desuspensions contributes the factor $\widehat\varepsilon((0,m),(0,1))$. The coefficient is therefore
$$
\begin{aligned}
&(-1)^{1+m(|F_{[n]}|-1)}
\widehat\varepsilon((0,m),(0,1))
\epsilon_\beta(\{i,j\},T_{ij};F)\\
&=(-1)^{1+m+m(|F_{[n]}|-1)}
\epsilon_\beta(\{i,j\},T_{ij};F)
=\epsilon_1.
\end{aligned}
$$

For a partition of $[n]$ into two nonempty blocks $S,T$, the two insertion orders in the commutator of Appendix~\ref{app:taylor-suspensions} are indexed by $(S,T)$ and $(T,S)$. Their coefficients are related by
$$
\begin{aligned}
&-(-1)^{|F_S|}\epsilon_\beta(S,T;F)
\widehat\varepsilon(\deg F_S-(0,1),\deg F_T-(0,1))\\
&=(-1)^{|F_T|}\epsilon_\beta(S,T;F)
\widehat\varepsilon(\deg F_S,\deg F_T)\\
&=(-1)^{|F_T|}\epsilon_\beta(T,S;F).
\end{aligned}
$$
The two decompositions with an empty block give the Hochschild differential. Indeed, with $\mathcal
U_0^\varepsilon(1)=\mu_\varepsilon$, we have $q_D^1(s^2\psi)=q_D^2(s^2\mu_\varepsilon\cdot s^2\psi)$ for every homogeneous Hochschild cochain $\psi$.

For an admissible decomposition $I\sqcup_{\mathrm{ord}}J\sqcup_{\mathrm{ord}}L=[m]$, the insertion of $(\mathcal U_{|T|}^\varepsilon)_{\boldsymbol o_{\mathrm{in}}}$ into $(\mathcal U_{|S|}^\varepsilon)_{\boldsymbol o_{\mathrm{out}}}$ has coefficient $\epsilon_2$. On the suspended variables, the Koszul scalar for this insertion can be written in two ways.
$$
\begin{aligned}
&(-1)^{|F_S|}
\widehat\varepsilon(\deg F_T-(0,1),\deg(su)_I)\\
&=\widehat\varepsilon(\deg(s^2F)_T,\deg(su)_I)
\widehat\varepsilon((0,1),\deg(s^2F)_S+\deg(su)_I).
\end{aligned}
$$
The factors on the right correspond to the permutation of $(s^2F)_T$ past $(su)_I$ and the insertion of
$$
s\circ(\mathcal U_{|T|}^\varepsilon)_{\boldsymbol o_{\mathrm{in}}}
\circ\bigl((s^{-2})^{\otimes|T|}\otimes(s^{-1})^{\otimes|J|}\bigr),
$$
which has degree $(0,1)$. Since $(\mathcal U_{|T|}^\varepsilon)_{\boldsymbol o_{\mathrm{in}}}$ has degree $(0,2-2|T|-|J|)$, the tensor product of maps satisfies
$$
\begin{aligned}
&\bigl((s^{-2})^{\otimes|S|}\otimes
(s^{-1})^{\otimes(|I|+1+|L|)}\bigr)\circ\Bigl(
\mathrm{id}^{\otimes(|S|+|I|)}
\otimes
\Bigl[s\circ(\mathcal U_{|T|}^\varepsilon)_{\boldsymbol o_{\mathrm{in}}}
\circ\bigl((s^{-2})^{\otimes|T|}\otimes(s^{-1})^{\otimes|J|}\bigr)\Bigr]
\otimes\mathrm{id}^{\otimes|L|}\Bigr)\\
&=(-1)^{|L|+|I||J|}
\bigl(\mathrm{id}^{\otimes(|S|+|I|)}
\otimes(\mathcal U_{|T|}^\varepsilon)_{\boldsymbol o_{\mathrm{in}}}
\otimes\mathrm{id}^{\otimes|L|}\bigr)\\
&\quad\circ\bigl((s^{-2})^{\otimes|S|}
\otimes(s^{-1})^{\otimes|I|}
\otimes(s^{-2})^{\otimes|T|}
\otimes(s^{-1})^{\otimes(|J|+|L|)}\bigr).
\end{aligned}
$$
The coefficient of the resulting insertion on $F_{[n]}\otimes u_{[m]}$ is therefore
$$
\begin{aligned}
&(-1)^{|L|+|I||J|+(|I|+1+|L|)|F_S|+|J||F_T|}\\
&\quad\cdot\widehat\varepsilon((0,2-2|T|-|J|),\deg F_S+\deg u_I)
\epsilon_\beta(S,T;F)\widehat\varepsilon(\deg F_T,\deg u_I)\\
&=(-1)^{|I||J|+|L|+|J|(|F_S|+|u_I|)
+(|I|+1+|L|)|F_S|+|J||F_T|}\epsilon_\beta(S,T;F)
\prod_{\substack{t\in T\\i\in I}}
\widehat\varepsilon(\deg F_t,\deg u_i)\\
&=\epsilon_2.
\end{aligned}
$$

By continuity and degreewise density of algebraic tensors in $\mathscr P_{n,\boldsymbol o}$, the equality extends to the completed tensor products.
\end{proof}

\subsection{Dual suspensions and the sign of the star graph}\label{app:first-component-stars}

Let $\lambda_1,\ldots,\lambda_r\in W^\vee$ be homogeneous. Under the identification $W^\vee[-1]\cong(W[1])^\vee$ in \eqref{eq:shifted-dual-pairing}, we have $\underline{\lambda}_j=(-1)^{|\lambda_j|}\lambda_j\circ s^{-1}$. Hence, by the Koszul rule, $\underline{\lambda}_{[r]}=(-1)^{\sum_{j=1}^r j|\lambda_j|}\lambda_{[r]}\circ(s^{-1})^{\otimes r}$.

For $\sigma\in\mathfrak S_r$, the braiding identity $\beta_\sigma\circ(s^{-1})^{\otimes r}=\mathrm{sgn}(\sigma)(s^{-1})^{\otimes r}\circ\beta_\sigma$ of \S\ref{subsec:shifted-quadratic-duals} gives
$$
\begin{aligned}
\epsilon_\beta(\sigma;\underline{\lambda}_{[r]})
&=(-1)^{\sum_{j=1}^r j(|\lambda_j|+|\lambda_{\sigma(j)}|)}
\mathrm{sgn}(\sigma)\epsilon_\beta(\sigma;\lambda_{[r]})\\
&=(-1)^{\sum_{j=1}^r j|\lambda_{\sigma(j)}|}
\epsilon_{\mathrm{HKR}}(\sigma;\lambda_{[r]}).
\end{aligned}
$$

Take $W,J$ as in the row for $A$ in \S\ref{subsec:fourier-transform}. Fix $r\ge1$, homogeneous elements $a,f_1,\ldots,f_r\in A$, and indices $i_1,\ldots,i_r\in I$. As in the proof of Proposition~\ref{prop:projected-hkr}, put $\lambda_j=s\xi_{i_j}$ and $F=a\,\underline{\lambda}_{[r]}^\odot$.

For the star graph $\Gamma$ with ordered edges $z\to t_1,\ldots,z\to t_r$, the term in the Leibniz expansion of $(-1)^{r|F|}\Phi_\Gamma(F\otimes f_{[r]})$ indexed by $\sigma\in\mathfrak S_r$, with the source derivative of $z\to t_j$ acting on $\underline{\lambda}_{\sigma(j)}$, is
$$
(-1)^r\epsilon_{\mathrm{HKR}}(\sigma;\lambda_{[r]})\,a\,\mu_A^{(r)}\bigl((\bigotimes_{j=1}^r\partial_{\lambda_{\sigma(j)}})(f_{[r]})\bigr).
$$
Indeed, permuting the $\underline{\lambda}_j$ contributes $\epsilon_\beta(\sigma;\underline{\lambda}_{[r]})$. For the edge $z\to t_j$ with coordinate index $i=i_{\sigma(j)}$, passing $\partial_{\xi_i}$ and $\partial_{y_i}$ through $a$ contributes the scalar $\widehat\varepsilon(-\deg\xi_i,\deg a)\widehat\varepsilon(\deg(s\xi_i),\deg a)=(-1)^{|a|}$ by the Koszul rule. For $j<k$, collecting the derivatives on the $A$-factors in tensor order contributes
$\widehat\varepsilon(\deg\lambda_{\sigma(j)},\deg\underline{\lambda}_{\sigma(k)})\widehat\varepsilon(\deg\lambda_{\sigma(k)},\deg\lambda_{\sigma(j)})=(-1)^{|\lambda_{\sigma(j)}|}$.

The coefficient is therefore $(-1)^{r|F|+r|a|+\sum_{j=1}^r(r-2j)|\lambda_{\sigma(j)}|}\epsilon_{\mathrm{HKR}}(\sigma;\lambda_{[r]})$. Since $|F|=|a|+\sum_{j=1}^r(|\lambda_j|+1)$, we have
\begin{equation}\label{eq:first-component-parity}
r|F|+r|a|+\sum_{j=1}^r(r-2j)|\lambda_{\sigma(j)}|\equiv r\pmod2.
\end{equation}

\section{Configuration spaces and bimodule identities}
\label{app:configuration-bimodule}
We determine the contributions from real-boundary and interior
collisions.

\subsection{Boundary orientations}
\label{app:boundary-propagators}
\label{app:compactifications}
We first compare the boundary and product orientations
on the codimension-one faces.
\begin{proof}[Proof of Lemma~\ref{lem:configuration-boundary-orientations}]
With the group factor oriented by $db\wedge da$ and placed first,~\eqref{eq:upper-half-plane-orientation-form} induces on $C^+_{n,m}$ the orientation used by Arnal, Manchon and Masmoudi~\cite[\S~I.1]{ArnalManchonMasmoudi}.
On $\partial_{T,J}\overline C^+_{n,\boldsymbol o}$, the exponent $lm_1+l+m_1$ of~\cite[Lemma~I.2.2]{ArnalManchonMasmoudi}, with $l=|I|$ and $m_1=|J|$, is $(|I|+1)(|J|+1)-1$.
On $\partial_T\overline C^+_{n,\boldsymbol o}$, the boundary orientation is the negative of the product orientation~\cite[Lemma~I.2.1]{ArnalManchonMasmoudi}.

For output $\mathfrak k$, translate the distinguished vertex $x_{p+1}$ to $0$ and let $a$ be the point of collision. The square-root map \eqref{eq:configuration-quadrant-coordinates} preserves the orientation of the outer configuration. For $a\ne0$, its derivative is $\zeta\mapsto\zeta/(2\sqrt a)$. For $a\in\mathbb H$, the derivative is a rotation up to a positive dilation. For $a>0$, it is
multiplication by a positive real number. If $a<0$, the coordinate $u\mapsto i(u-i\sqrt{-a})$ on the imaginary axis takes $it$ to $\sqrt{-a}-t$ in increasing label order. In that coordinate the derivative along the real axis is $1/(2\sqrt{-a})>0$. Thus the inner orientation is preserved in all three cases, and the transverse scale is multiplied to first order by $1/(2\sqrt{|a|})$.

At $a=0$, the inner and outer configurations have distinguished vertices $p+1$ and $*$, respectively. For a point of the collapsing cluster with coordinate $\epsilon\zeta$, where $\epsilon>0$ is the collision scale, the identity $\sqrt{\epsilon\zeta}=\sqrt\epsilon\sqrt\zeta$ shows that the induced map on the inner configuration is~\eqref{eq:configuration-quadrant-coordinates}. It therefore preserves the inner orientation by the convention of \S\ref{subsec:configuration-spaces-and-orientations}. Since the change of scale $\delta=\sqrt{\epsilon}$ (cf.~\cite[proof of Proposition~3.1, p.~217]{CattaneoRossiTorossian}) is increasing, the boundary signs agree in the upper half-plane and quadrant models.
\end{proof}

\subsection{Collisions on \texorpdfstring{$\mathbb R$}{R}}

Fix a face $\partial_{T,J}\overline C^+_{n,\boldsymbol o}$ in~\eqref{eq:configuration-face-products}, with $d=2n+m-2>0$.
Write $S=[n]\setminus T$ and $[m]=I\sqcup_{\mathrm{ord}}J\sqcup_{\mathrm{ord}}L$ as in \S\ref{subsec:configuration-codimension-one-faces}.
When $J=\varnothing$, the face specifies the position of $*$ between $I$ and $L$.

\begin{lemma}\label{lem:real-face-comparison}
With the inner configuration first in the product orientation
of~\eqref{eq:configuration-face-products}, the following equality holds
for continuous maps $\mathscr P_{n,\boldsymbol o}\to E_{\mathfrak o_0}$
of degree $(0,1-d)$:
\begin{equation}\label{eq:real-boundary-target}
\begin{aligned}
&\sum_{\Gamma\in\mathcal G_{n,m}^{[d-1]}}\sum_\lambda
 \left(\prod_{\substack{u,v\in V(\Gamma)\\u\ne v}}
             \frac{1}{r_{uv}(\Gamma)!}\right)
 \left(\int_{\partial_{T,J}\overline C^+_{n,\boldsymbol o}}
       \bigwedge_{e\in E(\Gamma)}
       \omega_e^{\mathfrak o_0,\lambda(e)}\right)
 \Phi_{\Gamma,\lambda}^{\varepsilon}\\
&\qquad=
 \sum_{\substack{
   \Gamma_{\mathrm{in}}\in\mathcal G_{|T|,|J|}\\
   \Gamma_{\mathrm{out}}\in\mathcal G_{|S|,m-|J|+1}}}
 \mathcal O_{\Gamma_{\mathrm{out}}}^{\mathfrak o_0,\varepsilon}
 \circ_*
 \mathcal O_{\Gamma_{\mathrm{in}}}^{\mathfrak o_{\mathrm{in}},\varepsilon}.
\end{aligned}
\end{equation}
On the left, $\lambda$ ranges over all edge decorations of $\Gamma$. On the right, the sum over
decorations and the operators are as in~\eqref{eq:integrated-graph-operation}.
In $\circ_*$, the braiding orders the arguments as $F_S,u_I,F_T,u_J,u_L$,
and $\mathcal O_{\Gamma_{\mathrm{in}}}^{\mathfrak o_{\mathrm{in}},\varepsilon}(F_T;u_J)$ occupies the position of
$*$ between $u_I$ and $u_L$.
\end{lemma}

\begin{proof}
Let $\Gamma_{\mathrm{in}}$ be the subgraph of $\Gamma$ on $T\sqcup J$, and let $\Gamma_{\mathrm{out}}$ be the graph obtained from $\Gamma$ by contracting $\Gamma_{\mathrm{in}}$ to $*$.

The restrictions of the non-loop edge forms $\omega_e^{\mathfrak o_0,\lambda(e)}$ to $\partial_{T,J}\overline C^+_{n,\boldsymbol o}$ follow from \cite[Lemma~5.2]{CFFR} and \cite[Lemma~3.4(ii)--(iv)]{CattaneoRossiTorossian}. With respect to~\eqref{eq:configuration-face-products}, the restriction is the pullback along $\mathrm{pr}_{\mathrm{in}}$ of the corresponding edge form of $\Gamma_{\mathrm{in}}$ if both endpoints belong to the collapsing cluster, and the pullback along $\mathrm{pr}_{\mathrm{out}}$ of the corresponding edge form of $\Gamma_{\mathrm{out}}$ otherwise. For the corresponding factorizations of graph forms, see \cite[Eqs.~(47)--(49)]{CFFR}.

Suppose $\mathfrak o_0=\mathfrak k$ and $p+1\in J$. For an edge joining $w\in S$ to $v\in T\sqcup J$,
\cite[Lemma~3.4(iii)]{CattaneoRossiTorossian} and~\eqref{eq:k-endpoint-edge-forms} give the following
nonzero restrictions
$$
\left.\omega_{w\to v}^{\mathfrak k,++}\right|_{\partial_{T,J}}
=
\left.\omega_{v\to w}^{\mathfrak k,--}\right|_{\partial_{T,J}}
=
2\mathrm{pr}_{\mathrm{out}}^*\pi_w^*\rho.
$$
Thus the wedge product of two such forms for the same $w$ vanishes. All edge forms joining an outside Type II vertex to the collapsing cluster restrict to zero.

For a loop at $v$ and output $\mathfrak k$, the identity $\pi_v^*t=2\arg u_v$ gives
$$
\left.\pi_v^*\rho\right|_{\partial_{T,J}}
=
\begin{cases}
\mathrm{pr}_{\mathrm{in}}^*\pi_v^*\rho,
&v\in T,\ p+1\in J,\\
0,&v\in T,\ p+1\notin J,\\
\mathrm{pr}_{\mathrm{out}}^*\pi_v^*\rho,
&v\in S.
\end{cases}
$$

Let $e$ have exactly one endpoint in the collapsing cluster and suppose that $\omega_e^{\mathfrak o_0,\lambda(e)}$ has nonzero restriction to the face. For $i\in I_{\lambda(e)}$, let $z=\theta_i$ if the source lies in the cluster and $z=x_i$ if the target does. By~\eqref{eq:brane-generator-indices}, \eqref{eq:output-block-propagators-ab} and \cite[Lemma~3.4(iii)--(iv)]{CattaneoRossiTorossian}, $z$ is a generator of $E_{\mathfrak o_{\mathrm{in}}}$. Consequently,
$$
\mathrm{pr}_{E_{\mathfrak o_{\mathrm{in}}}}\circ\partial_z
=
\left.\partial_z\right|_{E_{\mathfrak o_{\mathrm{in}}}}
\circ\mathrm{pr}_{E_{\mathfrak o_{\mathrm{in}}}}.
$$
Together with $\mathrm{pr}_K\mathrm{pr}_A=\mathrm{pr}_K\mathrm{pr}_B=\mathrm{pr}_K$, the graph insertion formula~\eqref{eq:graph-reattachment} identifies the sum over reattachments with composition at $*$. When $J=\varnothing$ and $|T|=1$, the inner configuration space is a point and the inner operator is $\mathrm{pr}_{E_{\mathfrak o_{\mathrm{in}}}}$.

For fixed $w$ outside the collapsing cluster, prescribe $m_{v,\kappa}$ edges $w\to v$ of decoration $\kappa$. The coefficients before and after contraction are equal:
$$
\prod_v\frac{1}{r_{wv}!}
\frac{r_{wv}!}{\prod_\kappa m_{v,\kappa}!}
=
\frac{1}{r_{w*}!}
\frac{r_{w*}!}{\prod_{v,\kappa}m_{v,\kappa}!}.
$$
Before contraction, we choose the decorations of the edges $w\to v$ separately for each $v$. After contraction, we assign the pairs $(v,\kappa)$ to the edges $w\to *$ with multiplicities $m_{v,\kappa}$. The same count applies to edges $v\to w$.

Order the edges of $\Gamma_{\mathrm{in}}$ before those of $\Gamma_{\mathrm{out}}$. For a nonzero contribution, the wedge products of the edge forms on the two factors in~\eqref{eq:configuration-face-products} must have degrees $2|T|+|J|-2$ and $2|S|+m-|J|-1$, respectively. Integration with the product orientation, followed by summation over graphs and decorations, proves~\eqref{eq:real-boundary-target}.
\end{proof}

\subsection{Collisions in the interior}

Suppose that $\mathfrak o_0=\mathfrak k$ and that the points indexed by $T$ collide in $\mathbb H$.
Let $\pi_*$ be the projection from the outer configuration space to $\overline C^+_{1,1}$ at the collapsed point $*$. For $v\in T$, the restriction of $\pi_v$ to this face is $\pi_*\circ\mathrm{pr}_{\mathrm{out}}$.
Hence
\begin{equation}\label{eq:interior-face-pi-restriction}
\left.\pi_v^*\rho\right|_{\partial_T\overline C^+_{n,\boldsymbol o}}
=
\begin{cases}
\mathrm{pr}_{\mathrm{out}}^*\pi_*^*\rho,&v\in T,\\
\mathrm{pr}_{\mathrm{out}}^*\pi_v^*\rho,&v\notin T .
\end{cases}
\end{equation}

\begin{lemma}[{Adapted from \cite[Eqs.~(45)--(46)]{CFFR}
  and \cite[proof of Theorem~3.5]{CattaneoRossiTorossian}}]
\label{lem:two-type-i-short-loop}
Suppose that $T=\{i,j\}$ with $i<j$. Consider the terms
of~\eqref{eq:positive-stokes-boundary} in which contracting an edge joining
$i$ and $j$ leaves a second edge as a short loop at $*$.
Fix the remaining graph data and use the product orientation on $\partial_{\{i,j\}}\overline
C^+_{n,\boldsymbol o}$ given by~\eqref{eq:configuration-face-products}. After integration over $\overline
C_{\{i,j\}}$, the total contribution of the two edges is
\begin{equation}\label{eq:interior-short-loop}
\pi_*^*\rho\otimes
\Delta_*^{\mathrm{sl}}\circ\mu\circ
\bigl(\tau_{i\to j}^{I}+\tau_{j\to i}^{I}\bigr),
\end{equation}
where $\mu$ multiplies the polyvector factors at $i$ and $j$.
\end{lemma}

\begin{proof}
Let $d\varphi_Q=d\arg(z_i-z_j)/(2\pi)$ be the normalized angle form on $\overline C_{\{i,j\}}$, with the inner coordinates induced by the quadrant model.
By~\cite[Lemma~3.4(i)]{CattaneoRossiTorossian} and $\pi_*^*t=2\arg u_*$, the restriction of the superpropagator for an edge $e$ joining $i$ and $j$ is
$$
\left.\varpi_e^{\mathfrak k}\right|_{\partial_{\{i,j\}}}
=
\mathrm{pr}_{\mathrm{in}}^*d\varphi_Q\otimes\tau_e^I
+\tfrac12\mathrm{pr}_{\mathrm{out}}^*\pi_*^*\rho
 \otimes
 \bigl(\tau_e^{++}+\tau_e^{--}-\tau_e^{+-}-\tau_e^{-+}\bigr).
$$
For a loop $\ell$ at $v\in\{i,j\}$, \eqref{eq:interior-face-pi-restriction} and \eqref{eq:loop-superpropagators} yield
$
\left.\varpi_\ell^{\mathfrak k}\right|_{\partial_{\{i,j\}}}=\mathrm{pr}_{\mathrm{out}}^*\pi_*^*\rho\otimes\Delta_v^{\mathrm{sl}}.
$

Since $\dim\overline C_{\{i,j\}}=1$ and $\int_{\overline C_{\{i,j\}}}d\varphi_Q=1$, only terms with one factor $d\varphi_Q$ survive integration over $\overline C_{\{i,j\}}$. The edge carrying $d\varphi_Q$ may be placed first by the independence of the superpropagator product of the edge order in \S\ref{subsec:propagators-and-graph-integrals}. If the two edges joining $i$ and $j$ have the same direction, the two choices of the edge carrying $d\varphi_Q$ cancel the factor $1/2!$ in~\eqref{eq:positive-stokes-boundary} (cf.~\cite[proof of Theorem~3.5, Fig.~4]{CattaneoRossiTorossian}). If the two edges have opposite directions, each choice has multiplicity one.

For each $J\in\{I_{++},I_{--},I_{+-},I_{-+}\}$, summing over the four placements of the ends of the remaining edge gives
$$
\mu\circ(\Delta_i^J+\Delta_j^J+\tau_{i\to j}^J+\tau_{j\to i}^J)
=\Delta_*^J\circ\mu,
$$
by~\eqref{eq:edge-subset-product-rule}.
Taking the linear combination in \eqref{eq:short-loop-operator} and summing over the two directions of the edge carrying $d\varphi_Q$ proves~\eqref{eq:interior-short-loop}.
\end{proof}

\section{Continuous module comparisons}\label{app:continuous-module-comparisons}

This appendix computes $\mathsf P_BR_{B,1}:B\to B$, proves the $A_\infty$-morphism identities for $R_B$, and verifies the differential identity for $\mathrm{curry}_B$ on algebraic tensors.

\subsection{Keller's condition}
\label{app:keller-details}
We show that $\mathsf P_BR_{B,1}$ sends each PBW monomial in $B$
to itself up to sign.
\begin{proof}[Evaluation on Koszul generators for Lemma~\ref{lem:keller-comparison}]
Let $u\in K$ be a homogeneous monomial and let $\bar a_\mu,b_\nu$ be as in \S\ref{subsec:keller-condition}. To make the comparison in Lemma~\ref{lem:keller-comparison}, it suffices to evaluate the following two
cochains on the free generators $1_A\otimes\bar a_\mu$ of $\mathcal K_K(A;K)$
$$
(i_A^{\mathrm{bar}}\iota_A)^*
\mathrm{res}_A^{-1}R_{B,1}(ub_\nu)
\qquad\text{and}\qquad
\vartheta_B(ub_\nu).
$$

For $n\ge1$, let $a_{i_1},\ldots,a_{i_n}\in W_A$ be coordinate generators and $b\in B$ homogeneous. By \eqref{eq:four-block-incidence} and \eqref{eq:edge-factor-degrees}, the $n$ edges of any graph contributing to $d_{n,1}^K(a_{i_1},\ldots,a_{i_n};1_K;b)$ join the vertex carrying $b$ to the vertices carrying $a_{i_1},\ldots,a_{i_n}$, one to each, since each $a_{i_j}$ has tensor length one. By~\eqref{eq:four-block-incidence} and~\eqref{eq:brane-generator-indices}, the same graphs, with the vertex carrying $b$ of Type~I and the vertex carrying $1_K$ omitted, contribute to $(p_A\mathcal U_1^\varepsilon(b))_n(a_{i_1},\ldots,a_{i_n})$.

Place $1_K$ at $0$, $b$ at $1$, and $a_{i_1},\ldots,a_{i_n}$ at $t_1<\cdots<t_n<0$. In the quadrant,
$$
\begin{gathered}
\omega^{+-}(1,\mathrm i\sqrt{-t_j})
=
\omega^{-+}(\mathrm i\sqrt{-t_j},1)
=dz_j,\quad
z_j=1-\frac2\pi\arctan\sqrt{-t_j}.
\end{gathered}
$$
Ordering the edges by $j$, we obtain
$$
\int_{0<z_1<\cdots<z_n<1}
dz_1\cdots dz_n=\frac1{n!}.
$$

For the star graphs contributing to $(p_A\mathcal U_1^\varepsilon(b))_n$, take the section $(\mathrm i;t_1,\ldots,t_n)$ of $C^+_{1,n}$ with $t_1<\cdots<t_n$ in $\mathbb R$. By \eqref{eq:output-block-propagators-ab}, the corresponding edge forms are $\omega^+(\mathrm i,t_j)$ and $\omega^-(t_j,\mathrm i)$, which coincide by \eqref{eq:two-colored-propagators}. Their integral is also $1/n!$ by \eqref{eq:star-integral}.

Moving $b$ to the first tensor position by the braiding contributes the scalar $\widehat\varepsilon(\sum_j\deg a_{i_j},\deg b)$ and transports the edge operators to the corresponding vertices by \eqref{eq:tensor-product-of-maps}. For $p=n,q=1,k=1_K$, the coefficient in \eqref{eq:derived-right-action-components} is $\epsilon^{R_B}=(-1)^{(n+1)|b|}\widehat\varepsilon(\deg b,\sum_j\deg a_{i_j})$. The two braiding factors cancel, and with the sign in \eqref{eq:unsuspended-taylor-components} we have
$$
\epsilon^{R_B}\,\widehat\varepsilon\Bigl(\sum_j\deg a_{i_j},\deg b\Bigr)(-1)^{n|b|}=(-1)^{|b|}.
$$
Since $\mathrm{pr}_K=\epsilon_A\circ\mathrm{pr}_A$, we obtain
$$
\bigl(R_{B,1}(b)\bigr)_n(a_{i_1},\ldots,a_{i_n};1_K)=(-1)^{|b|}\epsilon_A\left((p_A\mathcal U_1^\varepsilon(b))_n(a_{i_1},\ldots,a_{i_n})\right).
$$
For $n=0$, both sides equal $(-1)^{|b|}\epsilon_B(b)$. On the left this follows from
\eqref{eq:one-sided-augmentations} and \eqref{eq:derived-right-action-components}. On the right it
follows from the empty graph and the identity $\epsilon_B=\mathrm{pr}_K|_B$.

For $W,J$ as in the row for $A$ in \S\ref{subsec:fourier-transform}, the coordinate assignments \eqref{eq:coordinate-exchange} and the identification $W^\vee[-1]\cong(W[1])^\vee$ in \eqref{eq:shifted-dual-pairing} yield, for $i,j\in I_{+-}\sqcup I_{-+}$,
$$
\Psi_J(b_i)(\bar a_j)=
(-1)^{|a_i|}\delta_{ij}
\begin{cases}
1,&i\in I_{+-},\\
\varepsilon(\deg_G e_i,\deg_G e_i),
&i\in I_{-+}.
\end{cases}
$$

Let $n=\sum_i\mu_i=\sum_i\nu_i$. By~\eqref{eq:projected-hkr} and the evaluation of~\eqref{eq:hkr-composite} on the Koszul generators in the proof of Proposition~\ref{prop:hkr}, we obtain
$$
\begin{aligned}
\left(
(i_A^{\mathrm{bar}}\iota_A)^*
\mathrm{res}_A^{-1}R_{B,1}(ub_\nu)
\right)(1_A\otimes\bar a_\mu)&=
(-1)^{|ub_\nu|+n}
u\langle\Psi_J(b_\nu),\bar a_\mu\rangle_n\\
&=
(-1)^{|u|}
\left(
\prod_{i\in I_{-+}}
\varepsilon(\deg_G e_i,\deg_G e_i)^{\nu_i}
\right)
u\langle b_\nu,\bar a_\mu\rangle_n .
\end{aligned}
$$
Here the inclusions $\iota_A$ and $\alpha_A$ use the same symmetrization on $S_{\widehat\varepsilon}^n(W_A[1])$, the desuspension in~\eqref{eq:left-handed-hom} agrees with that in~\eqref{eq:hkr-cochain-extension}, and $|a_i|+|b_i|=1$.

For $\sum_i\mu_i\ne\sum_i\nu_i$, both cochains vanish on $1_A\otimes\bar a_\mu$ by \eqref{eq:bimodule-operation-support} and \eqref{eq:keller-pairing-map}. Hence
\begin{equation}\label{eq:keller-star-evaluation}
\mathsf P_BR_{B,1}(ub_\nu)
={} (-1)^{|u|}
\left(
\prod_{i\in I_{-+}}
\varepsilon(\deg_G e_i,\deg_G e_i)^{\nu_i}
\right)ub_\nu .
\qedhere
\end{equation}
\end{proof}

\subsection{Currying and the derived right action}
\label{app:cochain-currying}

Let $\widetilde d_K$ be the square-zero coderivation on $\mathcal B^c(A,K,B)$ associated with the bimodule structure of Proposition~\ref{prop:two-brane-bimodule}. For homogeneous $h\in\mathcal C^\bullet(A,K,B)$, write $\widetilde h$ for the bicomodule map given by \eqref{eq:bicomodule-map-extension}. Since $|\mu_\varepsilon|=2$, applying \eqref{eq:gerstenhaber-coderivation-commutator} to the formula for
the Hochschild differential in \S\ref{subsec:hochschild-cochains} gives
$$
 \widetilde{\partial_\mu h}=-[\widetilde d_K,\widetilde h].
$$
On $A[1]^{\otimes p}\otimes K[1]\otimes B[1]^{\otimes q}$, the component of $\widetilde h$ with values in $K[1]$ is
$$
 h^{p,q}=s h_{p,q}(s^{-1})^{\otimes(p+q+1)}.
$$

\begin{proof}[Proof of the $A_\infty$-morphism identities for $R_B$ and of the differential identity for $\mathrm{curry}_B$ in Lemma~\ref{lem:cochain-currying}]
We first suspend the two identities in \eqref{eq:cochain-currying-components}. For homogeneous $a_i\in
A$, $k\in K$ and $b_j\in B$, we obtain

\begin{equation}\label{eq:currying-right-suspended-components}
\begin{aligned}
&(s^{-1}(\mathrm{curry}_Ah)^p(\bar a_{[p]}))^q(\bar k;\bar b_{[q]})=(-1)^{|h|+|\bar a_{[p]}|}
h^{p,q}(\bar a_{[p]};\bar k;\bar b_{[q]}),\\
&(s^{-1}(\mathrm{curry}_Bh)^q(\bar b_{[q]}))^p(\bar a_{[p]};\bar k)=\widehat\varepsilon(\deg\bar b_{[q]},\deg\bar a_{[p]}+\deg\bar k)
h^{p,q}(\bar a_{[p]};\bar k;\bar b_{[q]}).
\end{aligned}
\end{equation}

In the first equality, the Koszul scalar of the $q+1$ inverse suspensions on $\bar k,\bar b_{[q]}$ and the preceding factors $\bar a_{[p]}$ is $(-1)^{(q+1)|\bar a_{[p]}|}$. In the second, the braiding scalar $\widehat\varepsilon(\deg\bar b_{[q]},\deg\bar a_{[p]}+\deg\bar k)$ becomes the coefficient $\epsilon^{R_B}$ after desuspension.

Let $E=\mathrm{End}_{A-}^{\infty}(K)^{\mathrm{op}_{\widehat\varepsilon}}$. Define $h_B,\tau:\mathcal B(B)\to E$ by
$$
 h_B|_{B[1]^{\otimes q}}=s^{-1}(\mathrm{curry}_Bh)^q\quad(q\ge0),
 \qquad
 \tau(1)=0,\qquad
 \tau|_{B[1]^{\otimes q}}=s^{-1}R_B^q\quad(q\ge1),
$$
where $R_B^q=sR_{B,q}(s^{-1})^{\otimes q}$.
Thus $\deg h_B=\deg h-(0,1)$ and $\deg\tau=(0,1)$. For $q\ge1$, substituting $h_{p,q}=d_{p,q}^K$ in the formula for $\mathrm{curry}_B h$
in~\eqref{eq:currying-right-suspended-components} gives the corresponding components of $\tau$
by~\eqref{eq:derived-right-action-components}.

For homogeneous $c\in\mathcal B(B)$, write $\Delta c=\sum c_{(1)}\otimes c_{(2)}$ for deconcatenation. For homogeneous maps $g,g':\mathcal B(B)\to E$ and homogeneous $z\in\mathcal B^c(A,K)$, define the endomorphism $\mathcal R_g$ of $\mathcal B^c(A,K)\otimes\mathcal B(B)$ and the convolution $g*g':\mathcal B(B)\to E$ by
$$
\begin{gathered}
\mathcal R_g(z\otimes c) =\sum\widehat\varepsilon(\deg z,\deg c_{(1)})
       \widetilde{g(c_{(1)})}(z)\otimes c_{(2)},\\
(g*g')(c) =\sum\widehat\varepsilon(\deg g',\deg c_{(1)})
       g(c_{(1)})\cdot_{\mathrm{op}}g'(c_{(2)}).
\end{gathered}
$$
Applying the counit to the last factor of $\mathcal R_g(z\otimes c)$ gives $\widehat\varepsilon(\deg z,\deg c)\widetilde{g(c)}(z)$. Hence $g\mapsto\mathcal R_g$ is injective. By coassociativity of $\Delta$, the composition $\mathcal R_g\mathcal R_{g'}$ applies $g'$ and $g$ to the first two factors of the iterated deconcatenation, respectively. Using the opposite product in $E$ and \eqref{eq:left-end-cofree-operations}, we obtain
\begin{equation}\label{eq:currying-right-anti-composition}
 \mathcal R_g\mathcal R_{g'}
 =\widehat\varepsilon(\deg g,\deg g')\mathcal R_{g'*g}.
\end{equation}
By \eqref{eq:currying-right-suspended-components} and the definition of $\tau$,
$$
 \widetilde h=\mathcal R_{h_B},\qquad
 \widetilde d_K
 =\widetilde d_{A,K}\otimes1+1\otimes\widetilde d_B+\mathcal R_\tau .
$$
The differential on $E$ satisfies
$\widetilde{d_E f}=-[\widetilde d_{A,K},\widetilde f]$ by \eqref{eq:left-end-cofree-operations} in \S\ref{subsec:endomorphism-actions}. Consequently
$$
 [\widetilde d_{A,K}\otimes1+1\otimes\widetilde d_B,\mathcal R_g]
 =-\mathcal R_{d_Eg+(-1)^{|g|}g\widetilde d_B}.
$$

For $g=g'=\tau$, \eqref{eq:currying-right-anti-composition} yields $\mathcal R_\tau^2=-\mathcal R_{\tau*\tau}$. Together with the differential identity above, this implies
$$
 0=\widetilde d_K^{\,2}=-\mathcal R_{d_E\tau+\tau*\tau-\tau\widetilde d_B}.
$$
By injectivity of $g\mapsto\mathcal R_g$, $d_E\tau+\tau*\tau-\tau\widetilde d_B=0$. For the coalgebra map $\widetilde R_B:\mathcal B(B)\to\mathcal B(E)$ with corestriction $s\tau$, this says that the coderivation
$$
 \widetilde d_E\widetilde R_B-\widetilde R_B\widetilde d_B
$$
along $\widetilde R_B$ has zero corestriction to $E[1]$. It therefore vanishes by \S\ref{subsec:tensor-coalgebra-maps-coderivations}, so $R_B$ is an $A_\infty$-morphism.

Finally, the four terms in \eqref{eq:right-cochain-differential}, after suspension, read
$$
 -s^{-1}\delta_{R_B}(s h_B)
 =d_Eh_B+(-1)^{|h_B|}h_B\widetilde d_B
   +\tau*h_B-(-1)^{|h_B|}h_B*\tau ,
$$
where the arity-$q$ component of $\delta_{R_B}(s h_B)$ is
$s(\delta_{R_B}\mathrm{curry}_B h)_q(s^{-1})^{\otimes q}$.
Applying $g\mapsto\mathcal R_g$ and using \eqref{eq:currying-right-anti-composition}, we obtain
$$
 -\mathcal R_{s^{-1}\delta_{R_B}(s h_B)}
 =-[\widetilde d_K,\mathcal R_{h_B}]
 =\widetilde{\partial_\mu h}
 =\mathcal R_{(\partial_\mu h)_B}.
$$
The injectivity of $g\mapsto\mathcal R_g$ now gives
$\mathrm{curry}_B(\partial_\mu h)=-\delta_{R_B}\mathrm{curry}_B h$
on algebraic tensors.
\end{proof}

\section{Relative bar and Koszul bimodules}
\label{app:relative-comparisons}\label{subsec:two-brane-resolutions}
We use the identifications $A=K\widehat\otimes\widehat S_{\widehat\varepsilon}(W_A)$
and $B=K\widehat\otimes\widehat S_{\widehat\varepsilon}(W_B)$ of \S\ref{subsec:two-brane-data}.
Following \cite[\S1]{FRW}, we construct continuous $A_\infty$ $A$--$B$ bimodule quasi-isomorphisms
$$
 \mathcal K_K(A;K)\longrightarrow\mathcal B_K(A;K)\overset{\mu}{\rightsquigarrow}K .
$$

\subsection{The left bar complex of \texorpdfstring{$A$}{A} relative to \texorpdfstring{$K$}{K} and its map to \texorpdfstring{$K$}{K}}
\label{app:relative-bar-bimodule-unital}

Let $\mathcal B_K(A;K)$ be the left bar complex of $A$ relative to $K$ in \S\ref{subsec:one-sided-bar-koszul}, with $K$ regarded as a left $A$-module via $a\cdot k=\epsilon_A(a)k$ in \eqref{eq:one-sided-augmentations} of \S\ref{subsec:bimodule-structure}. For $n\ge0$ and homogeneous monomials $a_0,\ldots,a_n\in A$, write $x=a_0\otimes_K\bar a_{K;[n]}\in\mathcal B_{K,n}(A;K)$, and fix a homogeneous $k\in K$.

The differential and left $A$-action on $\mathcal B_K(A;K)$ have suspended components
$$
d_{\mathrm{un}}^{0,0}=s\,d_{\mathcal B_K(A;K)}s^{-1},\qquad d_{\mathrm{un}}^{1,0}(\bar a;\bar x)=(-1)^{|a|-1}\overline{ax},
$$
for homogeneous $a\in A$. For $q\ge1$ and homogeneous $b_1,\ldots,b_q\in B$, set
\begin{equation}\label{eq:relative-bar-right-b-operations}
 d_{\mathrm{un}}^{0,q}(\overline{xk};\bar b_{{K;}[q]})
 =\sum_{j=0}^{n}(-1)^{|a_{[0,n]}|+j}
 s\Bigl((a_0\otimes_K\bar a_{K;[j]})\,
 s^{-1}d_K^{n-j,q}(\bar a_{[j+1,n]};\bar k;\bar b_{[q]})\Bigr).
\end{equation}
Set $d_{\mathrm{un}}^{p,q}=0$ for $p\ge1$ and $p+q\ge2$.

For $p,q\ge0$ and homogeneous monomials $\alpha_1,\ldots,\alpha_p\in A$, $b_1,\ldots,b_q\in B$, set
\begin{equation}\label{eq:relative-bar-to-k-components}
 \mu^{p,q}(\bar\alpha_{{K;}[p]};\overline{xk};\bar b_{{K;}[q]})
 \mathrel{{:=}}{}(-1)^{|\bar\alpha_{[p]}|+|a_{[0,n]}|+1} 
 \cdot d_K^{p+n+1,q}
 (\bar\alpha_{[p]},\bar a_0,\bar a_{[n]};
 \bar k;\bar b_{[q]}).
\end{equation}
The components $d_{\mathrm{un}}^{p,q}$ and $\mu^{p,q}$ have degrees $(0,1)$ and $(0,0)$, respectively.

\begin{proposition}\label{prop:relative-bar-to-k}
For $p,q\ge0$, the components $d_{\mathrm{un}}^{p,q}$ and $\mu^{p,q}$ descend to tensor products over $K$ and extend to continuous linear maps on
$$
 \bigoplus_{n\ge0}\Bigl(
 A[1]^{\widehat\otimes_K p}\widehat\otimes_K
 \mathcal B_{K,n}(A;K)[1]
 \widehat\otimes_K B[1]^{\widehat\otimes_K q}
 \Bigr),
$$
with values in $\mathcal B_K(A;K)[1]$ and $K[1]$, respectively. The components $d_{\mathrm{un}}^{p,q}$ equip $\mathcal B_K(A;K)$ with a continuous $A_\infty$ $A$--$B$ bimodule structure, and $\mu^{p,q}$ are the Taylor components of a continuous $A_\infty$ $A$--$B$ bimodule quasi-isomorphism $\mu:\mathcal B_K(A;K)\rightsquigarrow K$, with $\mu_{0,0}$ equal to the augmentation of $\mathcal B_K(A;K)$.
\end{proposition}

\begin{proof}
The derivatives occurring in $d_K^{p,q}$ have indices in $I_{+-}\sqcup I_{-+}$ by \S\ref{subsec:bimodule-structure}, and $\partial_{x_i}|_K=\partial_{\theta_i}|_K=0$ for these indices by \eqref{eq:brane-generator-indices} of \S\ref{subsec:two-brane-data}. Thus \eqref{eq:relative-bar-right-b-operations} and \eqref{eq:relative-bar-to-k-components} are $K$-balanced by the Leibniz rule, the shifted $K$-actions \eqref{eq:shifted-module-actions} and the $K$-linearity of $\epsilon_A$.

In each resolution degree $n$, continuity of $d_K^{n-j,q}$, $d_K^{p+n+1,q}$ and right multiplication by $K$ implies continuity of \eqref{eq:relative-bar-right-b-operations} and \eqref{eq:relative-bar-to-k-components}. Together with continuity of the differential and left $A$-action established in \S\ref{subsec:one-sided-bar-koszul}, this gives continuous linear maps $d_{\mathrm{un}}^{p,q}$ and $\mu^{p,q}$ on the direct sum in Proposition~\ref{prop:relative-bar-to-k}, endowed with the coproduct topology. Their compositions with \eqref{eq:coproduct-relative-tensor-map}, for $P_n=\mathcal B_{K,n}(A;K)[1]$, $M_i=A[1]$ and $N_j=B[1]$, are jointly continuous on products of homogeneous components.

We first verify the $A_\infty$ identities on algebraic tensor products over $\mathbb C$
(cf.~\cite[Propositions~3.3 and~3.5]{FRW}). In \eqref{eq:relative-bar-right-b-operations} and
\eqref{eq:relative-bar-to-k-components}, we thus replace $\overline{xk}$ by $\overline{a_0\otimes\bar
a_{[n]}\otimes k}$.

Give $t$ degree $(0,0)$ and leave $B$ unchanged. Extend the multiplication on $A$ to $A\otimes\mathbb
C[t]/(t^2)$ and the $A_\infty$ bimodule operations on $K$ to $K\otimes\mathbb C[t]/(t^2)$ by multiplying
the scalar coefficients in $\mathbb C[t]/(t^2)$. The $A_\infty$ identities still hold, since every term of each identity acquires the same scalar factor.

Consider the square-zero coderivation on
$$
\mathcal B^c\bigl(A\otimes\mathbb C[t]/(t^2),K\otimes\mathbb C[t]/(t^2),B\bigr).
$$
The coderivation preserves the subspace spanned by tensors containing exactly one $t$. Decompose this subspace according as $t$ occurs in an $A[1]$-factor or in the $K[1]$-factor. The second summand is invariant, and removing $t$ identifies the restricted coderivation with $\widetilde d_K$ on $\mathcal B^c(A,K,B)$. Thus the coderivation and its square-zero condition take the form
\begin{equation}\label{eq:relative-bar-block-identities}
 \begin{pmatrix}D&0\\T&\widetilde d_K\end{pmatrix},
 \qquad D^2=0,\qquad \widetilde d_KT+TD=0 .
\end{equation}

For $p,q,n\ge0$, the following map $J$ of degree $(0,-1)$ identifies $\mathcal B^c(A,\mathcal B(A;K),B)$ with the first summand
\begin{equation}\label{eq:relative-bar-suspension}
J(\bar\alpha_{[p]};\overline{a_0\otimes\bar a_{[n]}\otimes k};\bar b_{[q]})
=(-1)^{|\bar\alpha_{[p]}|+|a_{[0,n]}|}
 (\bar\alpha_{[p]},t\bar a_0,\bar a_{[n]};\bar k;\bar b_{[q]}).
\end{equation}
The coderivation induced by $d_{\mathrm{un}}^{p,q}$ and the bicomodule map induced by $\mu^{p,q}$ satisfy
\begin{equation}\label{eq:relative-bar-transport}
 \widetilde d_{\mathrm{un}}=-J^{-1}DJ,
 \qquad \widetilde\mu=-TJ.
\end{equation}

For $q\ge1$, the insertion of $d_K^{n-j,q}$ after $t\bar a_0,\bar a_{[j]}$ contributes the sign $(-1)^{|a_{[0,j]}|-j-1}$ in $D$. By \eqref{eq:relative-bar-suspension}, the corresponding coefficient in the $(0,q)$-component of $-J^{-1}DJ$ is
$$
(-1)^{1+|a_{[0,n]}|+|a_{[0,j]}|-j-1+|a_{[0,j]}|}=(-1)^{|a_{[0,n]}|+j},
$$
as in \eqref{eq:relative-bar-right-b-operations}. The $(0,0)$-component recovers the bar differential \eqref{eq:left-bar-differential} of \S\ref{subsec:one-sided-bar-koszul}. Among the terms involving the outer left inputs, only the multiplication of $\bar a$ and $t\bar a_0$
contributes to the corestriction. It gives $d_{\mathrm{un}}^{1,0}$. The minus sign in $-J^{-1}DJ$ accounts for the degrees $(0,-1)$ of $J$ and $(0,1)$ of the exterior bar differentials.

For $0\le r\le p$, the term of $-TJ$ retaining $\bar\alpha_{[r]}$ has coefficient
$$
(-1)^{|\bar\alpha_{[p]}|+|a_{[0,n]}|+1+|\bar\alpha_{[r]}|}=(-1)^{|\bar\alpha_{[r+1,p]}|+|a_{[0,n]}|+1},
$$
in agreement with the bicomodule map determined by \eqref{eq:relative-bar-to-k-components} via \eqref{eq:bicomodule-map-extension} of \S\ref{subsec:bicomodule-maps-coderivations}.

By \eqref{eq:relative-bar-block-identities} and \eqref{eq:relative-bar-transport},
$$
 \widetilde d_{\mathrm{un}}^{\,2}=J^{-1}D^2J=0,\qquad
 \widetilde d_K\widetilde\mu=-\widetilde d_KTJ=TDJ=\widetilde\mu\widetilde d_{\mathrm{un}}.
$$
Since $d_{\mathrm{un}}^{p,q}$ and $\mu^{p,q}$ are $K$-balanced, these identities hold on tensor products over $K$. By continuity in each resolution degree, they also hold on the completed tensor products.

By \eqref{eq:relative-bar-to-k-components} and \eqref{eq:one-sided-augmentations} of \S\ref{subsec:bimodule-structure}, $\mu_{0,0}$ is the augmentation $\mathcal B_K(A;K)\to K$. The contracting homotopy $h$ of \S\ref{subsec:one-sided-bar-koszul} shows that $\mu_{0,0}$ is a quasi-isomorphism.
\end{proof}

\subsection{The Koszul--bar comparison}
\label{app:relative-bar-bimodule-koszul-comparison}

For $E=A$ and $W=W_A$, \eqref{eq:classical-koszul-bar-free-modules} in \S\ref{subsec:classical-koszul-complexes} identifies the Koszul complex $\mathcal K_K(A;K)$ with $\bigoplus_{n\ge0}A\widehat\otimes S_{\widehat\varepsilon}^n(W_A[1])$. For homogeneous $a\in A$, $c\in S_{\widehat\varepsilon}^n(W_A[1])$ and $k\in K$, the right $K$-action on $\mathcal K_K(A;K)$ is $(a\otimes c)k=\widehat\varepsilon(\deg c,\deg k)\,ak\otimes c$.

Under this identification, the inclusion $\iota_A$ into $\overline{\mathcal B}_K(A;K)$ is given, for homogeneous $w_1,\ldots,w_n\in W_A$, by
\begin{equation}\label{eq:relative-antisymmetrization-map}
 \iota_A(a\otimes\bar w_{[n]}^\odot)
 =\sum_{\sigma\in\mathfrak S_n}\epsilon_\beta(\sigma;\bar w_{[n]})\,
 a\otimes_K\bar w_{\sigma(1)}\otimes_K\cdots\otimes_K\bar w_{\sigma(n)} .
\end{equation}
For the corresponding map associated to a Hecke symmetry, see Wambst~\cite[Lemmas~5.2--5.3]{Wambst}.

For $0<w<n$, denote by $\Delta_{n-w,w}(c)$ the component of the unshuffle coproduct \eqref{eq:unshuffle-coproduct} of \S\ref{subsec:reduced-symmetric-coalgebra} in $S_{\widehat\varepsilon}^{n-w}(W_A[1])\otimes S_{\widehat\varepsilon}^w(W_A[1])$, and set $\Delta_{0,n}(c)=1\otimes c$ and $\Delta_{n,0}(c)=c\otimes1$.

Let $B^\circ=K\otimes S_{\widehat\varepsilon}(W_B)\subseteq B$ be the dense graded subalgebra of $B$ in the model of \S\ref{subsec:two-brane-data}. Under the identification $W_B\cong(W_A[1])^\vee$ of \S\ref{subsec:keller-condition}, we define a bilinear map $\mathcal K_K(A;K)\otimes B^\circ\longrightarrow\mathcal K_K(A;K)$ of degree $(0,0)$ by
\begin{equation}\label{eq:classical-koszul-right-action}
(a\otimes c)\cdot(kb_\nu)
={} (-1)^w\widehat\varepsilon(\deg c,\deg k)
\prod_{i\in I_{+-}}
\varepsilon(\deg_G e_i,\deg_G e_i)^{\nu_i}
\cdot\sum_{(c)}
\langle b_\nu,c_{(2)}\rangle_w
\,ak\otimes c_{(1)}
\end{equation}
for PBW monomials $b_\nu\in S_{\widehat\varepsilon}^w(W_B)$, $w=\sum_i\nu_i\le n$, where $\Delta_{n-w,w}(c)=\sum_{(c)}c_{(1)}\otimes c_{(2)}$, and by $(a\otimes c)\cdot(kb_\nu)=0$ for $n<w$. For $w=0$, \eqref{eq:classical-koszul-right-action} recovers the right $K$-action on $\mathcal K_K(A;K)$.

Formula~\eqref{eq:classical-koszul-right-action} extends in each resolution degree $n$ to a continuous linear map
$$
\mathcal K_{K,n}(A;K)\widehat\otimes B
\longrightarrow\bigoplus_{j=0}^{n}\mathcal K_{K,j}(A;K),
$$
since only the components $K\widehat\otimes S_{\widehat\varepsilon}^w(W_B)$ with $w\le n$ contribute, the symmetric powers are finite-dimensional, and multiplication in $A$ is continuous. Joint continuity of the right action follows from the coproduct topology and the map \eqref{eq:coproduct-tensor-map} of \S\ref{subsec:direct-sums-over-length}.

\begin{proposition}[{Variant of \cite[Theorem~5.1]{FRW}}]
\label{prop:relative-ainfty}
With the right action of \eqref{eq:classical-koszul-right-action}, $\mathcal K_K(A;K)$ is a differential $\widehat G$-graded $A$--$B$ bimodule with continuous actions.
The composite $\iota_{A,K}$ of
$$
\mathcal K_K(A;K)
\xrightarrow{\iota_A}
\overline{\mathcal B}_K(A;K)
\hookrightarrow
\mathcal B_K(A;K)
$$
is a strict continuous $A_\infty$ $A$--$B$ bimodule quasi-isomorphism.
\end{proposition}

\begin{proof}
By Proposition~\ref{prop:classical-koszul-bar-comparison} and the homotopy equivalence of \S\ref{subsec:normalized-bar-contraction}, $\iota_{A,K}$ is a continuous left $A$-linear homotopy equivalence. Since $d_{\mathrm{un}}^{p,q}=0$ for $p\ge1$ and $p+q\ge2$, it remains to establish the following identities for homogeneous $m\in\mathcal K_K(A;K)$ and $b,b_1,\ldots,b_q\in B$:
\begin{equation}\label{eq:relative-iota-identities}
 d_{\mathrm{un}}^{0,1}(s\iota_{A,K}(m);sb)=(-1)^{|m|-1}s\iota_{A,K}(m\cdot b),\qquad d_{\mathrm{un}}^{0,q}(s\iota_{A,K}(m);\bar b_{K;[q]})=0\quad(q\ge2).
\end{equation}

By continuity and density, it suffices to take $m=a\otimes\bar w_{[n]}^\odot$, with $a\in A$ homogeneous, $w_1,\ldots,w_n$ coordinate generators in $W_A$, and homogeneous monomials $b,b_1,\ldots,b_q\in B^\circ$.

The second identity follows directly from the support condition \eqref{eq:bimodule-operation-support} of \S\ref{subsec:bimodule-structure}: the $j$-th summand of \eqref{eq:relative-bar-right-b-operations} applied to $s\iota_{A,K}(m)$ vanishes unless $n-j=n-j+q-1$.

For $q=1$ and $b=kb_\nu$, where $w=\sum_i\nu_i$, the support condition \eqref{eq:bimodule-operation-support} permits only $j=n-w$ in \eqref{eq:relative-bar-right-b-operations}. If $n<w$, both sides of the first identity in \eqref{eq:relative-iota-identities} vanish. For $n\ge w$, we group the permutations in \eqref{eq:relative-antisymmetrization-map} by the set of indices occupying the first $n-w$ positions. The first identity then reduces to
$$
m\cdot b
={} (-1)^{w+1}
\sum_{\substack{I\sqcup J=[n]\\|J|=w}}
\epsilon_\beta(I,J;\bar w_{[n]})
(a\otimes\bar w_I^\odot)
s^{-1}d_K^{w,1}
\left(\sum_{\sigma\in\mathfrak S_w}\beta_\sigma(\bar w_J);s1_K;sb\right).
$$
Here $(-1)^{|m|+w}=(-1)^{|m|-1}(-1)^{w+1}$ compares the coefficient in \eqref{eq:relative-bar-right-b-operations} with the suspension sign in \eqref{eq:relative-iota-identities}.

The value of $s^{-1}d_K^{w,1}$ on the symmetrization of $\bar w_J$ is
\begin{equation}\label{eq:relative-koszul-symmetrized-evaluation}
\begin{aligned}
s^{-1}d_K^{w,1}\left(\sum_{\sigma\in\mathfrak S_w}\beta_\sigma(\bar w_J);s1_K;sb\right)=-\widehat\varepsilon(\deg\bar w_J,\deg k)\prod_{i\in I_{+-}}\varepsilon(\deg_G e_i,\deg_G e_i)^{\nu_i}\,k\langle b_\nu,\bar w_J^\odot\rangle_w.
\end{aligned}
\end{equation}

For homogeneous $a_1,\ldots,a_w\in A$, the formulas \eqref{eq:left-handed-hom} for $\mathrm{res}_A^{-1}$ and \eqref{eq:derived-right-action-components} for $R_{B,1}$ yield
$$
s^{-1}d_K^{w,1}(\bar a_{[w]};s1_K;sb)
=(-1)^{|b|+1}\widehat\varepsilon(\deg\bar a_{[w]},\deg b)
(\mathrm{res}_A^{-1}R_{B,1}(b))(1_A\otimes\bar a_{[w]}\otimes1_K).
$$
The two additional inverse suspensions in $d_K^{w,1}$ contribute $-1$ by \eqref{eq:ordered-inverse-shifts}, and replacing $\deg a_{[w]}$ by $\deg\bar a_{[w]}$ in the braiding contributes $(-1)^{w|b|}$.

Symmetrize the evaluation of $\mathrm{res}_A^{-1}R_{B,1}(b)$ in the preceding formula using
\eqref{eq:relative-antisymmetrization-map}. By the definition of $\mathsf P_B$ in
\eqref{eq:keller-comparison-composites}, this gives $(\vartheta_B\mathsf P_BR_{B,1}(b))(1_A\otimes\bar
w_J^\odot)$. By continuity and density, \eqref{eq:keller-star-evaluation} of
Appendix~\ref{app:keller-details} holds for homogeneous $u=k\in K$. Applying
\eqref{eq:keller-pairing-map} at $1_A\otimes\bar w_J^\odot$, we obtain
$$
(\vartheta_B\mathsf P_BR_{B,1}(b))(1_A\otimes\bar w_J^\odot)=(-1)^{|k|}
\prod_{i\in I_{-+}}\varepsilon(\deg_G e_i,\deg_G e_i)^{\nu_i}
\,k\langle b_\nu,\bar w_J^\odot\rangle_w.
$$
If $\langle b_\nu,\bar w_J^\odot\rangle_w\ne0$, then $\deg\bar w_J=-\deg b_\nu$. By multiplicativity of $\widehat\varepsilon$ and $b=kb_\nu$,
$$
(-1)^{|b|+1+|k|}\widehat\varepsilon(\deg\bar w_J,\deg b)=-\widehat\varepsilon(\deg\bar w_J,\deg k)\varepsilon(\deg_G b_\nu,\deg_G b_\nu).
$$
Since $\varepsilon(\deg_G b_\nu,\deg_G b_\nu)=\prod_{i\in I_{+-}\sqcup I_{-+}}\varepsilon(\deg_G e_i,\deg_G e_i)^{\nu_i}$ and $\varepsilon(\deg_G e_i,\deg_G e_i)^2=1$, the factors indexed by $I_{-+}$ cancel, giving \eqref{eq:relative-koszul-symmetrized-evaluation}.

The right $K$-action contributes $\widehat\varepsilon(\deg\bar w_I,\deg k)$, so \eqref{eq:relative-koszul-symmetrized-evaluation} gives the combined factor $(-1)^w\widehat\varepsilon(\deg\bar w_{[n]},\deg k)$.
By the unshuffle coproduct formula \eqref{eq:unshuffle-coproduct}, with the components for $w=0,n$ as defined above, the resulting sum equals the right-hand side of \eqref{eq:classical-koszul-right-action}. This proves the first identity in \eqref{eq:relative-iota-identities}.

By injectivity of $\iota_{A,K}$, the restricted operations satisfy the $A_\infty$ bimodule identities of Proposition~\ref{prop:relative-bar-to-k}. By \eqref{eq:relative-iota-identities}, all higher operations vanish. By definition, the left and right units both act as the identity. Hence $\mathcal K_K(A;K)$ is a differential $\widehat G$-graded $A$--$B$ bimodule and $\iota_{A,K}$ is strict.
\end{proof}

\begin{ack}
We are grateful to Xiaojun Chen for his continuous support.
This work is supported by NSFC (Nos.~12271377, 12690015 and W2612040).
The work of G.S. was partly supported by the RSF grant 25-11-00210.
\end{ack}

\begin{ai}

We completed the main proofs and checked the signs by hand in the Deligne--Morgan bigraded setting before using generative AI.
We used ChatGPT (OpenAI) primarily to organize the manuscript and improve the exposition,
and also to locate relevant references and fill in some technical
details. 
We have verified the mathematical arguments and take
full responsibility for the content of this paper.
\end{ai}


\begin{thebibliography}{99}

\bibitem{ArdizzoniGoyvaertsMenini}
A.~Ardizzoni, I.~Goyvaerts and C.~Menini,
\href{https://doi.org/10.2989/16073606.2022.2112106}{Pre-rigid monoidal categories},
\textit{Quaest. Math.} \textbf{46} (2023), no.~8, 1503--1546.

\bibitem{ArnalManchonMasmoudi}
D.~Arnal, D.~Manchon and M.~Masmoudi,
Choix des signes pour la formalité de M. Kontsevich,
\textit{Pacific J. Math.} \textbf{203} (2002), no.~1, 23--66.

\bibitem{BahturinMontgomery}
Y.~Bahturin and S.~Montgomery,
PI-envelopes of Lie superalgebras,
\textit{Proc. Amer. Math. Soc.} \textbf{127} (1999), no.~10, 2829--2839.

\bibitem{Beilinson1996}
A.~Beilinson, V.~Ginzburg and W.~Soergel,
Koszul duality patterns in representation theory,
\textit{J. Amer. Math. Soc.} \textbf{9} (1996), no.~2, 473--527.

\bibitem{Braverman1996}
A.~Braverman and D.~Gaitsgory,
Poincaré--Birkhoff--Witt theorem for quadratic algebras of Koszul type,
\textit{J. Algebra} \textbf{181} (1996), no.~2, 315--328.

\bibitem{CFFR}
D.~Calaque, G.~Felder, A.~Ferrario and C.~A.~Rossi,
\href{https://doi.org/10.1112/S0010437X10004847}{Bimodules and branes in deformation quantization},
\textit{Compos. Math.} \textbf{147} (2011), no.~1, 105--160.

\bibitem{CFR}
D.~Calaque, G.~Felder and C.~A.~Rossi,
Deformation quantization with generators and relations,
\textit{J. Algebra} \textbf{337} (2011), 1--12.

\bibitem{CantariniKac2007}
N.~Cantarini and V.~G.~Kac,
Classification of linearly compact simple Jordan and generalized Poisson superalgebras,
\textit{J. Algebra} \textbf{313} (2007), no.~1, 100--124.

\bibitem{cattaneo2004}
A.~S.~Cattaneo and G.~Felder,
Coisotropic submanifolds in Poisson geometry and branes in the Poisson sigma model,
\textit{Lett. Math. Phys.} \textbf{69} (2004), 157--175.

\bibitem{CFRelative}
A.~S.~Cattaneo and G.~Felder,
Relative formality theorem and quantisation of coisotropic submanifolds,
\textit{Adv. Math.} \textbf{208} (2007), no.~2, 521--548.

\bibitem{CattaneoRossiTorossian}
A.~S.~Cattaneo, C.~A.~Rossi and C.~Torossian,
\href{https://doi.org/10.1016/j.geomphys.2013.07.001}{Biquantization of symmetric pairs and the quantum shift},
\textit{J. Geom. Phys.} \textbf{74} (2013), 211--250.

\bibitem{Chenyu}
R.~Chen and S.~Yu,
Differential calculus on bigraded spaces and Koszul duality,
preprint, \href{https://arxiv.org/abs/2512.20127v2}{arXiv:2512.20127v2} (2026).

\bibitem{oystaeyen2006}
X.-W.~Chen, T.~Petit and F.~Van Oystaeyen,
Note on the cohomology of color Hopf and Lie algebras,
\textit{J. Algebra} \textbf{299} (2006), no.~1, 419--442.

\bibitem{CovoloMichel}
T.~Covolo and J.-P.~Michel,
Determinants over graded-commutative algebras, a categorical viewpoint,
\textit{Enseign. Math.} \textbf{62} (2016), no.~3--4, 361--420.

\bibitem{deligne1999notes}
P.~Deligne and J.~W.~Morgan,
Notes on supersymmetry (following Joseph Bernstein),
in \textit{Quantum fields and strings: a course for mathematicians},
vol.~1, Amer. Math. Soc., Providence, RI, 1999, 41--97.

\bibitem{DolgushevRationalFormality}
V.~A.~Dolgushev,
\href{https://doi.org/10.1093/imrn/rnx045}{A formality quasi-isomorphism for Hochschild cochains over rationals can be constructed recursively},
\textit{Int. Math. Res. Not. IMRN} 2018, no.~18, 5729--5785.

\bibitem{DolgushevRogersEnhancement}
V.~A.~Dolgushev and C.~L.~Rogers,
\href{https://doi.org/10.1007/s10485-016-9424-4}{On an enhancement of the category of shifted $L_\infty$-algebras},
\textit{Appl. Categ. Structures} \textbf{25} (2017), no.~4, 489--503.

\bibitem{Etingof}
P.~Etingof,
Koszul duality and the PBW theorem in symmetric tensor categories in positive characteristic,
\textit{Adv. Math.} \textbf{327} (2018), 128--160.

\bibitem{FerrarioThesis}
A.~Ferrario,
\href{https://doi.org/10.3929/ethz-a-007116213}{\textit{$A_\infty$-bimodules in deformation quantization}},
doctoral thesis no.~20224, ETH Z\"urich, 2012.

\bibitem{ferrario2012}
A.~Ferrario,
Deformation quantization of $A_\infty$-Morita equivalences,
preprint, \href{https://arxiv.org/abs/1206.2846}{arXiv:1206.2846} (2012).

\bibitem{FRW}
A.~Ferrario, C.~A.~Rossi and T.~Willwacher,
\href{https://doi.org/10.1007/s11005-010-0439-8}{A note on the Koszul complex in deformation quantization},
\textit{Lett. Math. Phys.} \textbf{95} (2011), no.~1, 27--39.

\bibitem{Freni2026}
P.~Freni,
\href{https://doi.org/10.1007/s10485-025-09844-w}{On vector spaces with formal infinite sums},
\textit{Appl. Categ. Structures} \textbf{34} (2026), no.~2, Paper No.~15, 62 pp.

\bibitem{GuanHolsteinLazarevRasmussen2026}
A.~Guan, J.~Holstein, A.~Lazarev and K.~Rasmussen,
Hochschild cohomology of the second kind: Koszul duality and Morita invariance,
preprint, \href{https://arxiv.org/abs/2312.16645v5}{arXiv:2312.16645v5} (2026).

\bibitem{Stasheff2006}
H.~Kajiura and J.~Stasheff,
Homotopy algebras inspired by classical open-closed string field theory,
\textit{Comm. Math. Phys.} \textbf{263} (2006), no.~3, 553--581.

\bibitem{KellerDerivingDG}
B.~Keller,
\href{https://doi.org/10.24033/asens.1689}{Deriving DG categories},
\textit{Ann. Sci. \'Ecole Norm. Sup.} (4) \textbf{27} (1994), no.~1, 63--102.

\bibitem{KellerAInfinity}
B.~Keller,
Introduction to $A_\infty$-algebras and modules,
\textit{Homology Homotopy Appl.} \textbf{3} (2001), no.~1, 1--35.

\bibitem{KellerDerivedInvariance}
B.~Keller,
Derived invariance of higher structures on the Hochschild complex,
unpublished manuscript, 2003, revised 2018,
\url{https://webusers.imj-prg.fr/~bernhard.keller/publ/dih.pdf}.

\bibitem{KhoroshkinMerkulov}
A.~Khoroshkin and S.~Merkulov,
\href{https://doi.org/10.1007/s00220-023-04829-z}{On deformation quantization of quadratic Poisson structures},
\textit{Comm. Math. Phys.} \textbf{404} (2023), no.~2, 597--628.

\bibitem{Kontsevich}
M.~Kontsevich,
Deformation quantization of Poisson manifolds,
\textit{Lett. Math. Phys.} \textbf{66} (2003), no.~3, 157--216.

\bibitem{laurent2012poisson}
C.~Laurent-Gengoux, A.~Pichereau and P.~Vanhaecke,
\textit{Poisson structures},
Grundlehren Math. Wiss., vol.~347, Springer, Heidelberg, 2013.

\bibitem{LiaoSeol2023}
H.-Y.~Liao and S.~Seol,
\href{https://doi.org/10.1016/j.matpur.2023.02.003}{Keller admissible triples and Duflo theorem},
\textit{J. Math. Pures Appl.} (9) \textbf{174} (2023), 1--43.

\bibitem{LodayVallette}
J.-L.~Loday and B.~Vallette,
\href{https://doi.org/10.1007/978-3-642-30362-3}{\textit{Algebraic operads}},
Grundlehren Math. Wiss., vol.~346, Springer, Heidelberg, 2012.

\bibitem{lu2008koszul}
D.~M.~Lu, J.~H.~Palmieri, Q.~S.~Wu and J.~J.~Zhang,
Koszul equivalences in $A_\infty$-algebras,
\textit{New York J. Math.} \textbf{14} (2008), 325--378.

\bibitem{Manin1987}
Yu.~I.~Manin,
Some remarks on Koszul algebras and quantum groups,
\textit{Ann. Inst. Fourier (Grenoble)} \textbf{37} (1987), no.~4, 191--205.

\bibitem{MerkulovWillwacherTwoStep}
S.~Merkulov and T.~Willwacher,
An explicit two step quantization of Poisson structures and Lie bialgebras,
\textit{Comm. Math. Phys.} \textbf{364} (2018), no.~2, 505--578.

\bibitem{PetitVanOystaeyen}
T.~Petit and F.~Van Oystaeyen,
On the generalized enveloping algebra of a color Lie algebra,
\textit{Algebr. Represent. Theory} \textbf{10} (2007), no.~4, 367--378.

\bibitem{PolishchukPositselski2005}
A.~Polishchuk and L.~Positselski,
\textit{Quadratic algebras},
University Lecture Series, vol.~37, Amer. Math. Soc., Providence, RI, 2005.

\bibitem{Pop}
H.~C.~Pop,
A generalization of Scheunert's theorem on cocycle twisting of color Lie algebras,
preprint, \href{https://arxiv.org/abs/q-alg/9703002}{arXiv:q-alg/9703002} (1997).

\bibitem{Positselski2024}
L.~Positselski,
\href{https://doi.org/10.17323/1609-4514-2024-24-2-219-286}{Exact categories of topological vector spaces with linear topology},
\textit{Mosc. Math. J.} \textbf{24} (2024), no.~2, 219--286.

\bibitem{Priddy}
S.~B.~Priddy,
Koszul resolutions,
\textit{Trans. Amer. Math. Soc.} \textbf{152} (1970), 39--60.

\bibitem{rossi2013}
C.~A.~Rossi,
The Chevalley--Eilenberg complex and deformation quantization in presence of two branes,
\textit{Algebr. Represent. Theory} \textbf{16} (2013), no.~3, 819--841.

\bibitem{ScheunertConference}
M.~Scheunert,
\href{https://doi.org/10.1063/1.524113}{Generalized Lie algebras},
\textit{J. Math. Phys.} \textbf{20} (1979), no.~4, 712--720.

\bibitem{SheridanHMS2015}
N.~Sheridan,
\href{https://doi.org/10.1007/s00222-014-0507-2}{Homological mirror symmetry for Calabi--Yau hypersurfaces
in projective space},
\textit{Invent. Math.} \textbf{199} (2015), no.~1, 1--186.

\bibitem{ShoikhetPBW2007}
B.~Shoikhet,
Kontsevich formality and PBW algebras,
preprint, \href{https://arxiv.org/abs/0708.1634}{arXiv:0708.1634} (2007).

\bibitem{ShoikhetKoszul}
B.~Shoikhet,
Koszul duality in deformation quantization and
Tamarkin's approach to Kontsevich formality,
\textit{Adv. Math.} \textbf{224} (2010), no.~3, 731--771.

\bibitem{StacksProject}
The Stacks Project Authors,
\textit{Stacks Project},
\url{https://stacks.math.columbia.edu}.

\bibitem{Tamarkin1998}
D.~E.~Tamarkin,
Another proof of M. Kontsevich formality theorem for $\mathbb R^n$,
preprint, \href{https://arxiv.org/abs/math/9803025}{arXiv:math/9803025} (1998).

\bibitem{Wambst}
M.~Wambst,
Complexes de Koszul quantiques,
\textit{Ann. Inst. Fourier (Grenoble)} \textbf{43} (1993), no.~4, 1089--1156.

\bibitem{WillwacherModules}
T.~Willwacher,
\href{https://doi.org/10.1007/s11005-007-0179-6}{A counterexample to the quantizability of modules},
\textit{Lett. Math. Phys.} \textbf{81} (2007), no.~3, 265--280.

\bibitem{Willwacher2015}
T.~Willwacher,
Characteristic classes in deformation quantization,
\textit{Int. Math. Res. Not. IMRN} 2015, no.~15, 6538--6557.

\bibitem{WillwacherGraphComplex2015}
T.~Willwacher,
M. Kontsevich's graph complex and the Grothendieck--Teichm\"uller Lie algebra,
\textit{Invent. Math.} \textbf{200} (2015), no.~3, 671--760.

\end{thebibliography}
\end{document}